\documentclass[reqno]{amsart}

\usepackage[a4paper]{geometry}
\IfFileExists{t2aenc.def}{\usepackage[T2A]{fontenc}}{%
  \usepackage[T1]{fontenc}
  \IfFileExists{lmodern.sty}{\usepackage{lmodern}}{}}
\usepackage[utf8]{inputenc}
\IfFileExists{ukraineb.ldf}{\usepackage[ukrainian,russian,english]{babel}}{%
  \usepackage[english]{babel}}

\usepackage{amsmath,amssymb,mathtools}
\usepackage[mathscr]{eucal}
\usepackage{comment,enumerate,multicol}
\IfFileExists{accents.sty}{\usepackage{accents}}{}
\IfFileExists{dsfont.sty}{\usepackage{dsfont}}{}
\usepackage{booktabs,array,placeins}
\usepackage[font=small,labelfont=bf,labelsep=period]{caption}

\usepackage{xcolor}
\usepackage{tikz}
\usetikzlibrary{arrows.meta,calc,decorations.markings,patterns,positioning}

\definecolor{darkgreen}{rgb}{0.13,0.55,0.13}
\definecolor{revisiongreen}{HTML}{006B35}

\definecolor{rhInk}{HTML}{243447}
\definecolor{rhMuted}{HTML}{55677A}
\definecolor{rhRule}{HTML}{B8C4CE}
\definecolor{rhPale}{HTML}{F3F6F8}
\definecolor{rhBlue}{HTML}{255F85}
\definecolor{rhTeal}{HTML}{206F65}
\definecolor{rhAmber}{HTML}{9C5920}
\definecolor{rhViolet}{HTML}{6B548E}
\definecolor{rhBand}{HTML}{F8E6BD}
\definecolor{rhPos}{HTML}{F6E2BA}
\definecolor{rhNeg}{HTML}{D8EAF1}
\definecolor{rhI}{HTML}{EDF1F6}
\definecolor{rhII}{HTML}{D4E7F4}
\definecolor{rhIII}{HTML}{D5EDE5}
\definecolor{rhIV}{HTML}{F8E5BB}
\definecolor{rhV}{HTML}{EAE1F4}

\tikzset{
  rh axis/.style={draw=rhInk,line width=.55pt,-{Stealth[length=2mm]}},
  rh real/.style={draw=rhMuted,line width=.5pt},
  rh guide/.style={draw=rhRule,line width=.38pt},
  rh lip/.style={line width=.8pt},
  rh mid arrow/.style={
    postaction={decorate},
    decoration={markings,mark=at position #1 with
      {\arrow{Stealth[length=2.15mm,width=1.55mm]}}}
  },
  rh title/.style={font=\small\bfseries,text=rhInk,anchor=west},
  rh label/.style={font=\footnotesize,text=rhInk},
  rh note/.style={font=\scriptsize,text=rhMuted},
  rh dot/.style={circle,fill=rhInk,inner sep=0pt,minimum size=3.3pt},
  rh endpoint/.style={
    circle,draw=rhMuted,fill=white,line width=.62pt,
    inner sep=0pt,minimum size=3.7pt
  }
}

\usepackage[colorlinks=true]{hyperref}
\hypersetup{
  urlcolor=blue,
  citecolor=red,
  linkcolor=blue,
  pdftitle={Long-time asymptotics for the two-component modified
    Camassa-Holm system with step-like boundary conditions}
}
\newif\ifmchamsrefs
\IfFileExists{amsrefs.sty}{\mchamsrefstrue}{}
\ifmchamsrefs
  \usepackage[initials,nobysame]{amsrefs}
\else
  \NewCommandCopy{\mchbasecite}{\cite}
  \newcommand{\mchdetailcite}[2]{\mchbasecite[#2]{#1}}
  \RenewDocumentCommand{\cite}{m t*}{%
    \IfBooleanTF{#2}{\mchdetailcite{#1}}{\mchbasecite{#1}}}
\fi

\numberwithin{equation}{section}
\theoremstyle{plain}
\newtheorem{theorem}{Theorem}[section]

\theoremstyle{definition}
\newtheorem*{rh-pb*}{Basic RH problem}
\newtheorem*{rh-I*}{RH problem normalized as $I$ at $\infty$}
\newtheorem*{sol-rh-pb*}{Soliton RH problem}
\newtheorem*{data*}{Data of this RH problem associated with $\BS{u_0(x)}$}

\theoremstyle{remark}
\newtheorem{remark}[theorem]{Remark}
\newtheorem*{notations*}{Notations}
\newtheorem*{assumptions*}{Assumptions}

\providecommand{\BS}[1]{\boldsymbol{#1}}
\newcommand{\R}{\mathbb{R}}
\newcommand{\dd}{\mathrm{d}}
\newcommand{\eul}{\mathrm{e}}
\newcommand{\e}{\eul}
\newcommand{\ii}{\mathrm{i}}
\newcommand{\ord}{\mathrm{O}}

\providecommand{\abs}[1]{\lvert#1\rvert}

\newlength{\dhatheight}

\renewcommand{\Im}{\operatorname{Im}}
\renewcommand{\Re}{\operatorname{Re}}
\newcommand{\diag}{\operatorname{diag}}
\DeclareMathOperator{\Res}{Res}

\newcommand{\bl}{\textcolor{blue}}

\newif\ifshort
\shorttrue

\allowdisplaybreaks[2]
\title[Long-time asymptotics for the two-component mCH system]{%
  Long-time asymptotics for the two-component modified
  Camassa--Holm system with step-like boundary conditions}

\author[Iryna Karpenko]{Iryna Karpenko}
\address{IK: Faculty of Mathematics\\ University of Vienna\\
Oskar-Morgenstern-Platz 1\\ 1090 Wien\\ Austria\\ and B. Verkin Institute for Low Temperature Physics and Engineering\\ 47, Nauky ave\\ 61103 Kharkiv\\ Ukraine}
\email{\href{mailto:iryna.karpenko@univie.ac.at}{iryna.karpenko@univie.ac.at}}

\author[Dmitry Shepelsky]{Dmitry Shepelsky}
\address{DS: B.Verkin Institute for Low Temperature Physics and Engineering, Kharkiv, Ukraine\\ and V.N.Karazin Kharkiv National University, Ukraine}
\email{\href{mailto:shepelsky@yahoo.com }{shepelsky@yahoo.com}}

\author[Gerald Teschl]{Gerald Teschl}
\address{GT: Faculty of Mathematics\\ University of Vienna\\
Oskar-Morgenstern-Platz 1\\ 1090 Wien\\ Austria}
\email{\href{mailto:gerald.teschl@univie.ac.at}{gerald.teschl@univie.ac.at}}


\begin{document}

\begin{abstract}
We study the long-time asymptotics of solutions of the two-component
modified Camassa--Holm system with step-like backgrounds $0<A_1<A_2$.
Assuming that the discrete spectrum is empty, we apply nonlinear
steepest descent to the left and right Riemann--Hilbert problems
to compute the leading terms of $u$ and $v$ in five sectors
determined by $\xi=x/t$. Both fields converge exponentially to
$A_1$ in sector~I and to $A_2$ in sector~V. Their common leading
correction to $A_1$ consists of two oscillatory terms in sector~II
and one in sector~III, each of order $t^{-1/2}$. In sector~IV,
where $3A_1^2<\xi<3A_2^2$, the rarefaction profile $\sqrt{\xi/3}$
connects the two backgrounds and approximates both fields with an
error of order $t^{-1}$. The estimates are uniform for $\xi$ in
compact subintervals of each sector.
\end{abstract}

\maketitle

\section{Introduction}

We study the large-time behavior of solutions of the Cauchy problem
for the two-component modified Camassa--Holm (2-mCH) system
\begin{equation}\label{eq:pde}
 \begin{aligned}
  m_t+(Qm)_x&=0, &\qquad m&=u-u_{xx},\\
  n_t+(Qn)_x&=0, & n&=v-v_{xx},
 \end{aligned}
 \qquad Q=(u-u_x)(v+v_x),\qquad x\in\R,\quad t>0.
\end{equation}
The initial values $u(x,0)=u_0(x)$ and $v(x,0)=v_0(x)$ satisfy
\[
 \lim_{x\to-\infty}(u_0(x),v_0(x))=(A_1,A_1),\qquad
 \lim_{x\to+\infty}(u_0(x),v_0(x))=(A_2,A_2),\qquad
 0<A_1<A_2.
\]
We assume that these limits persist for each fixed $t>0$ and that
the initial momenta $m_0=u_0-u_{0,xx}$ and $n_0=v_0-v_{0,xx}$ are
positive. 

In~\cite{KST26}, we have developed the
Riemann--Hilbert (RH) formalism for this Cauchy problem. They
constructed a $2\times2$ matrix RH problem for the left background
$A_1$ and another for the right background $A_2$. Their parametric
formulas for $u$ and $v$ involve the scattering data and the initial
momentum ratio $m_0/n_0$. We apply the nonlinear steepest descent
method of Deift and Zhou~\cite{DZ93} to derive the asymptotics of
both fields as $t\to+\infty$ in five sectors of the $(x,t)$-plane
determined by the ratio $x/t$. We focuse on the case when discrete spectrum is empty.

In the absence of discrete spectrum, the sign distributions of the
left and right phases determine the contour deformations in the five
limiting sectors in reciprocal coordinates. Reconstructing the physical
coordinate $x$ in each sector gives the limiting ray
map~\eqref{eq:signature-physical-map} of
Section~\ref{subsec:pole-free-physical-rays}.

Write $\xi=x/t$. In sector~I ($\xi<3A_1^2/4$), both fields converge
exponentially to the left background $A_1$
(Theorem~\ref{thm:sector-i-background}). In sectors~II and~III, the
leading oscillatory correction to $A_1$ is the same for $u$ and $v$.
It is of order $t^{-1/2}$, with a remainder of order $t^{-1}\log t$.
Two pairs of real stationary points of the left phase contribute to
this correction in sector~II ($3A_1^2/4<\xi<A_1^2$), and one pair
contributes in sector~III ($A_1^2<\xi<3A_1^2$)
(Theorems~\ref{thm:sector-ii-fields} and~\ref{thm:sector-iii-fields}).

In sector~IV ($3A_1^2<\xi<3A_2^2$), both fields follow the
rarefaction profile $\sqrt{\xi/3}$ with an error of order $t^{-1}$.
This profile increases from $A_1$ to $A_2$
(Theorem~\ref{thm:sector-iv-fields}). In sector~V ($\xi>3A_2^2$),
both fields converge exponentially to the right background $A_2$
(Theorem~\ref{thm:sector-v-background}). In all five sectors, $u-v$
is exponentially small. All estimates are uniform for $\xi$ in
compact subintervals of the respective sectors as $t\to+\infty$.
Theorem~\ref{thm:solitonless-main-results} collects the five
asymptotic formulas, valid both in the generic case and at a simple
resonance at $\pm A_2^{-1}$.

System~\eqref{eq:pde} was introduced by Song, Qu, and Qiao~\cite{SQQ11}. Setting $v=u$ reduces it
to the scalar modified Camassa--Holm (mCH) equation
\[
 m_t+\bigl((u^2-u_x^2)m\bigr)_x=0,\qquad m=u-u_{xx}.
\]
Boutet de Monvel, Karpenko, and Shepelsky~\cite{BKS20} developed
the RH approach to the scalar Cauchy problem for solutions tending
to the same nonzero constant as $x\to\pm\infty$. In a subsequent
paper~\cite{BKS21}, they showed that when this constant is $1$ and
the discrete spectrum is empty, the leading terms of $u(x,t)-1$
in the sectors $3/4<x/t<1$ and $1<x/t<3$ are modulated oscillations
of order $t^{-1/2}$. On the same unit background,
Karpenko~\cite{Karpenko2022}*{Theorem~4.1} determined the individual
soliton profiles in the sector $3<x/t<9$ for simple discrete
eigenvalues corresponding to smooth solitons.

In~\cite{KST22}, we extended the RH approach to the scalar mCH equation
with step-like boundary conditions and obtained a parametric representation
of the solution. For the \textit{increasing step} $0<A_1<A_2$ considered
here, we proved in~\cite{KST25} that the scalar problem is globally solvable
in reciprocal coordinates and gave a positivity condition for reconstruction
in the physical coordinate.
Fan, Li, and Yang~\cite{FLY} studied the long-time asymptotics for
the opposite ordering, with left background $1$ and right background
$1/c$, where $c>1$ (\textit{decreasing step}). For this decreasing step, they identified sectors
in which the leading term is a modulated elliptic wave.

For the original Camassa--Holm equation
\[
 u_t-u_{txx}+2\kappa u_x+3uu_x
 =2u_xu_{xx}+uu_{xxx}
\]
on the line, Boutet de Monvel and
Shepelsky~\cite{BS06} developed an RH formulation of the Cauchy
problem with decaying initial data and obtained a parametric
representation of the solution. Boutet de Monvel, Kostenko,
Shepelsky, and Teschl~\cite{BKST09} used nonlinear steepest descent
to determine the long-time asymptotics in the soliton and oscillatory
sectors. Within the oscillatory range, they found two leading terms
of order $t^{-1/2}$ for $x/t<0$ and one for $x/t>0$. Boutet de
Monvel, Its, and Shepelsky~\cite{BIS10} described the asymptotics
in two transition regions in terms of solutions of the second
Painlev\'e equation. For step-like data tending to a positive
constant as $x\to-\infty$ and to zero as $x\to+\infty$,
Minakov~\cite{Minakov15} formulated the corresponding RH problem.
He subsequently determined how the asymptotic sectors depend on
the height of the step, identifying sectors with modulated elliptic
waves and, for sufficiently large steps, a sector with genus-two
oscillations~\cite{Minakov16}.

For the Korteweg--de Vries equation with step-like initial data,
Andreiev, Egorova, Lange, and Teschl~\cite{AELT16} derived the
leading rarefaction profile and its first correction. Their analysis
uses a local Airy model at each of the two moving spectral endpoints.

For the two-component mCH system considered here, the ordering
$A_1<A_2$ gives rise to a rarefaction wave connecting the two
backgrounds. In this region, the deformation of the right RH problem
introduces a spectral band whose positive endpoint moves from
$A_1^{-1}$ to $A_2^{-1}$ as $x/t$ increases.

A feature specific to the two-component system appears in the
reconstruction of $u$ and $v$. Since the two conservation laws
in~\eqref{eq:pde} have the same velocity $Q$, the geometric mean
$\rho=\sqrt{mn}$ satisfies $\rho_t+(Q\rho)_x=0$, and the logarithmic
ratio $r=\tfrac14\log(m/n)$ is constant along each characteristic
of $Q$. As observed in~\cite{KST26}*{Remark~5.5}, the expansion of
the RH solution at $\lambda=0$ determines $x+2r$ as a function of
the characteristic label and time. The initial ratio $m_0/n_0$
therefore supplies the value of $r$ needed to recover the physical
coordinate $x$ and reconstruct the two fields. In the scalar
reduction $v=u$, the momenta coincide and $r$ vanishes identically.

\subsection{Notation and assumptions}\label{sec:notation-assumptions}

\begin{notations*} We follow the notations of~\cite{KST26}*{Section~2}.
Throughout the paper, $\sigma_1,\sigma_2,\sigma_3$ stand for the standard
Pauli matrices,
\[
\sigma_1:=
\begin{pmatrix}0&1\\1&0\end{pmatrix},
\qquad
\sigma_2:=
\begin{pmatrix}0&-\ii\\ \ii&0\end{pmatrix},
\qquad
\sigma_3:=
\begin{pmatrix}1&0\\0&-1\end{pmatrix}.
\]
For any $2\times2$ matrices $A$ and $B$, we denote their commutator by
$[A,B]:=AB-BA$ and, for $\alpha\in\mathbb C$, we write
\[
e^{\alpha\hat\sigma_3}A:= e^{\alpha\sigma_3}Ae^{-\alpha\sigma_3}.
\]
We denote the upper and lower half-planes by
\[
\mathbb C^\pm:=\{\lambda\in\mathbb C:\ \pm\Im \lambda>0\},
\]
and set
\[
 \mathbb R_1:=(-\infty,0),
 \qquad
 \mathbb R_2:=(0,+\infty).
\]
For $j=1,2$, we introduce the intervals
\[
\Sigma_j:=
\left(-\infty,-\frac{1}{A_j}\right]
\cup
\left[\frac{1}{A_j},\infty\right),
\qquad
\dot{\Sigma}_j:=
\left(-\infty,-\frac{1}{A_j}\right)
\cup
\left(\frac{1}{A_j},\infty\right),
\]
\[
\Sigma_0:=
\left[-\frac{1}{A_1},-\frac{1}{A_2}\right]
\cup
\left[\frac{1}{A_2},\frac{1}{A_1}\right],
\qquad
\dot{\Sigma}_0:=
\left(-\frac{1}{A_1},-\frac{1}{A_2}\right)
\cup
\left(\frac{1}{A_2},\frac{1}{A_1}\right),
\]
and
\[
\Gamma_j:=
\left[-\frac{1}{A_j},\frac{1}{A_j}\right],
\qquad
\dot{\Gamma}_j:=
\left(-\frac{1}{A_j},\frac{1}{A_j}\right).
\]
The functions
\[
l_j(\lambda):=\sqrt{\lambda^2-\frac{1}{A_j^2}},
\qquad j=1,2,
\]
are defined with branch cuts along $\Gamma_j$ and normalized by
$l_j(\lambda)\sim\lambda$ as $\lambda\to\infty$.

We orient the real axis from left to right. 
For $\lambda$ on a real cut, $\lambda_+$ and $\lambda_-$ denote the
points on its upper and lower sides, respectively. If a scalar-, vector-,
or matrix-valued function $F$ admits the corresponding boundary values,
we write
\[
 F_\pm(\lambda)
 \equiv F(\lambda_\pm)
 :=
 \lim_{\varepsilon\downarrow0}
 F(\lambda\pm\ii\varepsilon).
\]

For a function $f$, its Schwarz conjugate is denoted by
\[
 f^*(\lambda):=\overline{f(\bar\lambda)}.
\]
For a vector or matrix $A$, we denote its Hermitian transpose by
\[
 A^\dagger:=\overline{A}^{\,\mathsf T}.
\]

For a scalar-, vector-, or matrix-valued function $F$ with a simple pole at a
point $\lambda_k$ on a cut, we denote its residues from the two sides by
\begin{equation}\label{ic:one-sided-residues}
 \Res_{\lambda=\lambda_{k\pm}}F
 :=
 \lim_{\substack{\lambda\to\lambda_k\\
                  \pm\Im\lambda>0}}
 (\lambda-\lambda_k)F(\lambda).
\end{equation}

Finally, for an interval
$\Omega\subseteq\mathbb R$, we denote the Sobolev space $W^{k,p}(\Omega)$ by
\[
W^{k,p}(\Omega)
=
\left\{
f\in L^p(\Omega):
D^j f\in L^p(\Omega),\quad j=1,\ldots,k
\right\}.
\]

\end{notations*}

\begin{assumptions*}
We assume that $(u,v)$ is a real global classical solution of
\eqref{eq:pde}. On each finite time interval $[0,T]$ we impose the
direct-scattering hypotheses of~\cite{KST26}. In particular,
$m,n,Q\in C([0,T];C_b^1(\R))$, so positivity of the initial
momenta is preserved. Set
\[\delta_j=(\rho-A_j)/(2A_j)-r_x.\] On the infinite end of
$\R_j$, we require $\rho\to A_j$ and $r,r_x\to0$, uniformly for
$t\in[0,T]$. The norms in
\[
 (1+\abs{x})^2(\rho-A_j),\ (1+\abs{x})^2r_x\in L^1(\R_j),
 \qquad \delta_j/\rho\in W^{1,1}(\R_j),\qquad j=1,2,
\]
are uniformly bounded on $[0,T]$. 

We assume that the initial
logarithmic momentum ratio is a smooth, compactly supported function
of the initial mass. More precisely, there exists $h\in C_c^\infty(\R)$
such that
\[
 r(x,0)=h\!\left(\int_0^x\rho(z,0)\,\dd z\right),
 \qquad x\in\R .
\]

For the contour deformations we impose the following additional
conditions on the scattering data at $t=0$.
\begin{enumerate}
\item
The right and left reflection coefficients extend holomorphically
to neighborhoods of compact subintervals of $\dot\Sigma_1$ and
$\dot\Sigma_0$. At infinity they and their Schwarz conjugates are
$\ord(\lambda^{-2})$ in a fixed horizontal strip.
\item
Fix a spatial base point. At $\lambda=A_j^{-1}$, multiply each
column of the $j$th Jost solution by $l_j(\lambda)^{1/2}$,
choosing the square root positive for real $\lambda>A_j^{-1}$.
We require each product, taken from the half-plane of analyticity
of that column, to extend holomorphically to a disk about zero in
the parameter $l_j(\lambda)$. The columns for the other background
extend holomorphically in $\lambda$ on their respective sheets.
The conditions at $-A_j^{-1}$ follow by symmetry. At $A_1^{-1}$,
the scattering identity of~\cite{KST26} gives $\alpha_1\ne0$.
At $A_2^{-1}$ we admit both the generic case $\gamma_2\ne0$
and a simple resonance when $\gamma_2=0$.
\item
The discrete spectrum consists of finitely many simple pairs
$\pm\lambda_k$, $0<\lambda_k<A_2^{-1}$, possibly none.
The norming constants have the signs specified in~\cite{KST26}.
We impose the pole and branch-point conditions of the direct RH
problems in that paper, including the column conditions at a
resonant threshold and the bounded expansion at $\lambda=0$.
\end{enumerate}
\end{assumptions*}

\subsection{Main results}
\label{subsec:solitonless-main-results}

We state the asymptotics of the two physical fields along the rays
$x=\xi t$. The five open sectors are listed in
Table~\ref{tab:pole-free-regions} and shown in
Figure~\ref{fig:pole-free-ray-map}.

\begin{theorem}\label{thm:solitonless-main-results}
Let $(u,v)$ be a solution of~\eqref{eq:pde} satisfying the
assumptions of Section~\ref{sec:notation-assumptions}, and suppose
that the discrete spectrum is empty. Let $A_1$ and $A_2$ be the
common limits of both fields as $x\to-\infty$ and $x\to+\infty$,
respectively, with $0<A_1<A_2$. In each item, let $J$ be any compact subinterval of
the indicated range of $\xi=x/t$. All estimates hold uniformly for
$\xi\in J$ as $t\to+\infty$. The constants in the remainders and
the exponential decay rate $c_J>0$ may depend on $J$ and on the
initial data. In sectors~II and~III, set
$\widetilde\zeta_0=\xi-A_1^2$.

\begin{enumerate}[\upshape(I)]
\item \emph{Left background, $\xi<3A_1^2/4$}
(Theorem~\ref{thm:sector-i-background}).
\[
 u(x,t)=A_1+\ord(\e^{-c_Jt}),\qquad
 v(x,t)=A_1+\ord(\e^{-c_Jt}).
\]

\item \emph{Two pairs of stationary points, $3A_1^2/4<\xi<A_1^2$}
(Theorem~\ref{thm:sector-ii-fields}).
\[
 \begin{aligned}
  u(x,t)&=A_1+\frac{\mathcal U(\widetilde\zeta_x,t)}{\sqrt t}
                  +\ord(t^{-1}\log t),\\
  v(x,t)&=A_1+\frac{\mathcal U(\widetilde\zeta_x,t)}{\sqrt t}
                  +\ord(t^{-1}\log t).
 \end{aligned}
\]
Here $\widetilde\zeta_x=\widetilde\zeta_0+
2t^{-1}\log D_0(\widetilde\zeta_0)$ is the corrected ray
in~\eqref{eq:sii-physical-ray}, with $D_0$ given by~\eqref{eq:sii-D0}.
The coefficient $\mathcal U$ is the sum of the two oscillatory terms
in~\eqref{eq:sii-U}. They correspond to the stationary pairs
$\pm s_1$ and $\pm s_2$ of the left phase~\eqref{eq:signature-phase},
with the positive roots in~\eqref{eq:signature-roots} evaluated at
$\widetilde\zeta_x$. Their phase constants and model coefficients
are given by~\eqref{eq:sii-ds} and~\eqref{eq:sii-beta}.

\item \emph{One pair of stationary points, $A_1^2<\xi<3A_1^2$}
(Theorem~\ref{thm:sector-iii-fields}).
\[
 \begin{aligned}
  u(x,t)&=A_1+
   \frac{\mathcal U_{\rm III}(\widetilde\zeta_{x,{\rm III}},t)}{\sqrt t}
   +\ord(t^{-1}\log t),\\
  v(x,t)&=A_1+
   \frac{\mathcal U_{\rm III}(\widetilde\zeta_{x,{\rm III}},t)}{\sqrt t}
   +\ord(t^{-1}\log t).
 \end{aligned}
\]
Here $\widetilde\zeta_{x,{\rm III}}=\widetilde\zeta_0+
2t^{-1}\log D_{{\rm III},0}(\widetilde\zeta_0)$ is the corrected
ray in~\eqref{eq:siii-physical-ray}, with $D_{{\rm III},0}$ given
by~\eqref{eq:siii-D0}. The coefficient $\mathcal U_{\rm III}$ is the
single oscillatory term in~\eqref{eq:siii-U}. It comes from the
stationary pair $\pm s$, with $s>0$ given by~\eqref{eq:siii-stationary}
at $\widetilde\zeta_{x,{\rm III}}$. Its phase constant and model
coefficient are given by~\eqref{eq:siii-ds} and~\eqref{eq:sii-beta}.

\item \emph{Rarefaction, $3A_1^2<\xi<3A_2^2$}
(Theorem~\ref{thm:sector-iv-fields}).
\[
 u(x,t)=\sqrt{\frac{x}{3t}}+\ord(t^{-1}),\qquad
 v(x,t)=\sqrt{\frac{x}{3t}}+\ord(t^{-1}).
\]
The profile $\sqrt{\xi/3}$ increases from $A_1$ to $A_2$.
Under the limiting ray map~\eqref{eq:siv-coordinate}, it equals
$1/d(\zeta)$, where $\zeta=y/t$ is the right reciprocal ray
variable in~\eqref{eq:signature-rays} and $d(\zeta)$ is the moving
endpoint in~\eqref{eq:sector-iv-g}.

\item \emph{Right background, $\xi>3A_2^2$}
(Theorem~\ref{thm:sector-v-background}).
\[
 u(x,t)=A_2+\ord(\e^{-c_Jt}),\qquad
 v(x,t)=A_2+\ord(\e^{-c_Jt}).
\]
\end{enumerate}

In all five sectors the difference of the two fields satisfies
\[
 u(x,t)-v(x,t)=\ord(\e^{-c_Jt}).
\]
All conclusions hold both in the generic case and at a simple
resonance at $\pm A_2^{-1}$, as specified in
Section~\ref{sec:notation-assumptions}.
\end{theorem}

\section{The right and left Riemann--Hilbert problems and reconstruction}
\label{sec:rh-reconstruction}

We recall the right and left RH problems for~\eqref{eq:pde} and the
reconstruction of $u$ and $v$ from their solutions, following
Karpenko, Shepelsky, and Teschl~\cite{KST26}*{Sections~3--5}.

\subsection{Scattering data and reciprocal coordinates}

The scattering data are determined by the spatial spectral problem
at $t=0$,
\[
 \Psi_x=\frac12
 \begin{pmatrix}-1&\lambda m_0\\-\lambda n_0&1\end{pmatrix}\Psi.
\]
Let $\Psi_1$ and $\Psi_2$ be the Jost solutions normalized at
$-\infty$ and $+\infty$, respectively. On $\dot{\Sigma}_1$ the
scattering matrix $c(\lambda)=(c_{ij}(\lambda))_{i,j=1}^2$ is defined by
\[
 \Psi_1(x,0,\lambda)=\Psi_2(x,0,\lambda)c(\lambda).
\]
The right reflection coefficient is defined by
\begin{equation}\label{eq:rh-reflections}
 \mathfrak r(\lambda)
 :=
 \begin{cases}
  \dfrac{c_{21}(\lambda)}{c_{11}(\lambda)},
  &\lambda\in\dot\Sigma_1,\\[3mm]
  \dfrac{c_{21}(\lambda_+)}{c_{11}(\lambda_+)},
  &\lambda\in\dot\Sigma_0.
 \end{cases}
\end{equation}
The left reflection coefficient is defined by
\begin{equation}\label{eq:rh-reflections-band}
 \widetilde{\mathfrak r}(\lambda)
 :=
 \begin{cases}
  \dfrac{\overline{c_{21}(\lambda)}}{c_{11}(\lambda)},
  &\lambda\in\dot\Sigma_1,\\[3mm]
  \dfrac{1}{c_{21}(\lambda_+)c_{11}(\lambda_+)}
  =
  \dfrac{\ii}{|c_{11}(\lambda_+)|^2},
  &\lambda\in\dot\Sigma_0.
 \end{cases}
\end{equation}
In particular, $|\mathfrak r|<1$ on $\dot\Sigma_1$ and
$|\mathfrak r|=1$ on $\dot\Sigma_0$.

The discrete eigenvalues are the simple zeros of $c_{11}(\lambda_+)$
in $\dot\Gamma_2$. Write them as $\pm\lambda_k$, $1\le k\le N$,
where $0<\lambda_k<A_2^{-1}$, and set
$\lambda_{-k}=-\lambda_k$ for $1\le k\le N$. At each eigenvalue,
the Jost columns satisfy
\[
 \Psi_1^{(1)}(x,0,\lambda_{k+})
 =\mathfrak b_k\,\Psi_2^{(2)}(x,0,\lambda_{k+}),
 \qquad 1\le |k|\le N,
\]
where $\mathfrak b_k$ is a nonzero real constant and the superscript
$(j)$ denotes column $j$. The right and left norming constants are
\begin{equation}\label{eq:rh-norming}
 \varkappa_k=\frac{\mathfrak b_k}{c'_{11,k}},\qquad
 \widetilde\varkappa_k=\frac{1}{\mathfrak b_k c'_{11,k}},\qquad
 c'_{11,k}=
 \left.\partial_\lambda c_{11}(\lambda_+)\right|_{\lambda=\lambda_k}.
\end{equation}
In this normalization $\varkappa_k<0$, $\widetilde\varkappa_k<0$,
$\varkappa_{-k}=\varkappa_k$, and
$\widetilde\varkappa_{-k}=\widetilde\varkappa_k$~\cite{KST26}*{Section~3}.

The right and left reciprocal coordinates are
\begin{align}
 y(x,t)&=x-\frac1{A_2}\int_x^\infty
       \bigl(\rho(z,t)-A_2\bigr)\,\dd z-A_2^2t,
       \label{eq:rh-y-right}\\
 \widetilde y(x,t)&=x+\frac1{A_1}\int_{-\infty}^x
       \bigl(\rho(z,t)-A_1\bigr)\,\dd z-A_1^2t.
       \label{eq:rh-y-left}
\end{align}
The conservation law for $\rho$ gives
\[
 y_x=\rho/A_2,\qquad \widetilde y_x=\rho/A_1,\qquad
 y_t=-Qy_x,\qquad \widetilde y_t=-Q\widetilde y_x.
\]
At each fixed $t$ the two maps are increasing diffeomorphisms of
$\R$ onto $\R$. Their derivatives also give
\begin{equation}\label{eq:rh-label-relation}
 \widetilde y=\frac{A_2}{A_1}y+C,\qquad
 C=\frac1{A_1}\left[
 \int_{-\infty}^0\bigl(\rho(z,0)-A_1\bigr)\,\dd z+
 \int_0^\infty\bigl(\rho(z,0)-A_2\bigr)\,\dd z\right].
\end{equation}
In these coordinates the phases take the form
\begin{equation}\label{eq:rh-phases}
 \widehat f_2(y,t,\lambda)
 =\frac{\ii A_2l_2(\lambda)}2\left(y-\frac{2t}{\lambda^2}\right),
 \qquad
 \widehat f_1(\widetilde y,t,\lambda)
 =\frac{\ii A_1l_1(\lambda)}2
       \left(\widetilde y-\frac{2t}{\lambda^2}\right).
\end{equation}

\subsection{The right RH problem}

For fixed $y$ and $t$, find a $2\times2$ matrix
$\widehat N(y,t,\lambda)$ with the following properties.

\begin{enumerate}[(i)]
\item \emph{Analyticity.}
The matrix $\widehat N$ is analytic in $\mathbb C\setminus\R$ and
extends continuously from each half-plane to the real axis away from
the branch points $\pm A_1^{-1}$, $\pm A_2^{-1}$ and the discrete
eigenvalues. It is bounded as $\lambda\to0$ from both half-planes.

\item \emph{Jump relation.}
On the real axis, oriented from left to right, the boundary values
satisfy $\widehat N_+=\widehat N_-\widehat G_{\mathrm R}$, where
\begin{equation}\label{eq:rh-jump-right}
 \widehat G_{\mathrm R}=
 \begin{cases}
 \e^{-\widehat f_2\hat\sigma_3}
 \begin{pmatrix}
 1-|\mathfrak r|^2&-\overline{\mathfrak r}\\
 \mathfrak r&1
 \end{pmatrix},&\lambda\in\dot\Sigma_1,\\[4mm]
 \e^{-\widehat f_2\hat\sigma_3}
 \begin{pmatrix}0&-\mathfrak r^{-1}\\ \mathfrak r&1\end{pmatrix},
 &\lambda\in\dot\Sigma_0,\\[3mm]
 -\ii\sigma_1,&\lambda\in\dot\Gamma_2\setminus
                         \{\pm\lambda_k:1\le k\le N\}.
 \end{cases}
\end{equation}

\item \emph{Residue conditions.}
For $1\le |k|\le N$, the first column has a simple pole at
$\lambda_{k+}$ and the second column has a simple pole at
$\lambda_{k-}$. The second column is regular at $\lambda_{k+}$
and the first at $\lambda_{k-}$. With the convention
of~\eqref{ic:one-sided-residues}, the residues satisfy
\begin{equation}\label{eq:rh-poles-right}
 \begin{aligned}
  \Res_{\lambda=\lambda_{k+}}\widehat N^{(1)}(y,t,\lambda)
  &=\varkappa_k\,\e^{2\widehat f_2(y,t,\lambda_{k+})}
                  \widehat N^{(2)}(y,t,\lambda_{k+}),\\
  \Res_{\lambda=\lambda_{k-}}\widehat N^{(2)}(y,t,\lambda)
  &=\varkappa_k\,\e^{-2\widehat f_2(y,t,\lambda_{k-})}
                  \widehat N^{(1)}(y,t,\lambda_{k-}).
 \end{aligned}
\end{equation}

\item \emph{Normalization.}
As $\lambda\to\infty$,
\[
 \widehat N(y,t,\lambda)=I+\ord(\lambda^{-1}).
\]

\item \emph{Behavior at the branch points.}
For each $\lambda_0\in\{\pm A_1^{-1},\pm A_2^{-1}\}$,
\[
 \widehat N(y,t,\lambda)=\ord\bigl(|\lambda-\lambda_0|^{-1/4}\bigr),
 \qquad \lambda\to\lambda_0.
\]
\end{enumerate}

\subsection{The left RH problem}

For fixed $\widetilde y$ and $t$, find a $2\times2$ matrix
$\widehat{\widetilde N}(\widetilde y,t,\lambda)$ with the following
properties.

\begin{enumerate}[(i)]
\item \emph{Analyticity.}
The matrix $\widehat{\widetilde N}$ is analytic in
$\mathbb C\setminus\R$ and extends continuously from each half-plane
to the real axis away from the branch points $\pm A_1^{-1}$,
$\pm A_2^{-1}$ and the discrete eigenvalues. It is bounded as
$\lambda\to0$ from both half-planes.

\item \emph{Jump relation.}
On the real axis, oriented from left to right, the boundary values
satisfy $\widehat{\widetilde N}_+
=\widehat{\widetilde N}_-\widehat G_{\mathrm L}$, where
\begin{equation}\label{eq:rh-jump-left}
 \widehat G_{\mathrm L}=
 \begin{cases}
 \e^{-\widehat f_1\hat\sigma_3}
 \begin{pmatrix}
 1&-\widetilde{\mathfrak r}\\
 \overline{\widetilde{\mathfrak r}}&1-|\widetilde{\mathfrak r}|^2
 \end{pmatrix},&\lambda\in\dot\Sigma_1,\\[4mm]
 -\ii\,\e^{-\widehat f_{1,-}\sigma_3}
 \begin{pmatrix}0&1\\1&\widetilde{\mathfrak r}\end{pmatrix}
 \e^{\widehat f_{1,+}\sigma_3},&\lambda\in\dot\Sigma_0,\\[3mm]
 -\ii\sigma_1,&\lambda\in\dot\Gamma_2\setminus
                         \{\pm\lambda_k:1\le k\le N\}.
 \end{cases}
\end{equation}
Here $\widehat f_{1,\pm}=\widehat f_1(\widetilde y,t,\lambda_\pm)$.
On $\dot\Sigma_0$, both boundary values enter the jump because
$l_1(\lambda_-)=-l_1(\lambda_+)$.

\item \emph{Residue conditions.}
For $1\le |k|\le N$, the second column has a simple pole at
$\lambda_{k+}$ and the first column has a simple pole at
$\lambda_{k-}$. The first column is regular at $\lambda_{k+}$
and the second at $\lambda_{k-}$. With the convention
of~\eqref{ic:one-sided-residues}, the residues satisfy
\begin{equation}\label{eq:rh-poles-left}
 \begin{aligned}
  \Res_{\lambda=\lambda_{k+}}
    \widehat{\widetilde N}^{(2)}(\widetilde y,t,\lambda)
  &=\widetilde\varkappa_k\,\e^{-2\widehat f_1(\widetilde y,t,\lambda_{k+})}
    \widehat{\widetilde N}^{(1)}(\widetilde y,t,\lambda_{k+}),\\
  \Res_{\lambda=\lambda_{k-}}
    \widehat{\widetilde N}^{(1)}(\widetilde y,t,\lambda)
  &=\widetilde\varkappa_k\,\e^{2\widehat f_1(\widetilde y,t,\lambda_{k-})}
    \widehat{\widetilde N}^{(2)}(\widetilde y,t,\lambda_{k-}).
 \end{aligned}
\end{equation}

\item \emph{Normalization.}
As $\lambda\to\infty$,
\[
 \widehat{\widetilde N}(\widetilde y,t,\lambda)=I+\ord(\lambda^{-1}).
\]

\item \emph{Behavior at the branch points.}
At $\lambda_0=\pm A_1^{-1}$,
\[
 \widehat{\widetilde N}(\widetilde y,t,\lambda)
 =\ord\bigl(|\lambda-\lambda_0|^{-1/4}\bigr),
 \qquad \lambda\to\lambda_0.
\]
At $\lambda_0=\pm A_2^{-1}$, the behavior depends on the coefficient
$\gamma_2$ in the threshold expansion of $c_{11}$
in~\cite{KST26}*{Corollary~3.33}. If $\gamma_2\ne0$ (generic case), the matrix
is bounded as $\lambda\to\lambda_0$. If $\gamma_2=0$ (simple resonance case), then
$\widehat{\widetilde N}=\ord(|\lambda-\lambda_0|^{-1/2})$ as
$\lambda\to\lambda_0$. In this case there are scalars
$\widehat\tau_{\lambda_0,\pm}(\widetilde y,t)$ such that, as
$\lambda\to\lambda_0$ through $\dot\Sigma_0$,
\begin{equation}\label{eq:rh-resonant-columns}
 \begin{aligned}
 \widehat{\widetilde N}_+^{(1)}&=\ord(1),&
 \widehat{\widetilde N}_+^{(2)}
 -\frac{\widehat\tau_{\lambda_0,+}}{l_2(\lambda_+)}
       \widehat{\widetilde N}_+^{(1)}&=\ord(1),\\
 \widehat{\widetilde N}_-^{(2)}&=\ord(1),&
 \widehat{\widetilde N}_-^{(1)}
 -\frac{\widehat\tau_{\lambda_0,-}}{l_2(\lambda_-)}
       \widehat{\widetilde N}_-^{(2)}&=\ord(1).
 \end{aligned}
\end{equation}
\end{enumerate}

For the scattering data of the classical solution considered here,
each RH problem has a unique solution of determinant one. For fixed
$t$, the right RH problem at $y$ is equivalent to the left RH
problem at $\widetilde y=(A_2/A_1)y+C$~\cite{KST26}*{Section~4.4}.
The constant $C$ is given by~\eqref{eq:rh-label-relation}.

\subsection{Reconstruction of the two fields}

Write $x(y,t)$ for the inverse of~\eqref{eq:rh-y-right} and
$\widetilde x(\widetilde y,t)$ for the inverse of~\eqref{eq:rh-y-left}.
Since $r_t+Qr_x=0$, fixing a reciprocal coordinate fixes the value
of $r$ along the corresponding characteristic. In particular,
\begin{align}
 r(x(y,t),t)&=r^\sharp(y),&
 r^\sharp(y)&=r(x(y,0),0),\label{eq:rh-profile-right}\\
 r(\widetilde x(\widetilde y,t),t)&=\widetilde r^\sharp(\widetilde y),&
 \widetilde r^\sharp(\widetilde y)&=r(\widetilde x(\widetilde y,0),0).
 \label{eq:rh-profile-left}
\end{align}
These are the same initial profile
$r(z,0)=\tfrac14\log(m_0(z)/n_0(z))$ expressed in the two coordinates.

Set $\mathcal E=-(I+\ii\sigma_1)/\sqrt2$. As $\lambda\to0$ from
$\mathbb C^+$, the two RH matrices have the expansions
of~\cite{KST26}*{Section~5},
\begin{align}
 -\ii\mathcal E^{-1}\widehat N(y,t,\lambda)
 &=\begin{pmatrix}
 \lambda\widehat a_2 & \widehat a_1\\
 \widehat a_1^{-1} & \lambda\widehat a_3
 \end{pmatrix}+\ord(\lambda^2),\label{eq:rh-zero-right}\\
 -\ii\mathcal E^{-1}\widehat{\widetilde N}(\widetilde y,t,\lambda)
 &=\begin{pmatrix}
 \lambda\widehat b_2 & \widehat b_1\\
 \widehat b_1^{-1} & \lambda\widehat b_3
 \end{pmatrix}+\ord(\lambda^2).\label{eq:rh-zero-left}
\end{align}
The coefficients $\widehat a_k(y,t)$ and $\widehat b_k(\widetilde y,t)$
are real, with $\widehat a_1,\widehat b_1>0$. Combining
the constant terms with the initial momentum ratio gives
\begin{align}
 x(y,t)&=y+A_2^2t-2\log\widehat a_1(y,t)-2r^\sharp(y),
 \label{eq:rh-x-right}\\
 \widetilde x(\widetilde y,t)
 &=\widetilde y+A_1^2t-2\log\widehat b_1(\widetilde y,t)
   -2\widetilde r^\sharp(\widetilde y).\label{eq:rh-x-left}
\end{align}
The first-order coefficients recover $p=u-u_x$ and $q=v+v_x$,
\begin{align*}
 p(x(y,t),t)&=2\widehat a_1\widehat a_2\,\e^{2r^\sharp(y)},&
 q(x(y,t),t)&=2\frac{\widehat a_3}{\widehat a_1}\,\e^{-2r^\sharp(y)},\\
 p(\widetilde x(\widetilde y,t),t)
 &=2\widehat b_1\widehat b_2\,\e^{2\widetilde r^\sharp(\widetilde y)},&
 q(\widetilde x(\widetilde y,t),t)
 &=2\frac{\widehat b_3}{\widehat b_1}\,
       \e^{-2\widetilde r^\sharp(\widetilde y)}.
\end{align*}

We  also recover the density from the left RH matrix along
the positive imaginary axis. More precisely,
\begin{equation}\label{eq:rh-density-left-axis}
 \frac{1}{\rho(\widetilde x(\widetilde y,t),t)}
 =
 2\lim_{\kappa\to+\infty}
   \ii\kappa\,
   \widehat{\widetilde N}_{12}(\widetilde y,t,\ii\kappa)
 -\frac{2}{A_1}(\widetilde r^\sharp)'(\widetilde y).
\end{equation}
This is the left density formula
of~\cite{KST26}*{Remark~5.11, (5.32)} in the form needed below.

To verify~\eqref{eq:rh-density-left-axis}, fix $t$ and write
\[
 a(\widetilde y,t)
 =\frac{A_1}{2\rho(\widetilde x(\widetilde y,t),t)}
   +(\widetilde r^\sharp)'(\widetilde y).
\]
The spatial Lax equation in the left reciprocal coordinate gives
\begin{equation}\label{eq:rh-left-spatial-12}
 \partial_{\widetilde y}\widehat{\widetilde N}_{12}
 =-\frac{\ii A_1}{2}\bigl(\lambda+l_1(\lambda)\bigr)
       \widehat{\widetilde N}_{12}
   +\ii a\,\widehat{\widetilde N}_{22}.
\end{equation}
Indeed, the gauge $\Psi\mapsto\e^{-r\sigma_3}\Psi$ and the
identity $\widetilde y_x=\rho/A_1$ give the spatial coefficient
$\ii A_1\lambda\sigma_2/2-a\sigma_3$. Conjugation by $\mathcal E$
takes $\sigma_2$ to $-\sigma_3$ and $\sigma_3$ to $\sigma_2$.
Restoring the phase on the right adds
$\widehat{\widetilde N}(\partial_{\widetilde y}\widehat f_1)\sigma_3$,
where $\partial_{\widetilde y}\widehat f_1=\ii A_1l_1/2$
by~\eqref{eq:rh-phases}. Taking the $(1,2)$ entry gives
\eqref{eq:rh-left-spatial-12}.

For $\lambda=\ii\kappa$, $\kappa>0$, we have
$l_1(\ii\kappa)=\ii\sqrt{\kappa^2+A_1^{-2}}$. Set
\[
 b_\kappa=\frac{A_1}{2}
  \left(\kappa+\sqrt{\kappa^2+A_1^{-2}}\right),
 \qquad b_\kappa/\kappa\to A_1 .
\]
Integrating~\eqref{eq:rh-left-spatial-12} backwards from
$\widetilde y+\delta$ to $\widetilde y$, with $\delta>0$ fixed,
gives
\[
 \begin{aligned}
 \widehat{\widetilde N}_{12}(\widetilde y,t,\ii\kappa)
 &=
 \e^{-b_\kappa\delta}
 \widehat{\widetilde N}_{12}(\widetilde y+\delta,t,\ii\kappa)
 -\ii\int_0^\delta \e^{-b_\kappa u}
 a(\widetilde y+u,t)
 \widehat{\widetilde N}_{22}(\widetilde y+u,t,\ii\kappa)\,\dd u .
 \end{aligned}
\]
The spatial Jost normalization gives
$\widehat{\widetilde N}_{22}(\cdot,t,\ii\kappa)\to1$ locally
uniformly in $\widetilde y$. Since $a$ is continuous and the
kernels $b_\kappa\e^{-b_\kappa u}$ have unit limiting mass
concentrated at $u=0$, multiplication by $\ii\kappa$ gives
\[
 \lim_{\kappa\to+\infty}
 \ii\kappa\,\widehat{\widetilde N}_{12}
       (\widetilde y,t,\ii\kappa)
 =\frac{a(\widetilde y,t)}{A_1}.
\]
Substituting the definition of $a$ proves~\eqref{eq:rh-density-left-axis}.

To recover $u$ and $v$ at a physical point $x$, we use
$m=\rho\,\e^{2r}$, $n=\rho\,\e^{-2r}$ and the Green function
$\tfrac12\e^{-|x|}$ of $1-\partial_x^2$. At fixed $t$ the change
of variables in the Green integrals is
$\rho\,\dd x=A_2\,\dd y=A_1\,\dd\widetilde y$. This gives
\begin{align}
 \begin{pmatrix}u(x,t)\\v(x,t)\end{pmatrix}
 &=\frac{A_2}{2}\int_{\R}\e^{-|x-x(\eta,t)|}
   \begin{pmatrix}\e^{2r^\sharp(\eta)}\\
                   \e^{-2r^\sharp(\eta)}\end{pmatrix}\,\dd\eta
   \label{eq:rh-fields-right}\\
 \begin{pmatrix}u(x,t)\\v(x,t)\end{pmatrix}&=\frac{A_1}{2}\int_{\R}\e^{-|x-\widetilde x(\eta,t)|}
   \begin{pmatrix}\e^{2\widetilde r^\sharp(\eta)}\\
                   \e^{-2\widetilde r^\sharp(\eta)}\end{pmatrix}\,\dd\eta .
   \label{eq:rh-fields-left}
\end{align}
The right RH solution supplies $x(\eta,t)$ in~\eqref{eq:rh-fields-right},
and the left RH solution supplies $\widetilde x(\eta,t)$
in~\eqref{eq:rh-fields-left}. The substitution
$\widetilde y=(A_2/A_1)y+C$ takes one integral into the other.

\section{Asymptotic analysis in the absence of discrete spectrum}
\label{sec:empty-spectrum}

In this section we assume that the discrete spectrum is empty, that is,
$c_{11}(\lambda_+)\ne0$ for all $\lambda\in\dot\Gamma_2$~\cite{KST26}*{Section~3.4}. The residue conditions in the right and
left RH problems of Section~\ref{sec:rh-reconstruction} then drop out,
and both jump matrices equal $-\ii\sigma_1$ throughout $\dot\Gamma_2$.
At the endpoints $\pm A_2^{-1}$ we allow both generic and resonant
behavior.

We apply the nonlinear steepest descent method of Deift and
Zhou~\cite{DZ93} in the reciprocal coordinates. To identify the
asymptotic sectors, we examine the exponential factors in the right
jump~\eqref{eq:rh-jump-right} at fixed $y/t$ and in the left
jump~\eqref{eq:rh-jump-left} at fixed $\widetilde y/t$. Their growth
and decay in the spectral plane determine how we deform the contours
in each sector. After reversing the deformations, we use the expansion
at $0_+$ together with the transported momentum ratio to reconstruct
the physical coordinate $x$ and obtain the asymptotics of $u$ and $v$.

\subsection{Signature of the phases and asymptotic regions}
\label{subsec:pole-free-signature}

For the right and left RH problems we use the reciprocal ray variables
\begin{equation}\label{eq:signature-rays}
 \zeta=\frac{y}{t},\qquad
 \widetilde\zeta=\frac{\widetilde y}{t}
                =\frac{A_2}{A_1}\zeta+\frac{C}{t},
\end{equation}
where the last identity follows from~\eqref{eq:rh-label-relation}.

The phases~\eqref{eq:rh-phases} have the common form
\begin{equation}\label{eq:signature-phase}
 \theta_j(\lambda;w)
 = A_j l_j(\lambda)\left(w-\frac{2}{\lambda^2}\right),\qquad j=1,2.
\end{equation}
Here
\[
w=
\begin{cases}
 \widetilde\zeta=\dfrac{\widetilde y}{t} & \text{for the left phase }\theta_1,\\[6pt]
 \zeta=\dfrac{y}{t} & \text{for the right phase }\theta_2.
\end{cases}
\]
Thus
\[
 2\widehat f_1(\widetilde y,t,\lambda)=\ii t\theta_1(\lambda;\widetilde\zeta),
 \qquad
 2\widehat f_2(y,t,\lambda)=\ii t\theta_2(\lambda;\zeta).
\]
With $w$ fixed, the factor $\e^{\ii t\theta_j}$ decays where $\Im\theta_j>0$, and
$\e^{-\ii t\theta_j}$ decays where $\Im\theta_j<0$.

For $j=1,2$, set $k_j(\lambda)=A_j l_j(\lambda)$. Then $k_j$ is
analytic off the cut $\Gamma_j=[-A_j^{-1},A_j^{-1}]$ and satisfies
$k_j(\lambda)^2=A_j^2\lambda^2-1$. Its branch is fixed by the
normalization $k_j(\lambda)\sim A_j\lambda$ as $\lambda\to\infty$.
In the upper half-plane this branch is given by
\[
 k_j(\lambda)
 = A_j\sqrt{\lambda-A_j^{-1}}\,\sqrt{\lambda+A_j^{-1}},
 \qquad \lambda\in\mathbb C^+,
\]
where both square roots are principal. The right-hand side has the
prescribed square and normalization. Since $\lambda-A_j^{-1}$ and
$\lambda+A_j^{-1}$ both lie in $\mathbb C^+$, each square root has
argument in $(0,\pi/2)$. Their arguments add to a number in $(0,\pi)$.
Since $A_j>0$, this gives $\Im k_j(\lambda)>0$ in $\mathbb C^+$ and,
by Schwarz symmetry, $\Im k_j(\lambda)<0$ in $\mathbb C^-$.

For $\lambda\notin\Gamma_j$ we have $1+k_j^2=A_j^2\lambda^2\ne0$.
The phase~\eqref{eq:signature-phase} therefore takes the form
\[
 \theta_j(\lambda;w)=w k_j-2A_j^2\frac{k_j}{1+k_j^2}.
\]
Multiplying the numerator and denominator of the fraction by
$1+\overline{k_j}^{\,2}$ gives
\[
 \frac{k_j}{1+k_j^2}
 =\frac{k_j(1+\overline{k_j}^{\,2})}{|1+k_j^2|^2}
 =\frac{k_j+|k_j|^2\overline{k_j}}{|1+k_j^2|^2}.
\]
Since $w$ is real and $\Im\overline{k_j}=-\Im k_j$, taking imaginary
parts yields
\begin{equation}\label{eq:signature-complex}
 \Im\theta_j(\lambda;w)
 =\Im k_j\left(w-\frac{2A_j^2(1-|k_j|^2)}{|1+k_j^2|^2}\right).
\end{equation}

We now locate the stationary points of $\theta_j$ on the intervals
$(-\infty,-A_j^{-1})$ and $(A_j^{-1},\infty)$, where the phase is
real. Differentiation gives
\begin{equation}\label{eq:signature-derivative}
 \partial_\lambda\theta_j(\lambda;w)
 = A_j\frac{\lambda}{l_j(\lambda)}
   \left(w+\frac{2}{\lambda^2}-\frac{4}{A_j^2\lambda^4}\right).
\end{equation}
The ratio $\lambda/l_j(\lambda)$ is real, continuous, and nonvanishing
on each component of $\dot\Sigma_j$. By the normalization
$l_j(\lambda)\sim\lambda$, it tends to $1$ as $\lambda\to\pm\infty$
and is therefore positive on both components.
By~\eqref{eq:signature-derivative}, a point $\lambda$ with
$|\lambda|>A_j^{-1}$ is a stationary point of $\theta_j(\cdot;w)$
if and only if
\[
 w=\frac{4}{A_j^2\lambda^4}-\frac{2}{\lambda^2}.
\]
Since the right-hand side is even in $\lambda$, the stationary points
occur in pairs $\pm\lambda$. It therefore suffices to solve this
equation on $(A_j^{-1},\infty)$.

For each real $w$, we seek the stationary points with $\lambda>A_j^{-1}$.
Completing the square in the stationary-point equation gives
\[
 w=\frac{A_j^2}{4}
 \left[\left(\frac{4}{A_j^2\lambda^2}-1\right)^2-1\right].
\]
As $\lambda$ increases from $A_j^{-1}$ to $2A_j^{-1}$, the quantity
$4/(A_j^2\lambda^2)-1$ decreases from $3$ to $0$. The right-hand
side therefore decreases from $2A_j^2$ to its minimum $-A_j^2/4$.
As $\lambda$ increases from $2A_j^{-1}$ to infinity,  the quantity
$4/(A_j^2\lambda^2)-1$ 
decreases from $0$ toward $-1$, and the right-hand side increases
from $-A_j^2/4$ to $0$.

The sign of $4/(A_j^2\lambda^2)-1$ determines which square root
to take on each interval. Solving for $\lambda^2$ gives
\begin{equation}\label{eq:signature-roots}
 \begin{aligned}
  \lambda^2
  &=\frac{4}{A_j^2\bigl(1+\sqrt{1+4w/A_j^2}\bigr)},
  && A_j^{-1}<\lambda<2/A_j,\\[2mm]
  \lambda^2
  &=\frac{4}{A_j^2\bigl(1-\sqrt{1+4w/A_j^2}\bigr)},
  && 2/A_j<\lambda<\infty.
 \end{aligned}
\end{equation}

For $w<-A_j^2/4$, there are no real stationary points. At
$w=-A_j^2/4$, there is a double stationary point at $\lambda=2/A_j$.
For $-A_j^2/4<w<0$, both intervals in~\eqref{eq:signature-roots}
contain a stationary point. As $w\uparrow0$, the larger point tends
to infinity and the smaller one tends to $\sqrt{2}/A_j$. At $w=0$, the unique positive stationary point is $\lambda=\sqrt{2}/A_j$.
For $0<w<2A_j^2$, the first line of~\eqref{eq:signature-roots} gives
the unique stationary point in $(A_j^{-1},\infty)$. It reaches the
branch point $\lambda=A_j^{-1}$ at $w=2A_j^2$. At $w=2A_j^2$ the phase is cubic at $\lambda=\pm A_j^{-1}$
in the local variable $k_j$, since $\theta_j=2A_j^2 k_j^3/(1+k_j^2)$
on this ray. For $w>2A_j^2$,
the positive root lies inside the cut, in $(0,A_j^{-1})$. Thus the
open interval $(A_j^{-1},\infty)$ contains no stationary points
for $w\ge 2A_j^2$. See Table~\ref{tab:pole-free-signature}.

\begin{table}[htbp]
\centering
\caption{Sign of $\Im\theta_j$ just above the real interval $(A_j^{-1},\infty)$.
Use the left ray column for $\theta_1$ and the right ray column for $\theta_2$.
The signs are listed in order of increasing $\lambda$.}
\label{tab:pole-free-signature}
\begin{tabular}{@{}llll@{}}
\toprule
Left ray $\widetilde\zeta$ & Right ray $\zeta$
 & Stationary points in $(A_j^{-1},\infty)$ & Signs\\
\midrule
$\widetilde\zeta<-A_1^2/4$ & $\zeta<-A_2^2/4$ & none & $-$\\
$\widetilde\zeta=-A_1^2/4$ & $\zeta=-A_2^2/4$ & $2/A_j$ (double) & $-,\,-$\\
$-A_1^2/4<\widetilde\zeta<0$ & $-A_2^2/4<\zeta<0$ &
 one on each side of $2/A_j$ & $-,\,+,\,-$\\
$\widetilde\zeta=0$ & $\zeta=0$ & $\sqrt{2}/A_j$ & $-,\,+$\\
$0<\widetilde\zeta<2A_1^2$ & $0<\zeta<2A_2^2$ & one in $(A_j^{-1},\sqrt{2}/A_j)$ & $-,\,+$\\
$\widetilde\zeta=2A_1^2$ & $\zeta=2A_2^2$ & none (endpoint $A_j^{-1}$) & $+$\\
$\widetilde\zeta>2A_1^2$ & $\zeta>2A_2^2$ & none & $+$\\
\bottomrule
\end{tabular}
\end{table}

On $\dot\Sigma_0$, the 
jump function of the left RH problem \eqref{eq:rh-jump-left} contains a real exponential. Indeed,
the boundary values
\[
 l_1(\lambda_+)=-l_1(\lambda_-)
 =\ii\sqrt{A_1^{-2}-\lambda^2},
 \qquad A_2^{-1}<|\lambda|<A_1^{-1},
\]
imply that $\theta_1$ is purely imaginary on either side of the cut.
Consequently, the upper and lower boundary values of $\widehat f_1$
on $\dot\Sigma_0$ satisfy
\[
 \widehat f_1(\widetilde y,t,\lambda_+)
 =-\widehat f_1(\widetilde y,t,\lambda_-)
 \in\mathbb R.
\]
The exponential factors cancel in the
off-diagonal entries of the jump, and their product in the $(2,2)$
entry is
\begin{equation}\label{eq:signature-left-band}
 \e^{-2\widehat f_1(\widetilde y,t,\lambda_+)}
 =
 \exp\!\left\{
 A_1t\sqrt{A_1^{-2}-\lambda^2}
 \left(\widetilde\zeta-\frac{2}{\lambda^2}\right)
 \right\}.
\end{equation}
The sign of the exponent is therefore the sign of
$\widetilde\zeta-2/\lambda^2$. Since $2/\lambda^2>2A_1^2$ on
$\dot\Sigma_0$, for each fixed $\widetilde\zeta\le 2A_1^2$ the
factor in~\eqref{eq:signature-left-band} decays exponentially as
$t\to\infty$, uniformly on compact subsets of $\dot\Sigma_0$.
The jump matrix of the left RH problem thus converges to $-\ii\sigma_1$ on these subsets.
At the critical value $\widetilde\zeta=2A_1^2$, the exponent
in~\eqref{eq:signature-left-band} reduces to
$ -\frac{2A_1^3t}{\lambda^2}
 \left(A_1^{-2}-\lambda^2\right)^{3/2}$.
It is strictly negative throughout $\dot\Sigma_0$, so the exponential
still decays as $t\to\infty$, uniformly on compact subsets of
$\dot\Sigma_0$.

For $\widetilde\zeta>2A_1^2$ and $\lambda\in\dot\Sigma_0$, the
exponent in~\eqref{eq:signature-left-band} is positive precisely
when $|\lambda|>\sqrt{2/\widetilde\zeta}$. Since
$\sqrt{2/\widetilde\zeta}<A_1^{-1}$, the factor grows exponentially
as $t\to\infty$ at each fixed point of $\dot\Sigma_0$ sufficiently
close to either branch point $\pm A_1^{-1}$. If $2A_1^2<\widetilde\zeta<2A_2^2$, the points
$\lambda=\pm\sqrt{2/\widetilde\zeta}$ lie in $\dot\Sigma_0$.
At these points the exponent vanishes and the factor equals $1$
for all $t$. If $\widetilde\zeta\ge 2A_2^2$, the exponent is
positive throughout $\dot\Sigma_0$.
For fixed $t$ and $\widetilde\zeta$, the factor tends to $1$ as
$|\lambda|\uparrow A_1^{-1}$, since $\sqrt{A_1^{-2}-\lambda^2}$
tends to zero.

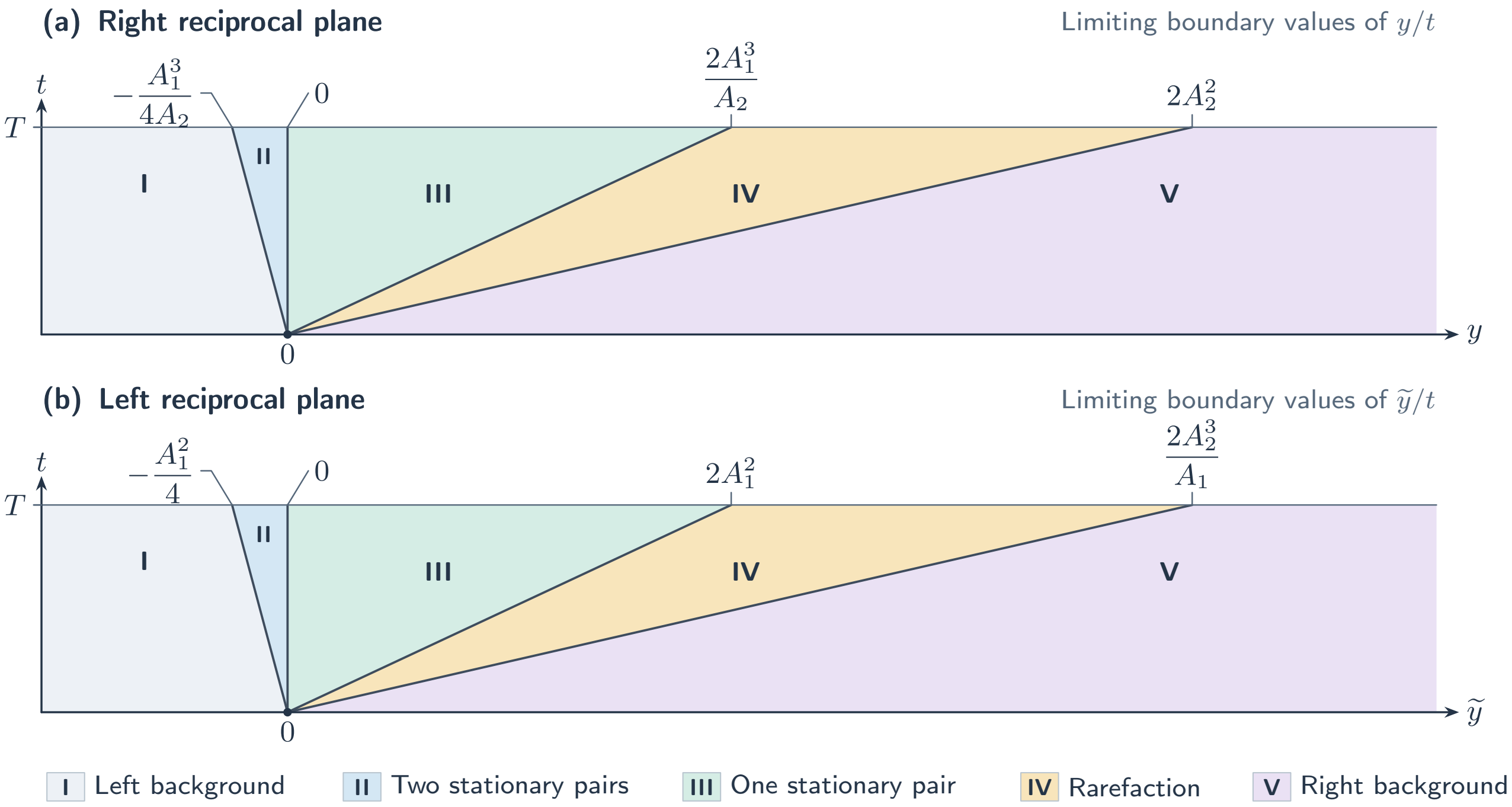
\begin{figure}[htbp]
\centering
\begingroup
\newcommand{\reciprocalsectorpanel}[5]{%
  \def\firstboundary{-.32}
  \def\thirdboundary{2.56}
  \def\fourthboundary{5.22}
  \def\plotleft{-1.42}
  \def\plotright{6.63}
  \node[sector heading,anchor=west] at (\plotleft,1.50) {#1};
  \node[sector note,anchor=east] at (\plotright,1.50)
    {Limiting boundary values of $#2/t$};

  \fill[rhI]   (\plotleft,0)--(0,0)--(\firstboundary,1)--(\plotleft,1)--cycle;
  \fill[rhII]  (0,0)--(\firstboundary,1)--(0,1)--cycle;
  \fill[rhIII] (0,0)--(0,1)--(\thirdboundary,1)--cycle;
  \fill[rhIV]  (0,0)--(\thirdboundary,1)--(\fourthboundary,1)--cycle;
  \fill[rhV]   (0,0)--(\plotright,0)--(\plotright,1)--(\fourthboundary,1)--cycle;
  \foreach \boundary in {\firstboundary,0,\thirdboundary,\fourthboundary}
    \draw[sector boundary] (0,0)--(\boundary,1);
  \draw[rhMuted,line width=.42pt] (\plotleft,1)--(\plotright,1);

  \draw[sector axis] (\plotleft,0)--({\plotright+.13},0);
  \draw[sector axis] (\plotleft,0)--(\plotleft,1.14);
  \draw[rhMuted,line width=.5pt] (\plotleft,1)--++(-.045,0);
  \node[anchor=south] at (\plotleft,1.16) {$t$};
  \node[anchor=east] at ({\plotleft-.085},1) {$T$};
  \node[anchor=west] at ({\plotright+.17},0) {$#2$};
  \node[anchor=north] at (0,-.044) {$0$};
  \fill[rhInk] (0,0) circle[radius=1.28pt];

  \draw[sector leader] (\firstboundary,1)--({\firstboundary-.12},1.165)
    --({\firstboundary-.18},1.165);
  \node[anchor=east] at ({\firstboundary-.21},1.165) {$#3$};
  \draw[sector leader] (0,1)--(.12,1.165);
  \node[anchor=west] at (.15,1.165) {$0$};
  \draw[sector leader] (\thirdboundary,1)--++(0,.060);
  \node[anchor=south] at (\thirdboundary,1.078) {$#4$};
  \draw[sector leader] (\fourthboundary,1)--++(0,.060);
  \node[anchor=south] at (\fourthboundary,1.078) {$#5$};

  \node[sector name] at ({(\plotleft+.73*\firstboundary)/2},.73) {I};
  \node[sector name,font=\sffamily\scriptsize\bfseries]
    at ({.86*\firstboundary/2},.86) {II};
  \node[sector name] at ({.68*\thirdboundary/2},.68) {III};
  \node[sector name] at ({.68*(\thirdboundary+\fourthboundary)/2},.68) {IV};
  \node[sector name] at ({(\plotright+.68*\fourthboundary)/2},.68) {V};
}
\resizebox{.96\linewidth}{!}{%
\begin{tikzpicture}[x=1.84cm,y=2.20cm,line join=round,line cap=round,
  every node/.style={font=\small,text=rhInk,inner sep=0pt},
  sector heading/.style={font=\sffamily\small\bfseries},
  sector note/.style={font=\sffamily\footnotesize,text=rhMuted},
  sector name/.style={font=\sffamily\footnotesize\bfseries},
  sector boundary/.style={draw=rhInk!88,line width=.68pt},
  sector leader/.style={draw=rhMuted,line width=.44pt},
  sector axis/.style={draw=rhInk,line width=.62pt,-{Stealth[length=1.55mm]}}]
  \begin{scope}[yshift=4.01cm]
    \reciprocalsectorpanel{(a)\enspace Right reciprocal plane}{y}
      {-\dfrac{A_1^3}{4A_2}}{\dfrac{2A_1^3}{A_2}}{2A_2^2}
  \end{scope}
  \begin{scope}
    \reciprocalsectorpanel{(b)\enspace Left reciprocal plane}{\widetilde y}
      {-\dfrac{A_1^2}{4}}{2A_1^2}{\dfrac{2A_2^3}{A_1}}
  \end{scope}
  \foreach \position/\shade/\region/\description in {
    -1.28/rhI/I/{Left background}, .43/rhII/II/{Two stationary pairs},
    2.39/rhIII/III/{One stationary pair}, 4.34/rhIV/IV/{Rarefaction},
    5.68/rhV/V/{Right background}}{
    \node[fill=\shade,draw=rhRule,line width=.35pt,minimum width=.40cm,
      minimum height=.30cm,font=\sffamily\scriptsize\bfseries]
      at (\position,-.36) {\region};
    \node[anchor=west,font=\sffamily\footnotesize]
      at ({\position+.16},-.36) {\description};
  }
\end{tikzpicture}%
}
\endgroup
\caption{The five limiting sectors in the two reciprocal planes for $0<A_1<A_2$.
The diagrams are schematic. The four labels above each panel give the
limiting values of the indicated ratio. By~\eqref{eq:rh-label-relation},
the three left phase lines meet $t=0$ at $y=-A_1C/A_2$,
and the right phase line $y=2A_2^2t$ has equation
$\widetilde y=(2A_2^3/A_1)t+C$ in the left coordinate.}
\label{fig:reciprocal-sector-planes}
\end{figure}

We first consider the range $\widetilde\zeta<2A_1^2$, where we use
the left RH problem because the exponential factor
in~\eqref{eq:signature-left-band} decays on compact subsets of
$\dot\Sigma_0$. Within this range, the number of stationary points
of $\theta_1$ on $\dot\Sigma_1$ changes at
$\widetilde\zeta=-A_1^2/4$ and $\widetilde\zeta=0$, as shown in
Table~\ref{tab:pole-free-signature}. In the $(\widetilde y,t)$-plane,
the corresponding rays $\widetilde y=-A_1^2t/4$ and $\widetilde y=0$
divide the region $\widetilde y<2A_1^2t$, $t>0$, into three open
regions. We call them \emph{sectors}~I, II, and~III in order of increasing
$\widetilde y$ at fixed $t$.

In sector~I, where $\widetilde\zeta<-A_1^2/4$, the left phase has
no stationary points on $\dot\Sigma_1$. In sector~II, where
$-A_1^2/4<\widetilde\zeta<0$, it has two symmetric pairs, and in
sector~III, where $0<\widetilde\zeta<2A_1^2$, it has one symmetric
pair. By~\eqref{eq:signature-rays}, 
\[
 \zeta=\frac{A_1}{A_2}\left(\widetilde\zeta-\frac{C}{t}\right).
\]
For fixed $\widetilde\zeta$, the right ray variable $\zeta$ tends to
$A_1\widetilde\zeta/A_2$. Thus  
 the corresponding intervals in
the right ray variable $\zeta$ are (in the limit $t\to\infty$),
\[
 \left(-\infty,-\frac{A_1^3}{4A_2}\right),\qquad
 \left(-\frac{A_1^3}{4A_2},0\right),\qquad
 \left(0,\frac{2A_1^3}{A_2}\right),
\]
respectively.

We define \emph{sector}~IV as the open region between the upper boundary
$\widetilde\zeta=2A_1^2$ of sector~III and the right critical ray
$\zeta=2A_2^2$, where the stationary points of $\theta_2$ reach
$\pm A_2^{-1}$. Its limiting range
in the right coordinate $\zeta$ is
\[
 \frac{2A_1^3}{A_2}<\zeta<2A_2^2,
\]
which is nonempty since $A_1<A_2$. For each fixed $\zeta$ in this
interval, $\widetilde\zeta>2A_1^2$ for all sufficiently large $t$.
Thus the jump matrix of the left RH problem contains a growing exponential near $\pm A_1^{-1}$,
while the right phase still has a symmetric pair of stationary points
on $\dot\Sigma_2$.

We define \emph{sector~V} to be the region $\zeta>2A_2^2$. Its boundary with
sector~IV is $\widetilde\zeta=2A_2^3/A_1+C/t$ in the left
coordinate. Since $\partial_\lambda\theta_2>0$ on $\dot\Sigma_2$
by~\eqref{eq:signature-derivative},  the
right phase has no stationary points on this set and we can use the right RH problem
in this sector. The triangular factor containing $\e^{\ii t\theta_2}$
can be moved just above the real axis and the one containing
$\e^{-\ii t\theta_2}$ just below it, so that both off-diagonal
entries decay as $t\to\infty$. For all sufficiently large $t$,
the four boundaries separate the five open sectors in each reciprocal
plane. Figure~\ref{fig:reciprocal-sector-planes}
shows all five sectors in both reciprocal planes.

\subsection{Deformation of the RH problem in each sector}

We now describe the contour deformations for fixed rays in the
interior of each sector. We call the phase $g$ in the exponential
factors $\e^{\pm\ii t g}$ the \emph{$g$-function}. We take
$g=\theta_1$ in sectors~I--III and $g=\theta_2$ in sector~V.
In sector~IV we construct a new $g$-function whose branch points
depend on the ray variable $\zeta$.

In what follows, we will use two triangular factorizations of the
jump matrix $J$. We write $J=UL$ for the \emph{upper--lower}
factorization and $J=LU$ for the \emph{lower--upper} factorization,
where $U$ is upper triangular, $L$ is lower triangular, and the
diagonal entries of both matrixes are $1$. When a
diagonal factor $D$ is written separately, the corresponding products
are $UDL$ and $LDU$, respectively.

In either factorization, we move the first triangular factor below
the real axis and the last above it, choosing the order so that both
off-diagonal exponentials decay. Away from the branch points, the
first assumption on the initial scattering data gives the required
holomorphic continuations into the lenses. Near $A_1^{-1}$, the
second assumption and the scattering relation $c=\Psi_2^{-1}\Psi_1$
at $t=0$ imply that $k_1^{1/2}c$ is holomorphic in $k_1=A_1l_1$.
The regularized denominators $k_1^{1/2}c_{11}$ and $k_1^{1/2}c_{22}$
have nonzero limits as $k_1\to0$ by~\cite{KST26}*{Corollary~3.33}.
Thus the left reflection amplitudes $c_{12}/c_{11}$ and
$c_{21}/c_{22}$ extend around $A_1^{-1}$ through the upper and
lower half-planes, respectively. The same argument applies to
$c_{21}/c_{11}$ above and $c_{12}/c_{22}$ below for the right
lenses in sectors~IV and~V. On the adjacent mixed interval,
the upper trace is $\mathfrak r=c_{21,+}/c_{11,+}$ by
\eqref{eq:rh-reflections}. For the lower trace,
\cite{KST26}*{Corollary~3.25, (3.68b,c)} gives
$c_{12,-}=\ii c_{11,+}$ and $c_{22,-}=\ii c_{21,+}$. Hence
\begin{equation}\label{eq:right-lens-continuation}
 \left(\frac{c_{12}}{c_{22}}\right)_{\!-}
 =\frac{c_{11,+}}{c_{21,+}}=\mathfrak r^{-1}.
\end{equation}
These are precisely the two amplitudes in the right jump on
$\dot\Sigma_0$. Reflection across the imaginary axis gives the
corresponding continuations at $-A_1^{-1}$.

\subsubsection{Sector I ($\widetilde\zeta<-A_1^2/4$)}

We use the left RH problem and take
$g(\lambda)=\theta_1(\lambda;\widetilde\zeta)$. On both components
of $\dot\Sigma_1$, the phase is real and $g'(\lambda)<0$. Hence
$\Im g<0$ just above these intervals and $\Im g>0$ just below them.
We therefore use the lower--upper factorization of the left jump
in~\eqref{eq:rh-jump-left},
\begin{equation}\label{eq:sector-i-factorization}
 \widehat G_{\mathrm L}
 = L U
 =
 \begin{pmatrix}
  1 & 0\\
  \overline{\widetilde{\mathfrak r}}\,\e^{\ii t g} & 1
 \end{pmatrix}
 \begin{pmatrix}
  1 & -\widetilde{\mathfrak r}\,\e^{-\ii t g}\\
  0 & 1
 \end{pmatrix},
 \qquad \lambda\in\dot\Sigma_1.
\end{equation}
We move $L$ onto a contour just below the real axis, where
$\e^{\ii t g}$ decays, and $U$ onto a contour just above it,
where $\e^{-\ii t g}$ decays.

On $\dot\Sigma_0$, the $(2,2)$ entry of the left jump tends to zero
exponentially as $t\to\infty$, uniformly on compact subintervals,
by~\eqref{eq:signature-left-band}. The jump thus converges to
$-\ii\sigma_1$, which is already its value on $\dot\Gamma_2$.
The resulting outer model has the constant jump $-\ii\sigma_1$
on $\Gamma_1$ and corresponds to the left background $A_1$.

\subsubsection{Sector II ($-A_1^2/4<\widetilde\zeta<0$)}

We again use the left RH problem with
$g(\lambda)=\theta_1(\lambda;\widetilde\zeta)$. Let $s_1<s_2$ be
the two positive stationary points given by~\eqref{eq:signature-roots},
so that $A_1^{-1}<s_1<2/A_1<s_2$. The derivative $g'$ is positive on
\[
 E_{\rm II}=(-s_2,-s_1)\cup(s_1,s_2)
\]
and negative on $\dot\Sigma_1\setminus\overline{E_{\rm II}}$.
On the intervals where $g'<0$, we use the lower--upper
factorization
\begin{equation}\label{eq:sector-ii-factorization_1}
 \widehat G_{\mathrm L}
 = L U
 =
 \begin{pmatrix}
  1 & 0\\
  \overline{\widetilde{\mathfrak r}}\,\e^{\ii t g} & 1
 \end{pmatrix}
 \begin{pmatrix}
  1 & -\widetilde{\mathfrak r}\,\e^{-\ii t g}\\
  0 & 1
 \end{pmatrix},
 \qquad \lambda\in\dot\Sigma_1\setminus\overline{E_{\rm II}}.
\end{equation}
and move the
triangular factors as in Sector~I.

On $E_{\rm II}$, we have $\Im g>0$ just above the real axis and
$\Im g<0$ just below it. We therefore use the upper--lower
factorization with the diagonal factor written explicitly. Setting
$\mathfrak h(\lambda)=1-|\widetilde{\mathfrak r}(\lambda)|^2>0$, we write
the left jump~\eqref{eq:rh-jump-left} as
\begin{equation}\label{eq:sector-ii-factorization}
 \widehat G_{\mathrm L}
 =
 \begin{pmatrix}
  1 & -\dfrac{\widetilde{\mathfrak r}}{\mathfrak h}\,\e^{-\ii t g}\\
  0 & 1
 \end{pmatrix}
 \begin{pmatrix}
  \mathfrak h^{-1} & 0\\
  0 & \mathfrak h
 \end{pmatrix}
 \begin{pmatrix}
  1 & 0\\
  \dfrac{\overline{\widetilde{\mathfrak r}}}{\mathfrak h}\,\e^{\ii t g} & 1
 \end{pmatrix},
 \qquad \lambda\in E_{\rm II}.
\end{equation}
We move the upper triangular factor onto a contour just below
$E_{\rm II}$, where $\e^{-\ii t g}$ decays, and the lower triangular
factor onto a contour just above it, where $\e^{\ii t g}$ decays.
The diagonal factor remains on $E_{\rm II}$ and is removed by a
scalar conjugation
\begin{equation}\label{eq:sector-ii-scalar}
 D_{\rm II}(z)=
 \exp\!\left\{
   \frac{l_1(z)}{2\pi\ii}
   \int_{E_{\rm II}}\frac{\log \mathfrak h(\mu)}{l_1(\mu)(\mu-z)}\,\dd\mu
 \right\},
 \qquad z\in\mathbb C\setminus(\Gamma_1\cup\overline {E_{\rm II}}).
\end{equation}
The Plemelj formula gives
$D_{{\rm II},+}/D_{{\rm II},-}=\mathfrak h$ on $E_{\rm II}$. Thus right
multiplication by $D_{\rm II}^{\sigma_3}$ removes the diagonal jump,
since
\[
 D_{{\rm II},-}^{-\sigma_3}
\begin{pmatrix}\mathfrak h^{-1}&0\\0&\mathfrak h\end{pmatrix}
 D_{{\rm II},+}^{\sigma_3}=I,
 \qquad \lambda\in E_{\rm II}.
\]
On $\dot\Gamma_1$, the integral in~\eqref{eq:sector-ii-scalar} has
the same boundary values from both sides, while $l_{1,+}=-l_{1,-}$.
Hence $D_{{\rm II},+}D_{{\rm II},-}=1$, so the conjugation
preserves the jump $-\ii\sigma_1$ of the left background model.
It also preserves the normalization at infinity. Indeed,
$E_{\rm II}$ is symmetric and $\log \mathfrak h(\mu)/l_1(\mu)$ is odd,
which gives $D_{\rm II}(\infty)=1$.

At each of the four stationary points $s\in\{\pm s_1,\pm s_2\}$,
we have $g'(s)=0$ and $g''(s)\ne0$. Hence
\[
 g(\lambda)-g(s)
 =\tfrac12 g''(s)(\lambda-s)^2+O\bigl((\lambda-s)^3\bigr).
\]
The quadratic term in $t\bigl(g(\lambda)-g(s)\bigr)$ gives the local
scale $\lambda-s=O(t^{-1/2})$. We use a parabolic-cylinder model
near each of the four points.

\subsubsection{Sector III ($0<\widetilde\zeta<2A_1^2$)}

We use the left RH problem with
$g(\lambda)=\theta_1(\lambda;\widetilde\zeta)$. By~\eqref{eq:signature-roots},
the phase has two stationary points $\pm s$, where
$A_1^{-1}<s<\sqrt{2}/A_1$. For $A_1^{-1}<|\lambda|<s$, we have
$g'(\lambda)<0$. We therefore use the lower--upper factorization
of the left jump, moving the lower triangular factor below the real
axis and the upper triangular factor above it.

On the two unbounded intervals
\[
 E_{\rm III}=(-\infty,-s)\cup(s,\infty),
\]
we have $g'(\lambda)>0$, so $\Im g>0$ just above the real axis and
$\Im g<0$ just below it. Here we use the upper--lower factorization
with the diagonal factor written explicitly. Setting
$\mathfrak h(\lambda)=1-|\widetilde{\mathfrak r}(\lambda)|^2$, we obtain
\begin{equation}\label{eq:sector-iii-factorization}
 \widehat G_{\mathrm L}
 =
 \begin{pmatrix}
  1 & -\dfrac{\widetilde{\mathfrak r}}{\mathfrak h}\,\e^{-\ii t g}\\
  0 & 1
 \end{pmatrix}
 \begin{pmatrix}
  \mathfrak h^{-1} & 0\\
  0 & \mathfrak h
 \end{pmatrix}
 \begin{pmatrix}
  1 & 0\\
  \dfrac{\overline{\widetilde{\mathfrak r}}}{\mathfrak h}\,\e^{\ii t g} & 1
 \end{pmatrix},
 \qquad \lambda\in E_{\rm III}.
\end{equation}
We move the upper triangular factor below $E_{\rm III}$, where
$\e^{-\ii t g}$ decays, and the lower triangular factor above it,
where $\e^{\ii t g}$ decays.

To remove the diagonal jump on $E_{\rm III}$, define
\begin{equation}\label{eq:sector-iii-scalar}
 D_{\rm III}(z)=
 \exp\!\left\{
   \frac{l_1(z)}{2\pi\ii}
   \int_{E_{\rm III}}
   \frac{\log \mathfrak h(\mu)}{l_1(\mu)(\mu-z)}\,\dd\mu
 \right\},
 \qquad z\in\mathbb C\setminus
 \bigl(\Gamma_1\cup\overline{E_{\rm III}}\bigr).
\end{equation}
The Plemelj formula gives
$D_{{\rm III},+}/D_{{\rm III},-}=\mathfrak h$ on $E_{\rm III}$. On
$\dot\Gamma_1$, the integral has equal boundary values from both
sides, while $l_{1,+}=-l_{1,-}$, so
$D_{{\rm III},+}D_{{\rm III},-}=1$. Moreover,
$D_{\rm III}(\infty)=1$, since $E_{\rm III}$ is symmetric and
$\log \mathfrak h(\mu)/l_1(\mu)$ is odd. Thus right multiplication by
$D_{\rm III}^{\sigma_3}$ removes the diagonal jump on $E_{\rm III}$
and preserves the constant jump $-\ii\sigma_1$ of the left
background model.

Both stationary points are simple. Near each point $\pm s$, the
quadratic term in the phase gives the local scale
$\lambda\mp s=O(t^{-1/2})$, and we use a parabolic-cylinder model
there.

\subsubsection{Sector IV ($2A_1^3/A_2<\zeta<2A_2^2$, the rarefaction region)}

Fix a ray $y=t\zeta$ with $2A_1^3/A_2<\zeta<2A_2^2$. By
\eqref{eq:signature-rays}, its left ray variable satisfies
\[
 \widetilde\zeta
 =\frac{A_2}{A_1}\zeta+\frac{C}{t}
 \longrightarrow \frac{A_2}{A_1}\zeta>2A_1^2,
\]
and thus $\widetilde\zeta>2A_1^2$ for all sufficiently large $t$.
On $\dot\Sigma_0$, the quantity $2/\lambda^2$ tends to $2A_1^2$
as $|\lambda|\uparrow A_1^{-1}$. Thus, for each fixed $\lambda$
sufficiently close to either endpoint $\pm A_1^{-1}$ from within
$\dot\Sigma_0$, we have
\[
 \frac{2}{\lambda^2}<\frac{A_2}{A_1}\zeta.
\]
At each such point, the coefficient of $t$ in the exponent
in~\eqref{eq:signature-left-band} has a positive limit. The real
exponential in the left jump therefore grows as $t\to\infty$.

We turn to the right RH problem. As $\lambda\downarrow A_2^{-1}$,
the factor in parentheses in~\eqref{eq:signature-derivative}
satisfies
\[
 \zeta+\frac{2}{\lambda^2}-\frac{4}{A_2^2\lambda^4}
 \longrightarrow \zeta-2A_2^2<0.
\]
Since $A_2\lambda/l_2(\lambda)>0$ for $\lambda>A_2^{-1}$, there
exists $\varepsilon\in(0,A_1^{-1}-A_2^{-1})$ such that
\[
 \partial_\lambda\theta_2(\lambda;\zeta)<0
 \qquad\text{for } A_2^{-1}<\lambda<A_2^{-1}+\varepsilon.
\]
The factor $\e^{\ii t\theta_2}$ therefore decays on a contour
below this interval, and $\e^{-\ii t\theta_2}$ decays on a contour
above it. To move the triangular factors into these half-planes,
we would need a lower--upper factorization of the right jump.

The obstruction is the zero in the $(1,1)$ entry of the jump.
Indeed, in a factorization $\widehat G_{\rm R}=LDU$ with the
triangular factors defined above, we would have
\[
 (\widehat G_{\rm R})_{11}=D_{11},
 \qquad
 (\widehat G_{\rm R})_{21}=L_{21}D_{11}.
\]
On $\dot\Sigma_0$, however, $|\mathfrak r|=1$, so
$(\widehat G_{\rm R})_{11}=1-|\mathfrak r|^2=0$, while
$(\widehat G_{\rm R})_{21}=\mathfrak r\,\e^{\ii t\theta_2}\ne0$.
Hence this factorization is impossible.

We therefore seek a $g$-function with a larger cut $[-d,d]$,
where $A_2^{-1}<d<A_1^{-1}$. With this choice, the intervals
$A_2^{-1}<|\lambda|<d$ lie on the new cut. We choose $g$ so that
the real exponential in the transformed jump decays on these
intervals and $g'(\lambda)>0$ for $|\lambda|>d$, where we can use
the upper--lower factorization of the right jump.

For the moment, fix $d\in(A_2^{-1},A_1^{-1})$. To see how the new
phase enters the RH problem, write the right jump
on $\dot\Sigma_0\cup\dot\Sigma_1$ as
\[
 \widehat G_{\rm R}
 =\e^{-\frac{\ii t}{2}\theta_2\sigma_3}\,
  J_0(\lambda)\,
  \e^{\frac{\ii t}{2}\theta_2\sigma_3},
\]
where $J_0$ is the corresponding matrix of scattering data
in~\eqref{eq:rh-jump-right}. We replace $\theta_2$ by $g$ by setting
\[
 M=\widehat N\,
   \e^{-\frac{\ii t}{2}\theta_2\sigma_3}
   \e^{\frac{\ii t}{2}g\sigma_3}
  =\widehat N\,
   \e^{\frac{\ii t}{2}(g-\theta_2)\sigma_3}.
\]
Indeed, the jump relation $\widehat N_+=\widehat N_-\widehat G_{\rm R}$
then becomes
\[
 M_+
 =M_-\,\e^{-\frac{\ii t}{2}g_-\sigma_3}\,
       J_0(\lambda)\,
       \e^{\frac{\ii t}{2}g_+\sigma_3}.
\]
In particular, on the intervals where $g_+=g_-=g$, the exponential
factors in the $(1,2)$ and $(2,1)$ entries are now $\e^{-\ii t g}$
and $\e^{\ii t g}$, respectively.

The behavior of $\widehat N$ at infinity and at zero gives two
conditions on $g$. To preserve the normalization at infinity, we require
$g-\theta_2=O(\lambda^{-1})$ as $\lambda\to\infty$, so that $M=I+O(\lambda^{-1})$.

At $0_+$ and $0_-$, the matrix $\widehat N$ has finite one-sided
limits. The term $-2A_2l_2(\lambda)/\lambda^2$ in $\theta_2$ gives
a double pole. Since $A_2l_2(\lambda)=\pm\ii+O(\lambda^2)$ as
$\lambda\to0_\pm$, the singular term is $-2\ii/\lambda^2$ on the
upper side of the cut and $2\ii/\lambda^2$ on the lower side.
We choose $g$ to have the same singular term as $\theta_2$ on each
side. Then $g-\theta_2$ has finite limits at $0_\pm$, so the
diagonal multiplier in the definition of $M$ also has finite
one-sided limits for fixed $t$. 

Recall that
\[
 \theta_2(\lambda;\zeta)
 =A_2l_2(\lambda)\left(\zeta-\frac{2}{\lambda^2}\right).
\]
We seek $g$ in the same form, using the square root with the new cut
$[-d,d]$. Thus we set
\[
 L_d(\lambda)=\sqrt{\lambda^2-d^2},
 \qquad L_d(\lambda)\sim\lambda \quad\text{as }\lambda\to\infty,
\]
with the cut along $[-d,d]$. Notice that $L_d(0_+)=\ii d$.
Introduce
\[
 g(\lambda)=L_d(\lambda)
 \left(\alpha+\frac{\beta}{\lambda^2}\right),
\]
where $\alpha$ and $\beta$ are to be determined. At infinity,
both $l_2(\lambda)$ and $L_d(\lambda)$ are
$\lambda+O(\lambda^{-1})$. Hence
\[
 \theta_2(\lambda;\zeta)=A_2\zeta\lambda+O(\lambda^{-1}),
 \qquad
 g(\lambda)=\alpha\lambda+O(\lambda^{-1}),
\]
so the condition at infinity gives $\alpha=A_2\zeta$.

As $\lambda\to0$ from the upper half-plane, we have
$l_2(\lambda)=\ii/A_2+O(\lambda^2)$ and
$L_d(\lambda)=\ii d+O(\lambda^2)$. Consequently,
\[
 \theta_2(\lambda;\zeta)=-\frac{2\ii}{\lambda^2}+O(1),
 \qquad
 g(\lambda)=\frac{\ii d\,\beta}{\lambda^2}+O(1).
\]
The pole terms agree precisely when $\ii d\,\beta=-2\ii$, that is,
$\beta=-2/d$. On the lower side of the cut both square roots change
sign, so both phases have pole term $2\ii/\lambda^2$ at $0_-$.
We have therefore obtained
\[
 g(\lambda)
 =L_d(\lambda)\left(A_2\zeta-\frac{2}{d\lambda^2}\right),
\]
with the endpoint $d$ still to be determined from the decay
conditions.

To determine $d$, consider the part of the new cut given by
\[
 B_d=(-d,-A_2^{-1})\cup(A_2^{-1},d).
\]
On $B_d$, the boundary values of $L_d$ have opposite signs, so
$g_-=-g_+$, so the exponential factors cancel in the
off-diagonal entries of~\eqref{eq:rh-jump-right}. The jump matrix
for $M$ becomes
\[
 \begin{aligned}
 J_M(\lambda)
 &=
 \e^{-\frac{\ii t}{2}g_-(\lambda)\sigma_3}
 \begin{pmatrix}0&-\mathfrak r^{-1}\\ \mathfrak r&1\end{pmatrix}
 \e^{\frac{\ii t}{2}g_+(\lambda)\sigma_3}=
 \begin{pmatrix}
  0 & -\mathfrak r^{-1}\\
  \mathfrak r & \e^{-\ii t g_+(\lambda)}
 \end{pmatrix},
 \qquad \lambda\in B_d.
 \end{aligned}
\]
Since $g_+$ is purely imaginary on $B_d$, the $(2,2)$ entry is the
real exponential $\exp\{t\,\Im g_+(\lambda)\}$. It decays as
$t\to\infty$ precisely when $\Im g_+(\lambda)<0$.

For $A_2^{-1}<\lambda<d$, we have
\[
 \Im g_+(\lambda)
 =\sqrt{d^2-\lambda^2}
  \left(A_2\zeta-\frac{2}{d\lambda^2}\right),
\]
where $\sqrt{d^2-\lambda^2}>0$. Hence decay requires
the factor in parentheses to be negative for $A_2^{-1}<\lambda<d$.
Letting $\lambda\uparrow d$, we obtain
\[
 A_2\zeta-\frac{2}{d^3}\le 0.
\]

For $\lambda>d$, the phase is real, and the upper--lower
factorization of the right jump requires $g'(\lambda)>0$.
Since $g(\lambda)\to0$ as $\lambda\downarrow d$, this requires
$g(\lambda)>0$ for $\lambda>d$. On this interval $L_d(\lambda)>0$,
so the same factor $A_2\zeta-2/(d\lambda^2)$ must now be positive.
Letting $\lambda\downarrow d$ gives
\[
 A_2\zeta-\frac{2}{d^3}\ge 0.
\]
Together, the two inequalities give $A_2\zeta=2/d^3$. Substituting
this identity into $g$ and using $L_d(\lambda)^2=\lambda^2-d^2$,
we obtain
\begin{equation}\label{eq:sector-iv-g}
 d(\zeta)=\left(\frac{2}{A_2\zeta}\right)^{1/3},
 \qquad
g(\lambda;\zeta)
 := g_{\rm IV}(\lambda;\zeta)
 =A_2\zeta\,\frac{L_d(\lambda)^3}{\lambda^2}.
\end{equation}
Finally, the sector inequalities $2A_1^3<A_2\zeta<2A_2^3$ give
$A_2^{-1}<d(\zeta)<A_1^{-1}$, so the moving endpoints $\pm d(\zeta)$
indeed lie in $\dot\Sigma_0$.

On $B_d$, the upper boundary value of the square root is
$L_{d,+}(\lambda)=\ii\sqrt{d^2-\lambda^2}$. Cubing this expression
in~\eqref{eq:sector-iv-g} gives
\[
 g_{{\rm IV},+}(\lambda;\zeta)
 =-\ii A_2\zeta\,\frac{(d^2-\lambda^2)^{3/2}}{\lambda^2}.
\]
Thus the $(2,2)$ entry of $J_M$ is the real exponential
\[
 \e^{-\ii t g_{{\rm IV},+}(\lambda;\zeta)}
 =\exp\!\left\{-tA_2\zeta\,
       \frac{(d^2-\lambda^2)^{3/2}}{\lambda^2}\right\}.
\]
Since $\zeta>0$ and $0<|\lambda|<d$ on $B_d$, the coefficient
of $-t$ is positive. It has a positive minimum on every compact
subinterval of $B_d$, so the $(2,2)$ entry tends to zero
exponentially and uniformly there. Consequently,
\[
 J_M(\lambda)\longrightarrow
 \begin{pmatrix}0&-\mathfrak r(\lambda)^{-1}\\
                 \mathfrak r(\lambda)&0\end{pmatrix}
 \qquad\text{as }t\to\infty.
\]

For real $\lambda$ with $|\lambda|>d$, the phase $g_{\rm IV}$ is
real. Using $L_d'(\lambda)=\lambda/L_d(\lambda)$ and
$L_d(\lambda)^2=\lambda^2-d^2$, we obtain
\[
 \partial_\lambda g_{\rm IV}(\lambda;\zeta)
 =A_2\zeta\left(
     \frac{3L_d(\lambda)}{\lambda}
     -\frac{2L_d(\lambda)^3}{\lambda^3}
   \right)
 =A_2\zeta\,
   \frac{(\lambda^2+2d^2)L_d(\lambda)}{\lambda^3}.
\]
The branch condition $L_d(\lambda)\sim\lambda$ at infinity implies
that $L_d(\lambda)$ has the same sign as $\lambda$ on both exterior
intervals. Hence $\partial_\lambda g_{\rm IV}>0$ for $|\lambda|>d$.
In particular, for each real $s$ with $|s|>d$ and all sufficiently
small $\eta>0$,
\[
 \Im g_{\rm IV}(s+\ii\eta;\zeta)>0,
 \qquad
 \Im g_{\rm IV}(s-\ii\eta;\zeta)<0.
\]
Thus $\e^{\ii t g_{\rm IV}}$ decays on a nearby contour in the
upper half-plane, and $\e^{-\ii t g_{\rm IV}}$ decays on a nearby
contour in the lower half-plane.

These signs determine how we use the upper--lower factorization.
Since $g_+=g_-=g_{\rm IV}$ outside the cut, the transformed jump
on the exterior spectral intervals takes the form
\begin{equation}\label{eq:sector-iv-factorization}
 \begin{aligned}
 J_M
 &=
 \begin{pmatrix}
  1-|\mathfrak r|^2 & -\overline{\mathfrak r}\,\e^{-\ii t g_{\rm IV}}\\
  \mathfrak r\,\e^{\ii t g_{\rm IV}} & 1
 \end{pmatrix}=
 \underbrace{\begin{pmatrix}
  1 & -\overline{\mathfrak r}\,\e^{-\ii t g_{\rm IV}}\\
  0 & 1
 \end{pmatrix}}_{U}
 \underbrace{\begin{pmatrix}
  1 & 0\\
  \mathfrak r\,\e^{\ii t g_{\rm IV}} & 1
 \end{pmatrix}}_{L}.
 \end{aligned}
\end{equation}
This formula holds both for $|\lambda|>A_1^{-1}$ and for
$d<|\lambda|<A_1^{-1}$. On the latter intervals,
$|\mathfrak r|=1$, so the $(1,1)$ entry is zero and
$\overline{\mathfrak r}=\mathfrak r^{-1}$, as prescribed by
the right jump on $\dot\Sigma_0$. By
\eqref{eq:right-lens-continuation}, this is the lower trace of
the exterior amplitude. Both factors therefore extend around
$\pm A_1^{-1}$ on their respective sides of the real axis.

We move $U$ to the lower contour and $L$ to the upper contour,
where their respective off-diagonal entries decay. More explicitly,
we replace $M$ by $MU$ between the real axis and the lower contour,
and by $ML^{-1}$ between the real axis and the upper contour.
The jump relation $M_+=M_-UL$ then gives
\[
 M_+L^{-1}=M_-U.
\]
Thus the new boundary values agree on the exterior real intervals,
and the jump there is the identity.

On $\dot\Gamma_2$, the original right jump is $-\ii\sigma_1$. To see how it transforms, write
\[ 
\phi_\pm(\lambda) =\frac{\ii t}{2}\bigl(g_{{\rm IV},\pm}(\lambda)                   -\theta_{2,\pm}(\lambda)\bigr).
\]
Both $L_d$ and $l_2$ change sign across $\dot\Gamma_2$. Hence $g_{{\rm IV},-}=-g_{{\rm IV},+}$ and $\theta_{2,-}=-\theta_{2,+}$, so $\phi_-=-\phi_+$. The jump matrix for $M$ on this interval is therefore
\[
 J_M
 =\e^{-\phi_-\sigma_3}(-\ii\sigma_1)\e^{\phi_+\sigma_3}
 =\e^{\phi_+\sigma_3}(-\ii\sigma_1)\e^{\phi_+\sigma_3}
 =-\ii\sigma_1.
\]
The last equality follows from
$\e^{\phi_+\sigma_3}=\operatorname{diag}(\e^{\phi_+},\e^{-\phi_+})$:
the two diagonal multipliers cancel in each off-diagonal entry.
At $\lambda=0$, the same calculation holds by one-sided limits,
since the pole terms cancel in $g_{\rm IV}-\theta_2$.

On $B_d$, the $(2,2)$ entry of $J_M$ decays exponentially on
compact subintervals, while the two off-diagonal entries are
independent of $t$. Thus the outer jump on the open parts of
$[-d,d]$ is
\[
 J^{\rm out}(\lambda)=
 \begin{cases}
  -\ii\sigma_1, & |\lambda|<A_2^{-1},\\[2mm]
  \begin{pmatrix}0&-\mathfrak r^{-1}\\ \mathfrak r&0\end{pmatrix},
    & \lambda\in B_d.
 \end{cases}
\]

To obtain the same constant jump on both parts of the cut, we
multiply the outer RH unknown on the right by
$D^{\sigma_3}=\operatorname{diag}(D,D^{-1})$, where $D$ is a
scalar function. On $B_d$, this changes the jump to
\[
 D_-^{-\sigma_3}J^{\rm out}D_+^{\sigma_3}
 =
 \begin{pmatrix}
  0 & -(\mathfrak r D_+D_-)^{-1}\\
  \mathfrak r D_+D_- & 0
 \end{pmatrix}.
\]
For the $(2,1)$ entry to equal $-\ii$, we need
$D_+D_-=-\ii/\mathfrak r$. The $(1,2)$ entry then also equals
$-\ii$. On $\dot\Gamma_2$, the jump already equals $-\ii\sigma_1$,
and the same calculation shows that it is preserved when
$D_+D_-=1$. Thus the required scalar boundary conditions are
\[
 D_+(\lambda)D_-(\lambda)=
 \begin{cases}
  1, & |\lambda|<A_2^{-1},\\[1mm]
  -\ii/\mathfrak r(\lambda), & \lambda\in B_d.
 \end{cases}
\]

To solve these conditions, write $D=\exp\{L_d F\}$. Since
$L_{d,-}=-L_{d,+}$ on the cut, we have
\[
 D_+D_-=\exp\!\left\{L_{d,+}(F_+-F_-)\right\}.
\]
It therefore suffices to take $F$ continuous across $\dot\Gamma_2$
and to prescribe the jump
\[
 F_+-F_-=\frac{\ell}{L_{d,+}}
 \qquad\text{on }B_d,\qquad
 \ell(\lambda)=\log\!\bigl(-\ii/\mathfrak r(\lambda)\bigr).
\]
On $(A_2^{-1},d)$ choose the continuous logarithm with
\[
 \lim_{\lambda\downarrow A_2^{-1}}\ell(\lambda)=
 \begin{cases}
   \ii\pi/2, & \gamma_2\ne0,\\
   -\ii\pi/2, & \gamma_2=0\quad\text{(simple resonance)}.
 \end{cases}
\]
On $(-d,-A_2^{-1})$ set $\ell(-\lambda)=-\ell(\lambda)$ for
$A_2^{-1}<\lambda<d$. This is a logarithm of the prescribed value
there because $\mathfrak r(-\lambda)=-1/\mathfrak r(\lambda)$
on $\dot\Sigma_0$~\cite{KST26}*{(4.6c)}.

Indeed, in the generic case $\mathfrak r(\lambda)\to-1$ as
$\lambda\downarrow A_2^{-1}$ by~\cite{KST26}*{(4.7)}. At a simple
resonance, $c_{11,+}$ has a nonzero leading term proportional to
$l_2^{1/2}$~\cite{KST26}*{Section~4.1.2}. To determine its phase,
recall that $c_{11,+}$ is real on $\dot\Gamma_2$ and
$\overline{c_{11,+}}=\ii c_{21,+}$ on $\dot\Sigma_0$
by~\cite{KST26}*{Corollary~3.25 and Proposition~3.26}.
On passing from $(A_2^{-1},d)$ to the central interval through the
upper half-plane, the argument of $l_2^{1/2}$ changes from $0$ to
$\pi/4$. Thus the leading coefficient has argument $-\pi/4$ modulo
$\pi$. On the mixed interval it follows that
$-\ii/\mathfrak r=c_{11,+}/\overline{c_{11,+}}\to-\ii$.

The Cauchy integral for $F$ now gives
\begin{equation}\label{eq:sector-iv-scalar}
 D_{\rm IV}(z)=
 \exp\!\left\{
  \frac{L_d(z)}{2\pi\ii}
  \int_{B_d}
  \frac{\ell(\mu)}{L_{d,+}(\mu)(\mu-z)}\,\dd\mu
 \right\},
 \qquad z\in\mathbb C\setminus[-d,d].
\end{equation}
The endpoint values of $\ell$ fix the growth of $D_{\rm IV}$.
Indeed, on approaching $A_2^{-1}$ from the upper half-plane,
subtract the endpoint value of $\ell/L_{d,+}$ in the integral.
The difference is $\ord((\mu-A_2^{-1})^{1/2})$ near $A_2^{-1}$
by the threshold expansions and has a bounded Cauchy transform
there. The constant term gives
\[
 \log D_{\rm IV}(z)
 =-\frac{\ell(A_2^{-1}+0)}{2\pi\ii}\log(A_2^{-1}-z)+\ord(1).
\]
The power of $D_{\rm IV}$ is therefore $-1/4$ in the generic case
and $1/4$ at a simple resonance. The lower boundary has the opposite
power because $L_{d,-}=-L_{d,+}$. By symmetry, $D_{\rm IV}$ and
$D_{\rm IV}^{-1}$ satisfy the same fourth-root bounds at the
negative endpoint. Finally, $L_{d,+}$ is even on $B_d$ and $\ell$
is odd. Since $L_d(z)/(\mu-z)\to-1$ as $z\to\infty$,
\eqref{eq:sector-iv-scalar} implies $D_{\rm IV}(\infty)=1$.
Let $M^{\rm out}$ denote the normalized outer matrix with jump
$J^{\rm out}$. Then $M^{\rm out}D_{\rm IV}^{\sigma_3}$ has the
constant jump $-\ii\sigma_1$ on the open intervals of the cut and
tends to $I$ at infinity.

At either moving endpoint $\lambda_0=\pm d$, the identity
$L_d(\lambda)^2=(\lambda-\lambda_0)(\lambda+\lambda_0)$ gives
\[
 |g_{\rm IV}(\lambda;\zeta)|
 \sim A_2\zeta\,\frac{(2d)^{3/2}}{d^2}
       |\lambda-\lambda_0|^{3/2},
 \qquad \lambda\to\lambda_0.
\]
Thus $t g_{\rm IV}$ is of order one when
$t|\lambda-\lambda_0|^{3/2}$ is of order one. This gives the
local Airy scale $|\lambda-\lambda_0|=O(t^{-2/3})$.

At the limiting left edge $\zeta=2A_1^3/A_2$,
\eqref{eq:sector-iv-g} gives $d=A_1^{-1}$ and $L_d=l_1$.
Using $l_1(\lambda)^2=\lambda^2-A_1^{-2}$, we obtain
\[
 g_{\rm IV}(\lambda;2A_1^3/A_2)
 =2A_1^3\frac{l_1(\lambda)^3}{\lambda^2}
 =A_1l_1(\lambda)\left(2A_1^2-\frac{2}{\lambda^2}\right)
 =\theta_1(\lambda;2A_1^2).
\]

\begin{remark}
To see why sector~IV is the \emph{rarefaction region}, we identify
its leading profile formally. We first use the compact-support
assumption at $t=0$. Since $y_x(x,0)=\rho(x,0)/A_2$, the initial
mass satisfies
\[
 \int_0^x\rho(z,0)\,\dd z=A_2\bigl(y(x,0)-y(0,0)\bigr).
\]
By assumption, $r(x,0)$ is the compactly supported function $h$
of this initial mass. The transport identity~\eqref{eq:rh-profile-right}
therefore gives
\[
 r(x(y,t),t)=r(x(y,0),0)
            =h\bigl(A_2(y-y(0,0))\bigr).
\]
Along a fixed ray $y=t\zeta$ in sector~IV, the argument of $h$
tends to $+\infty$ because $\zeta>0$. Hence $r=0$ on this ray
for all sufficiently large $t$. It follows from $m=\rho\e^{2r}$
and $n=\rho\e^{-2r}$ that $m=n=\rho$ there.

Now consider a smooth self-similar leading profile in the physical
variable $\xi=x/t$. Each $x$-derivative contributes a factor
$t^{-1}$, so $m=u-u_{xx}$ and $n=v-v_{xx}$ give a common leading
term $U(\xi)$ for $u$, $v$, and $\rho$. The leading term of
$Q=(u-u_x)(v+v_x)$ is then $U^2$. At order $t^{-1}$, the
conservation law $\rho_t+(Q\rho)_x=0$ becomes
\[
 -\xi U'(\xi)+(U^3)'(\xi)
 =\bigl(3U(\xi)^2-\xi\bigr)U'(\xi)=0.
\]
Where $U$ varies, $\xi=3U^2$. Since $U>0$, larger values of $U$
travel along faster rays. The resulting continuous profile
\[
 U(\xi)=\sqrt{\xi/3},
 \qquad 3A_1^2<\xi<3A_2^2,
\]
connects $A_1$ at the left edge to $A_2$ at the right edge.
\\
Finally, along a physical ray $x=\xi t$ in this interval, the
identities $y_x=\rho/A_2$ and $y_t=-Q\rho/A_2$ give
\[
 \frac{\dd}{\dd t}y(\xi t,t)
 =y_t(\xi t,t)+\xi y_x(\xi t,t)
 =\frac{\rho(\xi t,t)}{A_2}\bigl(\xi-Q(\xi t,t)\bigr)
 \sim\frac{U(\xi)}{A_2}\bigl(\xi-U(\xi)^2\bigr)
 =\frac{2U(\xi)^3}{A_2}.
\]
Integration along the ray gives the limiting reciprocal speed
$\zeta=2U(\xi)^3/A_2$. Thus the formal rarefaction profile in the
right reciprocal coordinate is
\[
 U=\left(\frac{A_2\zeta}{2}\right)^{1/3}
   =\frac{1}{d(\zeta)},
 \qquad \frac{2A_1^3}{A_2}<\zeta<2A_2^2.
\]
\end{remark}

\subsubsection{Sector V ($\zeta>2A_2^2$)}

At the boundary $\zeta=2A_2^2$, the moving endpoint
in~\eqref{eq:sector-iv-g} reaches $d=A_2^{-1}$. Then $L_d=l_2$,
and the phase reduces to
\[
 g_{\rm IV}(\lambda;2A_2^2)
 =2A_2^3\frac{l_2(\lambda)^3}{\lambda^2}
 =\theta_2(\lambda;2A_2^2).
\]
For $\zeta>2A_2^2$, we take $g(\lambda)=\theta_2(\lambda;\zeta)$.
By~\eqref{eq:signature-derivative}, $g'(\lambda)>0$ on both
components of $\dot\Sigma_2$. Hence $\Im g>0$ just above these
intervals and $\Im g<0$ just below them. We can therefore use
the right RH problem with the upper--lower factorization
of~\eqref{eq:rh-jump-right},
\begin{equation}\label{eq:sector-v-factorization}
 \widehat G_{\mathrm R}
 = U L
 =
 \begin{pmatrix}
  1 & -\overline{\mathfrak r}\,\e^{-\ii t g}\\
  0 & 1
 \end{pmatrix}
 \begin{pmatrix}
  1 & 0\\
  \mathfrak r\,\e^{\ii t g} & 1
 \end{pmatrix},
 \qquad \lambda\in\dot\Sigma_1\cup\dot\Sigma_0.
\end{equation}
The $(1,1)$ entry of $UL$ is $1-|\mathfrak r|^2$. On
$\dot\Sigma_0$, this entry vanishes and
$\overline{\mathfrak r}=\mathfrak r^{-1}$, so the same factorization
gives the prescribed jump there as well.

We move $U$ onto a contour just below the real axis, where
$\e^{-\ii t g}$ decays, and $L$ onto a contour just above it,
where $\e^{\ii t g}$ decays. This leaves the identity jump on
$\dot\Sigma_1\cup\dot\Sigma_0$, so the scalar conjugating function
can be taken to be $1$. The outer model has the constant jump
$-\ii\sigma_1$ on $\Gamma_2$ and corresponds to the right
background $A_2$.

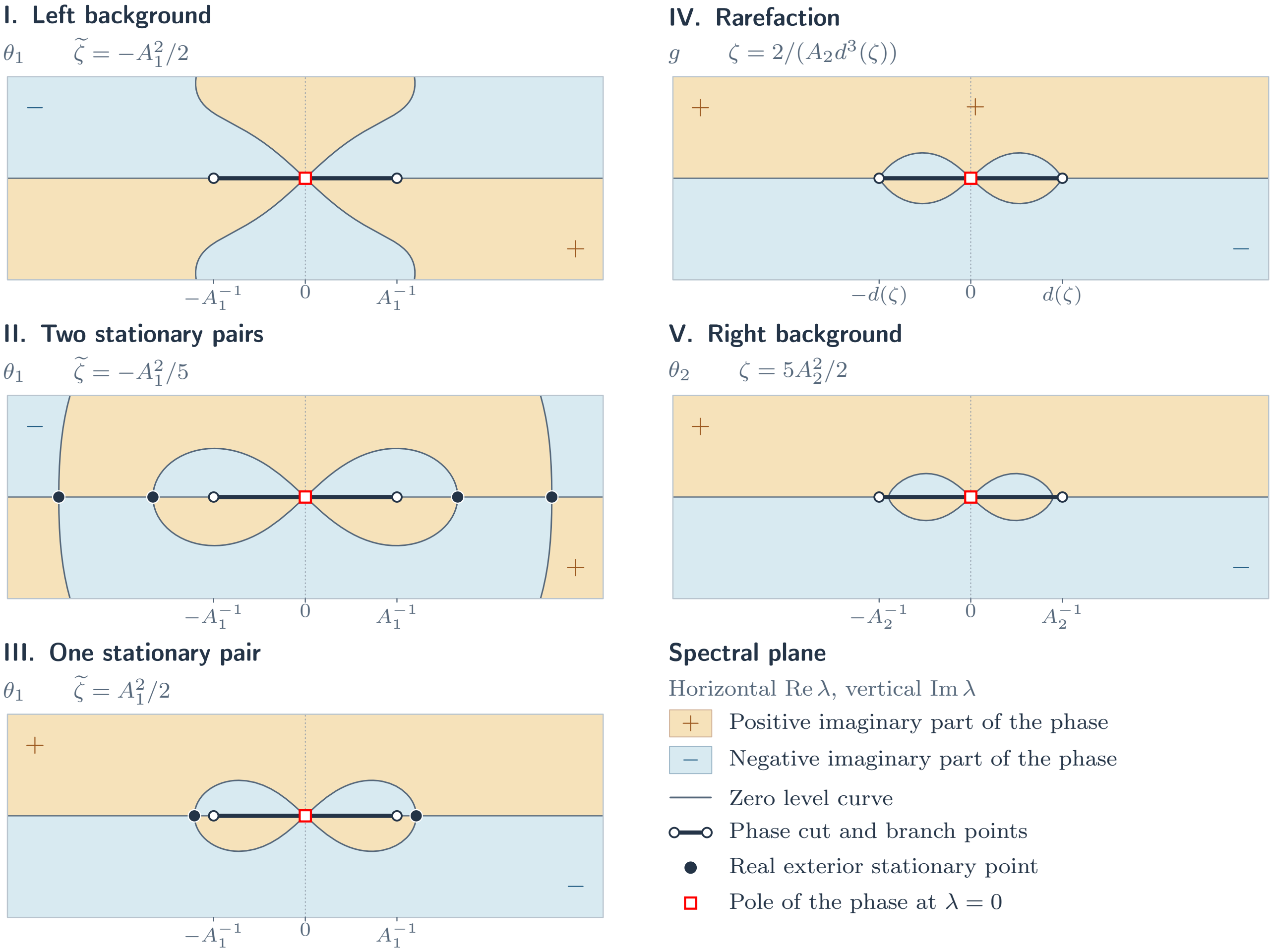
\begin{figure}[ht]
\centering
\resizebox{.965\linewidth}{!}{%
\begin{tikzpicture}[x=1cm,y=1cm,line cap=round,line join=round,
  every node/.style={font=\footnotesize,text=rhInk,inner sep=0pt},
  phase pole/.style={rectangle,draw=red,fill=white,line width=.75pt,
    minimum size=4pt,inner sep=0pt,outer sep=0pt,line join=miter}]
\begin{scope}[shift={(0.0cm,8.0cm)}]
\node[anchor=west,font=\sffamily\small\bfseries] at (0,3.46) {I.\enspace Left background};
\node[anchor=west,text=rhMuted] at (0,3.01) {$\theta_1\qquad \widetilde\zeta=-A_1^2/2$};
\begin{scope}[shift={(3.80cm,1.43cm)},x=1.15cm,y=1.08cm]
\clip (-3.25,-1.18) rectangle (3.25,1.18);
\fill[rhNeg] (-3.25,0) rectangle (3.25,1.18);
\fill[rhPos] (-3.25,-1.18) rectangle (3.25,0);
\def\rhDomainPicture{(-0.0025,0.0037)--(0,0)--(0.1606,0.1586)--(0.2754,0.2655)--(0.365,0.3429)--(0.4579,0.4167)--
(0.5447,0.4794)--(0.6403,0.5421)--(0.9661,0.7338)--(1.0292,0.7786)--(1.0791,0.8223)--(1.1126,0.8592)--
(1.1391,0.8961)--(1.1614,0.9366)--(1.1786,0.9809)--(1.1904,1.0288)--(1.196,1.0767)--(1.1961,1.1284)--
(1.1907,1.18)--(-1.1907,1.18)--(-1.1961,1.1284)--(-1.196,1.0767)--(-1.1904,1.0288)--(-1.1786,0.9809)--
(-1.1614,0.9366)--(-1.1391,0.8961)--(-1.1126,0.8592)--(-1.0791,0.8223)--(-1.0292,0.7786)--(-0.9661,0.7338)--
(-0.6403,0.5421)--(-0.5447,0.4794)--(-0.453,0.413)--(-0.3561,0.3356)--(-0.259,0.2507)--(-0.1606,0.1586)--cycle}
\def\rhLevelPicture{(-1.1907,1.18)--(-1.1961,1.1284)--(-1.196,1.0767)--(-1.1904,1.0288)--(-1.1786,0.9809)--(-1.1614,0.9366)--
(-1.1391,0.8961)--(-1.1126,0.8592)--(-1.0791,0.8223)--(-1.0292,0.7786)--(-0.9661,0.7338)--(-0.6403,0.5421)--
(-0.5447,0.4794)--(-0.453,0.413)--(-0.3561,0.3356)--(-0.2509,0.2434)--(-0.1377,0.1364)--(0,0)--
(0.1377,0.1364)--(0.2509,0.2434)--(0.3561,0.3356)--(0.453,0.413)--(0.5447,0.4794)--(0.6403,0.5421)--
(0.9661,0.7338)--(1.0292,0.7786)--(1.0791,0.8223)--(1.1126,0.8592)--(1.1391,0.8961)--(1.1614,0.9366)--
(1.1786,0.9809)--(1.1904,1.0288)--(1.196,1.0767)--(1.1961,1.1284)--(1.1907,1.18)}
\path[fill=rhPos,even odd rule] \rhDomainPicture;
\draw[rhMuted,line width=.52pt] \rhLevelPicture;
\begin{scope}[yscale=-1]
\path[fill=rhNeg,even odd rule] \rhDomainPicture;
\draw[rhMuted,line width=.52pt] \rhLevelPicture;
\end{scope}
\draw[rhMuted!65,line width=.33pt,densely dotted] (0,-1.18)--(0,1.18);
\draw[rhMuted,line width=.42pt] (-3.25,0)--(3.25,0);
\draw[rhInk,line width=1.5pt] (-1,0)--(1,0);
\draw[fill=white,draw=rhInk,line width=.65pt] (-1,0) circle[radius=1.7pt];
\draw[fill=white,draw=rhInk,line width=.65pt] (1,0) circle[radius=1.7pt];
\node[phase pole] at (0,0) {};
\node[text=rhBlue,font=\small\bfseries] at (-2.95,0.82) {$-$};
\node[text=rhAmber,font=\small\bfseries] at (2.95,-0.82) {$+$};
\end{scope}
\begin{scope}[shift={(3.80cm,1.43cm)},x=1.15cm,y=1.08cm]
\draw[rhRule,line width=.43pt] (-3.25,-1.18) rectangle (3.25,1.18);
\foreach \rx/\ticklabel in {-1/{-A_1^{-1}},0/0,1/{A_1^{-1}}}{
  \draw[rhMuted,line width=.4pt] (\rx,-1.18)--++(0,-.042);
  \node[anchor=north,font=\scriptsize,text=rhMuted] at (\rx,-1.24) {$\ticklabel$};}
\end{scope}
\end{scope}
\begin{scope}[shift={(0.0cm,4.0cm)}]
\node[anchor=west,font=\sffamily\small\bfseries] at (0,3.46) {II.\enspace Two stationary pairs};
\node[anchor=west,text=rhMuted] at (0,3.01) {$\theta_1\qquad \widetilde\zeta=-A_1^2/5$};
\begin{scope}[shift={(3.80cm,1.43cm)},x=1.15cm,y=1.08cm]
\clip (-3.25,-1.18) rectangle (3.25,1.18);
\fill[rhNeg] (-3.25,0) rectangle (3.25,1.18);
\fill[rhPos] (-3.25,-1.18) rectangle (3.25,0);
\def\rhDomainPicture{(-2.69,0)--(-1.6625,0)--(-1.6593,0.0553)--(-1.6494,0.1106)--(-1.6326,0.1659)--(-1.6103,0.2176)--
(-1.5809,0.2692)--(-1.5463,0.3171)--(-1.5068,0.3614)--(-1.4628,0.4019)--(-1.4138,0.4392)--(-1.3609,0.472)--
(-1.3054,0.4998)--(-1.2458,0.5234)--(-1.1863,0.5412)--(-1.1213,0.5547)--(-1.0562,0.5625)--(-0.9912,0.5649)--
(-0.9317,0.5626)--(-0.8721,0.5561)--(-0.8125,0.5454)--(-0.7529,0.5306)--(-0.6933,0.5116)--(-0.6299,0.4867)--
(-0.5687,0.4583)--(-0.5118,0.4277)--(-0.4568,0.3946)--(-0.3965,0.354)--(-0.2775,0.2618)--(-0.154,0.1512)--
(0,0)--(0.154,0.1512)--(0.2775,0.2618)--(0.3965,0.354)--(0.4568,0.3946)--(0.5118,0.4277)--
(0.5687,0.4583)--(0.6299,0.4867)--(0.6933,0.5116)--(0.7529,0.5306)--(0.8125,0.5454)--(0.8721,0.5561)--
(0.9317,0.5626)--(0.9912,0.5649)--(1.0562,0.5625)--(1.1213,0.5547)--(1.1863,0.5412)--(1.2458,0.5234)--
(1.3054,0.4998)--(1.3609,0.472)--(1.4138,0.4392)--(1.4628,0.4019)--(1.5068,0.3614)--(1.5463,0.3171)--
(1.5809,0.2692)--(1.6103,0.2176)--(1.6326,0.1659)--(1.6494,0.1106)--(1.6593,0.0553)--(1.6625,0)--
(2.69,0)--(2.6864,0.2544)--(2.6758,0.4815)--(2.6583,0.6822)--(2.6325,0.8714)--(2.6029,1.0288)--
(2.5667,1.18)--(-2.5667,1.18)--(-2.5965,1.0583)--(-2.6226,0.9292)--(-2.6434,0.8002)--(-2.661,0.6564)--
(-2.6737,0.5126)--(-2.6826,0.3577)--(-2.6882,0.1844)--cycle}
\def\rhLevelPicture{(-1.6625,0)--(-1.6593,0.0553)--(-1.6494,0.1106)--(-1.6326,0.1659)--(-1.6103,0.2176)--(-1.5809,0.2692)--
(-1.5463,0.3171)--(-1.5068,0.3614)--(-1.4628,0.4019)--(-1.4138,0.4392)--(-1.3609,0.472)--(-1.3054,0.4998)--
(-1.2458,0.5234)--(-1.1863,0.5412)--(-1.1213,0.5547)--(-1.0562,0.5625)--(-0.9912,0.5649)--(-0.9317,0.5626)--
(-0.8721,0.5561)--(-0.8125,0.5454)--(-0.7529,0.5306)--(-0.6933,0.5116)--(-0.6299,0.4867)--(-0.5687,0.4583)--
(-0.5118,0.4277)--(-0.4568,0.3946)--(-0.3965,0.354)--(-0.2775,0.2618)--(-0.154,0.1512)--(0,0)--
(0.1816,0.177)--(0.2515,0.2397)--(0.3227,0.2987)--(0.3913,0.3503)--(0.4627,0.3982)--(0.5316,0.4388)--
(0.5958,0.4715)--(0.666,0.5015)--(0.7367,0.5258)--(0.8071,0.5443)--(0.8775,0.5569)--(0.9479,0.5637)--
(1.0183,0.5645)--(1.0888,0.5593)--(1.1592,0.5475)--(1.2133,0.5338)--(1.2621,0.5176)--(1.3108,0.4974)--
(1.3596,0.4727)--(1.4033,0.4462)--(1.4463,0.4153)--(1.4842,0.3832)--(1.5209,0.3466)--(1.5521,0.3097)--
(1.5817,0.268)--(1.6066,0.2249)--(1.6269,0.1807)--(1.6424,0.1364)--(1.6534,0.0922)--(1.6601,0.0479)--
(1.6625,0)
(2.69,0)--(2.6882,0.1844)--(2.6826,0.3577)--(2.6737,0.5126)--(2.661,0.6564)--(2.6434,0.8002)--
(2.6226,0.9292)--(2.5965,1.0583)--(2.5667,1.18)
(-2.5667,1.18)--(-2.5965,1.0583)--(-2.6226,0.9292)--(-2.6434,0.8002)--(-2.661,0.6564)--(-2.6737,0.5126)--
(-2.6826,0.3577)--(-2.6882,0.1844)--(-2.69,0)}
\path[fill=rhPos,even odd rule] \rhDomainPicture;
\draw[rhMuted,line width=.52pt] \rhLevelPicture;
\begin{scope}[yscale=-1]
\path[fill=rhNeg,even odd rule] \rhDomainPicture;
\draw[rhMuted,line width=.52pt] \rhLevelPicture;
\end{scope}
\draw[rhMuted!65,line width=.33pt,densely dotted] (0,-1.18)--(0,1.18);
\draw[rhMuted,line width=.42pt] (-3.25,0)--(3.25,0);
\draw[rhInk,line width=1.5pt] (-1,0)--(1,0);
\draw[fill=white,draw=rhInk,line width=.65pt] (-1,0) circle[radius=1.7pt];
\draw[fill=white,draw=rhInk,line width=.65pt] (1,0) circle[radius=1.7pt];
\filldraw[fill=rhInk,draw=white,line width=.4pt] (-2.69,0) circle[radius=2.2pt];
\filldraw[fill=rhInk,draw=white,line width=.4pt] (-1.6625,0) circle[radius=2.2pt];
\filldraw[fill=rhInk,draw=white,line width=.4pt] (1.6625,0) circle[radius=2.2pt];
\filldraw[fill=rhInk,draw=white,line width=.4pt] (2.69,0) circle[radius=2.2pt];
\node[phase pole] at (0,0) {};
\node[text=rhBlue,font=\small\bfseries] at (-2.95,0.82) {$-$};
\node[text=rhAmber,font=\small\bfseries] at (2.95,-0.82) {$+$};
\end{scope}
\begin{scope}[shift={(3.80cm,1.43cm)},x=1.15cm,y=1.08cm]
\draw[rhRule,line width=.43pt] (-3.25,-1.18) rectangle (3.25,1.18);
\foreach \rx/\ticklabel in {-1/{-A_1^{-1}},0/0,1/{A_1^{-1}}}{
  \draw[rhMuted,line width=.4pt] (\rx,-1.18)--++(0,-.042);
  \node[anchor=north,font=\scriptsize,text=rhMuted] at (\rx,-1.24) {$\ticklabel$};}
\end{scope}
\end{scope}
\begin{scope}[shift={(0.0cm,0.0cm)}]
\node[anchor=west,font=\sffamily\small\bfseries] at (0,3.46) {III.\enspace One stationary pair};
\node[anchor=west,text=rhMuted] at (0,3.01) {$\theta_1\qquad \widetilde\zeta=A_1^2/2$};
\begin{scope}[shift={(3.80cm,1.43cm)},x=1.15cm,y=1.08cm]
\clip (-3.25,-1.18) rectangle (3.25,1.18);
\fill[rhNeg] (-3.25,0) rectangle (3.25,1.18);
\fill[rhPos] (-3.25,-1.18) rectangle (3.25,0);
\def\rhDomainPicture{(-3.25,0)--(-1.21,0)--(-1.2076,0.0406)--(-1.2004,0.0811)--(-1.1882,0.1217)--(-1.1724,0.1586)--
(-1.1517,0.1954)--(-1.1267,0.2306)--(-1.0996,0.2615)--(-1.0671,0.292)--(-1.0292,0.3211)--(-0.9912,0.3447)--
(-0.9533,0.3639)--(-0.91,0.3813)--(-0.8667,0.3945)--(-0.8179,0.4048)--(-0.7746,0.4102)--(-0.7258,0.4123)--
(-0.6392,0.4063)--(-0.549,0.3872)--(-0.4604,0.3556)--(-0.3756,0.3134)--(-0.2942,0.2618)--(-0.2077,0.1954)--
(-0.1166,0.1143)--(0,0)--(0.1166,0.1143)--(0.2077,0.1954)--(0.2942,0.2618)--(0.3756,0.3134)--
(0.4604,0.3556)--(0.549,0.3872)--(0.6392,0.4063)--(0.7258,0.4123)--(0.7746,0.4102)--(0.8179,0.4048)--
(0.8667,0.3945)--(0.91,0.3813)--(0.9533,0.3639)--(0.9912,0.3447)--(1.0292,0.3211)--(1.0671,0.292)--
(1.0996,0.2615)--(1.1267,0.2306)--(1.1517,0.1954)--(1.1724,0.1586)--(1.1882,0.1217)--(1.2004,0.0811)--
(1.2076,0.0406)--(1.21,0)--(3.25,0)--(3.25,1.18)--(-3.25,1.18)--cycle}
\def\rhLevelPicture{(-1.21,0)--(-1.2076,0.0406)--(-1.2004,0.0811)--(-1.1882,0.1217)--(-1.1724,0.1586)--(-1.1517,0.1954)--
(-1.1267,0.2306)--(-1.0996,0.2615)--(-1.0671,0.292)--(-1.0292,0.3211)--(-0.9912,0.3447)--(-0.9533,0.3639)--
(-0.91,0.3813)--(-0.8667,0.3945)--(-0.8179,0.4048)--(-0.7746,0.4102)--(-0.7258,0.4123)--(-0.6392,0.4063)--
(-0.549,0.3872)--(-0.4604,0.3556)--(-0.3756,0.3134)--(-0.2942,0.2618)--(-0.2077,0.1954)--(-0.1166,0.1143)--
(0,0)--(0.1324,0.1291)--(0.235,0.2176)--(0.3328,0.2876)--(0.3822,0.3171)--(0.4323,0.3429)--
(0.4834,0.3651)--(0.5363,0.3834)--(0.5904,0.3976)--(0.6392,0.4063)--(0.6933,0.4115)--(0.7421,0.4121)--
(0.7963,0.4079)--(0.845,0.3996)--(0.9208,0.3774)--(0.9912,0.3447)--(1.0508,0.3052)--(1.1062,0.2544)--
(1.131,0.2249)--(1.1517,0.1954)--(1.17,0.1634)--(1.1839,0.1327)--(1.1955,0.0996)--(1.2036,0.0664)--
(1.21,0)}
\path[fill=rhPos,even odd rule] \rhDomainPicture;
\draw[rhMuted,line width=.52pt] \rhLevelPicture;
\begin{scope}[yscale=-1]
\path[fill=rhNeg,even odd rule] \rhDomainPicture;
\draw[rhMuted,line width=.52pt] \rhLevelPicture;
\end{scope}
\draw[rhMuted!65,line width=.33pt,densely dotted] (0,-1.18)--(0,1.18);
\draw[rhMuted,line width=.42pt] (-3.25,0)--(3.25,0);
\draw[rhInk,line width=1.5pt] (-1,0)--(1,0);
\draw[fill=white,draw=rhInk,line width=.65pt] (-1,0) circle[radius=1.7pt];
\draw[fill=white,draw=rhInk,line width=.65pt] (1,0) circle[radius=1.7pt];
\filldraw[fill=rhInk,draw=white,line width=.4pt] (-1.21,0) circle[radius=2.2pt];
\filldraw[fill=rhInk,draw=white,line width=.4pt] (1.21,0) circle[radius=2.2pt];
\node[phase pole] at (0,0) {};
\node[text=rhAmber,font=\small\bfseries] at (-2.95,0.82) {$+$};
\node[text=rhBlue,font=\small\bfseries] at (2.95,-0.82) {$-$};
\end{scope}
\begin{scope}[shift={(3.80cm,1.43cm)},x=1.15cm,y=1.08cm]
\draw[rhRule,line width=.43pt] (-3.25,-1.18) rectangle (3.25,1.18);
\foreach \rx/\ticklabel in {-1/{-A_1^{-1}},0/0,1/{A_1^{-1}}}{
  \draw[rhMuted,line width=.4pt] (\rx,-1.18)--++(0,-.042);
  \node[anchor=north,font=\scriptsize,text=rhMuted] at (\rx,-1.24) {$\ticklabel$};}
\end{scope}
\end{scope}
\begin{scope}[shift={(8.35cm,8.0cm)}]
\node[anchor=west,font=\sffamily\small\bfseries] at (0,3.46) {IV.\enspace Rarefaction};
\node[anchor=west,text=rhMuted] at (0,3.01) {$g\qquad \zeta=2/(A_2 d^3(\zeta))$};
\begin{scope}[shift={(3.80cm,1.43cm)},x=1.15cm,y=1.08cm]
\clip (-3.25,-1.18) rectangle (3.25,1.18);
\fill[rhNeg] (-3.25,0) rectangle (3.25,1.18);
\fill[rhPos] (-3.25,-1.18) rectangle (3.25,0);
\def\rhDomainPicture{(-3.25,0)--(-1,0)--(-0.9588,0.0631)--(-0.91,0.1216)--(-0.8558,0.1725)--(-0.7963,0.2157)--
(-0.7312,0.2507)--(-0.6663,0.2749)--(-0.6012,0.2894)--(-0.5308,0.295)--(-0.4658,0.2909)--(-0.4008,0.2781)--
(-0.3358,0.2561)--(-0.2713,0.2249)--(-0.2122,0.1881)--(-0.1492,0.1401)--(-0.0827,0.0811)--(0,0)--
(0.0827,0.0811)--(0.1492,0.1401)--(0.2122,0.1881)--(0.2713,0.2249)--(0.3358,0.2561)--(0.4008,0.2781)--
(0.4658,0.2909)--(0.5308,0.295)--(0.6012,0.2894)--(0.6663,0.2749)--(0.7312,0.2507)--(0.7963,0.2157)--
(0.8558,0.1725)--(0.91,0.1216)--(0.9588,0.0631)--(1,0)--(3.25,0)--(3.25,1.18)--
(-3.25,1.18)--cycle}
\def\rhLevelPicture{(-1,0)--(-0.9588,0.0631)--(-0.91,0.1216)--(-0.8558,0.1725)--(-0.7963,0.2157)--(-0.7312,0.2507)--
(-0.6663,0.2749)--(-0.6012,0.2894)--(-0.5308,0.295)--(-0.4658,0.2909)--(-0.4008,0.2781)--(-0.3358,0.2561)--
(-0.2713,0.2249)--(-0.2122,0.1881)--(-0.1492,0.1401)--(-0.0827,0.0811)--(0,0)--(0.0946,0.0922)--
(0.1721,0.1586)--(0.2461,0.2102)--(0.3142,0.2467)--(0.39,0.275)--(0.4658,0.2909)--(0.5417,0.2948)--
(0.6175,0.2866)--(0.6771,0.2715)--(0.7312,0.2507)--(0.7854,0.2224)--(0.8342,0.1896)--(0.8829,0.1486)--
(0.9263,0.1036)--(0.9642,0.0556)--(1,0)}
\path[fill=rhPos,even odd rule] \rhDomainPicture;
\draw[rhMuted,line width=.52pt] \rhLevelPicture;
\begin{scope}[yscale=-1]
\path[fill=rhNeg,even odd rule] \rhDomainPicture;
\draw[rhMuted,line width=.52pt] \rhLevelPicture;
\end{scope}
\draw[rhMuted!65,line width=.33pt,densely dotted] (0,-1.18)--(0,1.18);
\draw[rhMuted,line width=.42pt] (-3.25,0)--(3.25,0);
\draw[rhInk,line width=1.5pt] (-1,0)--(1,0);
\draw[fill=white,draw=rhInk,line width=.65pt] (-1,0) circle[radius=1.7pt];
\draw[fill=white,draw=rhInk,line width=.65pt] (1,0) circle[radius=1.7pt];
\node[phase pole] at (0,0) {};
\node[text=rhAmber,font=\small\bfseries] at (-2.95,0.82) {$+$};
\node[text=rhAmber,font=\small\bfseries] at (0.05,0.83) {$+$};
\node[text=rhBlue,font=\small\bfseries] at (2.95,-0.82) {$-$};
\end{scope}
\begin{scope}[shift={(3.80cm,1.43cm)},x=1.15cm,y=1.08cm]
\draw[rhRule,line width=.43pt] (-3.25,-1.18) rectangle (3.25,1.18);
\foreach \rx/\ticklabel in {-1/{-d(\zeta)},0/0,1/{d(\zeta)}}{
  \draw[rhMuted,line width=.4pt] (\rx,-1.18)--++(0,-.042);
  \node[anchor=north,font=\scriptsize,text=rhMuted] at (\rx,-1.24) {$\ticklabel$};}
\end{scope}
\end{scope}
\begin{scope}[shift={(8.35cm,4.0cm)}]
\node[anchor=west,font=\sffamily\small\bfseries] at (0,3.46) {V.\enspace Right background};
\node[anchor=west,text=rhMuted] at (0,3.01) {$\theta_2\qquad \zeta=5A_2^2/2$};
\begin{scope}[shift={(3.80cm,1.43cm)},x=1.15cm,y=1.08cm]
\clip (-3.25,-1.18) rectangle (3.25,1.18);
\fill[rhNeg] (-3.25,0) rectangle (3.25,1.18);
\fill[rhPos] (-3.25,-1.18) rectangle (3.25,0);
\def\rhDomainPicture{(-3.25,0)--(-0.8944,0)--(-0.8915,0.0221)--(-0.8834,0.0442)--(-0.869,0.0701)--(-0.8506,0.0959)--
(-0.8017,0.1484)--(-0.7421,0.195)--(-0.6825,0.2287)--(-0.6175,0.2538)--(-0.5525,0.2683)--(-0.4875,0.273)--
(-0.4279,0.2689)--(-0.3683,0.2567)--(-0.3083,0.236)--(-0.2481,0.2065)--(-0.1953,0.1733)--(-0.1373,0.1291)--
(-0.0791,0.0774)--(0,0)--(0.0791,0.0774)--(0.1373,0.1291)--(0.1953,0.1733)--(0.2481,0.2065)--
(0.3083,0.236)--(0.3683,0.2567)--(0.4279,0.2689)--(0.4875,0.273)--(0.5525,0.2683)--(0.6175,0.2538)--
(0.6825,0.2287)--(0.7421,0.195)--(0.8017,0.1484)--(0.8506,0.0959)--(0.869,0.0701)--(0.8834,0.0442)--
(0.8915,0.0221)--(0.8944,0)--(3.25,0)--(3.25,1.18)--(-3.25,1.18)--cycle}
\def\rhLevelPicture{(-0.8944,0)--(-0.8915,0.0221)--(-0.8834,0.0442)--(-0.869,0.0701)--(-0.8506,0.0959)--(-0.8017,0.1484)--
(-0.7421,0.195)--(-0.6825,0.2287)--(-0.6175,0.2538)--(-0.5525,0.2683)--(-0.4875,0.273)--(-0.4279,0.2689)--
(-0.3683,0.2567)--(-0.3083,0.236)--(-0.2481,0.2065)--(-0.1953,0.1733)--(-0.1373,0.1291)--(-0.0791,0.0774)--
(0,0)--(0.083,0.0811)--(0.1556,0.1438)--(0.2233,0.1917)--(0.2914,0.2286)--(0.3605,0.2544)--
(0.4333,0.2696)--(0.5038,0.2727)--(0.5742,0.2646)--(0.6283,0.2504)--(0.6825,0.2287)--(0.7367,0.1985)--
(0.7854,0.1626)--(0.8287,0.1214)--(0.8666,0.0737)--(0.888,0.0332)--(0.8944,0)}
\path[fill=rhPos,even odd rule] \rhDomainPicture;
\draw[rhMuted,line width=.52pt] \rhLevelPicture;
\begin{scope}[yscale=-1]
\path[fill=rhNeg,even odd rule] \rhDomainPicture;
\draw[rhMuted,line width=.52pt] \rhLevelPicture;
\end{scope}
\draw[rhMuted!65,line width=.33pt,densely dotted] (0,-1.18)--(0,1.18);
\draw[rhMuted,line width=.42pt] (-3.25,0)--(3.25,0);
\draw[rhInk,line width=1.5pt] (-1,0)--(1,0);
\draw[fill=white,draw=rhInk,line width=.65pt] (-1,0) circle[radius=1.7pt];
\draw[fill=white,draw=rhInk,line width=.65pt] (1,0) circle[radius=1.7pt];
\node[phase pole] at (0,0) {};
\node[text=rhAmber,font=\small\bfseries] at (-2.95,0.82) {$+$};
\node[text=rhBlue,font=\small\bfseries] at (2.95,-0.82) {$-$};
\end{scope}
\begin{scope}[shift={(3.80cm,1.43cm)},x=1.15cm,y=1.08cm]
\draw[rhRule,line width=.43pt] (-3.25,-1.18) rectangle (3.25,1.18);
\foreach \rx/\ticklabel in {-1/{-A_2^{-1}},0/0,1/{A_2^{-1}}}{
  \draw[rhMuted,line width=.4pt] (\rx,-1.18)--++(0,-.042);
  \node[anchor=north,font=\scriptsize,text=rhMuted] at (\rx,-1.24) {$\ticklabel$};}
\end{scope}
\end{scope}
\begin{scope}[shift={(8.35cm,0cm)}]
\node[anchor=west,font=\sffamily\small\bfseries] at (0,3.46) {Spectral plane};
\node[anchor=west,text=rhMuted] at (0,3.01) {Horizontal $\Re\lambda$, vertical $\Im\lambda$};
\filldraw[fill=rhPos,draw=rhAmber!45,line width=.35pt] (.02,2.42) rectangle (.55,2.76);
\node[text=rhAmber] at (.285,2.59) {$+$};
\node[anchor=west] at (.76,2.59) {Positive imaginary part of the phase};
\filldraw[fill=rhNeg,draw=rhBlue!45,line width=.35pt] (.02,1.96) rectangle (.55,2.30);
\node[text=rhBlue] at (.285,2.13) {$-$};
\node[anchor=west] at (.76,2.13) {Negative imaginary part of the phase};
\draw[rhMuted,line width=.64pt] (.03,1.66)--(.54,1.66);
\node[anchor=west] at (.76,1.66) {Zero level curve};
\draw[rhInk,line width=1.5pt] (.08,1.22)--(.49,1.22);
\foreach \rx in {.08,.49}{\draw[fill=white,draw=rhInk,line width=.65pt] (\rx,1.22) circle[radius=1.7pt];}
\node[anchor=west] at (.76,1.22) {Phase cut and branch points};
\fill[rhInk] (.285,.78) circle[radius=2.2pt];
\node[anchor=west] at (.76,.78) {Real exterior stationary point};
\node[phase pole] at (.285,.335) {};
\node[anchor=west] at (.76,.335) {Pole of the phase at $\lambda=0$};
\end{scope}
\end{tikzpicture}%
}
\caption{Phase signatures for $0<A_1<A_2$.
Panels~I--III show $\Im\theta_1$ for  the representative values of $\tilde \zeta$ in the sectors
$\widetilde\zeta<-A_1^2/4$ (sector~I),
$-A_1^2/4<\widetilde\zeta<0$ (sector~II), and
$0<\widetilde\zeta<2A_1^2$ (sector~III).
Panel~IV shows $\Im g_{\rm IV}$ for  $\zeta$ in the 
rarefaction interval $2A_1^3/A_2<\zeta<2A_2^2$.
Its cut has endpoints $\pm d(\zeta)$ given by~\eqref{eq:sector-iv-g}.
Panel~V shows $\Im\theta_2$ for a representative value of $\zeta$ with
$\zeta>2A_2^2$. }
\label{fig:pole-free-phase-signs}
\end{figure}

Figure~\ref{fig:pole-free-phase-signs} shows where the exponential
factors decay as $t\to\infty$. The factor $\e^{\ii t g}$ decays
in the regions marked $+$, and $\e^{-\ii t g}$ decays in the
regions marked $-$. The cross marks $\lambda=0$, where the phase
has a double pole and the RH matrix has bounded one-sided limits.

\subsection{Physical rays and sector boundaries}
\label{subsec:pole-free-physical-rays}

We now derive the relation between the five reciprocal sectors and
the physical ray variable $\xi=x/t$. At the point
$x=x(y,t)=\widetilde x(\widetilde y,t)$, the right and left
reconstruction formulas~\eqref{eq:rh-x-right} and~\eqref{eq:rh-x-left}
give the exact identities
\[
 \begin{aligned}
 \xi
 &=\zeta+A_2^2
   -\frac{2}{t}\bigl(\log\widehat a_1(y,t)+r^\sharp(y)\bigr),\\
 \xi
 &=\widetilde\zeta+A_1^2
   -\frac{2}{t}\bigl(\log\widehat b_1(\widetilde y,t)
                       +\widetilde r^\sharp(\widetilde y)\bigr).
 \end{aligned}
\]
The transported profiles $r^\sharp$ and $\widetilde r^\sharp$ are
bounded, so their contributions to $\xi$ are $\ord(t^{-1})$.
In sectors~I--III, the estimate
$\log\widehat b_1(\widetilde y,t)=o(t)$ therefore gives
\[
 \xi=A_1^2+\widetilde\zeta+o(1)
    =A_1^2+\frac{A_2}{A_1}\zeta+o(1),
\]
where the second equality follows
from~\eqref{eq:signature-rays}. In sector~V, the corresponding
estimate $\log\widehat a_1(y,t)=o(t)$ gives
\[
 \xi=A_2^2+\zeta+o(1).
\]

In sector~IV, the change from $\theta_2$ to $g_{\rm IV}$ gives an
explicit term of order $t$ in $\log\widehat a_1$. To compute it,
recall from~\eqref{eq:sector-iv-g} that
$A_2\zeta d^3=2$, where $d=d(\zeta)$. Expanding both phases at
$0_+$ gives
\[
 \begin{aligned}
 \theta_2(\lambda;\zeta)
 &=-\frac{2\ii}{\lambda^2}
   +\ii\bigl(\zeta+A_2^2\bigr)+\ord(\lambda^2),\\
 g_{\rm IV}(\lambda;\zeta)
 &=-\frac{2\ii}{\lambda^2}
   +\frac{3\ii}{d^2}+\ord(\lambda^2).
 \end{aligned}
\]
Thus the pole terms cancel, and
\[
 \theta_2(\lambda;\zeta)-g_{\rm IV}(\lambda;\zeta)
 =\ii\left(\zeta+A_2^2-\frac{3}{d^2}\right)
   +\ord(\lambda^2),
 \qquad \lambda\to0_+.
\]

To recover $\widehat N$ from the matrix $M$ obtained after the
change of phase, we write
\[
 \widehat N
 =M\exp\!\left\{\frac{\ii t}{2}
        (\theta_2-g_{\rm IV})\sigma_3\right\}.
\]
Since $\sigma_3=\operatorname{diag}(1,-1)$, the multiplier of the
second column at $0_+$ is
\[
 \exp\!\left\{\frac{t}{2}
       \left(\zeta+A_2^2-\frac{3}{d^2}\right)\right\}.
\]
By~\eqref{eq:rh-zero-right}, $\widehat a_1$ is the $(1,2)$ entry
of $-\ii\mathcal E^{-1}\widehat N$ at $0_+$. Denoting the
corresponding entry of $-\ii\mathcal E^{-1}M$ by $a_{1,M}(y,t)$,
we obtain
\[
 \widehat a_1(y,t)
 =a_{1,M}(y,t)
  \exp\!\left\{\frac{t}{2}
       \left(\zeta+A_2^2-\frac{3}{d^2}\right)\right\}.
\]
Substitution into~\eqref{eq:rh-x-right} gives
\[
 \frac{x(y,t)}{t}
 =\frac{3}{d(\zeta)^2}
  -\frac{2}{t}\bigl(\log a_{1,M}(y,t)+r^\sharp(y)\bigr).
\]
Hence the estimate $\log a_{1,M}(y,t)=o(t)$ gives the limiting
physical ray
\[
 \xi=\frac{3}{d(\zeta)^2}+o(1)
    =3\left(\frac{A_2\zeta}{2}\right)^{2/3}+o(1).
\]
This agrees with the formal rarefaction profile, for which
$U=1/d(\zeta)$ and $\xi=3U^2$. At the two edges of sector~IV,
$d=A_1^{-1}$ and $d=A_2^{-1}$, giving the limiting physical
speeds $3A_1^2$ and $3A_2^2$, respectively.

If the logarithmic estimates above hold uniformly on compact
subintervals of the respective open sectors, then
\begin{equation}\label{eq:signature-physical-map}
 \frac{x(t\zeta,t)}{t}=F(\zeta)+o(1),
 \qquad
 F(\zeta)=
 \begin{cases}
  A_1^2+\dfrac{A_2}{A_1}\zeta,
     & \text{in sectors I--III},\\[2mm]
  3\left(\dfrac{A_2\zeta}{2}\right)^{2/3},
     & \text{in sector IV},\\[2mm]
  A_2^2+\zeta,
     & \text{in sector V},
 \end{cases}
\end{equation}
with the same uniformity. On the rarefaction interval,
\[
 F'(\zeta)
 =A_2\left(\frac{A_2\zeta}{2}\right)^{-1/3}
 =A_2d(\zeta).
\]
At the left edge this derivative equals $A_2/A_1$, and at the
right edge it equals $1$. Thus the rarefaction branch meets each
of the two affine branches with the same slope.

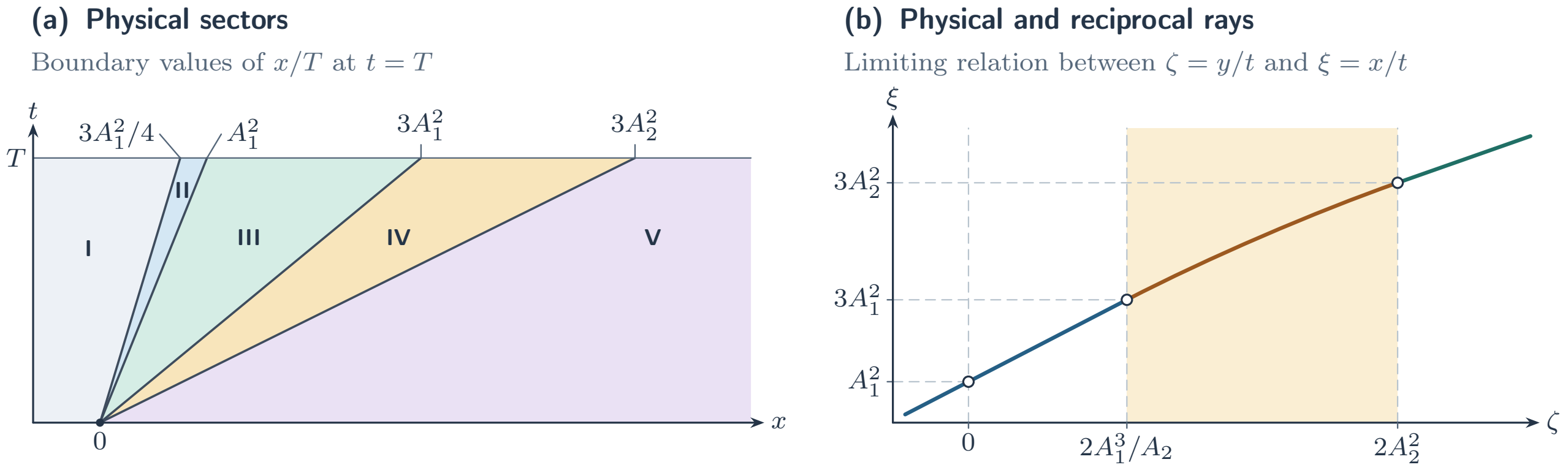
\begin{figure}[htbp]
\centering
\resizebox{.965\linewidth}{!}{%
\begin{tikzpicture}[x=1cm,y=1cm,line join=round,line cap=round,
  every node/.style={font=\footnotesize,text=rhInk,inner sep=0pt},
  ray/.style={draw=rhInk!88,line width=.68pt},
  guide/.style={draw=rhRule,line width=.42pt,densely dashed},
  axis/.style={draw=rhInk,line width=.60pt,-{Stealth[length=1.5mm]}}]
\node[anchor=west,font=\sffamily\small\bfseries] at (0,4.72)
  {(a)\enspace Physical sectors};
\node[anchor=west,text=rhMuted] at (0,4.26)
  {Boundary values of $x/T$ at $t=T$};
\begin{scope}[shift={(.75cm,.40cm)},x=.96cm,y=2.85cm]
  \fill[rhI]   (-.75,0)--(0,0)--(.90,1)--(-.75,1)--cycle;
  \fill[rhII]  (0,0)--(.90,1)--(1.20,1)--cycle;
  \fill[rhIII] (0,0)--(1.20,1)--(3.60,1)--cycle;
  \fill[rhIV]  (0,0)--(3.60,1)--(6.00,1)--cycle;
  \fill[rhV]   (0,0)--(7.30,0)--(7.30,1)--(6.00,1)--cycle;
  \foreach \boundary in {.90,1.20,3.60,6.00}
    \draw[ray] (0,0)--(\boundary,1);
  \draw[rhMuted,line width=.42pt] (-.75,1)--(7.30,1);
  \draw[axis] (-.75,0)--(7.45,0);
  \draw[axis] (-.75,0)--(-.75,1.13);
  \node[anchor=south] at (-.75,1.145) {$t$};
  \node[anchor=east] at (-.82,1) {$T$};
  \node[anchor=west] at (7.52,0) {$x$};
  \node[anchor=north] at (0,-.035) {$0$};
  \fill[rhInk] (0,0) circle[radius=1.25pt];
  \draw[rhMuted,line width=.44pt] (.90,1)--(.67,1.09);
  \node[anchor=east] at (.62,1.09) {$3A_1^2/4$};
  \draw[rhMuted,line width=.44pt] (1.20,1)--(1.36,1.09);
  \node[anchor=west] at (1.41,1.09) {$A_1^2$};
  \foreach \boundary/\speed in {3.60/{3A_1^2},6.00/{3A_2^2}}{
    \draw[rhMuted,line width=.44pt] (\boundary,1)--++(0,.05);
    \node[anchor=south] at (\boundary,1.065) {$\speed$};
  }
  \foreach \xx/\tt/\sector in
    {-.13/.66/I,.924/.88/II,1.67/.70/III,3.35/.70/IV,6.20/.70/V}
    \node[font=\sffamily\scriptsize\bfseries] at (\xx,\tt) {\sector};
\end{scope}
\begin{scope}[xshift=8.75cm]
  \node[anchor=west,font=\sffamily\small\bfseries] at (0,4.72)
    {(b)\enspace Physical and reciprocal rays};
  \node[anchor=west,text=rhMuted] at (0,4.26)
    {Limiting relation between $\zeta=y/t$ and $\xi=x/t$};
  \begin{scope}[shift={(1.35cm,.40cm)},x=1.10cm,y=.42cm]
    \fill[rhIV!65] (1.55,0) rectangle (4.20,7.55);
    \foreach \xx in {0,1.55,4.20}
      \draw[guide] (\xx,0)--(\xx,7.55);
    \foreach \yy/\xx/\speed in
      {1.05/0/{A_1^2},3.15/1.55/{3A_1^2},6.15/4.20/{3A_2^2}}{
      \draw[guide] (-.74,\yy)--(\xx,\yy);
      \draw[rhMuted,line width=.44pt] (-.74,\yy)--++(-.055,0);
      \node[anchor=east] at (-.84,\yy) {$\speed$};
    }
    \draw[axis] (-.74,0)--(5.59,0);
    \draw[axis] (-.74,0)--(-.74,7.90);
    \node[anchor=west] at (5.65,0) {$\zeta$};
    \node[anchor=south] at (-.74,8.00) {$\xi$};
    \foreach \xx/\speed in {0/0,1.55/{2A_1^3/A_2},4.20/{2A_2^2}}{
      \draw[rhMuted,line width=.44pt] (\xx,0)--++(0,-.14);
      \node[anchor=north] at (\xx,-.26) {$\speed$};
    }
    \draw[rhBlue,line width=1.18pt] (-.62,.21)--(1.55,3.15);
    \draw[rhAmber,line width=1.18pt] (1.55,3.15)
      .. controls (2.35,4.234) and (3.40,5.414) .. (4.20,6.15);
    \draw[rhTeal,line width=1.18pt] (4.20,6.15)--(5.50,7.346);
    \foreach \xx/\yy in {0/1.05,1.55/3.15,4.20/6.15}
      \draw[fill=white,draw=rhInk,line width=.60pt]
        (\xx,\yy) circle[radius=1.6pt];
  \end{scope}
\end{scope}
\end{tikzpicture}
}
\caption{Physical sectors and the limiting ray map for $0<A_1<A_2$.
Panel~(a) shows the four boundary speeds in the $(x,t)$-plane.
Panel~(b) shows $\xi=F(\zeta)$. The shaded rarefaction interval
$2A_1^3/A_2<\zeta<2A_2^2$ maps to $3A_1^2<\xi<3A_2^2$.
The two affine branches meet the rarefaction branch tangentially.
Both panels are schematic.}
\label{fig:pole-free-ray-map}
\end{figure}

Table~\ref{tab:pole-free-regions} lists the resulting sector
boundaries. Figure~\ref{fig:pole-free-ray-map} shows the sectors
in the $(x,t)$-plane and the limiting map $\xi=F(\zeta)$. For
example, the boundary $\widetilde\zeta=0$ between sectors~II
and~III has limiting right coordinate $\zeta=0$ and physical
speed $\xi=A_1^2$. It therefore corresponds to the point
$(0,A_1^2)$ in panel~(b). The representative rays in panels~I,
II, III, and~V of Figure~\ref{fig:pole-free-phase-signs} have
limiting physical speeds $A_1^2/2$, $4A_1^2/5$, $3A_1^2/2$,
and $7A_2^2/2$, respectively.

\begin{table}[htbp]
\centering
\caption{Limiting intervals of the physical ray $\xi=x/t$ and the
right reciprocal ray $\zeta=y/t$ in the five open sectors.}
\label{tab:pole-free-regions}
\begin{tabular}{@{}clll@{}}
\toprule
Sector & Physical ray $\xi$ & Right reciprocal ray $\zeta$ & RH deformation\\
\midrule
I
 & $\xi<3A_1^2/4$
 & $\zeta<-A_1^3/(4A_2)$
 & Left background\\
II
 & $3A_1^2/4<\xi<A_1^2$
 & $-A_1^3/(4A_2)<\zeta<0$
 & Left, two pairs of stationary points\\
III
 & $A_1^2<\xi<3A_1^2$
 & $0<\zeta<2A_1^3/A_2$
 & Left, one pair of stationary points\\
IV
 & $3A_1^2<\xi<3A_2^2$
 & $2A_1^3/A_2<\zeta<2A_2^2$
 & Right, moving cut $[-d,d]$\\
V
 & $\xi>3A_2^2$
 & $\zeta>2A_2^2$
 & Right background\\
\bottomrule
\end{tabular}
\end{table}

Near either edge of sector~IV, a reciprocal window of width
$\ord(t^{-2/3})$ corresponds to a window of width $\ord(t^{1/3})$
in the model coordinate $tF(\zeta)$, since $F'$ is positive and
finite at both edges. To locate the corresponding transition
windows about $x=3A_j^2t$, $j=1,2$, one therefore also needs
uniform control of the coordinate error
$x(t\zeta,t)-tF(\zeta)$ on the $t^{1/3}$ scale.
\FloatBarrier

\section{Sector~I asymptotics}
\label{sec:asymptotics-sector-i}

Fix a reciprocal ray $y=t\zeta$ with $\zeta<-A_1^3/(4A_2)$.
We consider the left RH problem~\eqref{eq:rh-jump-left} at the
corresponding value of $\widetilde y$. By~\eqref{eq:signature-rays},
\[
 \widetilde\zeta=\frac{\widetilde y}{t}
       =\frac{A_2}{A_1}\zeta+\frac{C}{t}.
\]
Thus $\widetilde\zeta<-A_1^2/4$ for all sufficiently large $t$.
We derive the estimates uniformly for $\widetilde\zeta$ in any
compact interval $K\subset(-\infty,-A_1^2/4)$. This also gives
uniformity on compact subintervals of $\zeta<-A_1^3/(4A_2)$.

\subsection{The left RH problem in reciprocal coordinates}
\label{subsubsec:si-reciprocal}

Consider the left RH problem for $\widehat{\widetilde N}$ with jump
matrix~\eqref{eq:rh-jump-left}, assuming that the discrete spectrum
is empty. In sector~I, we take the phase
in the jump matrix~\eqref{eq:rh-jump-left} as the $g$-function,
\[
 g(\lambda)=\theta_1(\lambda;\widetilde\zeta)
 =A_1l_1(\lambda)
  \left(\widetilde\zeta-\frac{2}{\lambda^2}\right).
\]
On $\dot\Sigma_1$, we have $\lambda/l_1(\lambda)\ge1$ and
$4/(A_1^2\lambda^4)-2/\lambda^2\ge-A_1^2/4$.
Hence~\eqref{eq:signature-derivative} gives
\[
 g'(\lambda)\le A_1\left(\max K+\frac{A_1^2}{4}\right)<0.
\]
Since $g$ is real on $\dot\Sigma_1$, for each $\lambda$ on these
intervals and all sufficiently small $\varepsilon>0$ we have
\[
 \Im g(\lambda+\ii\varepsilon)<0<\Im g(\lambda-\ii\varepsilon).
\]
In the factorization $\widehat G_{\mathrm L}=LU$
of~\eqref{eq:sector-i-factorization}, we therefore move $U$ above
the real axis, where $\e^{-\ii t g}$ decays, and $L$ below it,
where $\e^{\ii t g}$ decays.

On the central interval $\dot\Gamma_2$, the jump is $-\ii\sigma_1$.
On $\dot\Sigma_0$, the relation $g_-=-g_+$ cancels the exponentials
in the off-diagonal entries. By~\eqref{eq:signature-left-band}, the
jump there takes the form
\begin{equation}\label{eq:si-mixed}
 \begin{aligned}
 \widehat G_{\mathrm L}(\lambda)
 &=-\ii\begin{pmatrix}0&1\\1&\omega(\lambda)\end{pmatrix},
 \quad \lambda\in\dot\Sigma_0,\text{ where }
 \omega(\lambda)
 =\widetilde{\mathfrak r}(\lambda)\,\e^{-\ii t g_+(\lambda)}
 =\widetilde{\mathfrak r}(\lambda)
   \exp\!\left\{-tA_1\sqrt{A_1^{-2}-\lambda^2}
   \left(\frac{2}{\lambda^2}-\widetilde\zeta\right)\right\}.
 \end{aligned}
\end{equation}
This real exponential decays uniformly on compact subintervals of
$\dot\Sigma_0$ for $\widetilde\zeta\in K$.

\smallskip\noindent\textit{Continuation at the branch points.}\enspace
If the upper contour ended at $A_1^{-1}$, then $l_1(\lambda)\to0$
and hence $g(\lambda)\to0$ as $\lambda$ approached that endpoint.
Thus, however large $t$ is, there would be points on the contour
where $|\e^{-\ii t g(\lambda)}|=\e^{t\Im g(\lambda)}$ is arbitrarily
close to $1$. The decay would therefore fail to be uniform along
the contour. The same argument applies to $\e^{\ii t g}$ on the
lower contour.

\begin{figure}[htbp]
\centering
\begin{tikzpicture}[x=1.08cm,y=1cm,every node/.style={inner sep=1.5pt},
  ax/.style={draw=rhMuted,line width=.45pt},
  cut/.style={draw=rhInk,line width=1.05pt},
  mixed/.style={draw=rhViolet,line width=1.15pt},
  lab/.style={font=\footnotesize,text=rhInk},
  tag/.style={font=\footnotesize\bfseries,text=rhInk,anchor=west}]
 \node[tag] at (-7.15,2.77) {Original contour};
 \draw[ax] (-7.1,2.08)--(7.1,2.08);
 \foreach \x/\y in {-7/-4.50,4.50/7}
    \draw[cut,rh mid arrow=.72] (\x,2.08)--(\y,2.08);
 \foreach \x/\y in {-4.50/-1.50,1.50/4.50}
    \draw[mixed,rh mid arrow=.68] (\x,2.08)--(\y,2.08);
 \draw[cut,rh mid arrow=.68] (-1.50,2.08)--(1.50,2.08);
 \foreach \x/\s in {-5.75/{LU},-3/{\widehat G_{\rm L}},
   0/{-\ii\sigma_1},3/{\widehat G_{\rm L}},5.75/{LU}}
   \node[lab,above] at (\x,2.12) {$\s$};
 \foreach \x/\s in {-4.50/{-A_1^{-1}},-1.50/{-A_2^{-1}},
                            1.50/{A_2^{-1}},4.50/{A_1^{-1}}}{
   \node[rh dot] at (\x,2.08) {};
   \node[lab,below] at (\x,2.02) {$\s$};}
 \node[tag] at (-7.15,1.42) {After opening the lenses};
 \foreach \side in {-1,1}{
   \begin{scope}[xscale=\side]
     \fill[rhNeg!65] (3.15,0) .. controls (3.75,.71) and (4.38,.81) ..
       (5.2,.81)--(7,.81)--(7,0)--cycle;
     \fill[rhPos!58] (3.15,0) .. controls (3.75,-.71) and (4.38,-.81) ..
       (5.2,-.81)--(7,-.81)--(7,0)--cycle;
   \end{scope}}
 \draw[ax] (-7.1,0)--(7.1,0);
 \draw[rhBlue,rh lip,rh mid arrow=.39] (-7,.81)--(-5.2,.81)
   .. controls (-4.38,.81) and (-3.75,.71) .. (-3.15,0);
 \draw[rhBlue,rh lip,rh mid arrow=.73] (3.15,0)
   .. controls (3.75,.71) and (4.38,.81) .. (5.2,.81)--(7,.81);
 \draw[rhAmber,rh lip,rh mid arrow=.39] (-7,-.81)--(-5.2,-.81)
   .. controls (-4.38,-.81) and (-3.75,-.71) .. (-3.15,0);
 \draw[rhAmber,rh lip,rh mid arrow=.73] (3.15,0)
   .. controls (3.75,-.71) and (4.38,-.81) .. (5.2,-.81)--(7,-.81);
 \draw[cut] (-4.50,0)--(4.50,0);
 \foreach \x/\y in {-3.15/-1.50,1.50/3.15}
   \draw[mixed] (\x,0)--(\y,0);
 \foreach \x/\s in {-5.85/I,-3.84/{-\ii\sigma_1},-2.33/{\widehat G_{\rm L}},
   0/{-\ii\sigma_1},2.33/{\widehat G_{\rm L}},3.84/{-\ii\sigma_1},5.85/I}
   \node[lab,fill=white,inner sep=1.1pt] at (\x,0) {$\s$};
 \foreach \x/\s in {-4.50/{-A_1^{-1}},-1.50/{-A_2^{-1}},
                           1.50/{A_2^{-1}},4.50/{A_1^{-1}}}{
   \node[rh dot] at (\x,0) {};
   \node[lab,below] at (\x,-.1) {$\s$};}
 \node[rh dot] at (-3.15,0) {};
 \node[rh dot] at (3.15,0) {};
 \node[lab,below] at (-3.05,-.10) {$-\lambda_0$};
 \node[lab,below] at (3.05,-.10) {$\lambda_0$};
 \foreach \x in {-5.95,5.95}{
   \node[lab,text=rhBlue,above] at (\x,.83) {$U$};
   \node[lab,text=rhAmber,below] at (\x,-.83) {$L$};}
 \node[font=\scriptsize,text=rhInk] at (-5.85,.40) {$\Im g<0$};
 \node[font=\scriptsize,text=rhInk] at (-5.85,-.40) {$\Im g>0$};
 \node[lab] at (5.85,.41) {$\widehat{\widetilde N}U^{-1}$};
 \node[lab] at (5.85,-.41) {$\widehat{\widetilde N}L$};
\end{tikzpicture}
\caption{Opening the lenses for the left RH problem. All contours
are oriented from left to right. The mixed-interval jump
$\widehat G_{\rm L}$ is given in~\eqref{eq:si-mixed}.
The upper and lower contours meet the real axis at $\pm\lambda_0$
and pass around $\pm A_1^{-1}$. The labels on the lower diagram
give the jumps of $N^{(1)}$ on the contours.}
\label{fig:si-opening}
\end{figure}
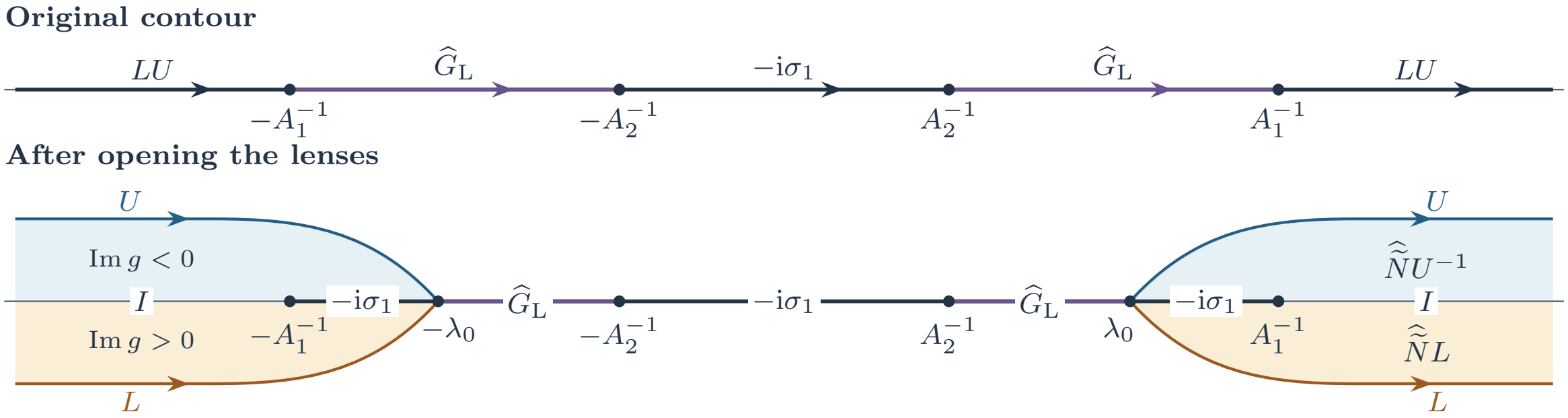

We therefore fix $\lambda_0$ in the  interval
$(A_2^{-1},A_1^{-1})$, close enough to $A_1^{-1}$ (where the scattering quotients extend in $k_1$), and choose the contours as
shown in the lower diagram of Figure~\ref{fig:si-opening}. On the
positive side, the upper and lower contours meet the real axis at
a point $\lambda_0\in(A_2^{-1},A_1^{-1})$ sufficiently close to
$A_1^{-1}$ and pass above and below the branch point, respectively. At  $\lambda_0$ we have $\Im g_+(\lambda_0)<0$ and
$\Im g_-(\lambda_0)>0$. More precisely,
\[
 -\Im g_+(\lambda_0)=\Im g_-(\lambda_0)
 =A_1\sqrt{A_1^{-2}-\lambda_0^2}
   \left(\frac{2}{\lambda_0^2}-\widetilde\zeta\right)>0.
\]
Since $\lambda_0<A_1^{-1}$ is fixed and $\widetilde\zeta\in K$,
this rate is bounded away from zero. By continuity, both exponentials
decay uniformly up to $\lambda_0$ along their respective contours.
Reflection across the imaginary axis maps the contours near $A_1^{-1}$
to those near $-A_1^{-1}$ and their common endpoint $\lambda_0$
to $-\lambda_0$.

Consider first the branch point $A_1^{-1}$. On $(A_1^{-1},\infty)$,
the reflection coefficients entering $U$ and $L$ are
$\widetilde{\mathfrak r}=c_{12}/c_{11}$ and
$\overline{\widetilde{\mathfrak r}}=c_{21}/c_{22}$, respectively.
Continuing $U$ through the upper half-plane and $L$ through the
lower half-plane gives their boundary values $U_+$ and $L_-$ on
the adjacent mixed interval. Notice that the left jump matrix on
this interval admits the factorization
\[
 \widehat G_{\mathrm L}(\lambda)
 =L_-(\lambda)(-\ii\sigma_1)U_+(\lambda),
 \qquad \lambda_0<\lambda<A_1^{-1}.
\]
Indeed, the first row and the $(2,1)$ entry of the product on the
right agree with those of $\widehat G_{\mathrm L}$ in~\eqref{eq:si-mixed}.
Since $g_-=-g_+$, the $(2,2)$ entry of the product is
\[
 -\ii\,\e^{-\ii t g_+(\lambda)}
 \left[
   \left(\frac{c_{21}}{c_{22}}\right)_{\!-}
   -\left(\frac{c_{12}}{c_{11}}\right)_{\!+}
 \right].
\]

To evaluate the difference in brackets, take $k_1=A_1l_1$ and
choose $k_1^{1/2}>0$ for $\lambda>A_1^{-1}$. As established above,
the entries of $k_1^{1/2}c$ are holomorphic in $k_1$ near zero.
The nonzero limits of the regularized denominators
$k_1^{1/2}c_{11}$ and $k_1^{1/2}c_{22}$ ensure that both quotients
are bounded at the branch point~\cite{KST26}*{Corollary~3.33}.
On the mixed interval, $c_{22,-}=\ii c_{21,+}$
by~\cite{KST26}*{Corollary~3.25, (3.68c)}. Since
$k_{1,-}=-k_{1,+}$ and $k_{1,-}^{1/2}=-\ii k_{1,+}^{1/2}$,
this relation gives
\[
 (k_1^{1/2}c_{21})_+=(k_1^{1/2}c_{22})_-.
\]
Here the first regularized coefficient is evaluated at $k_{1,+}$
and the second at $-k_{1,+}$. As $\lambda$ varies along the mixed
interval near $A_1^{-1}$, this equality holds on a segment of the
positive imaginary $k_1$-axis. By the identity theorem, it also
holds with $k_{1,+}$ replaced by $-k_{1,+}$. Hence
\[
 (k_1^{1/2}c_{21})_-=(k_1^{1/2}c_{22})_+,
 \qquad c_{21,-}=\ii c_{22,+}.
\]
Using the two boundary relations for the second row of $c$ and
$\det c_+=1$, we obtain
\begin{equation}\label{eq:si-band-identity}
 \begin{aligned}
 \left(\frac{c_{21}}{c_{22}}\right)_{\!-}
 -\left(\frac{c_{12}}{c_{11}}\right)_{\!+}
 &=\frac{c_{22,+}}{c_{21,+}}-\frac{c_{12,+}}{c_{11,+}}=\frac{\det c_+}{c_{11,+}c_{21,+}}
 =\frac{1}{c_{11,+}c_{21,+}}
 =\widetilde{\mathfrak r}(\lambda),
 \end{aligned}
\end{equation}
where the last equality follows from~\eqref{eq:rh-reflections-band}.
Thus the $(2,2)$ entry is $-\ii\omega(\lambda)$, completing the
verification of the factorization on $(\lambda_0,A_1^{-1})$.

At the negative branch point, \eqref{eq:si-band-identity} follows
by symmetry. The reflection $\lambda\mapsto-\overline{\lambda}$
preserves each half-plane, so the exterior symmetry
$\widetilde{\mathfrak r}(-\lambda)
=-\overline{\widetilde{\mathfrak r}(\lambda)}$ extends to both
quotients. The prescribed coefficient on $\dot\Sigma_0$ has the
same symmetry because it is even and purely
imaginary~\cite{KST26}*{Section~4.1.2}. Consequently, after opening
the lenses, the jump on both portions of the mixed interval is
\[
 L_-^{-1}(\lambda)\,\widehat G_{\mathrm L}(\lambda)\,
 U_+^{-1}(\lambda)=-\ii\sigma_1,
 \qquad \lambda_0<|\lambda|<A_1^{-1}.
\]

\smallskip\noindent\textit{Opening the lenses.}\enspace
With the endpoints $\pm\lambda_0$ fixed as above, the contours in
Figure~\ref{fig:si-opening} can be chosen independently of
$\widetilde\zeta\in K$. Indeed, near $A_1^{-1}$,
\eqref{eq:signature-complex} gives
\[
 \Im g\le(\max K)\Im k_1<0
 \qquad\text{for } |k_1|<1,\quad \Im k_1>0.
\]
This estimate also holds at the upper endpoint value
$k_{1,+}(\lambda_0)=\ii\sqrt{1-A_1^2\lambda_0^2}$.
Thus the upper contour can pass above $A_1^{-1}$ while remaining
in $\Im g<0$. By reflection, $\Im g<0$ on the corresponding upper
contour near $-A_1^{-1}$ and $\Im g>0$ on both lower contours.

On compact subintervals of $\dot\Sigma_1$, the uniform negative
bound for $g'$ gives the same signs on contours sufficiently close
to the real axis. For large $|\lambda|$, we have
\[
 g(\lambda)=A_1\widetilde\zeta\,\lambda+\ord(\lambda^{-1})
\]
uniformly for $\widetilde\zeta\in K$ in the prescribed horizontal
strip. Since $\max K<0$, we may take the unbounded portions of the
contours at small fixed heights above and below the real axis.
By compactness of the remaining arcs and of $K$, there exists
$\eta>0$ such that, for every $\widetilde\zeta\in K$,
\begin{equation}\label{eq:si-lip-decay}
 \Im g\le-\eta\quad\text{on the upper contours},\qquad
 \Im g\ge \eta\quad\text{on the lower contours}.
\end{equation}

Using the continued factors from~\eqref{eq:sector-i-factorization},
we define
\[
 N^{(1)}=
 \begin{cases}
  \widehat{\widetilde N}U^{-1},&\text{in the upper lenses},\\
  \widehat{\widetilde N}L,&\text{in the lower lenses},\\
  \widehat{\widetilde N},&\text{elsewhere}.
 \end{cases}
\]
On the real intervals inside the lenses, the jump of $N^{(1)}$
is $I$ for $|\lambda|>A_1^{-1}$ by~\eqref{eq:sector-i-factorization}
and $-\ii\sigma_1$ for $\lambda_0<|\lambda|<A_1^{-1}$
by~\eqref{eq:si-band-identity}. With all four lens contours oriented
from left to right, the jump is $U$ on the upper contours and $L$
on the lower contours. By~\eqref{eq:si-lip-decay} and the decay of
the reflection coefficients at infinity, these jumps differ from $I$
by $\ord(\e^{-\eta t}(1+|\lambda|)^{-2})$, uniformly for
$\widetilde\zeta\in K$.

\smallskip\noindent\textit{The outer model.}
The limiting jump on $\dot\Gamma_1$ is $-\ii\sigma_1$. The normalized
solution of the outer RH problem is
\begin{equation}\label{eq:si-outer}
 H(\lambda)=
 \left(\frac{\lambda+A_1^{-1}}{\lambda-A_1^{-1}}\right)^{1/4}
 \frac{I+\sigma_1}{2}
 +
 \left(\frac{\lambda-A_1^{-1}}{\lambda+A_1^{-1}}\right)^{1/4}
 \frac{I-\sigma_1}{2},
 \qquad \lambda\in\mathbb C\setminus\Gamma_1,
\end{equation}
where both fourth roots are analytic off $\Gamma_1$ and tend to $1$
at infinity.

Indeed, both fourth roots in~\eqref{eq:si-outer} tend to $1$ at
infinity, so $H(\lambda)\to I$. Since $H_{11}+H_{12}$ and
$H_{11}-H_{12}$ are the two roots, their product gives
$\det H=H_{11}^2-H_{12}^2=1$. On $\dot\Gamma_1$, the quotient in
the first root has limiting arguments $-\pi$ from above and $\pi$
from below. Thus the jump multipliers of the two roots are $-\ii$
and $\ii$, respectively. Using
$(I\pm\sigma_1)\sigma_1=\pm(I\pm\sigma_1)$, we obtain
$H_+=H_-(-\ii\sigma_1)$.

\smallskip\noindent\textit{The endpoints $\pm A_1^{-1}$.}\enspace
Consider a disk centered at $A_1^{-1}$ small enough to avoid the
lens contours. On the real segment to the left of $A_1^{-1}$,
both $N^{(1)}$ and $H$ have the jump $-\ii\sigma_1$. Hence
\[
 N^{(1)}_+H_+^{-1}
 =N^{(1)}_-(-\ii\sigma_1)
   \bigl[H_-(-\ii\sigma_1)\bigr]^{-1}
 =N^{(1)}_-H_-^{-1}.
\]
On the segment to the right of $A_1^{-1}$, both jumps are $I$.
Thus $N^{(1)}H^{-1}$ extends across both segments and is
holomorphic in the disk with its center removed.

For fixed $t$, the factors $U^{-1}$ and $L$ are bounded, so
$N^{(1)}$ inherits the bound $\ord(|\lambda-A_1^{-1}|^{-1/4})$
from the left RH matrix. Formula~\eqref{eq:si-outer} gives the
same bound for $H$ and, since $\det H=1$, for $H^{-1}$. Multiplying
the two bounds gives
$N^{(1)}H^{-1}=\ord(|\lambda-A_1^{-1}|^{-1/2})$. Consequently,
\[
 (\lambda-A_1^{-1})N^{(1)}H^{-1}
 =\ord(|\lambda-A_1^{-1}|^{1/2})\longrightarrow0
 \qquad\text{as }\lambda\to A_1^{-1}.
\]
By the removable singularity theorem, the matrix on the left extends
holomorphically to $A_1^{-1}$ with value zero. The Taylor series of
each entry therefore contains the factor $\lambda-A_1^{-1}$.
Dividing by this factor gives a holomorphic extension of
$N^{(1)}H^{-1}$ itself. The same argument applies at $-A_1^{-1}$.

\smallskip\noindent\textit{The endpoints $\pm A_2^{-1}$.}\enspace
On $A_2^{-1}<|\lambda|<\lambda_0$, the jump of $N^{(1)}H^{-1}$ is
\[
 H_-(I+\omega E_{21})H_-^{-1},
\]
where $E_{ij}$ has entry $1$ in position $(i,j)$ and zeros elsewhere.
Since $\lambda_0<A_1^{-1}$, the coefficient of $-t$ in
\eqref{eq:si-mixed} is bounded below by some $c_K>0$ throughout
these intervals, uniformly for $\widetilde\zeta\in K$. Thus, at
either endpoint $\lambda_\ast\in\{-A_2^{-1},A_2^{-1}\}$,
\cite{KST26}*{(4.24)} gives
\[
 \omega(\lambda)=
 \begin{cases}
  \ord\!\left(\e^{-c_Kt}|\lambda-\lambda_\ast|^{1/2}\right),
    & \gamma_2\ne0, \quad\text{(generic case)}\\[1mm]
  \ord\!\left(\e^{-c_Kt}|\lambda-\lambda_\ast|^{-1/2}\right),
    & \gamma_2=0 \quad\text{(simple resonance)},
 \end{cases}
 \qquad \lambda\to\lambda_\ast,\quad \lambda\in\dot\Sigma_0.
\]
In the generic case the jump is therefore uniformly close to $I$
up to the endpoint. At a simple resonance the singularity is
integrable, and we remove it to obtain a uniform estimate. We use
the same local construction in both cases.

Take small disjoint disks centered at $\pm A_2^{-1}$, outside the
lenses and away from zero. In either disk $D$, choose a smooth
cutoff $\chi$ on the real diameter, equal to $1$ near the center
and $0$ near $\partial D$. With $D\cap\dot\Sigma_0$ oriented from
left to right, set
\begin{equation}\label{eq:si-local-cauchy}
 \begin{aligned}
 \Phi(\lambda)
 &=\frac{1}{2\pi\ii}
   \int_{D\cap\dot\Sigma_0}
   \frac{\chi(s)\omega(s)}{s-\lambda}\,\dd s,\\
 P(\lambda)
 &=
 \begin{cases}
  H(\lambda)(I+\Phi(\lambda)E_{12}),&\Im\lambda>0,\\
  H(\lambda)(I+\Phi(\lambda)E_{21}),&\Im\lambda<0.
 \end{cases}
 \end{aligned}
\end{equation}
Since $(-\ii\sigma_1)E_{12}=E_{21}(-\ii\sigma_1)$ and $E_{21}^2=0$,
\[
 P_-^{-1}P_+
 =\bigl(I+(\Phi_+-\Phi_-)E_{21}\bigr)(-\ii\sigma_1).
\]
By the Plemelj formula, $\Phi_+-\Phi_-=\chi\omega$ on the mixed
interval and $\Phi_+-\Phi_-=0$ on the central interval. Thus $P$
has exactly the jump of $N^{(1)}$ near $\lambda_\ast$, and
$N^{(1)}P^{-1}$ is holomorphic in a punctured neighborhood of
$\lambda_\ast$. In both cases,
\[
 \int_{D\cap\dot\Sigma_0}|\chi(s)\omega(s)|\,\dd s
 =\ord(\e^{-c_Kt}).
\]
Since $\operatorname{supp}\chi$ lies a positive distance from
$\partial D$ and $H^{\pm1}$ are bounded there, we obtain
$PH^{-1}=I+\ord(\e^{-c_Kt})$ on $\partial D$, uniformly on $K$.

\smallskip\noindent\textit{Generic case $(\gamma_2\ne0)$.}\enspace
At $A_2^{-1}$, the regularized coefficient
$l_2^{1/2}c_{11}(\lambda_+)$ is holomorphic in $l_2$ and has a
nonzero limit at $l_2=0$. Since
$\widetilde{\mathfrak r}=\ii/|c_{11}(\lambda_+)|^2$ on the mixed
interval, the expansion of $\omega$ in powers of
$\sqrt{\lambda-A_2^{-1}}$ starts at order
$(\lambda-A_2^{-1})^{1/2}$ for fixed $t$. By symmetry the same
holds at $-A_2^{-1}$ with $-\lambda-A_2^{-1}$ in place of
$\lambda-A_2^{-1}$. Hence $\chi\omega$, extended by zero to the
central interval, is Hölder continuous at either endpoint, and
its Cauchy transform $\Phi$ is bounded there. It follows that
$P^{-1}$ is bounded. The generic endpoint condition also gives
$N^{(1)}=\widehat{\widetilde N}=\ord_t(1)$ in $D$.
Thus $N^{(1)}P^{-1}$ has a removable singularity at $\lambda_\ast$.

\smallskip\noindent\textit{Simple resonance $(\gamma_2=0)$.}\enspace
In this case $l_2^{1/2}c_{11}(\lambda_+)$ has a simple zero at
$l_2=0$. At the positive endpoint, writing $s=\lambda-A_2^{-1}>0$
on the mixed interval, the expansion of $\omega$ now starts at
order $s^{-1/2}$. The Cauchy transform of this leading term is
determined by
\[
 \int_0^\ell\frac{s^{-1/2}}{s-z}\,\dd s
 =\frac{\pi}{\sqrt{-z}}+\ord(1),
 \qquad z\to0,
\]
where $\ell>0$ is fixed and $\sqrt{-z}>0$ for $z<0$.
A constant term contributes at most a logarithm, and the terms
starting at order $s^{1/2}$ have bounded Cauchy transforms as in
the generic case. Reflection gives the same estimate at the
negative endpoint. Consequently,
\[
 \Phi(\lambda)=\ord_t(|\lambda-\lambda_\ast|^{-1/2})
\]
in both half-disks and for the boundary values on the mixed
interval.

By~\eqref{eq:si-local-cauchy}, $P^{-1}$ satisfies the same bound
as $\Phi$, while the resonant endpoint condition gives
$N^{(1)}=\ord_t(|\lambda-\lambda_\ast|^{-1/2})$. Their product
therefore has at most a simple pole. To exclude it, consider the
upper boundary value on the mixed interval. Since
$(I+\Phi_+E_{12})^{-1}=I-\Phi_+E_{12}$, we have
\[
 (N^{(1)}P^{-1})_+
 =
 \left(
  \widehat{\widetilde N}_+^{(1)},\,
  \widehat{\widetilde N}_+^{(2)}
   -\Phi_+\widehat{\widetilde N}_+^{(1)}
 \right)H_+^{-1}.
\]
By~\eqref{eq:rh-resonant-columns}, the first column
$\widehat{\widetilde N}_+^{(1)}$ is bounded. Thus the second
column in parentheses is $\ord_t(|\lambda-\lambda_\ast|^{-1/2})$,
and $H_+^{-1}$ is bounded. It follows that
\[
 (\lambda-\lambda_\ast)(N^{(1)}P^{-1})_+\longrightarrow0
 \qquad\text{as }\lambda\to\lambda_\ast
 \text{ along }\dot\Sigma_0.
\]
This limit is the residue of the possible simple pole. Hence the
singularity is removable at both $A_2^{-1}$ and $-A_2^{-1}$ also
in the resonant case.

\subsection{The error problem}
\label{subsec:si-error}

To compare $N^{(1)}$ with the local solution $P$ inside the two
disks and with the outer solution $H$ elsewhere, set
\[
 E(\lambda)=
 \begin{cases}
  N^{(1)}(\lambda)P(\lambda)^{-1},
    & \lambda\text{ inside either disk},\\
  N^{(1)}(\lambda)H(\lambda)^{-1},
    & \lambda\text{ outside both disks}.
 \end{cases}
\]
Then $E(\lambda)=I+\ord(\lambda^{-1})$ at infinity, and the
preceding endpoint analysis shows that $E$ is holomorphic at all
four branch points. Let $\Gamma$ denote the contour carrying the
remaining jumps, and write
\[
 E_+=E_-(I+W),\qquad \lambda\in\Gamma.
\]
We take the $+$ and $-$ sides of each oriented arc to be its left
and right sides, respectively.

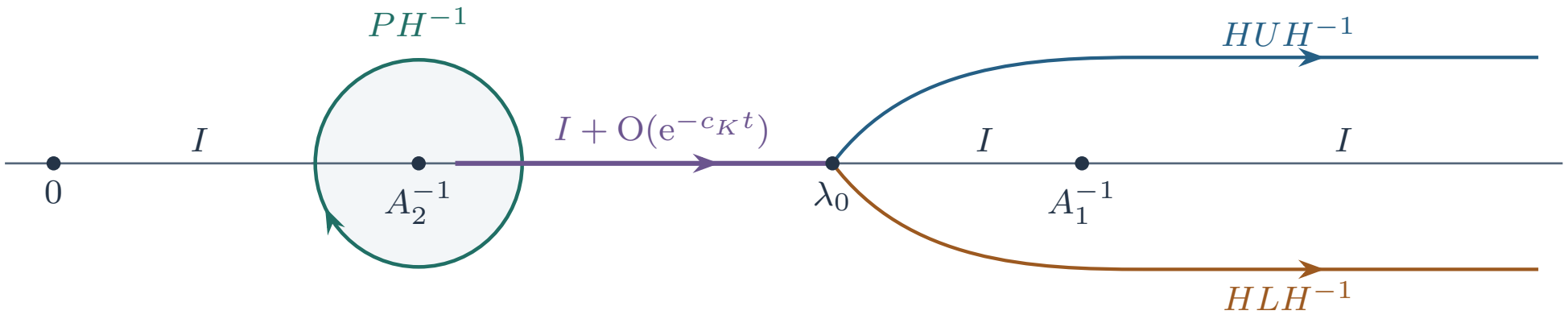
\begin{figure}[htbp]
\centering
\begin{tikzpicture}[x=1cm,y=1cm,every node/.style={inner sep=2pt},
  lab/.style={font=\footnotesize,text=rhInk}]
 \draw[rh real] (-.40,0)--(12.40,0);
 \fill[rhPale] (3,0) circle (.85);
 \draw[rh real] (2.12,0)--(3.9,0);
 \draw[rhTeal,line width=.85pt,rh mid arrow=.43] (3.85,0)
   arc[start angle=0,end angle=-360,radius=.85];
 \draw[rhViolet,line width=1.15pt,rh mid arrow=.70] (3.30,0)--(6.40,0);
 \draw[rhBlue,rh lip,rh mid arrow=.71] (6.40,0)
    .. controls (7.02,.82) and (8.04,.87) .. (8.95,.87)--(12.20,.87);
 \draw[rhAmber,rh lip,rh mid arrow=.71] (6.40,0)
    .. controls (7.02,-.82) and (8.04,-.87) .. (8.95,-.87)--(12.20,-.87);
 \foreach \x/\s in {0/0,3/{A_2^{-1}},6.40/{\lambda_0},8.45/{A_1^{-1}}}{
   \node[rh dot] at (\x,0) {};
   \node[lab,below] at (\x,-.07) {$\s$};}
 \node[lab,text=rhTeal] at (3,1.16) {$PH^{-1}$};
 \node[lab,text=rhViolet,above] at (5,.04) {$I+\ord(\e^{-c_Kt})$};
 \node[lab,text=rhBlue,above] at (10.15,.89) {$HUH^{-1}$};
 \node[lab,text=rhAmber,below] at (10.15,-.89) {$HLH^{-1}$};
 \node[lab,above] at (1.20,.02) {$I$};
 \node[lab,above] at (7.65,.02) {$I$};
 \node[lab,above] at (10.6,.02) {$I$};
\end{tikzpicture}
\caption{The error contour $\Gamma$ near $A_2^{-1}$ and $A_1^{-1}$.
The circle is oriented clockwise and the open arcs from left to
right. The remaining real jump begins where $\chi$ decreases from
one and ends at $\lambda_0$. The negative-side contours are obtained
by reflection, with the same orientation conventions.}
\label{fig:si-error}
\end{figure}

On a clockwise circle the $+$ side is the exterior. Thus
$E_+=N^{(1)}H^{-1}$ and $E_-=N^{(1)}P^{-1}$, giving
$I+W=PH^{-1}$. On the upper and lower lens contours, $H$ is
analytic, so the jumps are $HUH^{-1}$ and $HLH^{-1}$, respectively.
On the mixed interval inside either disk, the definition of $P$
in~\eqref{eq:si-local-cauchy} gives
\[
 \begin{aligned}
 I+W
 &=P_-\,\widehat G_{\mathrm L}\,P_+^{-1}=H_-\bigl(I+(\omega+\Phi_--\Phi_+)E_{21}\bigr)H_-^{-1}=H_-\bigl(I+(1-\chi)\omega E_{21}\bigr)H_-^{-1},
 \end{aligned}
\]
since $\Phi_+-\Phi_-=\chi\omega$. Extend $\chi$ by zero outside
the disks. The last expression then gives the jump on
$A_2^{-1}<|\lambda|<\lambda_0$. On
$\lambda_0<|\lambda|<A_1^{-1}$ the jumps of $N^{(1)}$ and $H$
are both $-\ii\sigma_1$, so $E$ has the identity jump there.
Thus $\Gamma$ consists of the two circles, the four lens contours,
and the portions of $A_2^{-1}<|\lambda|<\lambda_0$ on which
$(1-\chi)\omega\ne0$, together with their endpoints. Its positive side is shown in
Figure~\ref{fig:si-error}.

The matching estimate gives $W=\ord(\e^{-c_Kt})$ on the circles.
On the remaining real intervals, $1-\chi$ vanishes near
$\pm A_2^{-1}$ and $|\lambda|\le\lambda_0<A_1^{-1}$, so
\eqref{eq:si-mixed} gives the same bound there. On the lens
contours, $H$ and $H^{-1}$ are bounded, and~\eqref{eq:si-lip-decay}
gives $W=\ord(\e^{-\eta t}(1+|\lambda|)^{-2})$. Since the circles
and the real intervals have finite length, it follows that
\[
 \|W\|_{L^1(\Gamma)}+\|W\|_{L^2(\Gamma)}
 +\|W\|_{L^\infty(\Gamma)}
 \le C_K\e^{-c_Kt}
\]
for some $C_K,c_K>0$, uniformly for $\widetilde\zeta\in K$.

For a matrix-valued function $f\in L^2(\Gamma)$, define its Cauchy
transform entrywise by
\[
 (C_\Gamma f)(\lambda)
 =\frac{1}{2\pi\ii}\int_\Gamma\frac{f(s)}{s-\lambda}\,\dd s,
 \qquad \lambda\in\mathbb C\setminus\Gamma.
\]
Let $C_+f$ and $C_-f$ denote its nontangential boundary values from
the $+$ and $-$ sides of $\Gamma$. At almost every $s\in\Gamma$,
the Plemelj formulas give
\[
 (C_\pm f)(s)
 =\frac{1}{2\pi\ii}\operatorname{p.v.}
   \int_\Gamma\frac{f(u)}{u-s}\,\dd u
   \ \pm\frac12 f(s).
\]
In particular, $C_+f-C_-f=f$. Both operators are bounded on
$L^2(\Gamma)$, since $\Gamma$ consists of fixed smooth arcs with
transverse junctions and straight tails. Their norms are therefore
independent of $t$ and $\widetilde\zeta\in K$.

To obtain the Cauchy representation of $E$, write its jump in
additive form,
\[
 E_+-E_-=E_-W.
\]
Applying Cauchy's formula to $E-I$ in the regions separated by
$\Gamma$ gives
\[
 E(\lambda)-I=(C_\Gamma(E_-W))(\lambda).
\]
Indeed, the two sides of each arc contribute the difference
$E_+-E_-$, and the integrals around the junctions tend to zero
because $E$ is bounded there. The normalization $E-I=\ord(\lambda^{-1})$
makes the contribution at infinity vanish.

It remains to determine the boundary value $E_-$ in this formula.
Taking the minus boundary value and writing
$E_-W=W+(E_--I)W$, we obtain
\[
 E_--I=C_-W+C_-\bigl((E_--I)W\bigr).
\]
Here $E_--I\in L^2(\Gamma)$ by boundedness at the junctions and
the decay at infinity. Following~\cite{DZ93}, define the operator
$C_W$ on $L^2(\Gamma)$ by
\[
 C_W f=C_-(fW).
\]
Then the boundary equation becomes
\[
 (\mathrm{Id}-C_W)(E_--I)=C_-W,
\]
where $\mathrm{Id}$ is the identity operator on $L^2(\Gamma)$.
Since
\[
 \|C_W\|_{L^2\to L^2}
 \le \|C_-\|_{L^2\to L^2}\|W\|_{L^\infty(\Gamma)}
 =\ord(\e^{-c_Kt}),
\]
the inverse $(\mathrm{Id}-C_W)^{-1}$ exists for all sufficiently
large $t$ and is given by the convergent Neumann series
$\sum_{n=0}^{\infty}C_W^n$. Thus the boundary value and the
normalized solution are given by
\[
 \begin{aligned}
 E_-&=I+(\mathrm{Id}-C_W)^{-1}(C_-W),\\
 E(\lambda)
 &=I+\frac{1}{2\pi\ii}\int_\Gamma
       \frac{E_-(s)W(s)}{s-\lambda}\,\dd s,
 \qquad \lambda\notin\Gamma.
 \end{aligned}
\]

The inverse is uniformly bounded for large $t$, so the first
formula gives $\|E_--I\|_{L^2(\Gamma)}=\ord(\e^{-c_Kt})$.
Consequently the density in the second formula satisfies
\[
 \|E_-W\|_{L^1(\Gamma)}
 \le \|W\|_{L^1(\Gamma)}
    +\|E_--I\|_{L^2(\Gamma)}\|W\|_{L^2(\Gamma)}
 =\ord(\e^{-c_Kt}).
\]
If $\operatorname{dist}(\lambda,\Gamma)\ge\delta>0$, the Cauchy
kernel is bounded by $\delta^{-1}$ and its $\lambda$-derivative
by $\delta^{-2}$. The integral formula therefore yields
\begin{equation}\label{eq:si-error-zero}
 E(\lambda)=I+\ord(\e^{-c_Kt}),\qquad
 E'(\lambda)=\ord(\e^{-c_Kt}),
 \qquad \operatorname{dist}(\lambda,\Gamma)\ge\delta,
\end{equation}
uniformly for $\widetilde\zeta\in K$, with constants depending on
$\delta$. In particular, both estimates hold in a fixed disk about
zero.

Finally, given a compact subset of $\mathbb C\setminus\mathbb R$,
we may choose the lenses and disks sufficiently close to the real
axis that the compact set lies outside them and at positive distance
from $\Gamma$. There $\widehat{\widetilde N}=N^{(1)}=EH$. Since $H$
is bounded on the compact set, \eqref{eq:si-error-zero} gives
\begin{equation}\label{eq:si-matrix-asymptotics}
 \widehat{\widetilde N}(\widetilde y,t,\lambda)
 =H(\lambda)+\ord(\e^{-ct}),
 \qquad \widetilde y/t\in K,
\end{equation}
where $c>0$ may also depend on the spectral compact set.

\subsection{Reconstruction in $(\widetilde y,t)$}
\label{subsec:si-rec-fields}

\smallskip\noindent\textit{Expansion at $0_+$.}\enspace
The error contour stays a positive distance from zero. The identity
$\widehat{\widetilde N}=EH$ therefore holds in a fixed upper
half-disk about zero, with both estimates in~\eqref{eq:si-error-zero}.
At $0_+$ the fourth roots in~\eqref{eq:si-outer} have values
$\e^{-\ii\pi/4}$ and $\e^{\ii\pi/4}$, and their logarithmic derivatives
are $A_1/2$ and $-A_1/2$, respectively. It follows that
\[
 -\ii\mathcal E^{-1}H(\lambda)=\sigma_1+\frac{A_1\lambda}{2}I+\ord(\lambda^2),
 \qquad \lambda\to0_+ .
\]
Comparing the value and the first derivative of $EH$ at $0_+$
with~\eqref{eq:rh-zero-left} gives the three coefficients of the
left RH solution, uniformly for $\widetilde y/t\in K$,
\begin{equation}\label{eq:si-reconstruction-coefficients}
 \widehat b_1(\widetilde y,t)=1+\ord(\e^{-ct}),\qquad
 \widehat b_2(\widetilde y,t)=\frac{A_1}{2}+\ord(\e^{-ct}),\qquad
 \widehat b_3(\widetilde y,t)=\frac{A_1}{2}+\ord(\e^{-ct}).
\end{equation}

\smallskip\noindent\textit{Reconstruction in
$(\widetilde y,t)$.}\enspace
We evaluate the fields at $x=\widetilde x(\widetilde y,t)$
for $\widetilde y/t\in K$.
Recall from Section~\ref{sec:notation-assumptions} that the initial
logarithmic momentum ratio is a smooth, compactly supported function
$h$ of the initial mass,
\[
 r(x,0)=\frac14\log\frac{m(x,0)}{n(x,0)}
 =h\!\left(\int_0^x\rho(z,0)\,\dd z\right),
 \qquad h\in C_c^\infty(\R).
\]
Integrating $\widetilde y_x=\rho/A_1$ at $t=0$ gives
\[
 \int_0^x\rho(z,0)\,\dd z
 =A_1\bigl(\widetilde y(x,0)-\widetilde y(0,0)\bigr).
\]
Evaluating this identity at $x=\widetilde x(\widetilde y,0)$ and
using the transport identity~\eqref{eq:rh-profile-left}, we obtain
\[
 \begin{aligned}
  r(\widetilde x(\widetilde y,t),t)
  &=\widetilde r^\sharp(\widetilde y)
   =r(\widetilde x(\widetilde y,0),0)=h\!\left(A_1\bigl(\widetilde y-\widetilde y(0,0)\bigr)\right).
 \end{aligned}
\]
Thus $\widetilde r^\sharp$ has compact support. Since
$\widetilde y\le t\max K\to-\infty$ for $\widetilde y/t\in K$,
both $\widetilde r^\sharp(\widetilde y)$ and
$(\widetilde r^\sharp)'(\widetilde y)$ vanish throughout this
range for all sufficiently large $t$.

The left reconstruction formulas of Section~\ref{sec:rh-reconstruction},
together with~\eqref{eq:si-reconstruction-coefficients} and $Q=pq$,
now give
\begin{equation}\label{eq:si-reciprocal-fields}
 \begin{aligned}
  p(\widetilde x(\widetilde y,t),t)
   &=2\widehat b_1\widehat b_2
    =A_1+\ord(\e^{-ct}),\\
  q(\widetilde x(\widetilde y,t),t)
   &=2\frac{\widehat b_3}{\widehat b_1}
    =A_1+\ord(\e^{-ct}),\\
 Q(\widetilde x(\widetilde y,t),t)
   &=4\widehat b_2\widehat b_3
    =A_1^2+\ord(\e^{-ct}),
 \end{aligned}
\end{equation}
uniformly for $\widetilde y/t\in K$. Here the coefficients
$\widehat b_j$ are evaluated at $(\widetilde y,t)$.

To recover the density, let $\widehat{\widetilde N}^{[1]}$ denote
the coefficient of $\lambda^{-1}$ in the expansion of the left RH
matrix at infinity. Along the positive imaginary axis,
$\widehat{\widetilde N}=EH$ for sufficiently large $|\lambda|$.
In the Cauchy formula for $E$, the ratio $\lambda/(s-\lambda)$
tends to $-1$ for each $s\in\Gamma$ and is uniformly bounded on
$\Gamma$, since the contour lies in a fixed horizontal strip.
Thus dominated convergence, \eqref{eq:si-outer}, and the estimate
$\|E_-W\|_{L^1(\Gamma)}=\ord(\e^{-ct})$ give
\[
 \widehat{\widetilde N}^{[1]}
 =\frac{\sigma_1}{2A_1}
  -\frac{1}{2\pi\ii}\int_\Gamma E_-(s)W(s)\,\dd s
 =\frac{\sigma_1}{2A_1}+\ord(\e^{-ct}).
\]
The left density formula of~\cite{KST26}*{Remark~5.11, (5.32)}
therefore yields
\[
\frac{1}{\rho(\widetilde x(\widetilde y,t),t)}
 =2\bigl(\widehat{\widetilde N}^{[1]}\bigr)_{12}
  -\frac{2}{A_1}(\widetilde r^\sharp)'(\widetilde y)
 =\frac{1}{A_1}+\ord(\e^{-ct}).
\]
Consequently,
\[
\rho(\widetilde x(\widetilde y,t),t)
 =A_1+\ord(\e^{-ct}),
 \qquad \widetilde y/t\in K,
\]
with the same uniformity as in~\eqref{eq:si-reciprocal-fields}.

\subsection{Reconstruction in physical coordinates}
\label{subsubsec:si-physical}

For $\widetilde y/t\in K$ and all sufficiently large $t$, the
transported profile vanishes and~\eqref{eq:si-reconstruction-coefficients}
gives $\log\widehat b_1=\ord(\e^{-ct})$.  The reconstruction
formula~\eqref{eq:rh-x-left} therefore gives
\begin{equation}\label{eq:si-left-coordinate}
 \widetilde x(\widetilde y,t)
 =\widetilde y+A_1^2t+\ord(\e^{-ct}),
\end{equation}
uniformly for $\widetilde y/t\in K$, with $c>0$ depending on $K$.
Since $\widetilde y=(A_2/A_1)y+C$ by~\eqref{eq:rh-label-relation},
the same physical position is given in the right coordinate by
\[
 x(y,t)=\frac{A_2}{A_1}y+C+A_1^2t+\ord(\e^{-ct}).
\]
Dividing~\eqref{eq:si-left-coordinate} by $t$ yields
\[
 \xi=\frac{x}{t}
 =A_1^2+\widetilde\zeta+\ord(t^{-1}\e^{-ct}).
\]
Thus the limiting ray map sends
$\widetilde\zeta\in(-\infty,-A_1^2/4)$ onto
$\xi\in(-\infty,3A_1^2/4)$, in agreement
with~\eqref{eq:signature-physical-map}.

\begin{theorem}\label{thm:sector-i-background}
Under the assumptions of Section~\ref{sec:notation-assumptions},
suppose that the discrete spectrum is empty. For every compact
interval $J\subset(-\infty,3A_1^2/4)$, there exists $c_J>0$
such that
\begin{equation}\label{eq:si-physical-fields}
 u(x,t)=A_1+\ord(\e^{-c_Jt}),\qquad
 v(x,t)=A_1+\ord(\e^{-c_Jt}),
 \qquad t\to+\infty,
\end{equation}
uniformly for $x/t\in J$. The estimates hold both in the generic
case and in the case of a simple resonance at $\pm A_2^{-1}$.
\end{theorem}

\begin{proof}
Choose a compact interval $K\subset(-\infty,-A_1^2/4)$ such that
\[
 A_1^2+\min K<\min J\le\max J<A_1^2+\max K.
\]
Applying~\eqref{eq:si-left-coordinate} at $\widetilde y=t\min K$
and $\widetilde y=t\max K$, we obtain, for all sufficiently large $t$,
\[
 \widetilde x(t\min K,t)<t\min J
 \le t\max J<\widetilde x(t\max K,t).
\]
Since $\widetilde y_x=\rho/A_1>0$, the map
$\widetilde x(\cdot,t)$ is strictly increasing. Thus each $x$ with
$x/t\in J$ corresponds to a $\widetilde y$ with $\widetilde y/t\in K$.
Consequently, the estimates in~\eqref{eq:si-reciprocal-fields} give
\[
 \begin{aligned}
  p(x,t)&=u(x,t)-u_x(x,t)=A_1+\ord(\e^{-ct}),\\
  q(x,t)&=v(x,t)+v_x(x,t)=A_1+\ord(\e^{-ct}),
 \end{aligned}
\]
uniformly for $x/t\in J$.

To recover $u$ and $v$ separately, consider the difference of the
two Green formulas in~\eqref{eq:rh-fields-left}. Their integrands
agree outside $\operatorname{supp}\widetilde r^\sharp$. Since this
support is compact and $t\max K\to-\infty$, it lies entirely to the
right of $t\max K$ for all sufficiently large $t$. By monotonicity
of $\widetilde x(\cdot,t)$, all physical positions corresponding to
this support therefore lie to the right of $\widetilde x(t\max K,t)$.
For $x/t\in J$, formula~\eqref{eq:si-left-coordinate} gives
\[
 \begin{aligned}
  \widetilde x(t\max K,t)-x
  &\ge \widetilde x(t\max K,t)-t\max J \ge \tfrac12\bigl(A_1^2+\max K-\max J\bigr)t
 \end{aligned}
\]
for all sufficiently large $t$. The coefficient of $t$ is positive
by the choice of $K$.

We may therefore remove the absolute value in the Green kernel and
write
\[
 (u-v)(x,t)
 =\frac{A_1}{2}
  \int_{\operatorname{supp}\widetilde r^\sharp}
  \e^{\,x-\widetilde x(\eta,t)}
  \left(\e^{2\widetilde r^\sharp(\eta)}
       -\e^{-2\widetilde r^\sharp(\eta)}\right)\,\dd\eta .
\]
The integration is over a fixed compact set, and the preceding
distance estimate bounds the kernel by $\e^{-c't}$ for some $c'>0$.
Hence $u-v=\ord(\e^{-c't})$ uniformly for $x/t\in J$. Moreover,
differentiation with respect to $x$ leaves the kernel unchanged,
so $(u-v)_x=u-v$. It follows that
\[
 p+q=u+v-(u-v)_x=2v.
\]
The estimates for $p$ and $q$ give $v=A_1+\ord(\e^{-ct})$.
Combining this with the estimate for $u-v$ proves
\eqref{eq:si-physical-fields} with $c_J=\min\{c,c'\}$.
\end{proof}
\FloatBarrier

\section{Sector~II asymptotics}
\label{sec:asymptotics-sector-ii}

In sector~II we study the left RH problem along rays
$\widetilde y=t\widetilde\zeta$, with estimates uniform for
$\widetilde\zeta$ in any compact interval $K\subset(-A_1^2/4,0)$.
Since $\widetilde\zeta=(A_2/A_1)\zeta+C/t$
by~\eqref{eq:signature-rays}, the estimates also hold uniformly
for $\zeta$ in compact subintervals of $(-A_1^3/(4A_2),0)$
as $t\to\infty$.

We first determine how the four simple stationary points of the
left phase contribute to the leading oscillatory term in the RH
matrix. We then use the expansions of this matrix at $0$ and
$\infty$ to reconstruct the fields and the physical coordinate.

\subsection{The left RH problem in reciprocal coordinates}
\label{subsec:sii-reciprocal}

Consider the left RH problem~\eqref{eq:rh-jump-left}, assuming that the discrete spectrum
is empty. As in case of Sector I, in sector~II, we take the phase
in the jump matrix~\eqref{eq:rh-jump-left} as the $g$-function,
\[
 g(z;\widetilde\zeta)=\theta_1(z;\widetilde\zeta)=A_1l_1(z)\Bigl(\widetilde\zeta-\frac{2}{z^2}\Bigr).
\]

Let $s_1<s_2$ denote the two positive stationary points of $g$.
By~\eqref{eq:signature-roots}, they depend smoothly on
$\widetilde\zeta$ and satisfy $A_1^{-1}<s_1<2/A_1<s_2$.
By symmetry, the full set of stationary points on $\dot\Sigma_1$ is
$\mathcal S=\{-s_2,-s_1,s_1,s_2\}$.

It follows from~\eqref{eq:signature-derivative} that $g'$ is positive on
\[
 E_{\rm II}=(-s_2,-s_1)\cup(s_1,s_2)
\]
and negative on $\dot\Sigma_1\setminus\overline{E_{\rm II}}$.
Thus $g'$ changes sign from negative to positive at $s_1$ and from
positive to negative at $s_2$. Since both zeros are simple, we have
$g''(s_1)>0$ and $g''(s_2)<0$.

As $\widetilde\zeta$ varies over the compact interval $K$, the four
stationary points remain bounded and uniformly separated from one
another and from the cut $\Gamma_1$. By continuity and simplicity,
$|g''(s)|$ also has a positive lower bound, uniform for
$s\in\mathcal S$ and $\widetilde\zeta\in K$.

\smallskip\noindent\textit{Removing the diagonal jump.}\enspace On $\dot\Sigma_1$, the function
\[
 \mathfrak h(\lambda)=1-|\widetilde{\mathfrak r}(\lambda)|^2
\]
is positive, since $|\widetilde{\mathfrak r}|=|\mathfrak r|<1$.
As $\widetilde\zeta$ varies over $K$, the intervals
$\overline{E_{\rm II}}$ remain in a fixed compact subset of
$\dot\Sigma_1$. Hence $\mathfrak h$ has a positive lower bound on
these intervals, and its holomorphic continuation
$
 \mathfrak h(\lambda)
 =1-\widetilde{\mathfrak r}(\lambda)\,
       \overline{\widetilde{\mathfrak r}(\bar\lambda)}$
is bounded away from zero in sufficiently narrow lenses about
$E_{\rm II}$, uniformly for $\widetilde\zeta\in K$.

On $E_{\rm II}$, where $g'>0$, the factorization
\eqref{eq:sector-ii-factorization} of Section~\ref{sec:empty-spectrum}
has the diagonal matrix $\diag(\mathfrak h^{-1},\mathfrak h)$
between its two triangular factors. To remove this diagonal jump
before opening the lenses, we use the scalar function
from~\eqref{eq:sector-ii-scalar} and set
\begin{equation}\label{eq:sii-D}
 D_{\rm II}(\lambda)=
 \exp\!\left\{
   \frac{l_1(\lambda)}{2\pi\ii}
   \int_{E_{\rm II}}
   \frac{\log\mathfrak h(\mu)}
        {l_1(\mu)(\mu-\lambda)}\,\dd\mu
 \right\},
 \qquad
 N^{(0)}(\lambda)
 =\widehat{\widetilde N}(\widetilde y,t,\lambda)
  D_{\rm II}(\lambda)^{\sigma_3}.
\end{equation}
Here $\log\mathfrak h$ is the real logarithm on $E_{\rm II}$.
The function $D_{\rm II}$ is analytic and nonzero off
$\Gamma_1\cup\overline{E_{\rm II}}$, and its boundary values satisfy
\[
 D_{{\rm II},+}=\mathfrak h D_{{\rm II},-}
 \quad\text{on }E_{\rm II},
 \qquad
 D_{{\rm II},+}D_{{\rm II},-}=1
 \quad\text{on }\dot\Gamma_1.
\]
The first relation follows from the Plemelj formula. For the second,
the integral in~\eqref{eq:sii-D} has the same boundary values on
both sides of $\dot\Gamma_1$, while $l_{1,+}=-l_{1,-}$ there. On $E_{\rm II}$, the first relation cancels the diagonal factor
in~\eqref{eq:sector-ii-factorization}, leaving the product of the
two conjugated triangular factors.

To check the normalization at infinity, note that $E_{\rm II}$ is
bounded, so
\[
 \frac{1}{\mu-\lambda}
 =-\frac{1}{\lambda}+\ord(\lambda^{-2}),
 \qquad \lambda\to\infty,
\]
uniformly for $\mu\in E_{\rm II}$. The term $-1/\lambda$ makes
no contribution to the integral in~\eqref{eq:sii-D}, since
\[
 \int_{E_{\rm II}}\frac{\log\mathfrak h(\mu)}{l_1(\mu)}\,\dd\mu=0.
\]
Indeed, $\mathfrak h$ is even and $l_1$ is odd on $\dot\Sigma_1$,
so the integrals over $(-s_2,-s_1)$ and $(s_1,s_2)$ cancel.
Thus the integral in~\eqref{eq:sii-D} is $\ord(\lambda^{-2})$.
Since $l_1(\lambda)\sim\lambda$, the exponent is
$\ord(\lambda^{-1})$, which gives
$D_{\rm II}(\lambda)=1+\ord(\lambda^{-1})$.

For fixed $(\widetilde y,t)$ with $\widetilde y/t\in K$, the matrix
$N^{(0)}$ satisfies the following RH problem.

\begin{enumerate}[(i)]
\item \emph{Analyticity and normalization.}
The matrix $N^{(0)}$ is analytic in $\mathbb C\setminus\R$ and
satisfies
\[
 N^{(0)}(\lambda)=I+\ord(\lambda^{-1}),
 \qquad \lambda\to\infty.
\]
Its boundary values are continuous away from the branch points
$\pm A_1^{-1},\pm A_2^{-1}$ and the stationary points
$s\in\mathcal S$. It is bounded at $0_+$ and $0_-$. 

\item \emph{Jump relation.}
On the real axis, oriented from left to right,
\[
 N^{(0)}_+(\lambda)=N^{(0)}_-(\lambda)J^{(0)}(\lambda),
 \qquad
 J^{(0)}
 =D_{{\rm II},-}^{-\sigma_3}\,\widehat G_{\rm L}\,
  D_{{\rm II},+}^{\sigma_3}.
\]
Substitution of~\eqref{eq:rh-jump-left} gives
\[
 J^{(0)}(\lambda)=
 \begin{cases}
 \begin{pmatrix}
  1 & -\widetilde{\mathfrak r}\,D_{\rm II}^{-2}\e^{-\ii t g}\\
  \overline{\widetilde{\mathfrak r}}\,D_{\rm II}^{2}\e^{\ii t g}
    & \mathfrak h
 \end{pmatrix},
 & \lambda\in\dot\Sigma_1\setminus\overline{E_{\rm II}},\\[5mm]
 \begin{pmatrix}
  \mathfrak h &
  -\dfrac{\widetilde{\mathfrak r}\,\e^{-\ii t g}}
          {D_{{\rm II},-}D_{{\rm II},+}}\\[2mm]
  \overline{\widetilde{\mathfrak r}}\,
       D_{{\rm II},-}D_{{\rm II},+}\e^{\ii t g} & 1
 \end{pmatrix},
 & \lambda\in E_{\rm II},\\[5mm]
 -\ii\begin{pmatrix}
  0&1\\
  1&D_{{\rm II},-}^{2}\omega
 \end{pmatrix},
 & \lambda\in\dot\Sigma_0,\\[4mm]
 -\ii\sigma_1,
 & \lambda\in\dot\Gamma_2,
 \end{cases}
\]
where $\omega(\lambda)=\widetilde{\mathfrak r}(\lambda)
\e^{-\ii t g_+(\lambda)}$ as in~\eqref{eq:si-mixed}.

\item \emph{Behavior at the stationary points.}
For each $s\in\mathcal S$, $N^{(0)}(\lambda)$ is bounded as
$\lambda\to s$ from either half-plane. Indeed,
$N^{(0)}D_{\rm II}^{-\sigma_3}=\widehat{\widetilde N}$ has finite
one-sided limits at $s$, an interior point of $\dot\Sigma_1$.
The logarithmic term in $\log D_{\rm II}$ is a purely imaginary
multiple of $\log(s-\lambda)$, so its real part depends only on
the bounded angle $\arg(s-\lambda)$. Hence $D_{\rm II}$ and
$D_{\rm II}^{-1}$ are bounded near $s$, and so is $N^{(0)}$.

\item \emph{Behavior at $\pm A_1^{-1}$.}
At $\lambda_\ast=\pm A_1^{-1}$, the integral
in~\eqref{eq:sii-D} is analytic and $l_1(\lambda)\to0$. Hence
$D_{\rm II}(\lambda)=1+\ord(l_1(\lambda))$, and the branch-point
bound for the left RH problem gives
\[
 N^{(0)}(\lambda)=\ord\bigl(|\lambda-\lambda_\ast|^{-1/4}\bigr),
 \qquad \lambda\to\lambda_\ast .
\]

\item \emph{Behavior at $\pm A_2^{-1}$.}
Let $\lambda_\ast=\pm A_2^{-1}$.
The upper and lower boundary values of $D_{\rm II}$ extend
holomorphically to $\lambda_\ast$ from their respective sides and
are nonzero there. Thus the behavior of $N^{(0)}$ at these two
branch points is determined by the coefficient $\gamma_2$ in the
threshold expansion of $c_{11}$.

\begin{itemize}
\item \emph{Generic case $(\gamma_2\ne0)$.}
Both columns of $N^{(0)}(\lambda)$ are bounded as
$\lambda\to\lambda_\ast$ from either half-plane.

\item \emph{Simple resonance $(\gamma_2=0)$.}
In this case
\[
 N^{(0)}(\lambda)=\ord\bigl(|\lambda-\lambda_\ast|^{-1/2}\bigr),
 \qquad \lambda\to\lambda_\ast.
\]
The column conditions are more precise. As $\lambda\to\lambda_\ast$
along $\dot\Sigma_0$, the first column of $N^{(0)}_+$ and the
second column of $N^{(0)}_-$ are bounded. For the other two
columns, \eqref{eq:rh-resonant-columns} gives
\[
 \begin{aligned}
 \bigl(N^{(0)}_+\bigr)^{(2)}
 -\frac{\widehat\tau_{\lambda_\ast,+}}
        {D_{{\rm II},+}(\lambda_\ast)^2\,l_2(\lambda_+)}
  \bigl(N^{(0)}_+\bigr)^{(1)}
 &=\ord(1),\\[2mm]
 \bigl(N^{(0)}_-\bigr)^{(1)}
 -\frac{\widehat\tau_{\lambda_\ast,-}\,
         D_{{\rm II},-}(\lambda_\ast)^2}{l_2(\lambda_-)}
  \bigl(N^{(0)}_-\bigr)^{(2)}
 &=\ord(1).
 \end{aligned}
\]
Indeed, right multiplication by $D_{{\rm II},\pm}^{\sigma_3}$
multiplies the first column by $D_{{\rm II},\pm}$ and the second
by $D_{{\rm II},\pm}^{-1}$. In the two coefficients above we may
evaluate these factors at $\lambda_\ast$, since their variations
are $\ord(|\lambda-\lambda_\ast|)$ and $l_2(\lambda_\pm)$
vanishes to square-root order.
\end{itemize}
\end{enumerate}

For the reconstruction at $0_+$, the substitution $\mu\mapsto-\mu$
in~\eqref{eq:sii-D} shows that the integral is even in $\lambda$
near zero. The upper branch of $l_1$ is also even there, with
$l_1(0_+)=\ii/A_1$. Consequently,
\begin{equation}\label{eq:sii-D0}
 D_0(\widetilde\zeta)=D_{\rm II}(0_+)
 =\exp\!\left\{
   \frac{1}{2\pi A_1}
   \int_{E_{\rm II}}
   \frac{\log\mathfrak h(\mu)}{\mu l_1(\mu)}\,\dd\mu
 \right\}>0,
 \qquad D_{\rm II}'(0_+)=0.
\end{equation}

\smallskip\noindent\textit{Opening the lenses.}\enspace
On $\dot\Sigma_1\setminus\mathcal S$, we write the jump of
$N^{(0)}$ as $J^{(0)}=B_-B_+$. The order of the factors is chosen
so that $B_-$ can be moved below the real axis and $B_+$ above it.
In the following table, $U(\cdot)$ and $L(\cdot)$ denote upper and
lower triangular matrices with ones on the diagonal. Their arguments
give the $(1,2)$ and $(2,1)$ entries, respectively.

Applying the scalar conjugation~\eqref{eq:sii-D} to the
factorizations~\eqref{eq:sector-ii-factorization_1}
and~\eqref{eq:sector-ii-factorization} gives
\begin{equation}\label{eq:sii-lens-factors}
\renewcommand{\arraystretch}{1.6}
\begin{array}{c|cc}
 & B_- & B_+\\ \hline
 g'<0 &
 L\!\left(\overline{\widetilde{\mathfrak r}}\,
          D_{\rm II}^{2}\e^{\ii t g}\right) &
 U\!\left(-\widetilde{\mathfrak r}\,
          D_{\rm II}^{-2}\e^{-\ii t g}\right)\\[1mm]
 g'>0 &
 U\!\left(-\dfrac{\widetilde{\mathfrak r}}
                 {\mathfrak h D_{{\rm II},-}^{2}}\,
          \e^{-\ii t g}\right) &
 L\!\left(\dfrac{\overline{\widetilde{\mathfrak r}}\,
                       D_{{\rm II},+}^{2}}
                      {\mathfrak h}\,
          \e^{\ii t g}\right).
\end{array}
\end{equation}
The first row corresponds to $\dot\Sigma_1\setminus\overline{E_{\rm II}}$,
where $g'<0$ and $D_{\rm II}$ has the same boundary value on both
sides of the real axis. The second row corresponds to $E_{\rm II}$,
where $g'>0$. In the factorization~\eqref{eq:sector-ii-factorization},
the upper triangular factor lies to the left of the diagonal matrix
and the lower triangular factor to its right. Thus $B_-$ is obtained
by multiplying the $(1,2)$ entry of the upper factor by
$D_{{\rm II},-}^{-2}$, and $B_+$ by multiplying the $(2,1)$ entry
of the lower factor by $D_{{\rm II},+}^{2}$.

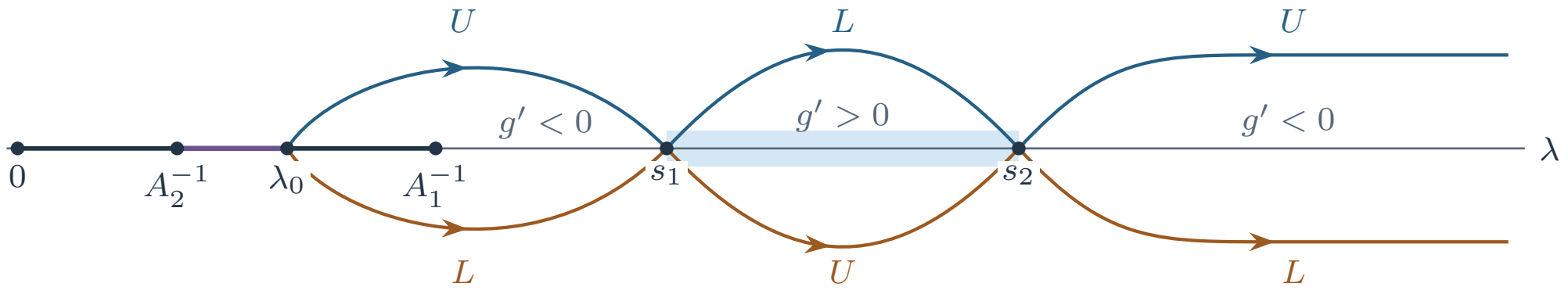
\begin{figure}[htbp]
\centering
\begin{tikzpicture}[x=.93cm,y=1cm,font=\footnotesize]
 \fill[rhII] (6.2,-.15) rectangle (9.4,.15);
 \draw[rh real] (.2,0)--(14,0);
 \draw[rhInk,line width=1.1pt] (.3,0)--(1.75,0);
 \draw[rhViolet,line width=1.25pt] (1.75,0)--(2.75,0);
 \draw[rhInk,line width=1.1pt] (2.75,0)--(4.10,0);

 \foreach \yy/\col in {1/rhBlue,-1/rhAmber}{
  \begin{scope}[yscale=\yy]
   \draw[\col,rh lip,rh mid arrow=.48] (2.75,0)
      .. controls (3.17,.62) and (4.98,1.16) .. (6.2,0);
   \draw[\col,rh lip,rh mid arrow=.47] (6.2,0)
      .. controls (7.32,1.12) and (8.30,1.10) .. (9.4,0);
   \draw[\col,rh lip,rh mid arrow=.55] (9.4,0)
      .. controls (10.22,.82) and (10.65,.79) .. (11.8,.79)
      --(13.85,.79);
  \end{scope}}

 \foreach \xx/\lab in
     {.3/{0},1.75/{A_2^{-1}},2.75/{\lambda_0},
      4.10/{A_1^{-1}},6.2/{s_1},9.4/{s_2}}{
   \node[rh dot] at (\xx,0){};
   \node[rh label,below=2pt,fill=white,inner sep=1pt]
        at (\xx,-.03){$\lab$};}

 \foreach \xx/\up/\lo in {4.35/U/L,7.8/L/U,11.9/U/L}{
   \node[rh label,text=rhBlue]  at (\xx,1.08){$\up$};
   \node[rh label,text=rhAmber] at (\xx,-1.04){$\lo$};}

 \node[rh label,text=rhMuted] at (5.10,.22){$g'<0$};
 \node[rh label,text=rhMuted] at (7.80,.28){$g'>0$};
 \node[rh label,text=rhMuted] at (11.85,.24){$g'<0$};
 \node[rh label,right] at (14,0){$\lambda$};
\end{tikzpicture}
\caption{Opening the lenses in sector~II on the positive half of
the real axis. The upper contours carry $B_+$ and the lower contours
carry $B_-$. The labels $U$ and $L$ identify the triangular factors
in~\eqref{eq:sii-lens-factors}. The violet interval
$(A_2^{-1},\lambda_0)$ carries the remaining nonconstant real jump.
The black intervals $(0,A_2^{-1})$ and $(\lambda_0,A_1^{-1})$
carry the jump $-\ii\sigma_1$. Reflection across the imaginary
axis gives the contours on the negative side, again oriented
from left to right.}
\label{fig:sii-lenses}
\end{figure}

We continue $B_-$ into the lower lens and $B_+$ into the upper
lens, using $\overline{\widetilde{\mathfrak r}(\bar\lambda)}$
for the continuation of the conjugate reflection coefficient.
Where $g'<0$, the upper contour lies in $\Im g<0$ and the lower
contour in $\Im g>0$. Thus $\e^{-\ii t g}$ decays on the upper
contour and $\e^{\ii t g}$ on the lower one. Where $g'>0$, the
signs are reversed, so $\e^{\ii t g}$ decays on the upper contour
and $\e^{-\ii t g}$ on the lower one. The contours meet at the
stationary points, as shown in Figure~\ref{fig:sii-lenses}.

Near $\pm A_1^{-1}$ we use the continuation from sector~I.
The upper and lower contours pass around each branch point and
meet the real axis at $\pm\lambda_0$, with
$A_2^{-1}<\lambda_0<A_1^{-1}$. These portions of the contours
can be chosen independently of $\widetilde\zeta\in K$. Indeed,
in the local variable $k_1=A_1l_1$,
\[
 g(\lambda)
 =(\widetilde\zeta-2A_1^2)k_1+\ord(k_1^3),
\]
and the coefficient of $k_1$ is bounded above by a strictly
negative constant on $K$. Moreover, the integral in~\eqref{eq:sii-D}
is analytic near both branch points, so
$D_{\rm II}(\lambda)=1+\ord(l_1(\lambda))$ there.

On $\lambda_0<|\lambda|<A_1^{-1}$, let $B_+$ and $B_-$ denote
the boundary values obtained by continuing the first row
of~\eqref{eq:sii-lens-factors} through the upper and lower
half-planes, respectively. The identity~\eqref{eq:si-band-identity}
and the relation $D_{{\rm II},-}D_{{\rm II},+}=1$ give
\[
 J^{(0)}=B_-(-\ii\sigma_1)B_+,
 \qquad \lambda_0<|\lambda|<A_1^{-1}.
\]
We now define
\begin{equation}\label{eq:sii-open}
 N^{(1)}(\lambda)=
 \begin{cases}
  N^{(0)}(\lambda)B_+(\lambda)^{-1},
       & \lambda\text{ in an upper lens},\\
  N^{(0)}(\lambda)B_-(\lambda),
       & \lambda\text{ in a lower lens},\\
  N^{(0)}(\lambda), & \text{elsewhere}.
 \end{cases}
\end{equation}
On a real interval enclosed by the lenses, the jump becomes
$B_-^{-1}J^{(0)}B_+^{-1}$. It is therefore $I$ on
$\dot\Sigma_1\setminus\mathcal S$ and $-\ii\sigma_1$ on
$\lambda_0<|\lambda|<A_1^{-1}$. In particular, the exterior
real intervals can be removed from the jump contour.

For fixed $(\widetilde y,t)$ with $\widetilde y/t\in K$, the
matrix $N^{(1)}$ satisfies the following RH problem.

\begin{enumerate}[(i)]
\item \emph{Analyticity and normalization.}
The matrix $N^{(1)}$ is analytic off the cut $\Gamma_1$ and the
upper and lower lens contours. It has no poles and satisfies
\[
 N^{(1)}(\lambda)=I+\ord(\lambda^{-1}),
 \qquad \lambda\to\infty.
\]
Near $0_\pm$ it coincides with $N^{(0)}$ and is bounded.

\item \emph{Jump relation.}
Orient the cut and all lens contours from left to right.
The boundary values satisfy
\[
 N^{(1)}_+(\lambda)=N^{(1)}_-(\lambda)J^{(1)}(\lambda),
\]
where
\[
 J^{(1)}(\lambda)=
 \begin{cases}
  B_+(\lambda),
    & \lambda\text{ on an upper lens contour},\\[1mm]
  B_-(\lambda),
    & \lambda\text{ on a lower lens contour},\\[2mm]
  -\ii\begin{pmatrix}
       0&1\\
       1&D_{{\rm II},-}(\lambda)^2\omega(\lambda)
      \end{pmatrix},
    & A_2^{-1}<|\lambda|<\lambda_0,\quad \lambda\in\R,\\[4mm]
  -\ii\sigma_1,
    & \lambda\in\dot\Gamma_2
      \ \text{or}\ \lambda_0<|\lambda|<A_1^{-1},\quad \lambda\in\R.
 \end{cases}
\]
Here $\omega(\lambda)=\widetilde{\mathfrak r}(\lambda)
\e^{-\ii t g_+(\lambda)}$ as in~\eqref{eq:si-mixed}.

\item \emph{Behavior at the stationary points.}
At each stationary point $s\in\mathcal S$, $N^{(1)}(\lambda)$
remains bounded as $\lambda\to s$ within any of the regions
between the lens contours. Indeed, $N^{(0)}$ is bounded there,
and the factors in~\eqref{eq:sii-open} are bounded for fixed $t$
because $D_{\rm II}^{\pm1}$ are bounded and $\mathfrak h(s)>0$.
At $\pm\lambda_0$, $N^{(1)}$ has finite limits from each of the
adjoining regions.

\item \emph{Behavior at the branch points.}
At $\lambda_\ast=\pm A_1^{-1}$, the continued triangular factors
are bounded, so $N^{(1)}$ satisfies the same fourth-root bound
as $N^{(0)}$,
\[
 N^{(1)}(\lambda)=\ord\bigl(|\lambda-\lambda_\ast|^{-1/4}\bigr),
 \qquad \lambda\to\lambda_\ast.
\]

At $\lambda_\ast=\pm A_2^{-1}$, the lenses lie outside a
neighborhood of the branch point. Hence $N^{(1)}=N^{(0)}$
there, and the two endpoint cases are as follows.
\begin{itemize}
\item \emph{Generic case $(\gamma_2\ne0)$.}
Both columns of $N^{(1)}$ are bounded as $\lambda\to\lambda_\ast$
from either half-plane.

\item \emph{Simple resonance $(\gamma_2=0)$.}
The matrix satisfies
$N^{(1)}(\lambda)=\ord(|\lambda-\lambda_\ast|^{-1/2})$.
Along $\dot\Sigma_0$, the first column of $N^{(1)}_+$ and the
second column of $N^{(1)}_-$ are bounded. The other two columns
satisfy the same relations as for $N^{(0)}$, namely
\eqref{eq:rh-resonant-columns} with the upper and lower coefficients
replaced by
\[
 D_{{\rm II},+}(\lambda_\ast)^{-2}\widehat\tau_{\lambda_\ast,+},
 \qquad
 D_{{\rm II},-}(\lambda_\ast)^2\widehat\tau_{\lambda_\ast,-},
\]
respectively.
\end{itemize}
\end{enumerate}

\smallskip\noindent\textit{The outer model and the fixed endpoints.}\enspace
On $(-A_2^{-1},A_2^{-1})$, the jump of $N^{(1)}$ is
$-\ii\sigma_1$. On $(\lambda_0,A_1^{-1})$ and $(-A_1^{-1},-\lambda_0)$, the
factorization $J^{(0)}=B_-(-\ii\sigma_1)B_+$ gives
$J^{(1)}=-\ii\sigma_1$ exactly after opening the lenses.

On $(A_2^{-1},\lambda_0)$ and $(-\lambda_0,-A_2^{-1})$,
the jump is
\[
 J^{(1)}(\lambda)
 =-\ii\begin{pmatrix}
  0&1\\
  1&D_{{\rm II},-}(\lambda)^2\omega(\lambda)
 \end{pmatrix},
 \qquad
 \omega(\lambda)=\widetilde{\mathfrak r}(\lambda)\,
                  \e^{-\ii t g_+(\lambda)}.
\]
By~\eqref{eq:si-mixed}, the coefficient of $-t$ in the real
exponential is
\[
 A_1\sqrt{A_1^{-2}-\lambda^2}
       \left(\frac{2}{\lambda^2}-\widetilde\zeta\right).
\]
Since $\lambda_0<A_1^{-1}$ and $\max K<0$, the exponential
in~\eqref{eq:si-mixed} decays uniformly on these intervals for
$\widetilde\zeta\in K$. Hence, at each fixed $\lambda$ in either
interval, $J^{(1)}(\lambda)\to-\ii\sigma_1$ as $t\to\infty$.

Therefore, the limiting jump is $-\ii\sigma_1$ on $\dot\Gamma_1$.
Since the lens jumps tend to $I$ away from the stationary points,
the outer
RH problem  has the constant jump $-\ii\sigma_1$ on
$\dot\Gamma_1$, and its solution normalized at infinity is the
matrix $H$ in~\eqref{eq:si-outer}.

Near each outer branch point $\lambda_\ast=\pm A_1^{-1}$, the
jumps of $N^{(1)}$ and $H$ agree exactly. Hence $N^{(1)}H^{-1}$
is holomorphic in a punctured neighborhood of $\lambda_\ast$.
Both $N^{(1)}$ and $H^{-1}$ are
$\ord(|\lambda-\lambda_\ast|^{-1/4})$, so their product is
$\ord(|\lambda-\lambda_\ast|^{-1/2})$. This bound rules out
negative powers in its Laurent expansion. The singularity is
therefore removable.

At the inner branch points $\lambda_\ast=\pm A_2^{-1}$, we use
the local construction of~\eqref{eq:si-local-cauchy}, replacing the density $\chi\omega$ by
$\chi D_{{\rm II},-}^2\omega$. Take small disjoint disks about
these points, away from zero and the lens contours. In each disk,
choose a smooth cutoff $\chi$ equal to one near its center and
supported strictly inside the disk. Set
\[
 \Phi(\lambda)
 =\frac{1}{2\pi\ii}\int_{\dot\Sigma_0}
   \frac{\chi(\mu)D_{{\rm II},-}(\mu)^2\omega(\mu)}
        {\mu-\lambda}\,\dd\mu,
 \qquad
 P(\lambda)=
 \begin{cases}
  H(\lambda)(I+\Phi(\lambda)E_{12}),&\Im\lambda>0,\\
  H(\lambda)(I+\Phi(\lambda)E_{21}),&\Im\lambda<0.
 \end{cases}
\]
The integral is oriented from left to right. By the Plemelj
formula, $\Phi_+-\Phi_-=\chi D_{{\rm II},-}^2\omega$ on the
mixed part of the diameter and $\Phi_+-\Phi_-=0$ on the central
part. Thus $P$ has exactly the jump of $N^{(1)}$ near the center,
where $\chi=1$. It follows that $N^{(1)}P^{-1}$ is holomorphic
in a punctured neighborhood of $\lambda_\ast$.

The factor $D_{{\rm II},-}^2$ extends holomorphically from below
and is nonzero at $\lambda_\ast$. Multiplication by this factor
preserves the leading power of the Cauchy density at the endpoint.
The estimates of Section~\ref{subsubsec:si-reciprocal} therefore
give the following two cases for fixed $t$.

\begin{itemize}
\item \emph{Generic case $(\gamma_2\ne0)$.}
The density is $\ord(|\mu-\lambda_\ast|^{1/2})$ near the endpoint,
and its Cauchy transform $\Phi$ is bounded there. Hence $P^{-1}$
is bounded. Since $N^{(1)}$ is also bounded in the generic case,
the singularity of $N^{(1)}P^{-1}$ is removable.

\item \emph{Simple resonance $(\gamma_2=0)$.}
The density is $\ord(|\mu-\lambda_\ast|^{-1/2})$, and
$\Phi(\lambda)=\ord(|\lambda-\lambda_\ast|^{-1/2})$.
Both $N^{(1)}$ and $P^{-1}$ satisfy this latter bound, so
$N^{(1)}P^{-1}$ has at most a simple pole at $\lambda_\ast$.

To rule out the pole, approach $\lambda_\ast$ along the upper
side of the mixed interval. The first column of $P_+$ is the
first column of $H_+$ and is therefore bounded. The first column
of $N^{(1)}_+=N^{(0)}_+$ is also bounded by the resonant column
condition~\eqref{eq:rh-resonant-columns}. Since $\det P=1$, the
adjugate formula pairs the first column of each matrix with
entries of the second column of the other. Each entry of
$N^{(1)}_+P_+^{-1}$ is therefore
$\ord(|\lambda-\lambda_\ast|^{-1/2})$ along this interval.
Consequently $(\lambda-\lambda_\ast)N^{(1)}P^{-1}\to0$ along
this approach. Its residue is zero, so the singularity is removable.
\end{itemize}

In both cases the cutoff density is integrable, and the exponential
bound above gives
\[
 \int_{\dot\Sigma_0}
 \bigl|\chi(\mu)D_{{\rm II},-}(\mu)^2\omega(\mu)\bigr|\,\dd\mu
 =\ord(\e^{-c_Kt})
\]
for some $c_K>0$, uniformly for $\widetilde\zeta\in K$. On the
boundary of either disk, the Cauchy kernel is bounded because the
circle is a positive distance from $\operatorname{supp}\chi$.
Thus $\Phi=\ord(\e^{-c_Kt})$ there, and the local matrix matches
the outer matrix to exponential accuracy,
\[
 P(\lambda)H(\lambda)^{-1}=I+\ord(\e^{-c_Kt}).
\]

\subsection{The local RH problem at a stationary point}
\label{subsec:sii-local}

In sector~II the left phase has four simple stationary points,
$\pm s_1$ and $\pm s_2$, where $0<s_1<s_2$ are the positive roots
given by~\eqref{eq:signature-roots}. On the parts of the lens
contours that stay a fixed positive distance from all four points,
the exponential factors in~\eqref{eq:sii-lens-factors} decay
uniformly as $t\to\infty$ for $\widetilde\zeta\in K$. Near each
stationary point the phase varies quadratically, so at distances
of order $t^{-1/2}$ its variation is of order $t^{-1}$. The
exponential factors therefore remain of order one on this scale.

We therefore use the parabolic-cylinder model to construct a local
approximation to $N^{(1)}$ in a disk about each of the four stationary
points. On the boundary of each disk, we match the local approximation
to the outer matrix $H$ given by~\eqref{eq:si-outer}.

\smallskip\noindent\textit{The local coordinate and the lens contours.}\enspace On the portions of the lens contours that stay a fixed positive
distance from the four stationary points, the jump matrix of
$N^{(1)}$ tends exponentially to $I$ as $t\to\infty$. As a contour
approaches $s\in\mathcal S$, the decay rate tends to zero because
$g(s)$ is real. Since $g'(s)=0$ and $g''(s)\ne0$, we have
\[
 g(\lambda)-g(s)
 =\frac12 g''(s)(\lambda-s)^2+\ord(|\lambda-s|^3).
\]
Thus, when $|\lambda-s|=\ord(t^{-1/2})$, the quantity
$t(g(\lambda)-g(s))$ remains bounded, and the off-diagonal entries
of the lens jumps can remain of order one. To determine their
contribution, we construct a local RH model in a disk about each
stationary point and match it to the outer matrix $H$ on the
boundary of the disk. The quadratic term in the phase leads to
the parabolic-cylinder model.

As $\widetilde\zeta$ varies in $K$, the four stationary points stay
uniformly separated from one another and from the cut $\Gamma_1$.
We may therefore choose disjoint disks around them with a common
fixed radius small enough to avoid the cut. We describe the local
construction in the disk centered at an arbitrary $s\in\mathcal S$.

Two features of the jump near $s$ enter the local construction.
The sign of $g''(s;\widetilde\zeta)$ determines which exponential
decays on each lens contour, and the endpoint value $\mathfrak h(s)$
determines the local behavior of $D_{\rm II}$. We set
\[
 \epsilon_s=\operatorname{sgn}\bigl(g''(s;\widetilde\zeta)\bigr),
 \qquad
 \nu_s=-\frac{1}{2\pi}\log\mathfrak h(s).
\]
Thus $\epsilon_s=1$ at a local minimum of $g$ and $\epsilon_s=-1$
at a local maximum. Since $0<\mathfrak h(s)\le1$ and
$\mathfrak h(s)$ is bounded away from zero for
$\widetilde\zeta\in K$, the parameters $\nu_s$ are nonnegative
and uniformly bounded.

We first choose a local variable in which the phase is exactly
quadratic. Define
\begin{equation}\label{eq:sii-morse}
 f_s(\lambda)
 =(\lambda-s)
  \left[
   \frac{2\epsilon_s\bigl(g(\lambda;\widetilde\zeta)
                         -g(s;\widetilde\zeta)\bigr)}
        {(\lambda-s)^2}
  \right]^{1/2},
 \qquad
 k=\sqrt t\,f_s(\lambda).
\end{equation}
Since $g'(s;\widetilde\zeta)=0$, the quotient in brackets extends
analytically to $\lambda=s$, where its value is
$|g''(s;\widetilde\zeta)|>0$. We choose its square root to be
positive at $s$. Then $f_s(z)^2=2\epsilon_s\bigl(g(z;\widetilde\zeta)-g(s;\widetilde\zeta)\bigr)$, $f_s(s)=0$, and
$f_s'(s)=\sqrt{|g''(s;\widetilde\zeta)|}>0$, so $f_s$ is a local
coordinate that preserves the orientation of the real axis.

Indeed, since $g'(s;\widetilde\zeta)=0$, Taylor expansion at $s$ gives
\[
 g(\lambda;\widetilde\zeta)-g(s;\widetilde\zeta)
 =\frac12 g''(s;\widetilde\zeta)(\lambda-s)^2
  +\ord(|\lambda-s|^3).
\]
Now $f_s(s)=0$, so by~\eqref{eq:sii-morse},
\[
 f_s'(s)
 =\lim_{\lambda\to s}\frac{f_s(\lambda)}{\lambda-s}
 =\lim_{\lambda\to s}
  \left[
   \frac{2\epsilon_s\bigl(g(\lambda;\widetilde\zeta)
                         -g(s;\widetilde\zeta)\bigr)}
        {(\lambda-s)^2}
  \right]^{1/2}
 =\sqrt{|g''(s;\widetilde\zeta)|}.
\]

Squaring $k=\sqrt{t}\,f_s(\lambda)$ and using~\eqref{eq:sii-morse},
we obtain
\[
 k^2=t\,f_s(\lambda)^2
 =2\epsilon_s\bigl(g(\lambda;\widetilde\zeta)
                  -g(s;\widetilde\zeta)\bigr)\,t.
\]
Since $\epsilon_s^2=1$, it follows that
\[
 g(\lambda;\widetilde\zeta)\,t
 =g(s;\widetilde\zeta)\,t+\frac{\epsilon_s k^2}{2}.
\]
Thus the exponential factors in the jump matrix take the form
\[
 \e^{\pm\ii g(\lambda;\widetilde\zeta)\,t}
 =\e^{\pm\ii g(s;\widetilde\zeta)\,t}\,
  \e^{\pm\ii\epsilon_s k^2/2}.
\]
The first factor is independent of $\lambda$ and has modulus one
because $g(s;\widetilde\zeta)$ is real. The second factor determines
the decay along each lens contour.

Since $f_s(s)=0$ and $f_s'(s)>0$, we have
\[
 k=\sqrt{t}\,f_s(\lambda)
   =\sqrt{t}\,(\lambda-s)
     \left(f_s'(s)+\ord(|\lambda-s|)\right).
\]
Thus, when $|\lambda-s|=\ord(t^{-1/2})$, multiplication by
$\sqrt{t}$ gives $k=\ord(1)$. This allows us to study the shrinking
neighborhood of $s$ on a fixed scale in the $k$-plane.

To describe how each exponential varies near $s$, we divide it
by its value at $s$. The exact phase identity then gives
\[
 \frac{\e^{\pm\ii g(\lambda;\widetilde\zeta)\,t}}
      {\e^{\pm\ii g(s;\widetilde\zeta)\,t}}
 =\e^{\pm\ii\epsilon_s k^2/2}.
\]
Since the denominator has modulus one, the quadratic exponential
on the right determines the decay along each local contour.

Inside the disk, we choose the four lens arcs so that in the
$k$-plane they lie on the rays
\[
 \arg k=\frac{\pi}{4},\quad \frac{3\pi}{4},\quad
        -\frac{3\pi}{4},\quad -\frac{\pi}{4}.
\]
On the first and third rays, $k^2=\ii|k|^2$, so
$\e^{\ii k^2/2}=\e^{-|k|^2/2}$. On the second and fourth rays,
$k^2=-\ii|k|^2$, so $\e^{-\ii k^2/2}=\e^{-|k|^2/2}$.
Thus each triangular factor in~\eqref{eq:sii-lens-factors} lies
on a ray where its exponential decays. The sign $\epsilon_s$
determines whether this factor contains $\e^{\ii t g}$ or
$\e^{-\ii t g}$.

\begin{figure}[htbp]
\centering
\providecolor{rhInk}{HTML}{243447}
\providecolor{rhMuted}{HTML}{55677A}
\providecolor{rhBlue}{HTML}{255F85}
\providecolor{rhAmber}{HTML}{9C5920}
\providecolor{rhTeal}{HTML}{206F65}
\begin{tikzpicture}[
  x=1cm,y=1cm,line cap=round,line join=round,
  every node/.style={font=\footnotesize,inner sep=1.3pt,text=rhInk},
  lens lip/.style={line width=.90pt},
  lens arrow/.style={postaction={decorate},decoration={markings,
    mark=at position #1 with {\arrow{Stealth[length=1.7mm,width=1.25mm]}}}},
  local disk/.style={draw=rhTeal,fill=rhTeal!4!white,line width=.62pt,
    dash pattern=on 2.9pt off 2.1pt},
  stationary/.style={circle,fill=rhInk,inner sep=0pt,minimum size=3.35pt}]
  \draw[local disk] (5.008,0.000) circle[radius=1.164cm];
  \draw[local disk] (9.991,0.000) circle[radius=1.164cm];
  \draw[rhMuted,line width=.48pt,-{Stealth[length=1.7mm]}]
    (0,0) -- (14.650,0) node[right] {$\lambda$};

  \foreach \flip/\lipcolor in {1/rhBlue,-1/rhAmber}{
  \begin{scope}[yscale=\flip]
    \draw[lens lip,\lipcolor] (1.018,0.000)
      .. controls (1.407,1.188) and (3.321,1.041) .. (4.059,0.674);
    \draw[lens lip,\lipcolor, lens arrow=.54] (4.059,0.674)
      .. controls (4.235,0.587) and (4.403,0.487) .. (4.562,0.374)
      .. controls (4.721,0.262) and (4.870,0.137) .. (5.008,0.000);
    \draw[lens lip,\lipcolor, lens arrow=.54] (5.008,0.000)
      .. controls (5.145,0.137) and (5.270,0.287) .. (5.379,0.449)
      .. controls (5.487,0.610) and (5.580,0.784) .. (5.653,0.969);
    \draw[lens lip,\lipcolor] (5.653,0.969)
      .. controls (6.061,2.007) and (8.334,1.636) .. (9.163,0.819);
    \draw[lens lip,\lipcolor, lens arrow=.54] (9.163,0.819)
      .. controls (9.302,0.682) and (9.440,0.546) .. (9.578,0.410)
      .. controls (9.716,0.274) and (9.854,0.137) .. (9.991,0.000);
    \draw[lens lip,\lipcolor, lens arrow=.54] (9.991,0.000)
      .. controls (10.128,0.137) and (10.265,0.275) .. (10.400,0.414)
      .. controls (10.536,0.552) and (10.671,0.692) .. (10.805,0.832);
    \draw[lens lip,\lipcolor, lens arrow=.83] (10.805,0.832)
      .. controls (11.272,1.325) and (12.319,1.305) .. (13.046,1.305)
      .. controls (13.434,1.305) and (13.822,1.305) .. (14.210,1.305);
  \end{scope}}

  \node[stationary] at (1.018,0.000) {};
  \node[below left=1pt] at (1.018,0.000) {$\lambda_0$};
  \node[stationary] at (1.794,0.000) {};
  \node[below=1.9pt] at (1.794,0.000) {$A_1^{-1}$};
  \node[stationary] at (5.008,0.000) {};
  \node[below=3.2pt] at (5.008,0.000) {$s_1$};
  \node[stationary] at (9.991,0.000) {};
  \node[below=3.2pt] at (9.991,0.000) {$s_2$};

  \node[above,text=rhBlue] at (2.619,1.314) {$\mathrm{e}^{-\mathrm{i}g t}$};
  \node[below,text=rhAmber] at (2.619,-1.314) {$\mathrm{e}^{\mathrm{i}g t}$};
  \node[above,text=rhBlue] at (7.421,1.819) {$\mathrm{e}^{\mathrm{i}g t}$};
  \node[below,text=rhAmber] at (7.421,-1.819) {$\mathrm{e}^{-\mathrm{i}g t}$};
  \node[above,text=rhBlue] at (12.804,1.528) {$\mathrm{e}^{-\mathrm{i}g t}$};
  \node[below,text=rhAmber] at (12.804,-1.528) {$\mathrm{e}^{\mathrm{i}g t}$};
\end{tikzpicture}
\caption{Lens contours near the positive stationary points in sector~II,
shown for $\widetilde\zeta=-A_1^2/5$. The dashed circles bound the disks
about $s_1$ and $s_2$. In each disk, the four arcs map under
$k=\sqrt{t}\,f_s(\lambda)$ to the rays
$\arg k=\pm\pi/4,\,\pm3\pi/4$. The arrows give the orientation of the
lens contours. Reflection across the imaginary axis gives the contours
near $-s_1$ and $-s_2$, with the arrows again directed from left to right.}
\label{fig:sii-local-lenses}
\end{figure}
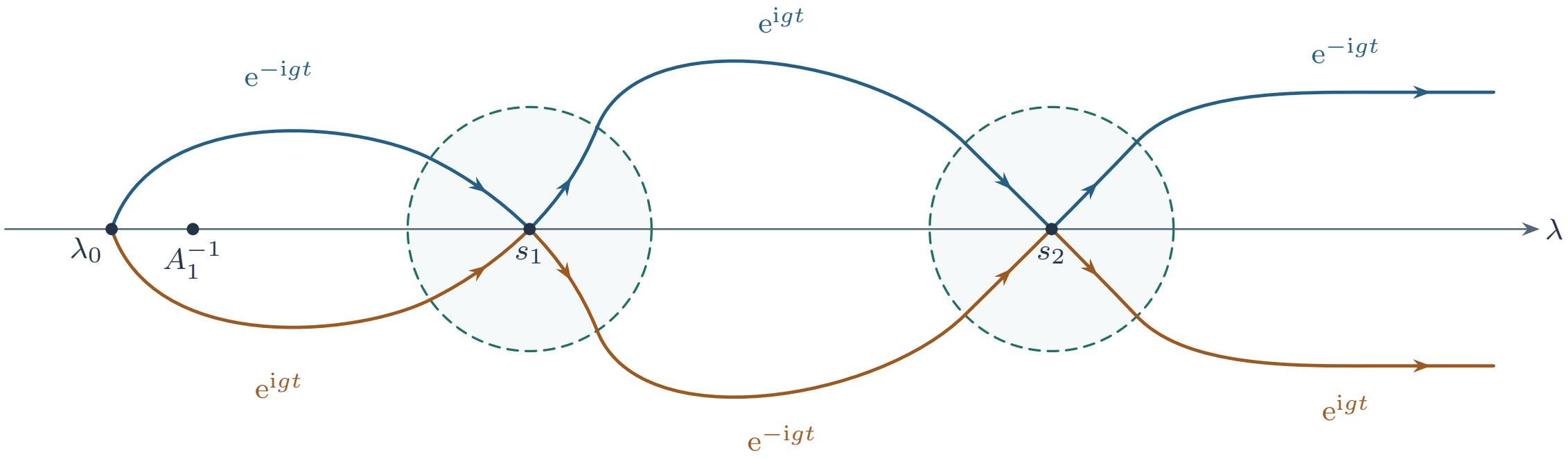

Outside the disks, we join the local arcs to form the upper and lower
lens contours shown in Figure~\ref{fig:sii-local-lenses}. On compact exterior intervals away
from the disks, $g'$ is bounded away from zero and has the sign
indicated in the figure. Near $\pm A_1^{-1}$ we use the contours
constructed above. At infinity,
\[
 g(\lambda;\widetilde\zeta)
 =A_1\widetilde\zeta\,\lambda+\ord(\lambda^{-1}).
\]
Since $\max K<0$, the upper and lower contours can be continued
at a fixed height above and below the real axis, respectively.
Along these horizontal tails the reflection coefficients are
$\ord(|\lambda|^{-2})$. Consequently, on the lens contours
outside the four disks,
\[
 J^{(1)}(\lambda)
 =I+\ord\!\left(\e^{-c_Kt}(1+|\lambda|)^{-2}\right)
\]
for some $c_K>0$, uniformly for $\widetilde\zeta\in K$.

\smallskip\noindent\textit{The scalar factor near $\pm s$.}\enspace
The local jumps in~\eqref{eq:sii-lens-factors} contain the powers
$D_{\rm II}^{\pm2}$. To express these jumps in the variable $k$,
we first determine the behavior of $D_{\rm II}$ near $s$. Since
$g'>0$ on $E_{\rm II}$, the interval with endpoint $s$ lies to
the right of $s$ when $\epsilon_s=1$ and to the left when
$\epsilon_s=-1$. In either case, $f_s'(s)>0$ gives
$-\epsilon_s f_s(\lambda)<0$ on this interval near $s$. Thus the
principal logarithm of $-\epsilon_s f_s(\lambda)$ has its cut
along the same interval as $D_{\rm II}$.

With the branch chosen above, $D_{\rm II}$ has the following
asymptotic expansion at the stationary point $s$:
\begin{equation}\label{eq:sii-Dlocal}
 D_{\rm II}(\lambda)
 =d_s\,\bigl(-\epsilon_s f_s(\lambda)\bigr)^{-\ii\epsilon_s\nu_s}
 \left[1+\ord\!\left(
   |\lambda-s|\bigl(1+|\log|\lambda-s||\bigr)
 \right)\right],
 \qquad \lambda\to s .
\end{equation}
Here $d_s$ is the common limit of
$D_{\rm II}(\lambda)\bigl(-\epsilon_s f_s(\lambda)\bigr)^{\ii\epsilon_s\nu_s}$
as $\lambda\to s$ from either half-plane.

Indeed, near $s$ the difference
\[
 \frac{1}{\mu-\lambda}
 \left(
   \frac{l_1(\lambda)}{l_1(\mu)}\log\mathfrak h(\mu)
   -\log\mathfrak h(\lambda)
 \right)
\]
is analytic at $\mu=\lambda$, where $\log\mathfrak h$ is continued
from its real values. The logarithmic term in~\eqref{eq:sii-D}
therefore comes from integrating $(\mu-\lambda)^{-1}$ with
coefficient $\log\mathfrak h(\lambda)/(2\pi\ii)$. When the
integration starts at $s$, its endpoint contribution is
$-\log(s-\lambda)$. When it ends at $s$, the contribution is
$\log(\lambda-s)$. Since $\log\mathfrak h(s)/(2\pi\ii)=\ii\nu_s$,
these two cases give the exponent $-\ii\epsilon_s\nu_s$
in~\eqref{eq:sii-Dlocal}.

Replacing $\log\mathfrak h(\lambda)$ by $\log\mathfrak h(s)$ in
the logarithmic term gives an error of the order displayed
in~\eqref{eq:sii-Dlocal}. Finally, $f_s(\lambda)/(\lambda-s)$
is analytic near $s$ and has positive value $f_s'(s)$ at $s$.
Thus replacing $\lambda-s$ by $f_s(\lambda)$ in the logarithm
adds an analytic term, whose value at $s$ is absorbed into $d_s$.
The estimate holds up to the lens contours, uniformly for
$\widetilde\zeta\in K$.

To compute $d_s$, let $I_s$ be the component of $E_{\rm II}$ with
endpoint $s$, and let $\lambda$ approach $s$ along the real axis
from outside $I_s$. On this side,
$-\epsilon_s f_s(\lambda)=|f_s(\lambda)|$, so~\eqref{eq:sii-Dlocal}
gives
\[
 d_s=\lim_{\lambda\to s}
 D_{\rm II}(\lambda)\,|f_s(\lambda)|^{\ii\epsilon_s\nu_s}.
\]

In the integral defining $D_{\rm II}$ in~\eqref{eq:sii-D}, we
subtract the endpoint value $\log\mathfrak h(s)/l_1(s)$ from the
density on $I_s$ and integrate the constant term separately.
Since $I_s$ has length $s_2-s_1$, we have
\[
 \int_{I_s}\frac{\dd\mu}{\mu-\lambda}
 =\epsilon_s\log\!\left(1+\frac{s_2-s_1}{|\lambda-s|}\right).
\]
The logarithmic term in this expression cancels in the limit
defining $d_s$. Indeed,
$l_1(\lambda)/l_1(s)=1+\ord(|\lambda-s|)$ and
$|f_s(\lambda)|/|\lambda-s|\to f_s'(s)$. Using
$\log\mathfrak h(s)/(2\pi\ii)=\ii\nu_s$, we obtain
\begin{equation}\label{eq:sii-ds}
 d_s=
 \bigl[(s_2-s_1)f_s'(s)\bigr]^{\ii\epsilon_s\nu_s}
 \exp\!\left\{
   \frac{l_1(s)}{2\pi\ii}
   \int_{E_{\rm II}}
   \left(
     \frac{\log\mathfrak h(\mu)}{l_1(\mu)}
     -\mathbf{1}_{I_s}(\mu)\frac{\log\mathfrak h(s)}{l_1(s)}
   \right)\frac{\dd\mu}{\mu-s}
 \right\}.
\end{equation}
On $I_s$, the integrand is a difference quotient of
$\log\mathfrak h/l_1$ and therefore has a finite limit at $s$.
The integral is real, and the base $(s_2-s_1)f_s'(s)$ is positive.
Thus both factors in~\eqref{eq:sii-ds} have modulus one.

\begin{figure}[htbp]
\centering
\begin{tikzpicture}[x=1cm,y=1cm]
 \foreach \shift/\sgn/\tr/\tl/\bl/\br in
  {0/{+1}/L/U/L/U,7.15/{-1}/U/L/U/L}{
  \begin{scope}[xshift=\shift cm]
   \draw[rh guide,dashed] (-2.25,0)--(2.25,0);
   \draw[rh guide,dashed] (0,-1.6)--(0,1.64);
   \draw[rhBlue,rh lip,rh mid arrow=.62] (0,0)--(1.28,1.28);
   \draw[rhBlue,rh lip,rh mid arrow=.62] (0,0)--(-1.28,1.28);
   \draw[rhAmber,rh lip,rh mid arrow=.62] (0,0)--(-1.28,-1.28);
   \draw[rhAmber,rh lip,rh mid arrow=.62] (0,0)--(1.28,-1.28);
   \node[rh dot] at (0,0){};
   \node[rh label,anchor=west] at (1.26,1.28){$X_1:\ \tr$};
   \node[rh label,anchor=east] at (-1.26,1.28){$X_2:\ \tl$};
   \node[rh label,anchor=east] at (-1.26,-1.28){$X_3:\ \bl$};
   \node[rh label,anchor=west] at (1.26,-1.28){$X_4:\ \br$};
   \node[rh label,anchor=south] at (0,1.69){$\epsilon_s=\sgn$};
   \node[rh label,anchor=north] at (0,-1.69){$k=\sqrt{t}\,f_s(z)$};
  \end{scope}}
\end{tikzpicture}
\caption{The four outward rays of the local RH problem in the
$k$-plane. The left diagram applies at $s_1$ and $-s_2$, the right
diagram at $s_2$ and $-s_1$. The letters indicate which off-diagonal
entry carries the Gaussian factor in~\eqref{eq:sii-cross}.}
\label{fig:sii-cross}
\end{figure}
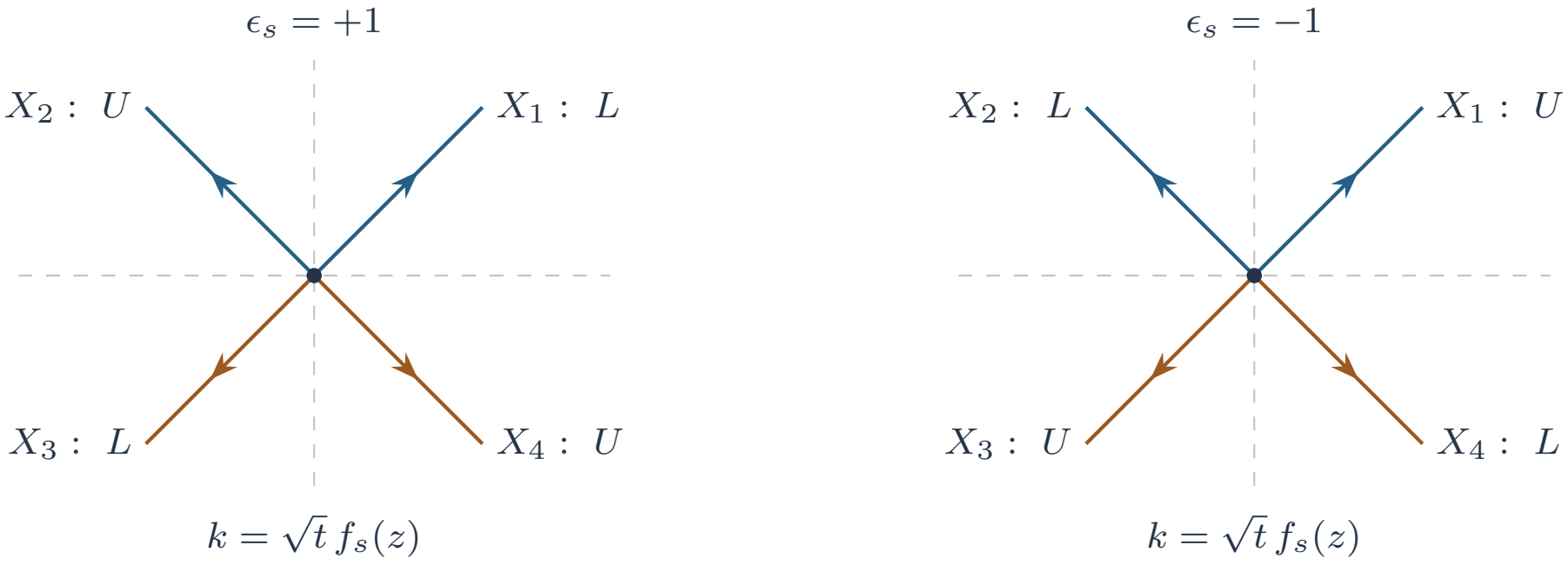

\smallskip\noindent\textit{The parabolic-cylinder model.}\enspace
In the local $k$-plane, the stationary point $s$ corresponds to
$k=0$. We orient all four rays away from $0$, as shown in both
panels of Figure~\ref{fig:sii-cross}. Starting with the upper-right
ray at $\arg k=\pi/4$, we label them $X_1,X_2,X_3,X_4$ in
counterclockwise order.

To compare these arrows with those in Figure~\ref{fig:sii-local-lenses},
recall that the lens contours are oriented from left to right.
The two arcs to the right of $s$ already point away from $s$, so
their orientation agrees with that of $X_1$ and $X_4$. The two
arcs to the left of $s$ point toward $s$. Passing to the outward
orientation on $X_2$ and $X_3$ therefore interchanges the $+$ and
$-$ sides of each arc, so we invert the corresponding jump matrices.

Let $Z_\epsilon(k;\widetilde{\mathfrak r}(s))$ denote the local RH
matrix, with $\epsilon=\epsilon_s=\operatorname{sgn}g''(s)$. It is
analytic off the four rays, remains bounded as $k\to0$, and tends
to $I$ as $k\to\infty$. On each ray its boundary values satisfy
$Z_{\epsilon,+}(k)=Z_{\epsilon,-}(k)J_\epsilon(k)$, where
\begin{equation}\label{eq:sii-cross}
\renewcommand{\arraystretch}{1.6}
\begin{array}{c|cc}
 &J_{+1}&J_{-1}\\ \hline
 X_1&
 L\!\left(\overline{\widetilde{\mathfrak r}(s)}\,k^{-2\ii\nu_s}\e^{\ii k^2/2}\right)&
 U\!\left(-\widetilde{\mathfrak r}(s)\,k^{-2\ii\nu_s}\e^{\ii k^2/2}\right)\\
 X_2&
 U\!\left(\dfrac{\widetilde{\mathfrak r}(s)}{\mathfrak h(s)}
               \,k^{2\ii\nu_s}\e^{-\ii k^2/2}\right)&
 L\!\left(-\dfrac{\overline{\widetilde{\mathfrak r}(s)}}{\mathfrak h(s)}
               \,k^{2\ii\nu_s}\e^{-\ii k^2/2}\right)\\
 X_3&
 L\!\left(-\dfrac{\overline{\widetilde{\mathfrak r}(s)}}{\mathfrak h(s)}
               \,k^{-2\ii\nu_s}\e^{\ii k^2/2}\right)&
 U\!\left(\dfrac{\widetilde{\mathfrak r}(s)}{\mathfrak h(s)}
               \,k^{-2\ii\nu_s}\e^{\ii k^2/2}\right)\\
 X_4&
 U\!\left(-\widetilde{\mathfrak r}(s)\,k^{2\ii\nu_s}\e^{-\ii k^2/2}\right)&
 L\!\left(\overline{\widetilde{\mathfrak r}(s)}\,k^{2\ii\nu_s}\e^{-\ii k^2/2}\right).
\end{array}
\end{equation}
All powers of $k$ in~\eqref{eq:sii-cross} are defined using the
principal logarithm. Consider the jump on $X_1$ for $\epsilon_s=1$.
In this case $s$ is the left endpoint of a component of $E_{\rm II}$,
so the upper-right lens carries the lower triangular factor in the
second row of~\eqref{eq:sii-lens-factors}. By~\eqref{eq:sii-Dlocal},
the power of $k$ contributed by $D_{\rm II}^2$ in the local model
is $(-k)^{-2\ii\nu_s}$. On $X_1$ we have $\arg k=\pi/4$ and
$\arg(-k)=-3\pi/4$, so $\log(-k)=\log k-\ii\pi$. Since
$\mathfrak h(s)=\e^{-2\pi\nu_s}$, it follows that
\[
 \frac{(-k)^{-2\ii\nu_s}}{\mathfrak h(s)}
 =\frac{\e^{-2\pi\nu_s}}{\mathfrak h(s)}\,k^{-2\ii\nu_s}
 =k^{-2\ii\nu_s}.
\]
Thus the $(2,1)$ entry of the jump on $X_1$ is
$\overline{\widetilde{\mathfrak r}(s)}\,
 k^{-2\ii\nu_s}\e^{\ii k^2/2}$.

On $X_2$, the same logarithm gives
$(-k)^{2\ii\nu_s}=\mathfrak h(s)^{-1}k^{2\ii\nu_s}$.
Here the lens arrow points toward $s$, whereas $X_2$ points away
from $0$. We therefore invert the upper triangular lens jump.
This changes the sign of its $(1,2)$ entry and gives the coefficient
$\widetilde{\mathfrak r}(s)/\mathfrak h(s)$ in~\eqref{eq:sii-cross}.
On the lower rays $X_3$ and $X_4$, we use
$\log(-k)=\log k+\ii\pi$ and invert the jump on $X_3$.
For $\epsilon_s=-1$, the local expansion~\eqref{eq:sii-Dlocal}
gives powers of $k$ directly, with 
the same orientation rule on
all four rays.

To match the local solution to the outer matrix $H$, we evaluate
$Z_\epsilon$ on the boundary of the disk about $s$. The local
coordinate $f_s$ vanishes only at $s$, so $|f_s(\lambda)|$ has a
positive minimum on this circle. Hence
$|k|=\sqrt{t}\,|f_s(\lambda)|$ tends uniformly to infinity there
as $t\to\infty$. We may therefore use the expansion
\begin{equation}\label{eq:sii-Zexp}
 Z_\epsilon(k;\widetilde{\mathfrak r}(s))
 =I+\frac{Z_{\epsilon,1}}{k}+\ord(k^{-2}),
 \qquad k\to\infty .
\end{equation}
For the fixed stationary point $s$ and sign $\epsilon=\epsilon_s$,
the coefficient $Z_{\epsilon,1}$ is the constant matrix
\[
 Z_{\epsilon,1}
 =\lim_{k\to\infty}
   k\bigl(Z_\epsilon(k;\widetilde{\mathfrak r}(s))-I\bigr).
\]
Substituting $k=\sqrt{t}\,f_s(\lambda)$ in~\eqref{eq:sii-Zexp}
gives, uniformly on the boundary of the disk,
\[
 Z_\epsilon\bigl(\sqrt{t}\,f_s(\lambda);
                   \widetilde{\mathfrak r}(s)\bigr)
 =I+\frac{1}{\sqrt{t}}\frac{Z_{\epsilon,1}}{f_s(\lambda)}
   +\ord(t^{-1}).
\]
Thus $Z_{\epsilon,1}$ determines the first correction from the
local model in the matching with $H$.

We now compute this coefficient. Suppose first that
$\widetilde{\mathfrak r}(s)\ne0$, so that $\nu_s>0$. For $\epsilon=1$, we identify the local problem
\eqref{eq:sii-cross} with the parabolic-cylinder model
of~\cite{Lenells17}*{Appendix~B, Theorem~B.1} by taking
$q=\overline{\widetilde{\mathfrak r}(s)}$. To compare the jump
matrices, recall that all four rays in Figure~\ref{fig:sii-cross}
point away from zero. In Figure~1 of~\cite{Lenells17}, $X_1$ and
$X_3$ have this orientation, while $X_2$ and $X_4$ point toward
zero. We therefore take Lenells's jumps on $X_1$ and $X_3$ as
written and invert his jumps on $X_2$ and $X_4$. This gives
exactly the column $\epsilon=1$ in~\eqref{eq:sii-cross}, so his
expansion at infinity applies to $Z_{+1}$.

The diagonal entries of $Z_{+1,1}$ vanish. For
$\widetilde{\mathfrak r}(s)\ne0$, the theorem gives
\[
 (Z_{+1,1})_{12}
 =-\ii\sqrt{\nu_s}\,
   \exp\!\left\{\ii\left(
     \frac{\pi}{4}-\arg q+\arg\Gamma(\ii\nu_s)
   \right)\right\},
\]
where $\nu_s=-\frac{1}{2\pi}\log\mathfrak h(s)$,
$q=\overline{\widetilde{\mathfrak r}(s)}$, and  $\Gamma$ denotes the Euler gamma function. Hence
\[
 \e^{-\ii\arg q}
 =\frac{\bar q}{|q|}
 =\frac{\widetilde{\mathfrak r}(s)}
        {|\widetilde{\mathfrak r}(s)|}.
\]
Moreover, since $\nu_s>0$, the identity
$\Gamma(1+\ii\nu_s)=\ii\nu_s\Gamma(\ii\nu_s)$ gives
\[
 \e^{\ii\arg\Gamma(\ii\nu_s)}
 =\frac{\Gamma(\ii\nu_s)}{|\Gamma(\ii\nu_s)|}
 =-\ii\,\frac{\Gamma(1+\ii\nu_s)}{|\Gamma(1+\ii\nu_s)|}.
\]

For $\epsilon=-1$, we obtain the solution from the case $\epsilon=1$
by reflection across the imaginary axis. The map $k\mapsto-\bar k$
interchanges $X_1$ with $X_2$ and $X_3$ with $X_4$. It also
interchanges the $+$ and $-$ sides of each outward ray. Thus the
jump of the reflected, conjugated matrix is the inverse of the
entrywise conjugate of the jump on the reflected ray. Comparing
the two columns of~\eqref{eq:sii-cross} and using uniqueness gives
\[
 Z_{-1}(k;\widetilde{\mathfrak r}(s))
 =\overline{
   Z_{+1}(-\bar k;\overline{\widetilde{\mathfrak r}(s)})
 }.
\]

To extract the coefficient of $k^{-1}$, we expand the right-hand
side using~\eqref{eq:sii-Zexp}. Since
$\overline{1/(-\bar k)}=-1/k$, we obtain
\[
 Z_{-1}(k;\widetilde{\mathfrak r}(s))
 =I-\frac{1}{k}\,
   \overline{Z_{+1,1}(\overline{\widetilde{\mathfrak r}(s)})}
   +\ord(k^{-2}).
\]
Comparing the coefficients of $k^{-1}$ yields
\[
 Z_{-1,1}(\widetilde{\mathfrak r}(s))
 =-\overline{Z_{+1,1}(\overline{\widetilde{\mathfrak r}(s)})}.
\]

For either sign of $\epsilon$, the matrix $Z_{\epsilon,1}$ is
determined by its upper-right entry. Indeed,
\begin{equation}\label{eq:sii-Z1}
 (Z_{\epsilon,1})_{11}=(Z_{\epsilon,1})_{22}=0,
 \qquad
 (Z_{\epsilon,1})_{21}=\overline{(Z_{\epsilon,1})_{12}}.
\end{equation}
For $\widetilde{\mathfrak r}(s)\ne0$, the formula for
$\epsilon=1$ and the reflection identity for $\epsilon=-1$ give
\begin{equation}\label{eq:sii-beta}
 (Z_{\epsilon,1})_{12}
 =-\ii\,\sqrt{\nu_s}\,
   \frac{\widetilde{\mathfrak r}(s)}
        {|\widetilde{\mathfrak r}(s)|}
   \left(
     \e^{-\ii\pi/4}
     \frac{\Gamma(1+\ii\nu_s)}{|\Gamma(1+\ii\nu_s)|}
   \right)^{\epsilon},
 \qquad \epsilon=\pm1 .
\end{equation}
The factor in parentheses has modulus one, so changing the sign
of $\epsilon$ replaces it by its complex conjugate. In both cases,
\[
 \bigl|(Z_{\epsilon,1})_{12}\bigr|=\sqrt{\nu_s}.
\]

If $\widetilde{\mathfrak r}(s)=0$, all four jump matrices
in~\eqref{eq:sii-cross} equal $I$. The solution then extends
analytically across the rays, and its boundedness at $k=0$ makes
the origin a removable singularity. Since $Z_\epsilon$ tends to
$I$ at infinity, Liouville's theorem gives $Z_\epsilon\equiv I$.
Consequently $Z_{\epsilon,1}=0$.

As $\widetilde\zeta$ varies over $K$, the four stationary points
remain in a compact subset of $\dot\Sigma_1$. Since
$\widetilde{\mathfrak r}$ is continuous and
$|\widetilde{\mathfrak r}|<1$ there, the values
$\widetilde{\mathfrak r}(s)$ lie in a compact subset of the open
unit disk. Theorem~B.1 of~\cite{Lenells17}, together with the
reflection identity for $\epsilon=-1$, therefore gives a uniform
bound for $Z_\epsilon$ in all four sectors of the $k$-plane.
The remainder in~\eqref{eq:sii-Zexp} is also uniform in $\arg k$,
in $s\in\mathcal S$, and in $\widetilde\zeta\in K$.

Finally, each jump matrix in~\eqref{eq:sii-cross} has determinant
one. Thus $\det Z_\epsilon$ extends analytically across the four
rays. It is bounded at $k=0$ and tends to one at infinity, so
Liouville's theorem gives $\det Z_\epsilon\equiv1$. The adjugate
formula then gives the same uniform boundedness for $Z_\epsilon^{-1}$.

\smallskip\noindent\textit{Matching to the outer matrix.}\enspace
We now construct a local approximation to $N^{(1)}$ near $s$ that
matches the outer matrix $H$ on the boundary of the disk. In the
coordinate $k=\sqrt{t}\,f_s(\lambda)$, the jumps of $Z_{\epsilon_s}$
already contain the powers of $k$ and the quadratic exponentials in
the leading terms of~\eqref{eq:sii-lens-factors}. To complete the
construction, we identify the scalar factors multiplying these terms
in the upper and lower triangular jumps.

Consider first an upper triangular jump. Its off-diagonal entry
contains $D_{\rm II}^{-2}\e^{-\ii t g}$. By~\eqref{eq:sii-Dlocal}
and $f_s(\lambda)=k/\sqrt{t}$, the leading term of
$D_{\rm II}^{-1}$ is
\[
 d_s^{-1}t^{-\ii\epsilon_s\nu_s/2}
 (-\epsilon_s k)^{\ii\epsilon_s\nu_s},
\]
where $d_s$ is given by~\eqref{eq:sii-ds},
$\epsilon_s=\operatorname{sgn}g''(s;\widetilde\zeta)$, and
$\nu_s=-\frac{1}{2\pi}\log\mathfrak h(s)$.
Moreover, the phase identity~\eqref{eq:sii-morse} gives
\[
 \e^{-\ii t g(\lambda;\widetilde\zeta)}
 =\e^{-\ii t g(s;\widetilde\zeta)}
  \e^{-\ii\epsilon_s k^2/2}.
\]
The factor independent of $k$ in the upper triangular entry is
$c_s^2$, where
\[
 c_s=d_s^{-1}t^{-\ii\epsilon_s\nu_s/2}
       \e^{-\ii t g(s;\widetilde\zeta)/2}.
\]
In the lower triangular entry the corresponding factor is $c_s^{-2}$.
Conjugating $Z_{\epsilon_s}$ by
$c_s^{\sigma_3}=\diag(c_s,c_s^{-1})$ restores both factors:
it multiplies the $(1,2)$ entry of each model jump by $c_s^2$
and the $(2,1)$ entry by $c_s^{-2}$. The resulting matrix
therefore has the leading lens jumps inside the disk.

It remains to match this matrix to $H$ on the boundary of the disk.
There $|k|\to\infty$ as $t\to\infty$, so $Z_{\epsilon_s}\to I$
by~\eqref{eq:sii-Zexp}. Since $|c_s|=1$, the conjugated matrix
also tends to $I$. We therefore multiply it on the left by
$H(\lambda)$. This preserves its jumps, since $H$ is analytic
throughout the disk, and gives the local approximation
\begin{equation}\label{eq:sii-local-matrix}
 P_s(\lambda)
 =H(\lambda)c_s^{\sigma_3}
   Z_{\epsilon_s}\bigl(\sqrt{t}\,f_s(\lambda);
                        \widetilde{\mathfrak r}(s)\bigr)
   c_s^{-\sigma_3}.
\end{equation}
In a lower triangular entry, the corresponding factor is $c_s^{-2}$,
since that entry contains $D_{\rm II}^{2}\e^{\ii t g}$. This explains
the diagonal conjugation in~\eqref{eq:sii-local-matrix}: multiplication
on the left by $\diag(c_s,c_s^{-1})$ and on the right by
$\diag(c_s^{-1},c_s)$ multiplies the $(1,2)$ entry by $c_s^2$ and
the $(2,1)$ entry by $c_s^{-2}$. Since $|d_s|=1$ and
$g(s;\widetilde\zeta)$ is real, $|c_s|=1$.

The outer matrix $H$ is analytic throughout the disk, so multiplying
by $H$ on the left preserves the local jumps. This choice also gives
the required matching on the boundary. Indeed, $|f_s(\lambda)|$ is
bounded away from zero there, and~\eqref{eq:sii-Zexp} gives
\begin{equation}\label{eq:sii-match}
 P_s(\lambda)H(\lambda)^{-1}
 =I+\frac{1}{\sqrt{t}}\,
 \frac{H(\lambda)c_s^{\sigma_3}
       Z_{\epsilon_s,1}(\widetilde{\mathfrak r}(s))
       c_s^{-\sigma_3}H(\lambda)^{-1}}
      {f_s(\lambda)}
 +\ord(t^{-1}).
\end{equation}
Here $H$ is the outer matrix~\eqref{eq:si-outer}, $I$ is the
$2\times2$ identity matrix, and $f_s$ is the local coordinate
defined in~\eqref{eq:sii-morse} by $k=\sqrt{t}\,f_s(\lambda)$
and the quadratic expansion of the phase at $s$. The diagonal
factor is $c_s^{\sigma_3}=\diag(c_s,c_s^{-1})$, where
\[
 c_s=d_s^{-1}t^{-\ii\epsilon_s\nu_s/2}
       \e^{-\ii t g(s;\widetilde\zeta)/2},
 \qquad
 \epsilon_s=\operatorname{sgn}g''(s;\widetilde\zeta),
 \qquad
 \nu_s=-\frac{1}{2\pi}\log\mathfrak h(s).
\]
The constant $d_s$ is given by~\eqref{eq:sii-ds}, and
$g(\lambda;\widetilde\zeta)=\theta_1(\lambda;\widetilde\zeta)$
is the left phase. Finally,
$Z_{\epsilon_s,1}(\widetilde{\mathfrak r}(s))$ is the coefficient
of $k^{-1}$ in~\eqref{eq:sii-Zexp} for the left reflection
coefficient evaluated at $s$. Its entries are given
in~\eqref{eq:sii-Z1} and~\eqref{eq:sii-beta}.

The estimate \eqref{eq:sii-match} is uniform on the circle for $\widetilde\zeta\in K$.
With the circle oriented clockwise, its $+$ side is the exterior.
Thus $P_sH^{-1}$ is the jump of the error matrix when $P_s$ is used
inside the disk and $H$ outside.

We next compare the jumps of $N^{(1)}$ and $P_s$ on the four lens
arcs inside the disk about $s$. On each arc, the two jump matrices
are triangular and differ only in their off-diagonal entry. In
constructing $P_s$, we replaced the coefficients
$\widetilde{\mathfrak r}$, its Schwarz conjugate, and
$\mathfrak h^{-1}$ in~\eqref{eq:sii-lens-factors} by their values
at $s$. Each coefficient is analytic near $s$, so its difference
from its value at $s$ is $\ord(|\lambda-s|)$. We also replaced
$D_{\rm II}^{\pm2}$ by the corresponding leading power
in~\eqref{eq:sii-Dlocal}. These powers are bounded on the lens
arcs, and the relative error in this replacement is
$\ord\!\bigl(|\lambda-s|(1+|\log|\lambda-s||)\bigr)$.

The exponential factor is the same in both jumps. Indeed, the
change of variable~\eqref{eq:sii-morse} is exact, and the four
arcs were chosen so that the exponential on each has modulus
\[
 \e^{-|k|^2/2}
 =\exp\!\left\{-\frac{t}{2}|f_s(\lambda)|^2\right\}.
\]
Since $f_s(s)=0$ and $f_s'(s)=\sqrt{|g''(s;\widetilde\zeta)|}$
is bounded away from zero for $\widetilde\zeta\in K$, we may
choose the disks sufficiently small that
$|f_s(\lambda)|\ge c|\lambda-s|$ throughout each disk, with
$c>0$ independent of $s$ and $\widetilde\zeta$.

To obtain the jump of the error matrix $N^{(1)}P_s^{-1}$, denote
the jumps of $N^{(1)}$ and $P_s$ on the arc by $J_{N^{(1)}}$ and
$J_{P_s}$, respectively. The jump relations give
\[
 J_{N^{(1)}P_s^{-1}}-I
 =P_{s,-}\bigl(J_{N^{(1)}}-J_{P_s}\bigr)P_{s,+}^{-1}.
\]
The uniform bounds for $P_s$ and $P_s^{-1}$ therefore give
\begin{equation}\label{eq:sii-gaussian}
 \bigl\|J_{N^{(1)}P_s^{-1}}(\lambda)-I\bigr\|
 \le C_K\,|\lambda-s|\bigl(1+|\log|\lambda-s||\bigr)
       \e^{-c_Kt|\lambda-s|^2}
\end{equation}
on all four arcs, uniformly for $\widetilde\zeta\in K$.

\subsection{The error problem}
\label{subsec:sii-error}

\begin{figure}[htbp]
\centering
\begin{tikzpicture}[x=.95cm,y=1cm]

 \draw[rh guide,densely dashed] (.05,0)--(14.35,0);
 \draw[rhViolet,line width=1.05pt,rh mid arrow=.70]
   (1.84,0)--(3.18,0);

 \foreach \sg/\col in {1/rhBlue,-1/rhAmber}{
   \begin{scope}[yscale=\sg]
     \draw[\col,rh lip,rh mid arrow=.42]
       (3.18,0)
       .. controls (3.85,.95) and (5.26,.93) .. (6.15,.48)
       --(6.63,0)--(7.11,.48);
     \draw[\col,rh lip,rh mid arrow=.49]
       (7.11,.48)
       .. controls (7.91,1.06) and (8.93,1.06) .. (9.60,.49)
       --(10.09,0)--(10.58,.49);
     \draw[\col,rh lip,rh mid arrow=.52]
       (10.58,.49)
       .. controls (11.08,1.00) and (11.69,.85) .. (12.24,.85)
       --(14.17,.85);
   \end{scope}
 }

 \foreach \xx/\rad in {1.50/.62,6.63/.68,10.09/.69}{
   \draw[rhTeal,line width=.85pt,rh mid arrow=.41]
     (\xx+\rad,0) arc[start angle=0,end angle=-360,radius=\rad];
 }

 \foreach \xx/\lab/\yy in {
   1.50/{A_2^{-1}}/-.80,
   3.18/{\lambda_0}/-.40,
   4.57/{A_1^{-1}}/-.37,
   6.63/{s_1}/-.92,
   10.09/{s_2}/-.92}{
   \node[rh dot] at (\xx,0) {};
   \node[rh label] at (\xx,\yy) {$\lab$};
 }

 \draw[rh guide] (2.47,-.96)--(2.47,-.06);
 \draw[rh guide] (7.74,1.24)--(6.78,.67);
 \draw[rh guide] (8.98,1.24)--(9.94,.68);
 \draw[rh guide] (7.47,-1.27)--(6.96,-.33);
 \draw[rh guide] (9.24,-1.27)--(9.76,-.33);

 \node[rh label,align=center,anchor=south] at (1.50,.76)
   {fixed circle\\$\ord(\e^{-c_Kt})$};

 \node[rh label,align=center,anchor=north] at (2.47,-.96)
   {mixed interval\\$\ord(\e^{-c_Kt})$};

 \node[rh label,align=center,anchor=south] at (8.36,1.24)
   {stationary-point circles\\$\ord(t^{-1/2})$};

 \node[rh label,align=center,anchor=north] at (8.36,-1.27)
   {on each cross\\$\|W\|_\infty=\ord(t^{-1/2}\log t)$};

 \node[rh label,align=center,anchor=south] at (12.64,.99)
   {lens arcs outside the disks\\
    $\ord\!\bigl(\e^{-c_Kt}(1+|\lambda|)^{-2}\bigr)$};

 \node[rh label,text=rhMuted,above] at (12.64,.04) {$W=0$};

\end{tikzpicture}
\caption[Error contour in sector~II]{The error contour in sector~II
for $\Re\lambda>0$. The labels give bounds for $W$ in the jump
$E_+=E_-(I+W)$, uniformly for $\widetilde\zeta\in K$.
On the clockwise circles about $s_1$ and $s_2$, the matching
formula~\eqref{eq:sii-match} gives $W=\ord(t^{-1/2})$.
Inside each circle, the blue upper arcs and the orange lower arcs
form a cross. The Gaussian bound~\eqref{eq:sii-gaussian} gives
$\|W\|_\infty=\ord(t^{-1/2}\log t)$ and
$\|W\|_1=\ord(t^{-1}\log t)$ on each cross. Thus only the
stationary-point circles can contribute at order $t^{-1/2}$ to
the Cauchy integral outside the disks at a fixed positive distance
from the contour. The violet segment begins where $1-\chi$ first
becomes nonzero and ends at $\lambda_0$. On the dashed real
intervals the jump is exactly $I$, including near $A_2^{-1}$ in
both the generic and the simple resonance cases. The same estimates
hold on the reflected contours in $\Re\lambda<0$.}
\label{fig:sii-error}
\end{figure}
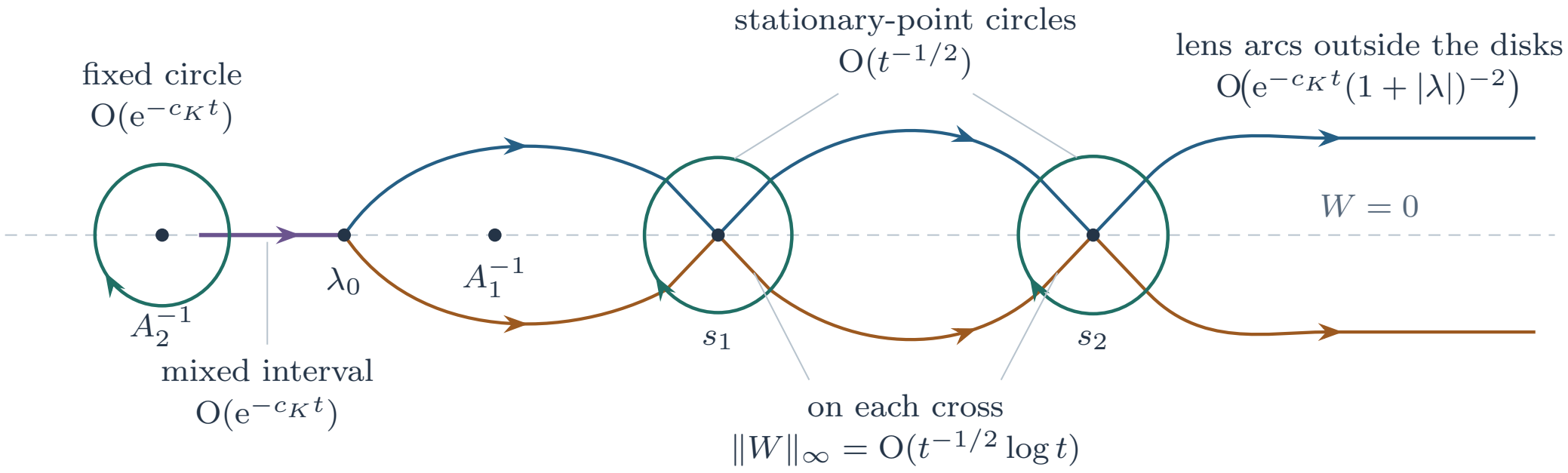

Let $P$ be $P_s$ in the four stationary-point disks, the cutoff
Cauchy matrix in the two disks about $\pm A_2^{-1}$, and
$H$ elsewhere. Set $E=N^{(1)}P^{-1}$. Then $E\to I$
at infinity. Figure~\ref{fig:sii-error} shows the three types of jump: those
on the upper and lower lens arcs, on the circles about $A_2^{-1}$,
$s_1$, and $s_2$, and on the remaining segment of the positive
real axis.

\begin{itemize}
\item \emph{Disk boundaries.}
Each circle is oriented clockwise, so its $+$ side is the exterior.
Since $E=N^{(1)}H^{-1}$ outside the disk and $E=N^{(1)}P^{-1}$
inside, the jump on the circle is
\[
 I+W=PH^{-1}.
\]
On the circle about each stationary point $s\in\mathcal S$, we have
$P=P_s$, and~\eqref{eq:sii-match} gives the leading term of $W$ at
order $t^{-1/2}$. On the circles about $\pm A_2^{-1}$, the local
Cauchy construction gives $W=\ord(\e^{-c_Kt})$.

\item \emph{Lens arcs.}
Outside the disks, the jump of $E$ is $HB_+H^{-1}$ on an upper
arc and $HB_-H^{-1}$ on a lower arc. Inside the disk about $s$,
the boundary values of $E=N^{(1)}P_s^{-1}$ give
\[
 I+W=P_{s,-}\,J_{N^{(1)}}\,P_{s,+}^{-1},
\]
where $J_{N^{(1)}}$ is the jump of $N^{(1)}$ on the arc.
The difference between the exact and local jumps gives the bound
\eqref{eq:sii-gaussian} for $W$.

At $s$, the original RH matrix has finite limits from each
half-plane. For fixed $t$, the scalar powers, the triangular lens
factors, and $P_s^{-1}$ are bounded in each sector adjacent to $s$.
Hence $E$ is bounded there. A circular arc of radius $\delta$
about $s$ therefore contributes $\ord(\delta)$ to the Cauchy
representation at any fixed point away from $s$. This contribution
vanishes as $\delta\downarrow0$.

\item \emph{Real intervals.}
Extend the cutoff $\chi$ by zero outside the disks about
$\pm A_2^{-1}$. On $A_2^{-1}<|\lambda|<\lambda_0$, the jump is
\[
 I+W
 =H_-\bigl(I+(1-\chi)D_{{\rm II},-}^{\,2}\omega E_{21}\bigr)
  H_-^{-1},
\]
with $\omega$ as in~\eqref{eq:si-mixed}. Since $\chi=1$ near
$\pm A_2^{-1}$, this jump is the identity near both endpoints.
On every other open real interval the jumps cancel. In particular,
$E$ is analytic in a fixed disk about $\lambda=0$.
\end{itemize}

We first estimate $W$ on the four arcs inside each stationary-point
disk. Set $r=|\lambda-s|$. By~\eqref{eq:sii-gaussian},
\[
 \|W(\lambda)\|
 \le C_K\,r\bigl(1+|\log r|\bigr)\e^{-c_Ktr^2}.
\]
On each arc, arclength is comparable to $\dd r$. Under the change
of variable $u=\sqrt{t}\,r$, the factor $r$ contributes
$t^{-1/2}$, while $\dd r=t^{-1/2}\dd u$ and
$|\log r|\le|\log u|+\tfrac12\log t$. Since
$u(1+|\log u|)\e^{-c_Ku^2}$ is bounded and integrable on
$(0,\infty)$, we obtain, on the union of the four local crosses,
\[
 \|W\|_{L^\infty}=\ord(t^{-1/2}\log t),\qquad
 \|W\|_{L^2}=\ord(t^{-3/4}\log t),\qquad
 \|W\|_{L^1}=\ord(t^{-1}\log t).
\]

On the four stationary-point circles, \eqref{eq:sii-match} gives
$W=\ord(t^{-1/2})$ uniformly. Since these circles have fixed
length, their contribution to each of the three norms is
$\ord(t^{-1/2})$. On the circles about $\pm A_2^{-1}$ and on the
remaining real intervals, $W$ is exponentially small. The same
holds on the lens arcs outside the disks, with the additional
factor $(1+|\lambda|)^{-2}$ ensuring integrability along the
unbounded arcs. Combining these estimates on the full error
contour $\Gamma$, we obtain
\begin{equation}\label{eq:sii-norms}
 \|W\|_{L^\infty(\Gamma)}=\ord(t^{-1/2}\log t),
 \qquad
 \|W\|_{L^2(\Gamma)}+\|W\|_{L^1(\Gamma)}
 =\ord(t^{-1/2}),
\end{equation}
uniformly for $\widetilde\zeta\in K$.

To solve the error RH problem, we use the Cauchy operators
introduced in Section~\ref{subsec:si-error}. For a matrix-valued
function $f$ on the oriented error contour $\Gamma$, let
\[
 (C_\Gamma f)(\lambda)
 =\frac{1}{2\pi\ii}\int_\Gamma
   \frac{f(\mu)}{\mu-\lambda}\,\dd\mu,
 \qquad \lambda\in\mathbb C\setminus\Gamma.
\]
We denote the boundary value of $C_\Gamma f$ from the minus side
of $\Gamma$ by $C_-f$. Writing the jump of $E$ as
$E_+=E_-(I+W)$ gives $E_+-E_-=E_-W$. The operator that enters
the boundary equation for $E_-$ is therefore
\[
 C_W f=C_-(fW).
\]

The $L^2(\Gamma)$ norm of $C_-$ is bounded uniformly for
$\widetilde\zeta\in K$. Indeed, the disks have fixed radii and
remain uniformly separated. Inside each stationary-point disk,
the coordinate $f_s$ maps the four lens arcs to a fixed cross,
and both $f_s'$ and $1/f_s'$ are uniformly bounded. Outside the
disks, the arcs can be chosen uniformly smooth, with straight
tails and with the angles at their junctions bounded away from
zero. The $L^2$ bounds for the Cauchy boundary operator therefore
hold with a constant independent of $\widetilde\zeta\in K$;
see~\cite{Lenells17}.

For $f\in L^2(\Gamma)$, it follows that
\[
 \|C_W f\|_{L^2(\Gamma)}
 \le C_K\|W\|_{L^\infty(\Gamma)}\|f\|_{L^2(\Gamma)}.
\]
By~\eqref{eq:sii-norms}, the operator norm of $C_W$ is thus
$\ord(t^{-1/2}\log t)$ uniformly on $K$. In particular, for all
sufficiently large $t$, $I-C_W$ is invertible on $L^2(\Gamma)$
by the Neumann series.

Similarly to Sector I, since $E$ is normalized at infinity and its additive jump is
$E_+-E_-=E_-W$, the Cauchy representation gives
\[
 E(\lambda)
 =I+\frac{1}{2\pi\ii}\int_\Gamma
       \frac{E_-(\mu)W(\mu)}{\mu-\lambda}\,\dd\mu,
 \qquad \lambda\in\mathbb C\setminus\Gamma .
\]
Taking the boundary value from the minus side and writing
$E_-W=W+(E_--I)W$, we obtain
\[
 E_--I=C_-W+C_W(E_--I).
\]
The Neumann series for $(\mathrm{Id}-C_W)^{-1}$ and the
$L^2$ estimate in~\eqref{eq:sii-norms} therefore give
\[
 \|E_--I\|_{L^2(\Gamma)}
 \le C_K\|W\|_{L^2(\Gamma)}
 =\ord(t^{-1/2}).
\]
Consequently,
\[
 \|(E_--I)W\|_{L^1(\Gamma)}
 \le \|E_--I\|_{L^2(\Gamma)}\|W\|_{L^2(\Gamma)}
 =\ord(t^{-1}).
\]
At a fixed positive distance from $\Gamma$, the Cauchy kernel is
uniformly bounded. We may thus replace $E_-W$ by $W$ in the
integral for $E(\lambda)$ with an error of order $t^{-1}$.

We now compute the term of order $t^{-1/2}$. The four local
crosses contribute $\ord(t^{-1}\log t)$ by their $L^1$ estimate,
and the jumps on the contour outside the stationary-point disks
and their boundaries are exponentially small. It therefore suffices
to integrate the leading term of~\eqref{eq:sii-match} on each
stationary-point circle.

For $\lambda$ outside the disks, the kernel $(\mu-\lambda)^{-1}$
is analytic in each disk as a function of $\mu$. The numerator
in~\eqref{eq:sii-match} is also analytic there, while $f_s(\mu)$
has a simple zero at $\mu=s$. Define
\begin{equation}\label{eq:sii-residues}
 \mathcal B_s(\widetilde\zeta,t)
 =\frac{
    H(s)c_s^{\sigma_3}
    Z_{\epsilon_s,1}(\widetilde{\mathfrak r}(s))
    c_s^{-\sigma_3}H(s)^{-1}}
   {f_s'(s)},
 \qquad
 \mathcal B(\lambda;\widetilde\zeta,t)
 =\sum_{s\in\mathcal S}
   \frac{\mathcal B_s(\widetilde\zeta,t)}{\lambda-s}.
\end{equation}
Here $H$ is the outer matrix~\eqref{eq:si-outer}, evaluated at $s$.
For the left phase $g(\lambda;\widetilde\zeta)
=\theta_1(\lambda;\widetilde\zeta)$, the sign $\epsilon_s$ and
the derivative of the local coordinate $f_s$ in~\eqref{eq:sii-morse}
are
\[
 \epsilon_s=\operatorname{sgn}g''(s;\widetilde\zeta),
 \qquad
 f_s'(s)=\sqrt{|g''(s;\widetilde\zeta)|},
\]
where primes denote differentiation with respect to $\lambda$.
The scalar $c_s$ is the factor used in the local matrix
$P_s$ in~\eqref{eq:sii-local-matrix}. Explicitly,
\[
 c_s=d_s^{-1}t^{-\ii\epsilon_s\nu_s/2}
       \e^{-\ii t g(s;\widetilde\zeta)/2},
 \qquad
 \nu_s=-\frac{1}{2\pi}
       \log\!\left(1-|\widetilde{\mathfrak r}(s)|^2\right),
\]
where $d_s$ is given by~\eqref{eq:sii-ds} and
$\widetilde{\mathfrak r}$ is the left reflection coefficient
defined in~\eqref{eq:rh-reflections-band}. Since
$\sigma_3=\diag(1,-1)$, we have
$c_s^{\sigma_3}=\diag(c_s,c_s^{-1})$.
Finally, $Z_{\epsilon_s,1}(\widetilde{\mathfrak r}(s))$ is the
coefficient of $k^{-1}$ in the expansion~\eqref{eq:sii-Zexp}
of the local RH solution for $k=\sqrt{t}\,f_s(\lambda)$.
Its entries are given by~\eqref{eq:sii-Z1} and~\eqref{eq:sii-beta}
when $\widetilde{\mathfrak r}(s)\ne0$, and the matrix is zero
when $\widetilde{\mathfrak r}(s)=0$.

The residue of the leading integrand at $\mu=s$ is
$t^{-1/2}\mathcal B_s/(s-\lambda)$. Since the circle is oriented
clockwise, its contribution to the Cauchy integral is the negative
of this residue, namely $t^{-1/2}\mathcal B_s/(\lambda-s)$.
Summing over the four circles gives
\begin{equation}\label{eq:sii-E}
 E(\lambda)
 =I+t^{-1/2}\mathcal B(\lambda;\widetilde\zeta,t)
   +\ord(t^{-1}\log t).
\end{equation}
The estimate is uniform for $\widetilde\zeta\in K$ and for $\lambda$
outside the disks at a fixed positive distance from $\Gamma$.

For reconstruction at $\lambda=0$, take a closed disk about zero
that stays a positive distance from $\Gamma$. On this disk the
differentiated kernel $(\mu-\lambda)^{-2}$ is uniformly bounded,
so the same estimates give
\[
 E'(\lambda)
 =t^{-1/2}\partial_\lambda\mathcal B(\lambda;\widetilde\zeta,t)
  +\ord(t^{-1}\log t).
\]
For reconstruction at infinity, let $\lambda\to\ii\infty$.
Along this axis, $\lambda/(\mu-\lambda)$ is uniformly bounded
for $\mu\in\Gamma$ and tends to $-1$ for each fixed $\mu$.
Multiplying the Cauchy representation by $\lambda$ after
subtracting $I$, we may therefore use the same $L^1$ estimates
to obtain
\[
 E^{[1]}
 :=\lim_{\lambda\to\ii\infty}\lambda\bigl(E(\lambda)-I\bigr)
 =t^{-1/2}\sum_{s\in\mathcal S}\mathcal B_s(\widetilde\zeta,t)
  +\ord(t^{-1}\log t).
\]

\subsection{Reconstruction in $(\widetilde y,t)$}
\label{subsec:sii-rec-fields}

We first recover the left RH matrix
$\widehat{\widetilde N}$ from the error matrix $E$. Outside the
disks and lenses, the definition of $E$ gives $N^{(1)}=EH$,
and~\eqref{eq:sii-open} gives $N^{(0)}=N^{(1)}$. Undoing the
scalar conjugation in~\eqref{eq:sii-D}, we therefore obtain
\[
 \widehat{\widetilde N}(\widetilde y,t,\lambda)
 =E(\lambda)H(\lambda)D_{\rm II}(\lambda)^{-\sigma_3}.
\]

Fix a compact subset of $\mathbb C\setminus\mathbb R$. We may
choose the disks and lenses sufficiently narrow that this set
lies outside them and stays a positive distance from the error
contour $\Gamma$. Substituting~\eqref{eq:sii-E} into the preceding
identity gives
\begin{equation}\label{eq:sii-matrix}
 \widehat{\widetilde N}(\widetilde y,t,\lambda)
 =
 \left[
   I+t^{-1/2}\mathcal B(\lambda;\widetilde\zeta,t)
   +\ord(t^{-1}\log t)
 \right]
 H(\lambda)D_{\rm II}(\lambda)^{-\sigma_3},
 \qquad \widetilde\zeta=\widetilde y/t .
\end{equation}
The remainder is uniform on the chosen compact set and for
$\widetilde\zeta\in K$. The leading term is the left background
matrix $H$ with its first column multiplied by $D_{\rm II}^{-1}$
and its second by $D_{\rm II}$. Each stationary point contributes
one term $\mathcal B_s/(\lambda-s)$ to the correction
$\mathcal B$ in~\eqref{eq:sii-residues}.

For reconstruction at $0_+$, the same expansion holds as
$\lambda\to0$ from the upper half-plane. Indeed, $E$ is analytic
in a fixed disk about zero, and the branches of $H$ and $D_{\rm II}$
from the upper half-plane extend analytically to $0_+$. Thus
\eqref{eq:sii-matrix} may be evaluated there using
$H(0_+)$ and $D_{\rm II}(0_+)$.

For a fixed left reciprocal label $\widetilde y$, the corresponding
physical point is $x=\widetilde x(\widetilde y,t)$. We evaluate the
fields at this point for $\widetilde y/t\in K$. By
Section~\ref{subsec:si-rec-fields}, the transported profile
$\widetilde r^\sharp$ is a compactly supported function of
$\widetilde y$. Since $K\subset(-A_1^2/4,0)$, every label in this
range satisfies $\widetilde y\le t\max K$, and $t\max K\to-\infty$.
Thus, for all sufficiently large $t$, the entire interval $tK$
lies to the left of the support of $\widetilde r^\sharp$. In
particular,
\[
 \widetilde r^\sharp(\widetilde y)
 =(\widetilde r^\sharp)'(\widetilde y)=0,
 \qquad \widetilde y/t\in K.
\]

We now extract $\widehat b_1$, $\widehat b_2$, and $\widehat b_3$
from the expansion at $0_+$. To compare~\eqref{eq:sii-matrix}
with~\eqref{eq:rh-zero-left}, we use the same constant matrix
$\mathcal E=-(I+\ii\sigma_1)/\sqrt{2}$ as in sector~I and write
\[
 \mathcal B_{\mathcal E}(\lambda)
 =\mathcal E^{-1}\mathcal B(\lambda;\widetilde\zeta,t)\mathcal E .
\]
By~\eqref{eq:sii-residues}, each residue $\mathcal B_s$ is a
scalar multiple of a conjugate of $Z_{\epsilon_s,1}$. Since
$Z_{\epsilon_s,1}$ has zero trace by~\eqref{eq:sii-Z1}, it follows
that $\mathcal B_{\mathcal E}$ also has zero trace. In the formulas
below, $\mathcal B_{\mathcal E,ij}$ and $\mathcal B'_{\mathcal E,ij}$
denote the $(i,j)$ entry of $\mathcal B_{\mathcal E}(0)$ and of
$\partial_\lambda\mathcal B_{\mathcal E}(0)$, respectively.

As $\lambda\to0$ from the upper half-plane, the background matrix
has the expansion derived in Section~\ref{subsec:si-rec-fields},
\[
 -\ii\mathcal E^{-1}H(\lambda)
 =\sigma_1+\frac{A_1}{2}\lambda I+\ord(\lambda^2).
\]
Moreover, $D_{\rm II}(0_+)=D_0$ and $D_{\rm II}'(0_+)=0$
by~\eqref{eq:sii-D0}. Thus, to first order in $\lambda$, the factor
$D_{\rm II}^{-\sigma_3}$ multiplies the first column by $D_0^{-1}$
and the second by $D_0$. Substituting into~\eqref{eq:sii-matrix}
gives
\[
 -\ii\mathcal E^{-1}\widehat{\widetilde N}
 =
 \left[I+t^{-1/2}\mathcal B_{\mathcal E}(\lambda)
          +\ord(t^{-1}\log t)\right]
 \left[\sigma_1+\frac{A_1}{2}\lambda I+\ord(\lambda^2)\right]
 D_{\rm II}(\lambda)^{-\sigma_3}.
\]
The remainder in the first factor and its first $\lambda$-derivative
are both $\ord(t^{-1}\log t)$ near $0_+$.

By~\eqref{eq:rh-zero-left}, $\widehat b_1$ is the value of the
$(1,2)$ entry at $0_+$, while $\widehat b_2$ and $\widehat b_3$
are the derivatives of the $(1,1)$ and $(2,2)$ entries there.
Right multiplication by $\sigma_1$ interchanges the two columns.
Consequently, the diagonal entries of
$\mathcal B'_{\mathcal E}(0)\sigma_1$ are
$\mathcal B'_{\mathcal E,12}$ and $\mathcal B'_{\mathcal E,21}$.
Reading off the three coefficients, we obtain
\begin{equation}\label{eq:sii-b}
\begin{aligned}
 \widehat b_1
 &=D_0\left(1+\frac{\mathcal B_{\mathcal E,11}}{\sqrt t}\right)
   +\ord(t^{-1}\log t),\\
 \widehat b_2
 &=D_0^{-1}\left[
   \frac{A_1}{2}
   +\frac{1}{\sqrt t}
    \left(\frac{A_1}{2}\mathcal B_{\mathcal E,11}
          +\mathcal B'_{\mathcal E,12}\right)\right]
   +\ord(t^{-1}\log t),\\
 \widehat b_3
 &=D_0\left[
   \frac{A_1}{2}
   +\frac{1}{\sqrt t}
    \left(\frac{A_1}{2}\mathcal B_{\mathcal E,22}
          +\mathcal B'_{\mathcal E,21}\right)\right]
   +\ord(t^{-1}\log t).
\end{aligned}
\end{equation}

Since $\widetilde r^\sharp(\widetilde y)=0$ on the rays under
consideration, the left reconstruction formulas reduce to
$p=2\widehat b_1\widehat b_2$ and $q=2\widehat b_3/\widehat b_1$
at $x=\widetilde x(\widetilde y,t)$. The factors $D_0$ cancel in
both expressions. Moreover, $D_0$ and $D_0^{-1}$ are bounded on
$K$, so $\widehat b_1$ is bounded away from zero for all sufficiently
large $t$. Substituting~\eqref{eq:sii-b} and using
$\mathcal B_{\mathcal E,22}=-\mathcal B_{\mathcal E,11}$ gives
\begin{equation}\label{eq:sii-pq}
\begin{aligned}
 p(\widetilde x(\widetilde y,t),t)
 &=A_1+\frac{2}{\sqrt t}
   \left(A_1\mathcal B_{\mathcal E,11}
         +\mathcal B'_{\mathcal E,12}\right)
   +\ord(t^{-1}\log t),\\
 q(\widetilde x(\widetilde y,t),t)
 &=A_1+\frac{2}{\sqrt t}
   \left(-A_1\mathcal B_{\mathcal E,11}
         +\mathcal B'_{\mathcal E,21}\right)
   +\ord(t^{-1}\log t).
\end{aligned}
\end{equation}
The terms containing $\mathcal B_{\mathcal E,11}$ have opposite
signs and therefore cancel in the sum. Thus the coefficient of
$t^{-1/2}$ in $(p+q)/2$ is
\[
 \mathcal U(\widetilde\zeta,t)
 :=\mathcal B'_{\mathcal E,12}+\mathcal B'_{\mathcal E,21}.
\]
Since $Q=pq$, multiplying the two expansions in~\eqref{eq:sii-pq}
yields
\[
 Q(\widetilde x(\widetilde y,t),t)
 =A_1^2+\frac{2A_1}{\sqrt t}\,\mathcal U(\widetilde\zeta,t)
  +\ord(t^{-1}\log t),
\]
uniformly for $\widetilde\zeta\in K$.

To recover the density, we use the expansion of
$\widehat{\widetilde N}$ at infinity. Along the positive imaginary
axis, $\widehat{\widetilde N}=EH D_{\rm II}^{-\sigma_3}$ for
sufficiently large $|\lambda|$. All three factors tend to $I$, so
the coefficient of $\lambda^{-1}$ in their product is the sum of
their respective coefficients. Since $D_{\rm II}^{-\sigma_3}$ is
diagonal, only $E$ and $H$ contribute to the $(1,2)$ entry.
By~\eqref{eq:si-outer}, the coefficient of $\lambda^{-1}$ in $H$
is $\sigma_1/(2A_1)$. Using the expansion of $E$ at infinity,
we therefore obtain
\[
 \bigl(\widehat{\widetilde N}^{[1]}\bigr)_{12}
 =\frac{1}{2A_1}
  +\frac{1}{\sqrt t}\sum_{s\in\mathcal S}(\mathcal B_s)_{12}
  +\ord(t^{-1}\log t),
\]
where the matrices $\mathcal B_s$ are given by~\eqref{eq:sii-residues}.

Since $\max K<0$ and $\widetilde r^\sharp$ has compact support,
the interval $tK$ lies to the left of its support for all
sufficiently large $t$. Both $\widetilde r^\sharp$ and its
derivative therefore vanish throughout $tK$. The left density
formula~\cite{KST26}*{Remark~5.11, (5.32)} then gives
\[
 \frac{1}{\rho(\widetilde x(\widetilde y,t),t)}
 =2\bigl(\widehat{\widetilde N}^{[1]}\bigr)_{12}
 =\frac{1}{A_1}
  +\frac{2}{\sqrt t}\sum_{s\in\mathcal S}(\mathcal B_s)_{12}
  +\ord(t^{-1}\log t),
\]
uniformly for $\widetilde y/t\in K$. At each corresponding
physical point $x=\widetilde x(\widetilde y,t)$, we have
$r(x,t)=\widetilde r^\sharp(\widetilde y)=0$. Hence
$m=\rho\,\e^{2r}$ and $n=\rho\,\e^{-2r}$ give $m=n=\rho$ there.

It remains to determine the physical coordinate. Since
$\widetilde r^\sharp(\widetilde y)=0$, the exact reconstruction
formula~\eqref{eq:rh-x-left} reduces to
\[
 \widetilde x(\widetilde y,t)
 =\widetilde y+A_1^2t-2\log\widehat b_1(\widetilde y,t).
\]
By~\eqref{eq:sii-D0}, $D_0(\widetilde\zeta)$ is positive and
bounded away from zero on $K$. We may therefore take the logarithm
in the first line of~\eqref{eq:sii-b} to obtain
\[
 \log\widehat b_1(\widetilde y,t)
 =\log D_0(\widetilde\zeta)
  +\frac{\mathcal B_{\mathcal E,11}}{\sqrt t}
  +\ord(t^{-1}\log t).
\]
Substitution yields
\begin{equation}\label{eq:sii-x}
 \widetilde x(\widetilde y,t)
 =\widetilde y+A_1^2t-2\log D_0(\widetilde\zeta)
  -\frac{2}{\sqrt t}\mathcal B_{\mathcal E,11}
  +\ord(t^{-1}\log t).
\end{equation}
In particular, $\log\widehat b_1=\ord(1)$ uniformly for
$\widetilde\zeta\in K$. Dividing~\eqref{eq:sii-x} by $t$ gives
\[
 \frac{\widetilde x(\widetilde y,t)}{t}
 =A_1^2+\widetilde\zeta+\ord(t^{-1}),
\]
which proves the sector~II ray relation
in~\eqref{eq:signature-physical-map}.

\smallskip\noindent\textit{The two oscillatory terms.}\enspace
Recall from~\eqref{eq:sii-pq} that the coefficient of $t^{-1/2}$
in $(p+q)/2$ is
\[
 \mathcal U(\widetilde\zeta,t)
 =(\mathcal B_{\mathcal E}'(0))_{12}
  +(\mathcal B_{\mathcal E}'(0))_{21}
 =\operatorname{tr}\!\left(\sigma_1\mathcal B_{\mathcal E}'(0)\right),
\]
where $\widetilde\zeta=\widetilde y/t$,
$\mathcal B_{\mathcal E}=\mathcal E^{-1}\mathcal B\mathcal E$,
and the prime denotes differentiation with respect to $\lambda$.
By~\eqref{eq:sii-residues}, differentiating each term of
$\mathcal B$ at $\lambda=0$ gives $-\mathcal B_s/s^2$.
Since both $\mathcal E$ and $H(s)$ commute with $\sigma_1$,
their conjugations cancel in the trace. Moreover, $|c_s|=1$
and the off-diagonal entries of $Z_{\epsilon_s,1}$ are complex
conjugates by~\eqref{eq:sii-Z1}. Thus
\[
 \mathcal U(\widetilde\zeta,t)
  =-\sum_{s\in\mathcal S}
   \frac{\operatorname{tr}\!\left(\sigma_1 c_s^{\sigma_3}
                  Z_{\epsilon_s,1}(\widetilde{\mathfrak r}(s))c_s^{-\sigma_3}\right)}
        {s^2\sqrt{|g''(s;\widetilde\zeta)|}} =-2\sum_{s\in\mathcal S}
 \frac{\Re\!\left\{
   c_s^2\bigl(Z_{\epsilon_s,1}(\widetilde{\mathfrak r}(s))\bigr)_{12}
 \right\}}
 {s^2 f_s'(s)} .
\]

Recall that $g=\theta_1(\cdot;\widetilde\zeta)$ is odd and that
$\widetilde{\mathfrak r}(-s)=-\overline{\widetilde{\mathfrak r}(s)}$.
Hence $\epsilon_{-s}=-\epsilon_s$, $\nu_{-s}=\nu_s$, and
$f_{-s}'(-s)=f_s'(s)$. The symmetries
$D_{\rm II}(-\bar\lambda)=\overline{D_{\rm II}(\lambda)}$ and
$f_{-s}(-\bar\lambda)=-\overline{f_s(\lambda)}$
in~\eqref{eq:sii-D} and~\eqref{eq:sii-morse} give
$d_{-s}=\overline{d_s}$ upon comparison in~\eqref{eq:sii-Dlocal}.
It follows from~\eqref{eq:sii-local-matrix} that
$c_{-s}=\overline{c_s}$. Likewise, the upper-right entries
in~\eqref{eq:sii-beta} at $s$ and $-s$ are complex conjugates.
The two points therefore contribute equally to the sum.

Pairing $s_1$ with $-s_1$ and $s_2$ with $-s_2$, and substituting
$c_s$ from~\eqref{eq:sii-local-matrix}, we obtain
\begin{equation}\label{eq:sii-U}
 \mathcal U(\widetilde\zeta,t)
 =-4\sum_{s\in\{s_1,s_2\}}
 \frac{\Re\!\left\{
   d_s^{-2}
   \e^{-\ii[t\,g(s;\widetilde\zeta)+\epsilon_s\nu_s\log t]}
   \bigl(Z_{\epsilon_s,1}(\widetilde{\mathfrak r}(s))\bigr)_{12}
 \right\}}
 {s^2\sqrt{|g''(s;\widetilde\zeta)|}} .
\end{equation}
The points $s_1,s_2$ in that formula are
the positive stationary points of the left phase
$g=\theta_1(\cdot;\widetilde\zeta)$ given
by~\eqref{eq:signature-roots}. At each such point,
$\epsilon_s=\operatorname{sgn}g''(s;\widetilde\zeta)$ and
$\nu_s=-(2\pi)^{-1}\log(1-|\widetilde{\mathfrak r}(s)|^2)$,
where $\widetilde{\mathfrak r}$ is the left reflection coefficient
in~\eqref{eq:rh-reflections-band}. The constant $d_s$ is given
by~\eqref{eq:sii-ds}, and the local model coefficient
$Z_{\epsilon_s,1}$ is specified
by~\eqref{eq:sii-Zexp}--\eqref{eq:sii-beta}.
By~\eqref{eq:sii-beta} and $|d_s|=1$,
the term associated with $s$ has amplitude
$4\sqrt{\nu_s}/(s^2\sqrt{|g''(s;\widetilde\zeta)|})$.
It vanishes when $\widetilde{\mathfrak r}(s)=0$.

\subsection{Reconstruction in physical coordinates}
\label{subsec:sii-physical}

By~\eqref{eq:sii-x}, the left reciprocal ray
$\widetilde\zeta=\widetilde y/t$ has limiting physical speed
$\xi=A_1^2+\widetilde\zeta$. To evaluate the oscillatory term at a
prescribed physical point $x$, we also retain the displacement
$-2\log D_0(\widetilde\zeta)$ in~\eqref{eq:sii-x}. Indeed, along
a stationary point $s=s(\widetilde\zeta)$ of the left phase, the
chain rule and $\partial_\lambda g(s;\widetilde\zeta)=0$ give
\[
 \frac{\dd}{\dd\widetilde\zeta}
 g(s(\widetilde\zeta);\widetilde\zeta)
 =\partial_{\widetilde\zeta}g(s(\widetilde\zeta);\widetilde\zeta)
 =A_1l_1(s(\widetilde\zeta)).
\]
Thus a correction of order $t^{-1}$ to the reciprocal ray can
change the phase $t\,g(s;\widetilde\zeta)$ by a term of order one.

\begin{theorem}\label{thm:sector-ii-fields}
Under the assumptions of Section~\ref{sec:notation-assumptions},
suppose that the discrete spectrum is empty. Let $A_1$ and $A_2$
be the left and right background values, respectively, and let
$J\subset(3A_1^2/4,A_1^2)$ be a compact interval. For a physical
ray $\xi=x/t\in J$, set
\begin{equation}\label{eq:sii-physical-ray}
 \widetilde\zeta_0=\xi-A_1^2,
 \qquad
 \widetilde\zeta_x=\widetilde\zeta_0
     +\frac{2}{t}\log D_0(\widetilde\zeta_0),
\end{equation}
where $D_0(\widetilde\zeta)=D_{\rm II}(0_+)$ is given
by~\eqref{eq:sii-D0}. Then the physical fields reconstructed
by~\eqref{eq:rh-fields-left} satisfy
\begin{equation}\label{eq:sii-physical-fields}
 \begin{aligned}
  u(x,t)
  &=A_1+\frac{\mathcal U(\widetilde\zeta_x,t)}{\sqrt t}
       +\ord(t^{-1}\log t),\\
  v(x,t)
  &=A_1+\frac{\mathcal U(\widetilde\zeta_x,t)}{\sqrt t}
       +\ord(t^{-1}\log t),
 \end{aligned}
 \qquad t\to+\infty .
\end{equation}
Moreover, for some $c_J>0$,
\[
 u(x,t)-v(x,t)=\ord(\e^{-c_Jt}).
\]
The estimates are uniform for $x/t\in J$, with constants that may
depend on $J$.

Here $\mathcal U$ is the sum of the two oscillatory terms
in~\eqref{eq:sii-U}. 
The conclusions hold both in the generic case and at a simple
resonance at $\pm A_2^{-1}$.
\end{theorem}

\begin{proof}
Choose a compact interval $K\subset(-A_1^2/4,0)$ whose interior
contains $J-A_1^2$. Applying~\eqref{eq:sii-x} at the endpoints
of $K$ gives
\[
 \widetilde x(t\min K,t)<t\min J,
 \qquad
 \widetilde x(t\max K,t)>t\max J
\]
for all sufficiently large $t$. Since $\widetilde y_x=\rho/A_1>0$,
the map $\widetilde y\mapsto\widetilde x(\widetilde y,t)$ is
strictly increasing. Hence each $x/t\in J$ corresponds to a
unique left label $\widetilde y$ with
$\widetilde\zeta=\widetilde y/t\in K$.

Recall from Section~\ref{subsec:si-rec-fields} that
$\widetilde r^\sharp$ has compact support. Since $\max K<0$,
this support lies to the right of $t\max K$ for all sufficiently
large $t$. Its image in the physical coordinate is therefore
separated from $x$ by a distance of order $t$. Indeed, for
$\eta\in\operatorname{supp}\widetilde r^\sharp$,
\[
 \begin{aligned}
 \widetilde x(\eta,t)-x
 &\ge \widetilde x(t\max K,t)-t\max J=t\bigl(A_1^2+\max K-\max J\bigr)+\ord(1).
 \end{aligned}
\]
The coefficient of $t$ is positive by the choice of $K$. Taking
$c_J=\tfrac12(A_1^2+\max K-\max J)$, we obtain
$\widetilde x(\eta,t)-x\ge c_Jt$ for all sufficiently large $t$.

Subtracting the two Green formulas in~\eqref{eq:rh-fields-left}
now gives
\[
 u(x,t)-v(x,t)
 =\frac{A_1}{2}
  \int_{\operatorname{supp}\widetilde r^\sharp}
  \e^{x-\widetilde x(\eta,t)}
  \left(\e^{2\widetilde r^\sharp(\eta)}
       -\e^{-2\widetilde r^\sharp(\eta)}\right)\,\dd\eta .
\]
The integral is over a fixed compact set, and the exponential is
bounded by $\e^{-c_Jt}$. Hence $u-v=\ord(\e^{-c_Jt})$.
Differentiating the same integral with respect to $x$ gives the
exact identity $(u-v)_x=u-v$. Consequently, the definitions
$p=u-u_x$ and $q=v+v_x$ yield
\[
 p+q=u+v-u_x+v_x=u+v-(u-v)_x.
\]
Since $(u-v)_x=u-v$ at these points, it follows that
\[
 p+q=u+v-(u-v)=2v.
\]
By~\eqref{eq:sii-pq} and~\eqref{eq:sii-U}, it follows that
\[
 v(x,t)
 =A_1+\frac{\mathcal U(\widetilde\zeta,t)}{\sqrt t}
      +\ord(t^{-1}\log t).
\]
The estimate for $u-v$ gives the same expansion for $u$.

It remains to express the exact reciprocal ray
$\widetilde\zeta=\widetilde y/t$ in terms of $x/t$.
Dividing~\eqref{eq:sii-x} by $t$ gives
\[
 \widetilde\zeta
 =\widetilde\zeta_0
  +\frac{2}{t}\log D_0(\widetilde\zeta)
  +\ord(t^{-3/2}).
\]
In~\eqref{eq:sii-D0}, the endpoints of integration depend
smoothly on $\widetilde\zeta$ and remain in a compact subset of
$\dot\Sigma_1$. Thus $\log D_0$ and its derivative are bounded
on $K$. The last display first gives
$\widetilde\zeta-\widetilde\zeta_0=\ord(t^{-1})$, and hence
\[
 \frac{2}{t}
 \bigl(\log D_0(\widetilde\zeta)-\log D_0(\widetilde\zeta_0)\bigr)
 =\ord(t^{-2}).
\]
Using the definition of $\widetilde\zeta_x$
in~\eqref{eq:sii-physical-ray}, we conclude that
\[
 \widetilde\zeta-\widetilde\zeta_x=\ord(t^{-3/2}).
\]

To estimate the effect of this substitution in $\mathcal U$, we
differentiate~\eqref{eq:sii-U} with respect to $\widetilde\zeta$.
The stationary points are simple and remain separated on $K$, so
$s_1,s_2$ depend smoothly on $\widetilde\zeta$, and
$|g''(s;\widetilde\zeta)|$ is bounded away from zero. The factors
$d_s$ in~\eqref{eq:sii-ds} also have bounded derivatives on $K$.
Indeed, after each integration interval is mapped affinely to
$[0,1]$, the difference quotient on the component with endpoint
$s$ extends smoothly to that endpoint. The other component stays
a positive distance from $s$.

The coefficient in~\eqref{eq:sii-beta} remains smooth even at a
zero of $\widetilde{\mathfrak r}(s)$. To see this, write
\[
 \sqrt{\nu_s}\,
 \frac{\widetilde{\mathfrak r}(s)}{|\widetilde{\mathfrak r}(s)|}
 =
 \widetilde{\mathfrak r}(s)
 \left(
   \frac{-\log(1-|\widetilde{\mathfrak r}(s)|^2)}
        {2\pi|\widetilde{\mathfrak r}(s)|^2}
 \right)^{1/2}.
\]
The factor in parentheses under the square root is a smooth
function of $|\widetilde{\mathfrak r}(s)|^2$ with limit $1/(2\pi)$
at zero. The normalized gamma factor is smooth there as well,
since $\Gamma(1)=1$. Thus all amplitude factors in~\eqref{eq:sii-U}
have bounded derivatives on $K$. Differentiating the phase
$t\,g(s;\widetilde\zeta)+\epsilon_s\nu_s\log t$ gives
\[
 \sup_{\widetilde\zeta\in K}
 \bigl|\partial_{\widetilde\zeta}\mathcal U(\widetilde\zeta,t)\bigr|
 \le C_K(1+t+\log t),\qquad t\ge2,
\]
for a constant $C_K$ independent of $t$. Since
$J-A_1^2$ lies in the interior of $K$, the corrected ray
$\widetilde\zeta_x$ also lies in $K$ for large $t$. The mean
value theorem therefore gives
\[
 \frac{1}{\sqrt t}
 \bigl|\mathcal U(\widetilde\zeta,t)
       -\mathcal U(\widetilde\zeta_x,t)\bigr|
 =\ord(t^{-1}).
\]
This proves~\eqref{eq:sii-physical-fields}.
\end{proof}

The two oscillatory terms may equivalently be written at the
fixed reciprocal ray $\widetilde\zeta_0=\xi-A_1^2$ by including
the coordinate displacement explicitly in the phase. For each
positive stationary point $s=s(\widetilde\zeta)$, Taylor expansion
along the stationary point gives
\[
 \begin{aligned}
 t\,g(s(\widetilde\zeta_x);\widetilde\zeta_x)
 &=
 t\,g(s(\widetilde\zeta_0);\widetilde\zeta_0)\\
 &\quad
 +2A_1l_1(s(\widetilde\zeta_0))
       \log D_0(\widetilde\zeta_0)
 +\ord(t^{-1}).
 \end{aligned}
\]
Evaluating the remaining factors in~\eqref{eq:sii-U} at
$\widetilde\zeta_0$ changes $\mathcal U$ by $\ord(t^{-1}\log t)$,
since $\widetilde\zeta_x-\widetilde\zeta_0=\ord(t^{-1})$.
After multiplication by $t^{-1/2}$, this change is absorbed into
the remainder in~\eqref{eq:sii-physical-fields}.
\FloatBarrier

\section{Sector~III asymptotics}
\label{sec:asymptotics-sector-iii}

In sector~III we consider the left RH problem on the rays
$\widetilde y=t\widetilde\zeta$, with $\widetilde\zeta$ in a compact
interval $K\subset(0,2A_1^2)$. By~\eqref{eq:signature-rays}, the
corresponding limiting interval in the right ray variable is
$0<\zeta<2A_1^3/A_2$. In this case, the left phase has one pair of stationary
points. 

We first determine how these stationary points contribute to the leading oscillatory term in the RH
matrix. We then use the expansions of this matrix at $0$ and
$\infty$ to reconstruct the fields and the physical coordinate.

\subsection{The left RH problem in reciprocal coordinates}
\label{subsec:siii-reciprocal}

Consider the left RH problem~\eqref{eq:rh-jump-left} with empty
discrete spectrum. The $g$-function is the original left phase
\[
 g(\lambda;\widetilde\zeta)
 =\theta_1(\lambda;\widetilde\zeta)
 =A_1l_1(\lambda)
   \left(\widetilde\zeta-\frac{2}{\lambda^2}\right).
\]
Let $s=s(\widetilde\zeta)$ be the positive stationary point.
By~\eqref{eq:signature-roots},
\begin{equation}\label{eq:siii-stationary}
 s^2=\frac{4}{A_1^2\bigl(1+\sqrt{1+4\widetilde\zeta/A_1^2}\bigr)},
 \qquad A_1^{-1}<s<\frac{\sqrt2}{A_1}.
\end{equation}
The other stationary point is $-s$. By~\eqref{eq:signature-derivative},
$g'<0$ on $A_1^{-1}<|\lambda|<s$ and $g'>0$ on
\[
 E_{\rm III}=(-\infty,-s)\cup(s,\infty).
\]
Thus $g''(s;\widetilde\zeta)>0$ and $g''(-s;\widetilde\zeta)<0$.
For $\widetilde\zeta\in K$, the two points remain a positive
distance from $\Gamma_1$, and $|g''(\pm s;\widetilde\zeta)|$ is
bounded away from zero.

\smallskip\noindent\textit{Removing the diagonal jump.}\enspace
On $E_{\rm III}=(-\infty,-s)\cup(s,\infty)$, where $g'>0$, the
factorization~\eqref{eq:sector-iii-factorization} leaves the diagonal
factor $\diag(\mathfrak h^{-1},\mathfrak h)$ on the real axis.
As in sector~II, we remove this factor by a scalar conjugation.
Recall that $\mathfrak h=1-|\widetilde{\mathfrak r}|^2$, where
$\widetilde{\mathfrak r}$ is the left reflection coefficient
defined in~\eqref{eq:rh-reflections-band}. Since $\mathfrak h>0$
on $E_{\rm III}$, we use its real logarithm in the formula
from~\eqref{eq:sector-iii-scalar},
\[
 D_{\rm III}(\lambda)
 =\exp\!\left\{
   \frac{l_1(\lambda)}{2\pi\ii}
   \int_{E_{\rm III}}
   \frac{\log\mathfrak h(\mu)}
        {l_1(\mu)(\mu-\lambda)}\,\dd\mu
 \right\}.
\]

The function $D_{\rm III}$ is analytic and nonzero in
$\mathbb C\setminus(\Gamma_1\cup\overline{E_{\rm III}})$.
With the real axis oriented from left to right, its boundary
values satisfy
\[
 \frac{D_{{\rm III},+}}{D_{{\rm III},-}}=\mathfrak h
 \quad\text{on }E_{\rm III},\qquad
 D_{{\rm III},+}D_{{\rm III},-}=1
 \quad\text{on }\dot\Gamma_1.
\]
Indeed, the first identity follows from the Plemelj formula.
For the second, the integral is analytic across $\dot\Gamma_1$,
while $l_{1,+}=-l_{1,-}$ there.

To check the normalization at infinity, observe that
$\widetilde{\mathfrak r}(\mu)=\ord(|\mu|^{-2})$ gives
$\log\mathfrak h(\mu)=\ord(|\mu|^{-4})$. Thus both
$\log\mathfrak h(\mu)/l_1(\mu)$ and
$\mu\log\mathfrak h(\mu)/l_1(\mu)$ are integrable on the two
half-lines. The constant term in $\log D_{\rm III}$ is
\[
 -\frac{1}{2\pi\ii}\int_{E_{\rm III}}
       \frac{\log\mathfrak h(\mu)}{l_1(\mu)}\,\dd\mu=0,
\]
since the integrand is odd and $E_{\rm III}$ is symmetric.
To obtain the same estimate as $\lambda$ approaches either real
half-line, we deform the two tails of the integral. Indeed, in the
strip from Section~\ref{sec:notation-assumptions},
\[
 \mathfrak h(\mu)
 =1-\widetilde{\mathfrak r}(\mu)
       \overline{\widetilde{\mathfrak r}(\bar\mu)}
 =1+\ord(|\mu|^{-4}).
\]
Thus, for sufficiently large $|\Re\mu|$, the real logarithm of
$\mathfrak h$ extends analytically to the strip and remains
$\ord(|\mu|^{-4})$ there. For $\Im\lambda\ge0$, shift the distant
tails a fixed distance below the real axis, joining them to the
undeformed intervals by vertical segments. For $\Im\lambda\le0$,
shift them above the real axis. The Cauchy integral and its
vanishing zeroth moment are unchanged by these deformations.

Denote the resulting integration contour by $E_{\rm III}^{\rm def}$.
Using the vanishing moment, we may write
\[
 \log D_{\rm III}(\lambda)
 =\frac{l_1(\lambda)}{2\pi\ii\lambda}
   \int_{E_{\rm III}^{\rm def}}
   \frac{\mu\log\mathfrak h(\mu)}
        {l_1(\mu)(\mu-\lambda)}\,\dd\mu .
\]
On $|\mu|\le|\lambda|/2$, the Cauchy kernel is bounded by
$2/|\lambda|$. On the remaining tails, the deformation keeps
$|\mu-\lambda|$ bounded away from zero, while
$\mu\log\mathfrak h(\mu)/l_1(\mu)=\ord(|\mu|^{-4})$.
Since $l_1(\lambda)/\lambda\to1$, we obtain
\[
 D_{\rm III}(\lambda)=1+\ord(\lambda^{-1}),
 \qquad \lambda\to\infty,
\]
uniformly up to the real axis from either half-plane.

At the stationary points $\pm s$, both $D_{\rm III}$ and its
inverse are bounded, as follows from the local expansion
\eqref{eq:siii-Dlocal} at $s$ and its reflection at $-s$.
The integral defining $D_{\rm III}$ is analytic near all four
fixed branch points. Since $l_1$ vanishes at $\pm A_1^{-1}$,
we have $D_{\rm III}=1+\ord(l_1)$ there. At $\pm A_2^{-1}$,
the upper and lower branches of $l_1$ extend analytically through
each point, so the corresponding branches of $D_{\rm III}$ extend
there as well and have nonzero limits.

 We now set
\begin{equation}\label{eq:siii-D}
 N_{{\rm III}}^{(0)}=\widehat{\widetilde N}D_{\rm III}^{\sigma_3}.
\end{equation}
$N_{{\rm III}}^{(0)}$ satisfies the following RH problem.

\begin{enumerate}[(i)]
\item \emph{Analyticity and normalization.}
The matrix $N_{{\rm III}}^{(0)}$ is analytic in $\mathbb C\setminus\R$ and
satisfies
\[
 N_{{\rm III}}^{(0)}(\lambda)=I+\ord(\lambda^{-1}),
 \qquad \lambda\to\infty.
\]
Its boundary values are continuous away from the branch points
$\pm A_1^{-1},\pm A_2^{-1}$ and the stationary points
$s_*\in\{-s,s\}$. It is bounded at $0_+$ and $0_-$. 

\item \emph{Jump relation.}
On the real axis, oriented from left to right,
\[
 N_{{\rm III},+}^{(0)}(\lambda)=N_{{\rm III},-}^{(0)}(\lambda)J_{{\rm III}}^{(0)}(\lambda),
 \qquad
 J_{{\rm III}}^{(0)}
 =D_{{\rm III},-}^{-\sigma_3}\,\widehat G_{\rm L}\,
  D_{{\rm III},+}^{\sigma_3}.
\]
Substitution of~\eqref{eq:rh-jump-left} gives
\[
 J_{{\rm III}}^{(0)}(\lambda)=
 \begin{cases}
 \begin{pmatrix}
  1 & -\widetilde{\mathfrak r}\,D_{\rm III}^{-2}\e^{-\ii t g}\\
  \overline{\widetilde{\mathfrak r}}\,D_{\rm III}^{2}\e^{\ii t g}
    & \mathfrak h
 \end{pmatrix},
 & \lambda\in\dot\Sigma_1\setminus\overline{E_{\rm III}},\\[5mm]
 \begin{pmatrix}
  \mathfrak h &
  -\dfrac{\widetilde{\mathfrak r}\,\e^{-\ii t g}}
          {D_{{\rm III},-}D_{{\rm III},+}}\\[2mm]
  \overline{\widetilde{\mathfrak r}}\,
       D_{{\rm III},-}D_{{\rm III},+}\e^{\ii t g} & 1
 \end{pmatrix},
 & \lambda\in E_{\rm III},\\[5mm]
 -\ii\begin{pmatrix}
  0&1\\
  1&D_{{\rm III},-}^{2}\omega
 \end{pmatrix},
 & \lambda\in\dot\Sigma_0,\\[4mm]
 -\ii\sigma_1,
 & \lambda\in\dot\Gamma_2,
 \end{cases}
\]
where $\omega(\lambda)=\widetilde{\mathfrak r}(\lambda)
\e^{-\ii t g_+(\lambda)}$ as in~\eqref{eq:si-mixed}.

\item \emph{Behavior at the stationary points.}
For each $s_*\in\{-s,s\}$, $N_{{\rm III}}^{(0)}(\lambda)$ is bounded as
$\lambda\to s_*$ from either half-plane. Indeed,
$N_{{\rm III}}^{(0)}D_{\rm III}^{-\sigma_3}=\widehat{\widetilde N}$ has finite
one-sided limits at $s_*$, an interior point of $\dot\Sigma_1$.
The logarithmic term in $\log D_{\rm III}$ is a purely imaginary
multiple of $\log(\lambda-s_*)$, so its real part depends only on
the bounded angle $\arg(\lambda-s_*)$. Hence $D_{\rm III}$ and
$D_{\rm III}^{-1}$ are bounded near $s_*$, and so is $N_{{\rm III}}^{(0)}$.

\item \emph{Behavior at $\pm A_1^{-1}$.}
At $\lambda_\ast=\pm A_1^{-1}$, the integral
in~\eqref{eq:sector-iii-scalar} is analytic and $l_1(\lambda)\to0$. Hence
$D_{\rm III}(\lambda)=1+\ord(l_1(\lambda))$, and the branch-point
bound for the left RH problem gives
\[
 N_{{\rm III}}^{(0)}(\lambda)=\ord\bigl(|\lambda-\lambda_\ast|^{-1/4}\bigr),
 \qquad \lambda\to\lambda_\ast .
\]

\item \emph{Behavior at $\pm A_2^{-1}$.}
Let $\lambda_\ast=\pm A_2^{-1}$.
The upper and lower boundary values of $D_{\rm III}$ extend
holomorphically to $\lambda_\ast$ from their respective sides and
are nonzero there. Thus the behavior of $N_{{\rm III}}^{(0)}$ at these two
branch points is determined by the coefficient $\gamma_2$ in the
threshold expansion of $c_{11}$.

\begin{itemize}
\item \emph{Generic case $(\gamma_2\ne0)$.}
Both columns of $N_{{\rm III}}^{(0)}(\lambda)$ are bounded as
$\lambda\to\lambda_\ast$ from either half-plane.

\item \emph{Simple resonance $(\gamma_2=0)$.}
In this case
\[
 N_{{\rm III}}^{(0)}(\lambda)=\ord\bigl(|\lambda-\lambda_\ast|^{-1/2}\bigr),
 \qquad \lambda\to\lambda_\ast.
\]
The column conditions are more precise. As $\lambda\to\lambda_\ast$
along $\dot\Sigma_0$, the first column of $N_{{\rm III},+}^{(0)}$ and the
second column of $N_{{\rm III},-}^{(0)}$ are bounded. For the other two
columns, \eqref{eq:rh-resonant-columns} gives
\[
 \begin{aligned}
 \bigl(N_{{\rm III},+}^{(0)}\bigr)^{(2)}
 -\frac{\widehat\tau_{\lambda_\ast,+}}
        {D_{{\rm III},+}(\lambda_\ast)^2\,l_2(\lambda_+)}
  \bigl(N_{{\rm III},+}^{(0)}\bigr)^{(1)}
 &=\ord(1),\\[2mm]
 \bigl(N_{{\rm III},-}^{(0)}\bigr)^{(1)}
 -\frac{\widehat\tau_{\lambda_\ast,-}\,
         D_{{\rm III},-}(\lambda_\ast)^2}{l_2(\lambda_-)}
  \bigl(N_{{\rm III},-}^{(0)}\bigr)^{(2)}
 &=\ord(1).
 \end{aligned}
\]
Indeed, right multiplication by $D_{{\rm III},\pm}^{\sigma_3}$
multiplies the first column by $D_{{\rm III},\pm}$ and the second
by $D_{{\rm III},\pm}^{-1}$. In the two coefficients above we may
evaluate these factors at $\lambda_\ast$, since their variations
are $\ord(|\lambda-\lambda_\ast|)$ and $l_2(\lambda_\pm)$
vanishes to square-root order.
\end{itemize}
\end{enumerate}

For reconstruction at $0_+$, the substitution $\mu\mapsto-\mu$
shows that the integral in~\eqref{eq:sector-iii-scalar} is even
in $\lambda$ near zero. The upper branch of $l_1$ is also even
there, with $l_1(0_+)=\ii/A_1$. Consequently,
\begin{equation}\label{eq:siii-D0}
 D_{{\rm III},0}(\widetilde\zeta):=D_{\rm III}(0_+)
 =\exp\!\left\{
   \frac{1}{2\pi A_1}\int_{E_{\rm III}}
   \frac{\log\mathfrak h(\mu)}{\mu l_1(\mu)}\,\dd\mu
 \right\}>0,
 \qquad D_{\rm III}'(0_+)=0 .
\end{equation}

\smallskip\noindent\textit{Opening the lenses.}\enspace
On $\dot\Sigma_1\setminus\{-s,s\}$, write $J_{{\rm III}}^{(0)}=B_{{\rm III},-}B_{{\rm III},+}$.
With the triangular matrices $U$ and $L$ used
in~\eqref{eq:sii-lens-factors}, we have
\begin{equation}\label{eq:siii-lens-factors}
\renewcommand{\arraystretch}{1.55}
\begin{array}{c|cc}
 &B_{{\rm III},-}&B_{{\rm III},+}\\ \hline
 A_1^{-1}<|\lambda|<s
 &
 L\!\left(\overline{\widetilde{\mathfrak r}}\,
           D_{\rm III}^{2}\e^{\ii t g}\right)
 &
 U\!\left(-\widetilde{\mathfrak r}\,
           D_{\rm III}^{-2}\e^{-\ii t g}\right)
 \\[1mm]
 |\lambda|>s
 &
 U\!\left(-\dfrac{\widetilde{\mathfrak r}}{\mathfrak h}
           D_{{\rm III},-}^{-2}\e^{-\ii t g}\right)
 &
 L\!\left(\dfrac{\overline{\widetilde{\mathfrak r}}}{\mathfrak h}
           D_{{\rm III},+}^{2}\e^{\ii t g}\right).
\end{array}
\end{equation}
The first row follows from~\eqref{eq:sector-i-factorization},
since $D_{\rm III}$ is continuous across these intervals.
The second follows from~\eqref{eq:sector-iii-factorization}.
Here $\mathfrak h$ is positive on the real intervals and tends
to $1$ at infinity, so its continuation is bounded away from zero
in sufficiently narrow lenses.

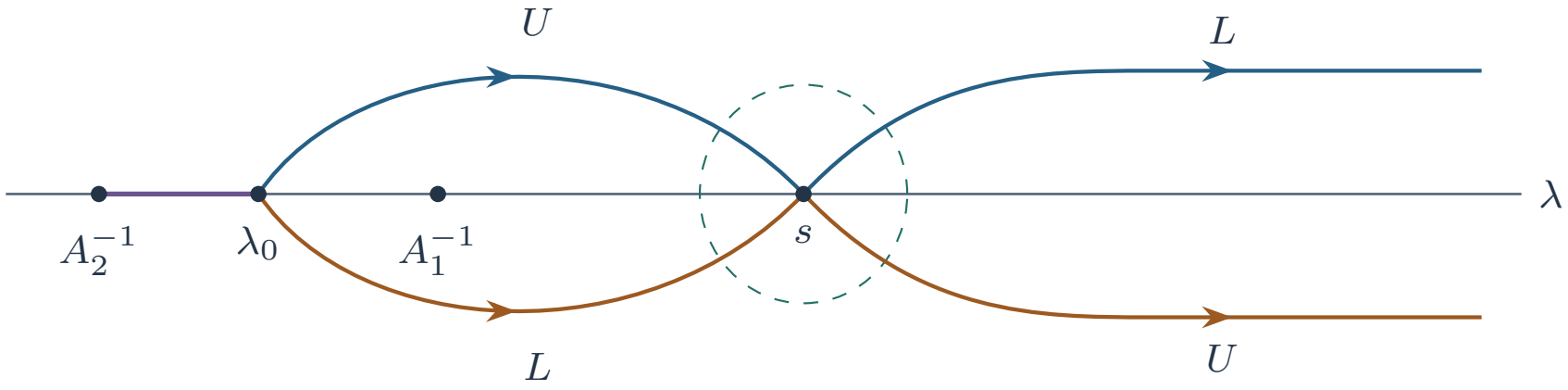
\begin{figure}[htbp]
\centering
\begin{tikzpicture}[x=.95cm,y=1cm]
 \draw[rh real] (.1,0)--(11.5,0);
 \draw[rhViolet,line width=1pt] (.8,0)--(2,0);
 \draw[rhTeal,dashed] (6.1,0) circle (.78);
 \foreach \yy/\col in {1/rhBlue,-1/rhAmber}{
  \begin{scope}[yscale=\yy]
   \draw[\col,rh lip,rh mid arrow=.48] (2,0)
    .. controls (2.75,1.05) and (4.92,1.18) .. (6.1,0);
   \draw[\col,rh lip,rh mid arrow=.65] (6.1,0)
    .. controls (6.97,.87) and (7.85,.88) .. (8.7,.88)
    --(11.2,.88);
  \end{scope}}
 \foreach \xx/\lab in {.8/{A_2^{-1}},2/{\lambda_0},
                       3.35/{A_1^{-1}},6.1/{s}}{
  \node[rh dot] at (\xx,0){};
  \node[rh label,below=3pt] at (\xx,0){$\lab$};}
 \node[rh label] at (4.1,1.23){$U$};
 \node[rh label] at (4.1,-1.23){$L$};
 \node[rh label] at (9.25,1.17){$L$};
 \node[rh label] at (9.25,-1.17){$U$};
 \node[rh label,right] at (11.5,0){$\lambda$};
\end{tikzpicture}
\caption{Sector~III lens contours near the positive stationary
point $s$. The dashed circle bounds the local disk. At $s$, the
upper lip changes from an upper triangular jump to a lower
triangular jump, as in~\eqref{eq:siii-lens-factors}. The violet
interval carries the remaining nonconstant real jump. Reflection
across the imaginary axis gives the contours near $-s$, with the
lips again oriented from left to right.}
\label{fig:siii-lenses}
\end{figure}

We continue $B_{{\rm III},+}$ above the real axis and $B_{{\rm III},-}$ below it. The
continuation of the conjugate reflection coefficient is
$\widetilde{\mathfrak r}^{\,*}(\lambda)
=\overline{\widetilde{\mathfrak r}(\bar\lambda)}$. Near
$\pm A_1^{-1}$ we use the continuation established in
Section~\ref{subsubsec:si-reciprocal}. Indeed, the coefficient
of $k_1=A_1l_1$ in the endpoint expansion of $g$ is
$\widetilde\zeta-2A_1^2$, which is bounded above by a negative
constant on $K$. The lips can therefore pass around these branch
points and meet the real axis at $\pm\lambda_0$, with
$A_2^{-1}<\lambda_0<A_1^{-1}$. Figure~\ref{fig:siii-lenses} shows how the upper and lower lens
contours extend from $\lambda_0$, pass on either side of
$A_1^{-1}$, and meet again at the stationary point $s$. By~\eqref{eq:si-band-identity},
\[
 J_{{\rm III}}^{(0)}=B_{{\rm III},-}(-\ii\sigma_1)B_{{\rm III},+},
 \qquad \lambda_0<|\lambda|<A_1^{-1}.
\]
At infinity the upper lip carries $\e^{\ii t g}$ and the lower
lip carries $\e^{-\ii t g}$. Since
$g(\lambda;\widetilde\zeta)=A_1\widetilde\zeta\lambda+
\ord(\lambda^{-1})$ and $\min K>0$, both factors decay on
horizontal tails at a fixed distance from the real axis.

Define
\begin{equation}\label{eq:siii-open}
 N_{{\rm III}}^{(1)}=
 \begin{cases}
 N_{{\rm III}}^{(0)}B_{{\rm III},+}^{-1},&\text{in an upper lens},\\
 N_{{\rm III}}^{(0)}B_{{\rm III},-},&\text{in a lower lens},\\
 N_{{\rm III}}^{(0)},&\text{elsewhere}.
 \end{cases}
\end{equation}
The matrix $N_{{\rm III}}^{(1)}$ satisfies the following RH problem.

\begin{enumerate}[(i)]
\item \emph{Analyticity and normalization.}
The matrix $N_{{\rm III}}^{(1)}$ is analytic off the cut $\Gamma_1$ and the
upper and lower lens contours. It has no poles and satisfies
\[
 N_{{\rm III}}^{(1)}(\lambda)=I+\ord(\lambda^{-1}),
 \qquad \lambda\to\infty.
\]
Near $0_\pm$ it coincides with $N_{{\rm III}}^{(0)}$ and is bounded.

\item \emph{Jump relation.}
Orient the cut and all lens contours from left to right.
The boundary values satisfy
\[
 N_{{\rm III},+}^{(1)}(\lambda)=N_{{\rm III},-}^{(1)}(\lambda)J_{{\rm III}}^{(1)}(\lambda),
\]
where
\[
 J_{{\rm III}}^{(1)}(\lambda)=
 \begin{cases}
  B_{{\rm III},+}(\lambda),
    & \lambda\text{ on an upper lens contour},\\[1mm]
  B_{{\rm III},-}(\lambda),
    & \lambda\text{ on a lower lens contour},\\[2mm]
  -\ii\begin{pmatrix}
       0&1\\
       1&D_{{\rm III},-}(\lambda)^2\omega(\lambda)
      \end{pmatrix},
    & A_2^{-1}<|\lambda|<\lambda_0,\quad \lambda\in\R,\\[4mm]
  -\ii\sigma_1,
    & \lambda\in\dot\Gamma_2
      \ \text{or}\ \lambda_0<|\lambda|<A_1^{-1},\quad \lambda\in\R.
 \end{cases}
\]
Here $\omega(\lambda)=\widetilde{\mathfrak r}(\lambda)
\e^{-\ii t g_+(\lambda)}$ as in~\eqref{eq:si-mixed}.

\item \emph{Behavior at the stationary points.}
At each stationary point $s_*\in\{-s,s\}$, $N_{{\rm III}}^{(1)}(\lambda)$
remains bounded as $\lambda\to s_*$ within any of the regions
between the lens contours. Indeed, $N_{{\rm III}}^{(0)}$ is bounded there,
and the factors in~\eqref{eq:siii-open} are bounded for fixed $t$
because $D_{\rm III}^{\pm1}$ are bounded and $\mathfrak h(s_*)>0$.
At $\pm\lambda_0$, $N_{{\rm III}}^{(1)}$ has finite limits from each of the
adjoining regions.

\item \emph{Behavior at the branch points.}
At $\lambda_\ast=\pm A_1^{-1}$, the continued triangular factors
are bounded, so $N_{{\rm III}}^{(1)}$ satisfies the same fourth-root bound
as $N_{{\rm III}}^{(0)}$,
\[
 N_{{\rm III}}^{(1)}(\lambda)=\ord\bigl(|\lambda-\lambda_\ast|^{-1/4}\bigr),
 \qquad \lambda\to\lambda_\ast.
\]

At $\lambda_\ast=\pm A_2^{-1}$, the lenses lie outside a
neighborhood of the branch point. Hence $N_{{\rm III}}^{(1)}=N_{{\rm III}}^{(0)}$
there, and the two endpoint cases are as follows.
\begin{itemize}
\item \emph{Generic case $(\gamma_2\ne0)$.}
Both columns of $N_{{\rm III}}^{(1)}$ are bounded as $\lambda\to\lambda_\ast$
from either half-plane.

\item \emph{Simple resonance $(\gamma_2=0)$.}
The matrix satisfies
$N_{{\rm III}}^{(1)}(\lambda)=\ord(|\lambda-\lambda_\ast|^{-1/2})$.
Along $\dot\Sigma_0$, the first column of $N_{{\rm III},+}^{(1)}$ and the
second column of $N_{{\rm III},-}^{(1)}$ are bounded. The other two columns
satisfy the same relations as for $N_{{\rm III}}^{(0)}$, namely
\eqref{eq:rh-resonant-columns} with the upper and lower coefficients
replaced by
\[
 D_{{\rm III},+}(\lambda_\ast)^{-2}\widehat\tau_{\lambda_\ast,+},
 \qquad
 D_{{\rm III},-}(\lambda_\ast)^2\widehat\tau_{\lambda_\ast,-},
\]
respectively.
\end{itemize}
\end{enumerate}

\smallskip\noindent\textit{The outer model and the fixed endpoints.}\enspace
On $|\lambda|<A_2^{-1}$ and on
$\lambda_0<|\lambda|<A_1^{-1}$ the jump is exactly
$-\ii\sigma_1$. On $A_2^{-1}<|\lambda|<\lambda_0$, the real
exponential in $\omega$ decays at a rate bounded away from zero
by~\eqref{eq:signature-left-band}. The outer RH problem is to find $H$ with the following properties.
\begin{enumerate}[(i)]
\item $H$ is analytic in $\mathbb C\setminus\Gamma_1$ and tends to $I$ at infinity.
\item On the cut, oriented from left to right, $H_+=H_-(-\ii\sigma_1)$.
\item At each end of the cut, $H(\lambda)=\ord(|\lambda\mp A_1^{-1}|^{-1/4})$.
\end{enumerate}
This is precisely the background problem solved in sector~I, so its solution
is the same matrix $H$ given in~\eqref{eq:si-outer}.

Near $\pm A_1^{-1}$ the jumps of $N_{{\rm III}}^{(1)}$ and $H$ agree
exactly. Their quotient is analytic in a punctured disk about each
endpoint and grows at most as the inverse square root of the
distance to that endpoint. Both singularities are therefore
removable.

Near each of the endpoints $\pm A_2^{-1}$, we construct a local
matrix that has the same jump as $N_{\rm III}^{(1)}$ near the
endpoint and matches the outer matrix $H$ on the boundary of the
disk. Choose two disjoint disks centered at $\pm A_2^{-1}$, small
enough to avoid zero, the other branch points, and the lens contours.
In each disk, choose a smooth cutoff $\chi$ on the real diameter,
equal to one near the center and zero near the boundary, as
in~\eqref{eq:si-local-cauchy}. The local matrix
$P_{\rm III}^{\rm fix}$ satisfies the following conditions.

\begin{enumerate}[(i)]
\item \emph{Analyticity and jump relation.}
The matrix $P_{\rm III}^{\rm fix}$ is analytic in each open
half-disk. Orient the real diameter from left to right and denote
its upper and lower boundary values by $P_{{\rm III},+}^{\rm fix}$
and $P_{{\rm III},-}^{\rm fix}$, respectively. Then
\[
 P_{{\rm III},+}^{\rm fix}(\lambda)
 =P_{{\rm III},-}^{\rm fix}(\lambda)
 \begin{cases}
  -\ii\sigma_1,
    & \lambda\in\dot\Gamma_2,\\[2mm]
  -\ii\begin{pmatrix}
       0&1\\
       1&\chi(\lambda)D_{{\rm III},-}(\lambda)^2\omega(\lambda)
      \end{pmatrix},
    & \lambda\in\dot\Sigma_0 .
 \end{cases}
\]
Thus $\chi$ acts only on the $(2,2)$ entry of the mixed jump.
Where $\chi=1$, the jump agrees with that of $N_{\rm III}^{(1)}$.
Where $\chi=0$, it reduces to the jump $-\ii\sigma_1$ of $H$.

\item \emph{Behavior at the endpoint.}
Let $\lambda_\ast$ be the center of the disk. In the generic case
$\gamma_2\ne0$, both columns of $P_{\rm III}^{\rm fix}$ remain
bounded as $\lambda\to\lambda_\ast$ from either half-disk. At a
simple resonance, $\gamma_2=0$, we have
\[
 P_{\rm III}^{\rm fix}(\lambda)
 =\ord\!\left(|\lambda-\lambda_\ast|^{-1/2}\right).
\]
The first column remains bounded in the upper half-disk, and the
second column remains bounded in the lower half-disk.

\item \emph{Matching on the circle.}
On the boundary of each disk,
\[
 P_{\rm III}^{\rm fix}(\lambda)H(\lambda)^{-1}
 =I+\ord(\e^{-c_Kt}),\qquad t\to+\infty,
\]
for some $c_K>0$, uniformly on both circles and for
$\widetilde\zeta\in K$.
\end{enumerate}

As in sector~I these conditions are realized by a Cauchy integral. With the
mixed part of the diameter oriented from left to right, put
\[
 \Phi_{\rm III}(\lambda)=\frac1{2\pi\ii}\int_{\text{diameter}\,\cap\,\dot\Sigma_0}
 \frac{\chi(\mu)D_{{\rm III},-}(\mu)^2\omega(\mu)}{\mu-\lambda}\,\dd\mu .
\]
Then $P_{\rm III}^{\rm fix}=H(I+\Phi_{\rm III}E_{12})$ above the diameter
and $P_{\rm III}^{\rm fix}=H(I+\Phi_{\rm III}E_{21})$ below it.
The Plemelj formula gives the stated jump, and the support of $\chi$
is separated from the circle.

The additional scalar
factor extends holomorphically from below and is nonzero at the
endpoint. In the generic case $\gamma_2\ne0$, the density
vanishes to square-root order and the local quotient is bounded.
At a simple resonance the density has at most an inverse
square-root singularity. The quotient then has at most a simple
pole. Along the upper side of the mixed interval, the first
columns of both $N_{{\rm III}}^{(1)}$ and the local matrix are bounded.
The adjugate calculation in Section~\ref{subsubsec:si-reciprocal}
therefore gives an inverse square-root bound for the quotient
on this interval, excluding the pole. In both cases the error
on the boundary of the endpoint disk is $\ord(\e^{-c_Kt})$.

\subsection{The local RH problem at a stationary point}
\label{subsec:siii-local}

In sector~III the left phase has two simple stationary points,
$\pm s$, with $s>0$ given by~\eqref{eq:siii-stationary}. On the
parts of the lens contours that stay a fixed positive distance from
$\pm s$, the exponential factors in~\eqref{eq:siii-lens-factors}
decay uniformly as $t\to\infty$. Near either point the phase varies
quadratically, so at distances of order $t^{-1/2}$ its variation is
of order $t^{-1}$. The exponential factors therefore remain of order
one on this scale.

We proceed as in Section~\ref{subsec:sii-local} for sector~II.
In a disk about each of the two stationary points, we use the
parabolic-cylinder model to construct a local approximation to
$N_{\rm III}^{(1)}$ and match it to the outer matrix $H$ on the
boundary of the disk.

\smallskip\noindent\textit{The local coordinate and the lens contours.}\enspace
Let $\lambda_*\in\{-s,s\}$. As $\widetilde\zeta$ varies in $K$,
the two stationary points remain separated from each other and
from $\Gamma_1$. We may therefore take disjoint disks about
$\pm s$ of the same radius, independent of $\widetilde\zeta$.
As in sector~II, set
\[
 \epsilon_{\lambda_*}
 =\operatorname{sgn}g''(\lambda_*;\widetilde\zeta),
 \qquad
 \nu_{\lambda_*}
 =-\frac{1}{2\pi}\log\mathfrak h(\lambda_*).
\]
Here $\epsilon_s=1$ and $\epsilon_{-s}=-1$. In the disk about
$\lambda_*$, define $f_{\lambda_*}$ by
\begin{equation}\label{eq:siii-morse}
 f_{\lambda_*}(\lambda)^2
 =2\epsilon_{\lambda_*}
   \bigl(g(\lambda;\widetilde\zeta)
        -g(\lambda_*;\widetilde\zeta)\bigr),
 \qquad
 f_{\lambda_*}(\lambda_*)=0,\qquad
 f_{\lambda_*}'(\lambda_*)>0.
\end{equation}
Indeed, dividing the right-hand side by $(\lambda-\lambda_*)^2$
gives an analytic function whose value at $\lambda_*$ is
$|g''(\lambda_*;\widetilde\zeta)|$. Taking its square root
positive at $\lambda_*$ gives
\[
 f_{\lambda_*}'(\lambda_*)
 =\sqrt{|g''(\lambda_*;\widetilde\zeta)|}.
\]
In particular, $f_{\lambda_*}$ is a conformal coordinate in a
sufficiently small disk. With $k=\sqrt t\,f_{\lambda_*}(\lambda)$,
equation~\eqref{eq:siii-morse} gives the exact identity
\[
 t\,g(\lambda;\widetilde\zeta)
 =t\,g(\lambda_*;\widetilde\zeta)
  +\frac{\epsilon_{\lambda_*}k^2}{2}.
\]
Thus the constant phase is evaluated at $\lambda_*$, while the
variation of the phase across the disk is described by $k^2/2$.

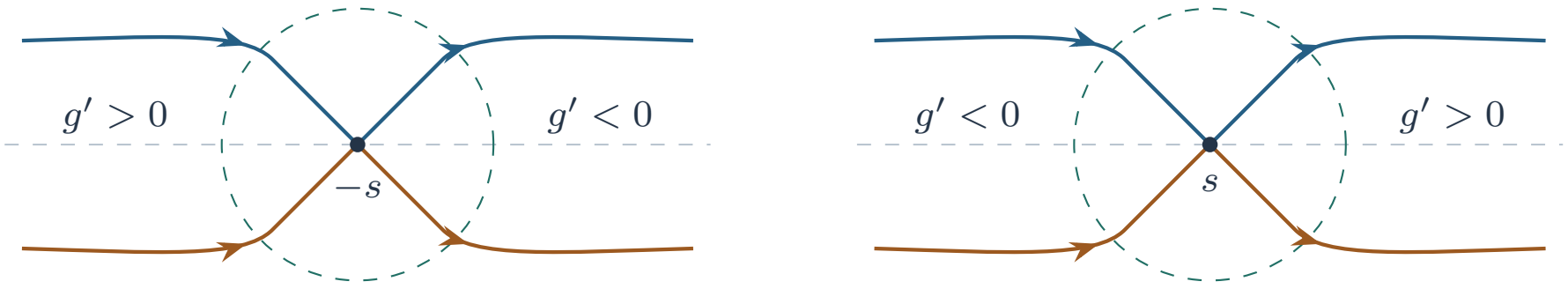
\begin{figure}[htbp]
\centering
\begin{tikzpicture}[x=1cm,y=1cm,font=\footnotesize]
 \foreach \shift/\point/\leftsign/\rightsign in
   {0/{-s}/{g'>0}/{g'<0},6.4/{s}/{g'<0}/{g'>0}}{
  \begin{scope}[xshift=\shift cm]
   \draw[rh guide,dashed] (-2.65,0)--(2.65,0);
   \draw[rhTeal,dashed] (0,0) circle (1.02);
   \foreach \yy/\col in {1/rhBlue,-1/rhAmber}{
    \begin{scope}[yscale=\yy]
     \draw[\col,rh lip,rh mid arrow=.60]
       (-2.52,.78) .. controls (-1.50,.81) and (-.86,.86)
       .. (-.64,.64)--(0,0);
     \draw[\col,rh lip,rh mid arrow=.40]
       (0,0)--(.64,.64)
       .. controls (.86,.86) and (1.50,.81) .. (2.52,.78);
    \end{scope}}
   \node[rh dot] at (0,0){};
   \node[rh label,below=3pt] at (0,0){$\point$};
   \node[rh label] at (-1.82,.22){$\leftsign$};
   \node[rh label] at (1.82,.22){$\rightsign$};
  \end{scope}}
\end{tikzpicture}
\caption{The lens contours in neighborhoods of $-s$ and $s$ in the
$\lambda$-plane. The dashed circles bound the stationary-point disks.
At either point the two arcs on the left are oriented toward the
stationary point and the two arcs on the right are oriented away
from it.}
\label{fig:siii-local-disks}
\end{figure}

Inside each disk we choose the lens arcs to be the preimages of
the rays
\[
 \arg k=\frac{\pi}{4},\quad \frac{3\pi}{4},\quad
        -\frac{3\pi}{4},\quad -\frac{\pi}{4}.
\]
On each arc, the exponential in the corresponding triangular
factor has modulus $\e^{-|k|^2/2}$. Figure~\ref{fig:siii-local-disks}
shows how these arcs join the lens contours
of Figure~\ref{fig:siii-lenses}. The global contours are oriented
from left to right at both stationary points.

\smallskip\noindent\textit{The scalar factor near $\pm s$.}\enspace
The lens jumps also contain $D_{\rm III}^{\pm2}$. To obtain their
local form, we separate the power of $f_{\lambda_*}$ from the
constant factor in $D_{\rm III}$. We first do this at $s$. Here
$E_{\rm III}$ extends to the right of $s$, so we use the principal
logarithm of $-f_s(\lambda)$, whose cut in the disk lies along
this part of the real axis. Then
\begin{equation}\label{eq:siii-Dlocal}
 D_{\rm III}(\lambda)
 =d_{{\rm III},s}\,(-f_s(\lambda))^{-\ii\nu_s}
 \left[1+\ord\!\left(
   |\lambda-s|\bigl(1+|\log|\lambda-s||\bigr)\right)\right],
 \qquad \lambda\to s .
\end{equation}

To compute $d_{{\rm III},s}$, subtract the value of
$\log\mathfrak h(\mu)/l_1(\mu)$ at $\mu=s$ on the finite interval
$(s,2s)$. For real $\lambda<s$ close to $s$, the part of the
integral with constant density is proportional to
\[
 \int_s^{2s}\frac{\dd\mu}{\mu-\lambda}
 =\log(2s-\lambda)-\log(s-\lambda).
\]
The second term gives the power $(-f_s)^{-\ii\nu_s}$.
The first tends to $\log s$, and the change from $s-\lambda$
to $|f_s(\lambda)|$ contributes $\log f_s'(s)$ to the constant.
Consequently,
\begin{equation}\label{eq:siii-ds}
 d_{{\rm III},s}
 =[s f_s'(s)]^{\ii\nu_s}
 \exp\!\left\{
 \frac{l_1(s)}{2\pi\ii}
 \int_{E_{\rm III}}
 \left(
   \frac{\log\mathfrak h(\mu)}{l_1(\mu)}
   -\mathbf 1_{(s,2s)}(\mu)
      \frac{\log\mathfrak h(s)}{l_1(s)}
 \right)\frac{\dd\mu}{\mu-s}
 \right\}.
\end{equation}
The difference in parentheses vanishes linearly at $s$, so the
integrand has a finite limit there. It is also integrable at
infinity. The integral is real and $s f_s'(s)>0$, which gives
$|d_{{\rm III},s}|=1$. After the endpoint value has been subtracted,
the same Cauchy integral estimate as in
Section~\ref{subsec:sii-local} gives the remainder
in~\eqref{eq:siii-Dlocal}, uniformly up to the lens arcs.

The expansion at $-s$ follows from
\[
 D_{\rm III}(-\bar\lambda)=\overline{D_{\rm III}(\lambda)},
 \qquad
 f_{-s}(-\bar\lambda)=-\overline{f_s(\lambda)}.
\]
Thus $d_{{\rm III},-s}=\overline{d_{{\rm III},s}}$ and
$\nu_{-s}=\nu_s$. In particular, at either stationary point
the leading term of $D_{\rm III}$ is
\[
 d_{{\rm III},\lambda_*}
 \bigl(-\epsilon_{\lambda_*}f_{\lambda_*}(\lambda)\bigr)^{
       -\ii\epsilon_{\lambda_*}\nu_{\lambda_*}}.
\]

\smallskip\noindent\textit{The model RH problem in the $k$-plane.}\enspace
Fix $\lambda_*\in\{-s,s\}$. In the local coordinate
$k=\sqrt{t}\,f_{\lambda_*}(\lambda)$, the phase satisfies
\[
 t\bigl(g(\lambda;\widetilde\zeta)-g(\lambda_*;\widetilde\zeta)\bigr)
 =\frac{\epsilon_{\lambda_*}k^2}{2},
 \qquad \epsilon_{-s}=-1,\quad \epsilon_s=1.
\]
To obtain the model jumps, we evaluate the scattering coefficients
in~\eqref{eq:siii-lens-factors} at $\lambda_*$ and use the leading
term of $D_{\rm III}$ from~\eqref{eq:siii-Dlocal} at $s$ and its
reflection at $-s$. We restore the constant diagonal factors when
matching the model to the outer matrix in~\eqref{eq:siii-local-matrix}.

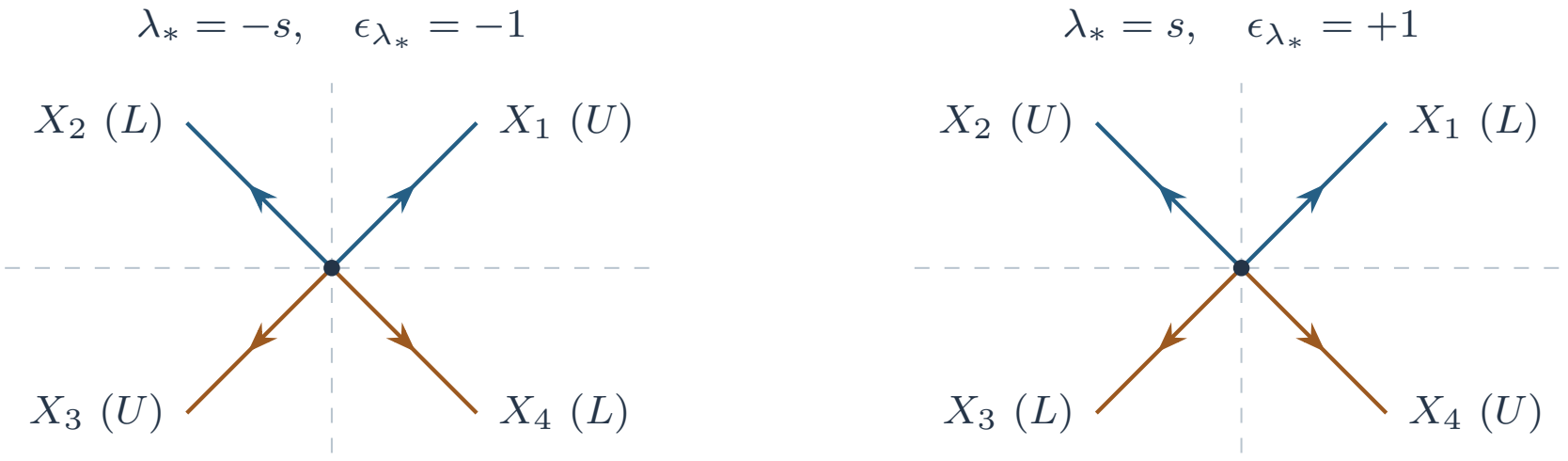
\begin{figure}[htbp]
\centering
\begin{tikzpicture}[x=1cm,y=1cm,font=\footnotesize]
 \foreach \shift/\point/\signval/\ur/\ul/\ll/\lr in
   {0/{-s}/{-1}/U/L/U/L,6.4/{s}/{+1}/L/U/L/U}{
   \begin{scope}[xshift=\shift cm]
     \draw[rh guide,dashed] (-2.3,0)--(2.3,0);
     \draw[rh guide,dashed] (0,-1.30)--(0,1.30);

     \draw[rhBlue,rh lip,rh mid arrow=.58] (0,0)--(1.02,1.02);
     \draw[rhBlue,rh lip,rh mid arrow=.58] (0,0)--(-1.02,1.02);
     \draw[rhAmber,rh lip,rh mid arrow=.58] (0,0)--(-1.02,-1.02);
     \draw[rhAmber,rh lip,rh mid arrow=.58] (0,0)--(1.02,-1.02);

     \node[rh dot] at (0,0) {};
     \node[rh label,anchor=west] at (1.05,1.02)  {$X_1\ (\ur)$};
     \node[rh label,anchor=east] at (-1.05,1.02) {$X_2\ (\ul)$};
     \node[rh label,anchor=east] at (-1.05,-1.02){$X_3\ (\ll)$};
     \node[rh label,anchor=west] at (1.05,-1.02) {$X_4\ (\lr)$};
     \node[rh label] at (0,1.68)
       {$\lambda_*=\point,\quad\epsilon_{\lambda_*}=\signval$};
   \end{scope}
 }
\end{tikzpicture}
\caption{The oriented model cross at $-s$ (left) and at $s$ (right).
The plus side of each ray lies to the left as one follows its arrow
away from the origin. The letters $U$ and $L$ indicate whether the
jump on that ray is upper or lower triangular. The two columns
of~\eqref{eq:siii-cross} follow the same order as the panels.}
\label{fig:siii-local-cross}
\end{figure}

The four lens arcs through $\lambda_*$ become the rays
\[
 X_1:\ \arg k=\frac{\pi}{4},\qquad
 X_2:\ \arg k=\frac{3\pi}{4},\qquad
 X_3:\ \arg k=-\frac{3\pi}{4},\qquad
 X_4:\ \arg k=-\frac{\pi}{4}.
\]
In Figure~\ref{fig:siii-local-disks}, the upper and lower lens
contours are both directed from left to right. Thus they approach
the stationary point along $X_2$ and $X_3$ and leave it along
$X_1$ and $X_4$. For the model RH problem we direct all four rays
away from $k=0$, as shown in Figure~\ref{fig:siii-local-cross}.
This reverses $X_2$ and $X_3$. On each of these two rays the plus
and minus sides are interchanged, so we take the inverse of the
corresponding lens jump.

For $\epsilon=\epsilon_{\lambda_*}$, let
$Z_\epsilon(k;\widetilde{\mathfrak r}(\lambda_*))$ satisfy the
following RH problem.

\begin{enumerate}[(i)]
\item \emph{Analyticity and normalization.}
$Z_\epsilon$ is analytic off the cross
$X_1\cup X_2\cup X_3\cup X_4$ and tends to $I$ as $k\to\infty$.

\item \emph{Jump relation.}
On each outward ray the boundary values satisfy
$Z_{\epsilon,+}=Z_{\epsilon,-}J_\epsilon$. As
in~\eqref{eq:siii-lens-factors}, $U$ and $L$ have ones on the
diagonal, with their argument in the upper-right and lower-left
entry, respectively. The jumps are
\begin{equation}\label{eq:siii-cross}
\renewcommand{\arraystretch}{1.65}
\begin{array}{c|cc}
 & J_{-1}\quad(\lambda_*=-s) & J_{+1}\quad(\lambda_*=s)\\ \hline
 X_1 &
 U\!\left(-\widetilde{\mathfrak r}(-s)\,
       k^{-2\ii\nu_s}\e^{\ii k^2/2}\right) &
 L\!\left(\overline{\widetilde{\mathfrak r}(s)}\,
       k^{-2\ii\nu_s}\e^{\ii k^2/2}\right)\\
 X_2 &
 L\!\left(-\dfrac{\overline{\widetilde{\mathfrak r}(-s)}}{\mathfrak h(-s)}
       k^{2\ii\nu_s}\e^{-\ii k^2/2}\right) &
 U\!\left(\dfrac{\widetilde{\mathfrak r}(s)}{\mathfrak h(s)}
       k^{2\ii\nu_s}\e^{-\ii k^2/2}\right)\\
 X_3 &
 U\!\left(\dfrac{\widetilde{\mathfrak r}(-s)}{\mathfrak h(-s)}
       k^{-2\ii\nu_s}\e^{\ii k^2/2}\right) &
 L\!\left(-\dfrac{\overline{\widetilde{\mathfrak r}(s)}}{\mathfrak h(s)}
       k^{-2\ii\nu_s}\e^{\ii k^2/2}\right)\\
 X_4 &
 L\!\left(\overline{\widetilde{\mathfrak r}(-s)}\,
       k^{2\ii\nu_s}\e^{-\ii k^2/2}\right) &
 U\!\left(-\widetilde{\mathfrak r}(s)\,
       k^{2\ii\nu_s}\e^{-\ii k^2/2}\right).
\end{array}
\end{equation}
All powers of $k$ use the principal logarithm. The same exponent
$\nu_s=-(2\pi)^{-1}\log\mathfrak h(s)$ occurs in both columns,
since $\mathfrak h=1-|\widetilde{\mathfrak r}|^2$ and
$\widetilde{\mathfrak r}(-s)=-\overline{\widetilde{\mathfrak r}(s)}$.
On each ray the exponential involving $k^2$ has modulus
$\e^{-|k|^2/2}$.

\item \emph{Behavior at the origin.}
$Z_\epsilon$ is bounded as $k\to0$ within each of the four sectors
between adjacent rays.
\end{enumerate}

For example, consider the jump on $X_2$ at $\lambda_*=s$. The upper
lens over $(A_1^{-1},s)$ carries the upper triangular factor with
off-diagonal entry
$-\widetilde{\mathfrak r}\,D_{\rm III}^{-2}\e^{-\ii t g}$.
Reversing the orientation changes the sign of this entry. The
$k$-dependent power coming from $D_{\rm III}^{-2}$ is
$(-k)^{2\ii\nu_s}$. Since $\arg k=3\pi/4$ on $X_2$, we have
$\log(-k)=\log k-\ii\pi$ and hence
\[
 (-k)^{2\ii\nu_s}
 =\e^{2\pi\nu_s}k^{2\ii\nu_s}
 =\frac{k^{2\ii\nu_s}}{\mathfrak h(s)}.
\]
This gives both the positive sign and the denominator
$\mathfrak h(s)$ in the $X_2$ entry of $J_{+1}$.

The jumps in~\eqref{eq:siii-cross} agree with those
in~\eqref{eq:sii-cross} for the same sign $\epsilon_{\lambda_*}$
and reflection coefficient $\widetilde{\mathfrak r}(\lambda_*)$.
The condition at the origin and the normalization at infinity
also agree. By uniqueness, the solution is the parabolic-cylinder
matrix of Section~\ref{subsec:sii-local} evaluated at these
parameters. Thus~\eqref{eq:sii-Zexp} gives
\[
 Z_{\epsilon_{\lambda_*}}
   \bigl(k;\widetilde{\mathfrak r}(\lambda_*)\bigr)
 =I+\frac{Z_{\epsilon_{\lambda_*},1}
          \bigl(\widetilde{\mathfrak r}(\lambda_*)\bigr)}{k}
   +\ord(k^{-2}),
 \qquad k\to\infty.
\]
The coefficient of $k^{-1}$ has zero diagonal entries. Its
$(1,2)$ entry is given by~\eqref{eq:sii-beta} with
$\epsilon=\epsilon_{\lambda_*}$ and the reflection coefficient
evaluated at $\lambda_*$. Its $(2,1)$ entry is the complex conjugate
of the $(1,2)$ entry by~\eqref{eq:sii-Z1}. If
$\widetilde{\mathfrak r}(\lambda_*)=0$, all four jumps equal $I$,
so the model matrix is $I$ and this coefficient vanishes.

As $\widetilde\zeta$ varies over $K$, the points $\pm s$ remain
in a compact subset of $\dot\Sigma_1$, where
$\widetilde{\mathfrak r}$ is continuous and
$|\widetilde{\mathfrak r}|<1$. The model parameters therefore lie
in a compact subset of the open unit disk. The bounds for
$Z_\epsilon$ and its inverse in Section~\ref{subsec:sii-local},
as well as the $\ord(k^{-2})$ remainder above, are consequently
uniform for $\widetilde\zeta\in K$.

\smallskip\noindent\textit{The local matrix and its matching to $H$.}\enspace
Fix $\lambda_*\in\{-s,s\}$ and set
$k=\sqrt t\,f_{\lambda_*}(\lambda)$ as in~\eqref{eq:siii-morse}.
To pass from the model jumps~\eqref{eq:siii-cross} to the leading
terms of the lens jumps~\eqref{eq:siii-lens-factors}, we restore
the factors independent of $k$. These can all be read from
$D_{\rm III}^{-1}\e^{-\ii t g/2}$, since an upper triangular
entry contains its square and a lower triangular entry contains
its inverse square.

By~\eqref{eq:siii-Dlocal} and its reflection at $-s$, the leading
term of $D_{\rm III}^{-1}$ at $\lambda_*$ is
\[
 d_{{\rm III},\lambda_*}^{-1}
 \bigl(-\epsilon_{\lambda_*}f_{\lambda_*}(\lambda)\bigr)
       ^{\ii\epsilon_{\lambda_*}\nu_{\lambda_*}}
 =
 d_{{\rm III},\lambda_*}^{-1}
 t^{-\ii\epsilon_{\lambda_*}\nu_{\lambda_*}/2}
 (-\epsilon_{\lambda_*}k)^{\ii\epsilon_{\lambda_*}\nu_{\lambda_*}}.
\]
Here $d_{{\rm III},s}$ is given by~\eqref{eq:siii-ds} and
$d_{{\rm III},-s}=\overline{d_{{\rm III},s}}$. The phase identity
in~\eqref{eq:siii-morse} gives the exact factorization
\[
 \e^{-\ii t g(\lambda;\widetilde\zeta)/2}
 =
 \e^{-\ii t g(\lambda_*;\widetilde\zeta)/2}
 \e^{-\ii\epsilon_{\lambda_*}k^2/4}.
\]
Denote the resulting factor independent of $k$ in
$D_{\rm III}^{-1}\e^{-\ii t g/2}$ by $c_{{\rm III},\lambda_*}$.
Conjugation by $c_{{\rm III},\lambda_*}^{\sigma_3}$ then multiplies
the upper-right entry of each model jump by $c_{{\rm III},\lambda_*}^2$
and the lower-left entry by $c_{{\rm III},\lambda_*}^{-2}$, as
required. Since the model matrix tends to $I$ as $k\to\infty$,
we multiply it on the left by the outer matrix $H$ from
\eqref{eq:si-outer}. This gives the local approximation to
$N_{\rm III}^{(1)}$ in the disk about $\lambda_*$,
\begin{equation}\label{eq:siii-local-matrix}
 \begin{aligned}
 c_{{\rm III},\lambda_*}
 &=d_{{\rm III},\lambda_*}^{-1}
   t^{-\ii\epsilon_{\lambda_*}\nu_{\lambda_*}/2}
   \e^{-\ii t g(\lambda_*;\widetilde\zeta)/2},\\
 P_{{\rm III},\lambda_*}(\lambda)
 &=H(\lambda)c_{{\rm III},\lambda_*}^{\sigma_3}
   Z_{\epsilon_{\lambda_*}}\!
   \left(\sqrt t\,f_{\lambda_*}(\lambda);
         \widetilde{\mathfrak r}(\lambda_*)\right)
   c_{{\rm III},\lambda_*}^{-\sigma_3}.
 \end{aligned}
\end{equation}
In particular, $|c_{{\rm III},\lambda_*}|=1$, since
$|d_{{\rm III},\lambda_*}|=1$ and both $\nu_{\lambda_*}$ and
$g(\lambda_*;\widetilde\zeta)$ are real.

The local matrix satisfies the following RH conditions.

\begin{enumerate}[(i)]
\item \emph{Analyticity and behavior at the stationary point.}
$P_{{\rm III},\lambda_*}$ is analytic in the disk off the four
lens arcs. It remains bounded as $\lambda\to\lambda_*$ within
each sector between adjacent arcs. Indeed, $H$ is analytic and
invertible throughout the disk, and the model matrix and its
inverse are bounded in each sector. These bounds are uniform
for $\widetilde\zeta\in K$.

\item \emph{Jump relation.}
On each arc oriented away from $\lambda_*$, the boundary values
satisfy
\[
 P_{{\rm III},\lambda_*,+}
 =P_{{\rm III},\lambda_*,-}\,
  c_{{\rm III},\lambda_*}^{\sigma_3}
  J_{\epsilon_{\lambda_*}}(k)
  c_{{\rm III},\lambda_*}^{-\sigma_3},
 \qquad k=\sqrt t\,f_{\lambda_*}(\lambda),
\]
where $J_{\epsilon_{\lambda_*}}$ is given by~\eqref{eq:siii-cross}.
The factor $H$ cancels from this relation because it has the same
boundary value on both sides of each arc. In the global lens
orientation, directed from left to right, the jump is inverted on
the arcs corresponding to $X_2$ and $X_3$.

\item \emph{Matching on the circle.}
The coordinate $f_{\lambda_*}$ has a simple zero at $\lambda_*$,
with $f_{\lambda_*}'(\lambda_*)=\sqrt{|g''(\lambda_*;\widetilde\zeta)|}$
bounded away from zero on $K$. Thus the disks can be chosen so that
$|f_{\lambda_*}(\lambda)|\ge c_K|\lambda-\lambda_*|$ throughout
each disk. On its boundary, which has fixed radius, $|k|$ therefore
tends to infinity uniformly as $t\to\infty$. Substituting the
large-$k$ expansion~\eqref{eq:sii-Zexp} into
\eqref{eq:siii-local-matrix} gives
\begin{equation}\label{eq:siii-match}
 P_{{\rm III},\lambda_*}(\lambda)H(\lambda)^{-1}
 =I+\frac{1}{\sqrt t}\,
 \frac{H(\lambda)c_{{\rm III},\lambda_*}^{\sigma_3}
       Z_{\epsilon_{\lambda_*},1}(\widetilde{\mathfrak r}(\lambda_*))
       c_{{\rm III},\lambda_*}^{-\sigma_3}H(\lambda)^{-1}}
      {f_{\lambda_*}(\lambda)}
 +\ord(t^{-1}).
\end{equation}
Here $Z_{\epsilon_{\lambda_*},1}$ is the coefficient given
in~\eqref{eq:sii-Z1}--\eqref{eq:sii-beta}, evaluated at
$\widetilde{\mathfrak r}(\lambda_*)$. The remainder is uniform
on both circles for $\widetilde\zeta\in K$.
\end{enumerate}

It remains to estimate the difference between the exact and model
jumps on the four arcs \emph{inside} each disk. In the model jump,
$\widetilde{\mathfrak r}$, its Schwarz conjugate, and
$\mathfrak h^{-1}$ are replaced by their values at $\lambda_*$.
Since these functions are analytic near $\lambda_*$, the error
in each coefficient is $\ord(|\lambda-\lambda_*|)$. Replacing
$D_{\rm III}^{\pm2}$ by the corresponding leading power
in~\eqref{eq:siii-Dlocal} introduces the relative error
\[
 \ord\!\left(
   |\lambda-\lambda_*|
   \bigl(1+\lvert\log|\lambda-\lambda_*|\rvert\bigr)
 \right).
\]
The remaining powers of $k$ are bounded on each ray, since their
exponents are purely imaginary and $\nu_{\lambda_*}$ is bounded
on $K$. Both errors multiply the same exponential. Its modulus
on the corresponding arc is exactly $\e^{-|k|^2/2}$ by
\eqref{eq:siii-morse}.

To see how these estimates enter the error RH problem, denote by
$P_-$ and $P_+$ the traces of $P_{{\rm III},\lambda_*}$ in the
global lens orientation, and by $J_{\rm III}^{(1)}$ the jump of
$N_{\rm III}^{(1)}$ on the same arc. The jump of
$N_{\rm III}^{(1)}P_{{\rm III},\lambda_*}^{-1}$ is
$P_-J_{\rm III}^{(1)}P_+^{-1}$. Subtracting $I$ gives
\[
 P_-J_{\rm III}^{(1)}P_+^{-1}-I
 =P_-\bigl(J_{\rm III}^{(1)}-P_-^{-1}P_+\bigr)P_+^{-1}.
\]
The difference in parentheses is precisely the difference between
the exact and model jumps estimated above. Since $P_-$ and
$P_+^{-1}$ are uniformly bounded and
$|k|=\sqrt t\,|f_{\lambda_*}(\lambda)|
\ge c_K\sqrt t\,|\lambda-\lambda_*|$, we obtain
\begin{equation}\label{eq:siii-gaussian}
 \bigl\|P_-J_{\rm III}^{(1)}P_+^{-1}-I\bigr\|
 \le C_K|\lambda-\lambda_*|
 \bigl(1+\lvert\log|\lambda-\lambda_*|\rvert\bigr)
 \e^{-c_Kt|\lambda-\lambda_*|^2}.
\end{equation}
This bound holds on all four arcs in each disk.
On the two boundary circles, the leading error is the
$t^{-1/2}$ term displayed in~\eqref{eq:siii-match}.

\subsection{The error problem}
\label{subsec:siii-error}

\begin{figure}[htbp]
\centering
\begin{tikzpicture}[
  x=.88cm,y=1cm,font=\footnotesize,
  errlabel/.style={fill=white,inner sep=2pt,align=center},
  errlead/.style={draw=rhMuted,line width=.4pt}
]
 \draw[rh guide,dashed] (.10,0)--(13.85,0);
 \draw[rhViolet,line width=1.15pt,rh mid arrow=.65]
   (1.84,0)--(3.50,0);

 \foreach \sg/\col in {1/rhBlue,-1/rhAmber}{
  \begin{scope}[yscale=\sg]
   \draw[\col,rh lip,rh mid arrow=.48]
     (3.50,0) .. controls (4.25,.95) and (6.50,1.15)
              .. (7.55,.65);
   \draw[\col,rh lip,rh mid arrow=.56]
     (8.85,.65) .. controls (9.50,1.08) and (10.10,.88)
              .. (11.05,.88)--(13.65,.88);
   \draw[\col,rh lip,rh mid arrow=.52] (7.55,.65)--(8.20,0);
   \draw[\col,rh lip,rh mid arrow=.52] (8.20,0)--(8.85,.65);
  \end{scope}
 }

 \foreach \xx/\rr in {1.48/.70,8.20/.91924}{
  \draw[rhTeal,line width=.9pt,rh mid arrow=.34]
    (\xx+\rr,0) arc[start angle=0,end angle=-360,radius=\rr];
 }

 \foreach \xx/\lab in {1.48/{A_2^{-1}},3.50/{\lambda_0},
                       5.55/{A_1^{-1}},8.20/{s}}{
  \node[rh dot] at (\xx,0){};
  \node[rh label,below=2pt,fill=white,inner sep=1pt]
    at (\xx,-.03){$\lab$};
 }
 \node[rh label,right] at (13.85,0){$\lambda$};

 \draw[errlead] (1.48,.70)--(1.48,1.38);
 \node[errlabel,anchor=south] at (1.48,1.38)
   {Endpoint circle\\$\ord(\e^{-c_Kt})$};

 \draw[errlead] (2.64,0)--(2.64,-1.20);
 \node[errlabel,anchor=north] at (2.64,-1.20)
   {Mixed interval\\$\ord(\e^{-c_Kt})$};

 \draw[errlead] (8.20,.91924)--(8.20,1.40);
 \node[errlabel,anchor=south] at (8.20,1.40)
   {Stationary-point circle\\$\ord(t^{-1/2})$};

 \draw[errlead] (8.56,-.36)--(9.48,-1.35);
 \node[errlabel,anchor=north] at (9.48,-1.35)
   {Local cross, $r=|\lambda-s|$\\
    $\ord\!\left(r(1+|\log r|)\e^{-c_Ktr^2}\right)$};

 \draw[errlead] (12.04,.88)--(12.04,1.38);
 \node[errlabel,anchor=south] at (12.04,1.38)
   {Exterior lips\\$\ord\!\left(\e^{-c_Kt}
                      (1+|\lambda|)^{-2}\right)$};
\end{tikzpicture}
\caption[Error contour in sector~III]{Bounds for $W_{\rm III}$ in
the jump $I+W_{\rm III}$ on the part of the contour in $\Re\lambda>0$.
The circle about $s$ carries the matching error~\eqref{eq:siii-match}.
The four arcs inside it carry the residual jumps estimated
in~\eqref{eq:siii-gaussian}. The violet segment begins where $\chi$
first differs from one and ends at $\lambda_0$. The dashed real
intervals carry the identity jump. Reflection gives the contours
in $\Re\lambda<0$, with both circles again oriented clockwise and
all lens arcs directed from left to right.}
\label{fig:siii-error}
\end{figure}
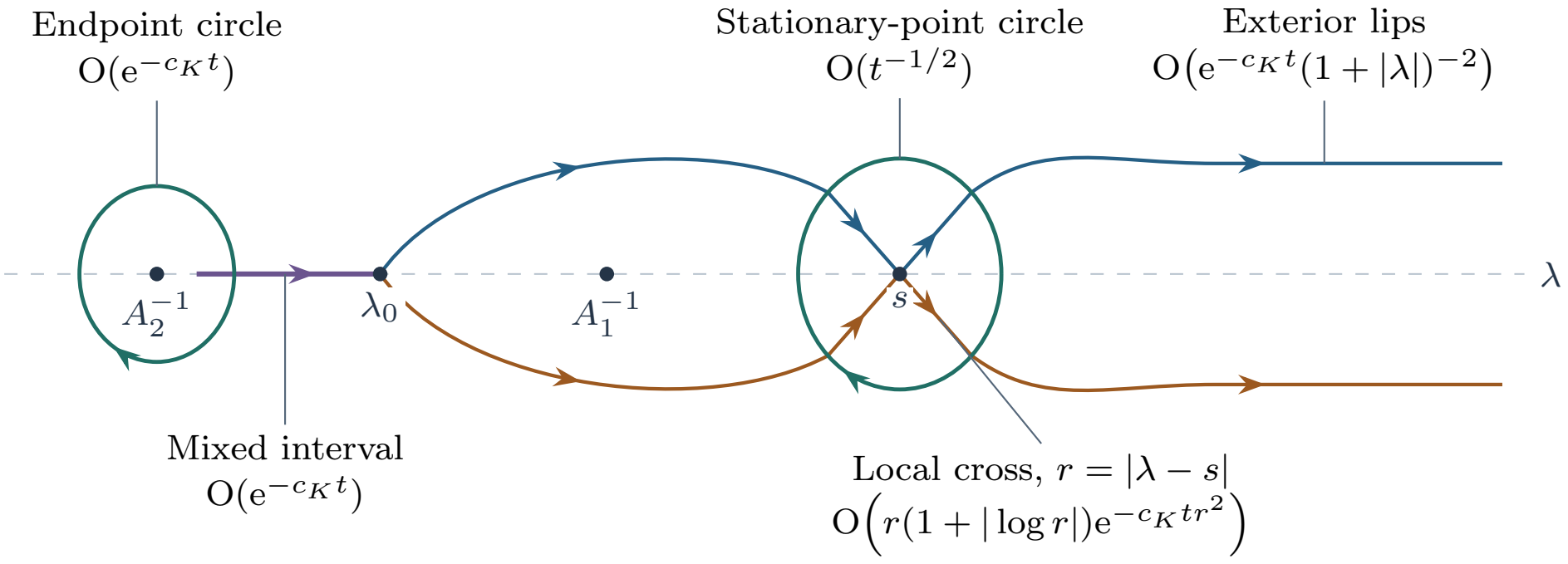

Fix a compact interval $K\subset(0,2A_1^2)$ for the left ray variable
$\widetilde\zeta=\widetilde y/t$. All estimates below are uniform for
$\widetilde\zeta\in K$ as $t\to+\infty$. To compare $N_{\rm III}^{(1)}$
with the approximations constructed above, set
\[
 P_{\rm III}(\lambda)=
 \begin{cases}
 P_{{\rm III},\lambda_*}(\lambda),
   &\text{in the disk about }\lambda_*,\quad \lambda_*=\pm s,\\
 P_{\rm III}^{\rm fix}(\lambda),
   &\text{in either of the disks about }\pm A_2^{-1},\\
 H(\lambda),&\text{outside the four disks}.
 \end{cases}
\]
Here $P_{{\rm III},\lambda_*}$ is the local matrix
in~\eqref{eq:siii-local-matrix}, $P_{\rm III}^{\rm fix}$ is the
fixed-endpoint matrix constructed in Section~\ref{subsec:siii-reciprocal},
and $H$ is the outer matrix in~\eqref{eq:si-outer}. Define the error
matrix by
\[
 \mathcal R_{\rm III}=N_{\rm III}^{(1)}P_{\rm III}^{-1}.
\]
Its contour $\Gamma_{\rm III}$ consists of the four disk boundaries,
the lens arcs, and the portions of the mixed intervals where a real
jump remains. Figure~\ref{fig:siii-error} shows these parts of the
contour in $\Re\lambda>0$.

The RH problem for $\mathcal R_{\rm III}$ is as follows.
\begin{enumerate}[(i)]
\item \emph{Analyticity and normalization.}
The matrix $\mathcal R_{\rm III}$ is analytic in
$\mathbb C\setminus\Gamma_{\rm III}$ and satisfies
\[
 \mathcal R_{\rm III}(\lambda)=I+\ord(\lambda^{-1}),
 \qquad \lambda\to\infty.
\]
It is analytic in a fixed disk about zero, since there the jumps of
$N_{\rm III}^{(1)}$ and $H$ agree and both matrices have bounded
one-sided limits.

\item \emph{Jump relation.}
Write $\mathcal R_{{\rm III},+}=\mathcal R_{{\rm III},-}(I+W_{\rm III})$.
On each oriented arc, the definition of $\mathcal R_{\rm III}$ gives
\[
 I+W_{\rm III}
 =P_{{\rm III},-}J_{\rm III}^{(1)}P_{{\rm III},+}^{-1},
\]
where $J_{\rm III}^{(1)}$ is the jump of $N_{\rm III}^{(1)}$ and is
taken to be $I$ on the disk boundaries.

\emph{Disk boundaries.}
Orient each circle clockwise. Its plus side is the exterior, where
$P_{\rm III}=H$, and its minus side is the interior, where
$P_{\rm III}$ is the local matrix. Thus the jump on the circle about
$\lambda_*=\pm s$ is $P_{{\rm III},\lambda_*}H^{-1}$.
Its first correction to $I$ is the $t^{-1/2}$ term
in~\eqref{eq:siii-match}. On the two circles about $\pm A_2^{-1}$,
the jump is $P_{\rm III}^{\rm fix}H^{-1}=I+\ord(\e^{-c_Kt})$.

\emph{Lens arcs.}
Keep the left-to-right orientation of Figure~\ref{fig:siii-lenses}.
Outside the disks, the jump is $HB_{{\rm III},+}H^{-1}$ on an upper
arc and $HB_{{\rm III},-}H^{-1}$ on a lower arc, with
$B_{{\rm III},\pm}$ given by~\eqref{eq:siii-lens-factors}.
These jumps are exponentially close to $I$, with the additional
factor $(1+|\lambda|)^{-2}$ on the unbounded arcs. On each of the
four arcs inside the disk about $\lambda_*=\pm s$, the jump is
\[
 I+W_{\rm III}
 =P_{{\rm III},\lambda_*,-}J_{\rm III}^{(1)}
  P_{{\rm III},\lambda_*,+}^{-1}.
\]
Both traces of the local matrix are taken in the orientation of the
lens arc. The pointwise bound for $W_{\rm III}$ on these arcs is
\eqref{eq:siii-gaussian}.

\emph{Real intervals.}
Extend $\chi$ by zero outside the disks about $\pm A_2^{-1}$. On
$A_2^{-1}<|\lambda|<\lambda_0$ the jump is
\[
 I+W_{\rm III}
 =H_-\bigl(I+(1-\chi)D_{{\rm III},-}^{\,2}\omega E_{21}\bigr)H_-^{-1}.
\]
It equals $I$ near $\pm A_2^{-1}$, where $\chi=1$. The support of
$1-\chi$ on these intervals stays a positive distance from both
endpoints $\pm A_2^{-1}$. There the prefactor is bounded, and the
real exponential in~\eqref{eq:si-mixed} gives
$W_{\rm III}=\ord(\e^{-c_Kt})$. All other open real intervals carry
the identity jump.

\item \emph{Endpoints and junctions.}
The fixed-endpoint analysis in Section~\ref{subsec:siii-reciprocal}
shows that the singularities at $\pm A_1^{-1}$ and $\pm A_2^{-1}$
are removable. At $\pm A_2^{-1}$ this holds both in the generic case
and at a simple resonance.
At $\lambda_*=\pm s$, both $N_{\rm III}^{(1)}$ and
$P_{{\rm III},\lambda_*}^{-1}$ are bounded in each sector between
adjacent arcs. Thus $\mathcal R_{\rm III}$ is bounded at each
vertex for fixed $t$, and a circle of radius tending to zero about
the vertex gives a vanishing contribution to the Cauchy integral.
The error matrix is also bounded at the lens junctions and at the
intersections with the disk boundaries.
\end{enumerate}

\smallskip\noindent\textit{Estimates on the error contour.}\enspace
On the cross about $\lambda_*=\pm s$, write $r=|\lambda-\lambda_*|$.
By~\eqref{eq:siii-gaussian},
\[
 \|W_{\rm III}(\lambda)\|
 \le C_K r(1+|\log r|)\e^{-c_Ktr^2}.
\]
Arc length is comparable to $\dd r$ on each of the four arcs. To
estimate the norms, set $u=\sqrt t\,r$. For $t\ge2$ the right-hand
side is bounded by
\[
 C_K t^{-1/2}\log t\,u(1+|\log u|)\e^{-c_Ku^2}.
\]
The function of $u$ in this bound is bounded, integrable, and
square integrable on $(0,\infty)$. Since $\dd r=t^{-1/2}\dd u$,
integration gives a further factor $t^{-1/2}$ in the $L^1$ norm
and $t^{-1/4}$ in the $L^2$ norm. Hence, on the union of the two
crosses,
\[
 \|W_{\rm III}\|_\infty=\ord(t^{-1/2}\log t),\qquad
 \|W_{\rm III}\|_2=\ord(t^{-3/4}\log t),\qquad
 \|W_{\rm III}\|_1=\ord(t^{-1}\log t).
\]

On the two stationary-point circles, \eqref{eq:siii-match} gives
$W_{\rm III}=\ord(t^{-1/2})$. Their lengths are fixed, so the same
bound holds in all three norms. The remaining jumps contribute
exponentially small terms to these norms, since the finite arcs
have uniformly bounded length and $(1+|\lambda|)^{-2}$ is integrable
on the unbounded arcs. On the full contour this gives
\begin{equation}\label{eq:siii-norms}
 \|W_{\rm III}\|_{L^\infty(\Gamma_{\rm III})}
 =\ord(t^{-1/2}\log t),\qquad
 \|W_{\rm III}\|_{L^2(\Gamma_{\rm III})}
 +\|W_{\rm III}\|_{L^1(\Gamma_{\rm III})}
 =\ord(t^{-1/2}).
\end{equation}

\smallskip\noindent\textit{Solution of the error RH problem.}\enspace
With the convention of Section~\ref{subsec:si-error}, let $C_-$
be the boundary value of the Cauchy integral on the minus side of
$\Gamma_{\rm III}$, and set $C_{W_{\rm III}}f=C_-(fW_{\rm III})$.
The disks have fixed radii and remain separated on $K$. The lens
arcs can be chosen uniformly smooth, with uniformly transverse
intersections and straight tails. Thus $C_-$ is bounded on
$L^2(\Gamma_{\rm III})$ uniformly on $K$. By~\eqref{eq:siii-norms},
\[
 \|C_{W_{\rm III}}\|_{L^2\to L^2}
 \le \|C_-\|_{L^2\to L^2}\,\|W_{\rm III}\|_\infty
 =\ord(t^{-1/2}\log t).
\]

The additive jump is
$\mathcal R_{{\rm III},+}-\mathcal R_{{\rm III},-}
 =\mathcal R_{{\rm III},-}W_{\rm III}$. The normalization at infinity
therefore gives the Cauchy representation
\[
 \mathcal R_{\rm III}(\lambda)
 =I+\frac{1}{2\pi\ii}
   \int_{\Gamma_{\rm III}}
   \frac{\mathcal R_{{\rm III},-}(\mu)W_{\rm III}(\mu)}
        {\mu-\lambda}\,\dd\mu .
\]
Taking its minus boundary value gives
\[
 (\mathrm{Id}-C_{W_{\rm III}})(\mathcal R_{{\rm III},-}-I)
 =C_-(W_{\rm III}).
\]
For sufficiently large $t$, the norm of $C_{W_{\rm III}}$ is less
than one. The Neumann series then gives
\[
 \mathcal R_{{\rm III},-}-I
 =(\mathrm{Id}-C_{W_{\rm III}})^{-1}C_-(W_{\rm III}),
 \qquad
 \|\mathcal R_{{\rm III},-}-I\|_2=\ord(t^{-1/2}),
\]
where the $L^2$ estimate follows from~\eqref{eq:siii-norms}. In
particular,
\[
 \|(\mathcal R_{{\rm III},-}-I)W_{\rm III}\|_1
 \le \|\mathcal R_{{\rm III},-}-I\|_2\,\|W_{\rm III}\|_2
 =\ord(t^{-1}).
\]
At a fixed positive distance from $\Gamma_{\rm III}$ the Cauchy
kernel is bounded. We may therefore replace
$\mathcal R_{{\rm III},-}W_{\rm III}$ by $W_{\rm III}$ in the
integral with an error of order $t^{-1}$.

\smallskip\noindent\textit{Contribution of the two stationary points.}\enspace
The $L^1$ bound on the two crosses gives a contribution of order
$t^{-1}\log t$ to the Cauchy integral. Thus only the matching jumps
on the circles about $\pm s$ can contribute at order $t^{-1/2}$.
On the circle about $\lambda_*$, the numerator of the first
correction in~\eqref{eq:siii-match} is analytic throughout the
disk. Since $f_{\lambda_*}$ has a simple zero at its center, this
correction has residue $t^{-1/2}\mathcal B^{\rm III}_{\lambda_*}$,
where
\begin{equation}\label{eq:siii-residues}
 \begin{aligned}
 \mathcal B^{\rm III}_{\lambda_*}(\widetilde\zeta,t)
 &=
 \frac{H(\lambda_*)c_{{\rm III},\lambda_*}^{\sigma_3}
 Z_{\epsilon_{\lambda_*},1}(\widetilde{\mathfrak r}(\lambda_*))
 c_{{\rm III},\lambda_*}^{-\sigma_3}H(\lambda_*)^{-1}}
 {f_{\lambda_*}'(\lambda_*)},
 \qquad \lambda_*=\pm s,\\[1mm]
 \mathcal B^{\rm III}(\lambda;\widetilde\zeta,t)
 &=\frac{\mathcal B^{\rm III}_s(\widetilde\zeta,t)}{\lambda-s}
  +\frac{\mathcal B^{\rm III}_{-s}(\widetilde\zeta,t)}{\lambda+s}.
 \end{aligned}
\end{equation}
Here $s$ is the positive stationary point in~\eqref{eq:siii-stationary},
$H$ is given by~\eqref{eq:si-outer}, and $c_{{\rm III},\lambda_*}$
is defined in~\eqref{eq:siii-local-matrix}. By~\eqref{eq:siii-morse},
\[
 f_{\lambda_*}'(\lambda_*)=\sqrt{|g''(\lambda_*;\widetilde\zeta)|},
 \qquad
 \epsilon_{\lambda_*}=\operatorname{sgn}g''(\lambda_*;\widetilde\zeta).
\]
The matrix $Z_{\epsilon_{\lambda_*},1}$ is the coefficient of
$k^{-1}$ in~\eqref{eq:sii-Zexp}, evaluated at the value
$\widetilde{\mathfrak r}(\lambda_*)$ of the left reflection
coefficient in~\eqref{eq:rh-reflections-band}. Its entries are
given by~\eqref{eq:sii-Z1}--\eqref{eq:sii-beta}.

For $\lambda$ outside the circle, the Cauchy kernel at its center
is $(\lambda_*-\lambda)^{-1}$. Clockwise integration gives the
negative of the residue, so the contribution of the leading term
is $t^{-1/2}\mathcal B^{\rm III}_{\lambda_*}/(\lambda-\lambda_*)$.
The $\ord(t^{-1})$ remainder in~\eqref{eq:siii-match} contributes
$\ord(t^{-1})$ on each circle. Summing the two residues and using
the estimates on the rest of the contour yields
\begin{equation}\label{eq:siii-E}
 \mathcal R_{\rm III}(\lambda)
 =I+t^{-1/2}\mathcal B^{\rm III}(\lambda;\widetilde\zeta,t)
   +\ord(t^{-1}\log t),
\end{equation}
uniformly for $\lambda$ outside the disks at a fixed positive
distance from $\Gamma_{\rm III}$.

For reconstruction we need the first spectral derivative at zero.
On a fixed smaller disk about zero, the differentiated Cauchy
kernel $(\mu-\lambda)^{-2}$ is uniformly bounded. The preceding
estimates therefore also apply after one differentiation. In
particular,
\[
 \mathcal R_{\rm III}'(0)
 =t^{-1/2}(\mathcal B^{\rm III})'(0;\widetilde\zeta,t)
  +\ord(t^{-1}\log t).
\]
We also need the coefficient of $\lambda^{-1}$ along the positive
imaginary axis. Set $\lambda=\ii\kappa$ and first let
$\kappa\to+\infty$ at fixed $t$. Since $\Gamma_{\rm III}$ lies in
a fixed horizontal strip, $\lambda/(\mu-\lambda)$ is uniformly
bounded on the contour for large $\kappa$ and tends to $-1$ for
each $\mu$. Dominated convergence in the Cauchy representation gives
\[
 \begin{aligned}
 \mathcal R_{\rm III}^{[1]}
 &:=\lim_{\kappa\to+\infty}
     \ii\kappa\bigl(\mathcal R_{\rm III}(\ii\kappa)-I\bigr)
 =-\frac{1}{2\pi\ii}\int_{\Gamma_{\rm III}}
       \mathcal R_{{\rm III},-}(\mu)W_{\rm III}(\mu)\,\dd\mu\\
 &=t^{-1/2}\bigl(\mathcal B^{\rm III}_s(\widetilde\zeta,t)
                 +\mathcal B^{\rm III}_{-s}(\widetilde\zeta,t)\bigr)
   +\ord(t^{-1}\log t).
 \end{aligned}
\]
The last line follows by the same $L^1$ estimates and clockwise
residue calculation used in~\eqref{eq:siii-E}.

\subsection{Reconstruction in $(\widetilde y,t)$}
\label{subsec:siii-rec-fields}

To return to the original left RH matrix, fix a compact subset
of $\mathbb C\setminus\mathbb R$. The disks and lenses can be
chosen sufficiently narrow that this set lies outside them and
at a positive distance from $\Gamma_{\rm III}$. There $N_{{\rm III}}^{(1)}=N_{{\rm III}}^{(0)}$
and $N_{{\rm III}}^{(1)}=\mathcal R_{\rm III}H$. Undoing~\eqref{eq:siii-D} gives
\begin{equation}\label{eq:siii-matrix}
 \widehat{\widetilde N}(\widetilde y,t,\lambda)
 =
 \left[I+t^{-1/2}{\mathcal B^{\rm III}}(\lambda;\widetilde\zeta,t)
       +\ord(t^{-1}\log t)\right]
 H(\lambda)D_{\rm III}(\lambda)^{-\sigma_3}.
\end{equation}
The remainder is uniform on the chosen compact set and for
$\widetilde\zeta\in K$. The expansion also holds at $0_+$ using
the upper branches of $H$ and $D_{\rm III}$.

We evaluate the fields at $x=\widetilde x(\widetilde y,t)$.
For $\widetilde y/t\in K$, we have
$\widetilde y\ge t\min K\to+\infty$. By~\eqref{eq:rh-profile-left}
and Section~\ref{subsec:si-rec-fields}, the transported profile
$\widetilde r^\sharp$ has compact support. Thus both
$\widetilde r^\sharp$ and its derivative vanish on $tK$ for all
sufficiently large $t$. At the corresponding physical points,
$r=0$ and $m=n=\rho$.

To read off the coefficients at $0_+$, set
${\mathcal B^{\rm III}}_{\mathcal E}=\mathcal E^{-1}{\mathcal B^{\rm III}}\mathcal E$,
where $\mathcal E=-(I+\ii\sigma_1)/\sqrt2$ is the matrix
in~\eqref{eq:rh-zero-left}. As in sector~II, an entry of
${\mathcal B^{\rm III}}_{\mathcal E}$ or its spectral derivative written
without an argument is evaluated at zero. Recall from Section~\ref{subsec:si-rec-fields} that, as
$\lambda\to0_+$,
\[
 -\ii\mathcal E^{-1}H(\lambda)
 =\sigma_1+\frac{A_1}{2}\lambda I+\ord(\lambda^2).
\]
Moreover, $D_{\rm III}(0_+)=D_{{\rm III},0}$ and
$D_{\rm III}'(0_+)=0$ by~\eqref{eq:siii-D0}. Thus
\eqref{eq:siii-matrix}, in the basis of~\eqref{eq:rh-zero-left},
takes the form
\[
 \begin{aligned}
 -\ii\mathcal E^{-1}\widehat{\widetilde N}
 &=
 \left[I+t^{-1/2}\mathcal B^{\rm III}_{\mathcal E}(\lambda)
          +\ord(t^{-1}\log t)\right]
 \left[\sigma_1+\frac{A_1}{2}\lambda I+\ord(\lambda^2)\right]
 \left[D_{{\rm III},0}^{-\sigma_3}+\ord(\lambda^2)\right].
 \end{aligned}
\]
By Section~\ref{subsec:siii-error}, the first remainder has the
same bound after one derivative in $\lambda$. In
\eqref{eq:rh-zero-left}, $\widehat b_1$ is the value of the
$(1,2)$ entry at $0_+$, while $\widehat b_2$ and $\widehat b_3$
are the derivatives of the $(1,1)$ and $(2,2)$ entries there.
Reading off these three quantities gives
\begin{equation}\label{eq:siii-b}
\begin{aligned}
 \widehat b_1
 &=D_{{\rm III},0}\left(1+t^{-1/2}{\mathcal B^{\rm III}}_{\mathcal E,11}\right)
       +\ord(t^{-1}\log t),\\
 \widehat b_2
 &=D_{{\rm III},0}^{-1}\left[\frac{A_1}{2}
   +t^{-1/2}\left(\frac{A_1}{2}{\mathcal B^{\rm III}}_{\mathcal E,11}
                     +{\mathcal B^{\rm III}}'_{\mathcal E,12}\right)\right]
       +\ord(t^{-1}\log t),\\
 \widehat b_3
 &=D_{{\rm III},0}\left[\frac{A_1}{2}
   +t^{-1/2}\left(\frac{A_1}{2}{\mathcal B^{\rm III}}_{\mathcal E,22}
                     +{\mathcal B^{\rm III}}'_{\mathcal E,21}\right)\right]
       +\ord(t^{-1}\log t).
\end{aligned}
\end{equation}
The left reconstruction formulas in Section~\ref{sec:rh-reconstruction}
reduce to $p=2\widehat b_1\widehat b_2$ and
$q=2\widehat b_3/\widehat b_1$. Since
${\mathcal B^{\rm III}}_{\mathcal E,22}=-{\mathcal B^{\rm III}}_{\mathcal E,11}$, we obtain
\begin{equation}\label{eq:siii-pq}
 \begin{aligned}
 p(\widetilde x(\widetilde y,t),t)
 &=A_1+\frac{2}{\sqrt t}
     \left(A_1{\mathcal B^{\rm III}}_{\mathcal E,11}
                       +{\mathcal B^{\rm III}}'_{\mathcal E,12}\right)
       +\ord(t^{-1}\log t),\\
 q(\widetilde x(\widetilde y,t),t)
 &=A_1+\frac{2}{\sqrt t}
     \left(-A_1{\mathcal B^{\rm III}}_{\mathcal E,11}
                       +{\mathcal B^{\rm III}}'_{\mathcal E,21}\right)
       +\ord(t^{-1}\log t).
 \end{aligned}
\end{equation}

The density is recovered from the $(1,2)$ entry of the coefficient
of $\lambda^{-1}$ at infinity. In the product
$\mathcal R_{\rm III}H D_{\rm III}^{-\sigma_3}$, the last factor contributes only
to the diagonal entries at this order. Using~\eqref{eq:si-outer}
and the left density formula of~\cite{KST26}*{Remark~5.11, (5.32)},
we obtain
\[
 \frac{1}{\rho(\widetilde x(\widetilde y,t),t)}
 =\frac1{A_1}+\frac{2}{\sqrt t}
       ({\mathcal B^{\rm III}}_s+{\mathcal B^{\rm III}}_{-s})_{12}
       +\ord(t^{-1}\log t).
\]
Finally, substituting the first line of~\eqref{eq:siii-b} into
the exact coordinate formula~\eqref{eq:rh-x-left} gives
\begin{equation}\label{eq:siii-x}
 \widetilde x(\widetilde y,t)
 =\widetilde y+A_1^2t-2\log D_{{\rm III},0}(\widetilde\zeta)
       -\frac{2}{\sqrt t}{\mathcal B^{\rm III}}_{\mathcal E,11}
       +\ord(t^{-1}\log t).
\end{equation}
In particular, $\log\widehat b_1=\ord(1)$ on $K$. This proves
the sector~III coordinate estimate used
in~\eqref{eq:signature-physical-map}.

\smallskip\noindent\textit{The oscillatory term.}\enspace
By~\eqref{eq:siii-pq}, the terms containing
${\mathcal B^{\rm III}}_{\mathcal E,11}$ cancel in $p+q$. Hence the
coefficient of $t^{-1/2}$ in $(p+q)/2$ is
\[
 \mathcal U_{\rm III}(\widetilde\zeta,t)
 ={\mathcal B^{\rm III}}'_{\mathcal E,12}+{\mathcal B^{\rm III}}'_{\mathcal E,21}
 =\operatorname{tr}\!\left(\sigma_1{\mathcal B^{\rm III}}_{\mathcal E}'(0)\right).
\]
Differentiating~\eqref{eq:siii-residues} gives
${\mathcal B^{\rm III}}'(0)=-({\mathcal B^{\rm III}}_s+{\mathcal B^{\rm III}}_{-s})/s^2$.
Both $\mathcal E$ and $H(\pm s)$ commute with $\sigma_1$,
so their conjugations cancel in the trace. Since $|c_{{\rm III},\pm s}|=1$,
the trace at either point equals twice the real
part of $c_{{\rm III},\pm s}^2$ times the upper-right model entry. More explicitly,
\[
 \mathcal U_{\rm III}(\widetilde\zeta,t)
 =-2\sum_{\lambda_*\in\{-s,s\}}
 \frac{\Re\!\left\{
 c_{{\rm III},\lambda_*}^{\,2}
 \bigl(Z_{\epsilon_{\lambda_*},1}
       (\widetilde{\mathfrak r}(\lambda_*))\bigr)_{12}\right\}}
 {s^2 f_{\lambda_*}'(\lambda_*)}.
\]
The two summands agree. Indeed, $f_{-s}'(-s)=f_s'(s)$,
$d_{{\rm III},-s}=\overline{d_{{\rm III},s}}$, and $g$ is odd, so
$c_{{\rm III},-s}=\overline{c_{{\rm III},s}}$. Moreover,
$\widetilde{\mathfrak r}(-s)=-\overline{\widetilde{\mathfrak r}(s)}$
and $\epsilon_{-s}=-\epsilon_s$. Substitution
in~\eqref{eq:sii-beta} therefore shows that the upper-right
model entries at $s$ and $-s$ are complex conjugates. Using
\eqref{eq:siii-local-matrix} at the positive point, we conclude
that
\begin{equation}\label{eq:siii-U}
 \mathcal U_{\rm III}(\widetilde\zeta,t)
 =-\frac{4}{s^2\sqrt{g''(s;\widetilde\zeta)}}
 \Re\!\left\{
   d_{{\rm III},s}^{-2}
   \e^{-\ii[t\,g(s;\widetilde\zeta)+\nu_s\log t]}
   \bigl(Z_{+1,1}(\widetilde{\mathfrak r}(s))\bigr)_{12}
 \right\}.
\end{equation}
Here $s=s(\widetilde\zeta)$ is the positive stationary point
in~\eqref{eq:siii-stationary} of the left phase
$g=\theta_1(\cdot;\widetilde\zeta)$ from~\eqref{eq:signature-phase}.
At this point $\epsilon_s=1$ and
$f_s'(s)=\sqrt{g''(s;\widetilde\zeta)}$. The parameter
$\nu_s=-(2\pi)^{-1}\log(1-|\widetilde{\mathfrak r}(s)|^2)$
is determined by the left reflection coefficient
in~\eqref{eq:rh-reflections-band}. The constant $d_{{\rm III},s}$ is given
by~\eqref{eq:siii-ds}, and $Z_{+1,1}$ is the coefficient of
$k^{-1}$ in~\eqref{eq:sii-Zexp}, with upper-right entry given
by~\eqref{eq:sii-beta}. Since $|d_{{\rm III},s}|=1$, the oscillation has
amplitude
$
 \frac{4\sqrt{\nu_s}}{s^2\sqrt{g''(s;\widetilde\zeta)}}$.
It vanishes when $\widetilde{\mathfrak r}(s)=0$. Multiplying
the expansions in~\eqref{eq:siii-pq} also gives
\[
 Q(\widetilde x(\widetilde y,t),t)
 =A_1^2+\frac{2A_1}{\sqrt t}\mathcal U_{\rm III}(\widetilde\zeta,t)
        +\ord(t^{-1}\log t).
\]

\subsection{Reconstruction in physical coordinates}
\label{subsec:siii-physical}

By~\eqref{eq:siii-x}, the left reciprocal ray
$\widetilde\zeta=\widetilde y/t$ has limiting physical speed
$\xi=A_1^2+\widetilde\zeta$. To evaluate the oscillatory term
at a prescribed physical point $x$, we also retain the
displacement $-2\log D_{{\rm III},0}(\widetilde\zeta)$ in~\eqref{eq:siii-x}.
Indeed, along the positive stationary point,
\[
 \frac{\dd}{\dd\widetilde\zeta}
 g(s(\widetilde\zeta);\widetilde\zeta)
 =\partial_{\widetilde\zeta}g(s(\widetilde\zeta);\widetilde\zeta)
 =A_1l_1(s(\widetilde\zeta)).
\]
Thus a correction of order $t^{-1}$ to the reciprocal ray can
change the phase $t\,g(s;\widetilde\zeta)$ by a term of order one.

\begin{theorem}\label{thm:sector-iii-fields}
Under the assumptions of Section~\ref{sec:notation-assumptions},
suppose that the discrete spectrum is empty. Let $A_1$ and $A_2$
be the left and right background values, respectively, and let
$J\subset(A_1^2,3A_1^2)$ be a compact interval. For a physical
ray $\xi=x/t\in J$, set
\begin{equation}\label{eq:siii-physical-ray}
 \widetilde\zeta_0=\xi-A_1^2,
 \qquad
 \widetilde\zeta_{x,{\rm III}}=\widetilde\zeta_0
      +\frac{2}{t}\log D_{{\rm III},0}(\widetilde\zeta_0),
\end{equation}
where $D_{{\rm III},0}(\widetilde\zeta)=D_{\rm III}(0_+)$ is given
by~\eqref{eq:siii-D0}. Then the physical fields reconstructed
by~\eqref{eq:rh-fields-left} satisfy
\begin{equation}\label{eq:siii-physical-fields}
 \begin{aligned}
  u(x,t)
  &=A_1+\frac{\mathcal U_{\rm III}(\widetilde\zeta_{x,{\rm III}},t)}{\sqrt t}
       +\ord(t^{-1}\log t),\\
  v(x,t)
  &=A_1+\frac{\mathcal U_{\rm III}(\widetilde\zeta_{x,{\rm III}},t)}{\sqrt t}
       +\ord(t^{-1}\log t),
 \end{aligned}
 \qquad t\to+\infty .
\end{equation}
Moreover, for some $c_J>0$,
\[
 u(x,t)-v(x,t)=\ord(\e^{-c_Jt}).
\]
The estimates are uniform for $x/t\in J$, with constants that may
depend on $J$.

Here $\mathcal U_{\rm III}$ is the single oscillatory term
in~\eqref{eq:siii-U}. The conclusions hold both in the generic
case and at a simple resonance at $\pm A_2^{-1}$.
\end{theorem}

\begin{proof}
Choose a compact interval $K\subset(0,2A_1^2)$ whose interior
contains $J-A_1^2$. Applying~\eqref{eq:siii-x} at the endpoints
of $K$ gives
\[
 \widetilde x(t\min K,t)<t\min J,\qquad
 \widetilde x(t\max K,t)>t\max J
\]
for all sufficiently large $t$. Since $\widetilde y_x=\rho/A_1>0$,
the map $\widetilde y\mapsto\widetilde x(\widetilde y,t)$ is
strictly increasing. Each $x/t\in J$ therefore corresponds to
a unique left label with $\widetilde\zeta=\widetilde y/t\in K$.

Since $\min K>0$, the support of $\widetilde r^\sharp$ lies to
the left of $t\min K$ for sufficiently large $t$. Its physical
image is consequently separated from $x$ by a distance of order
$t$. Indeed, for $\eta\in\operatorname{supp}\widetilde r^\sharp$,
\[
 \begin{aligned}
 x-\widetilde x(\eta,t)
 &\ge t\min J-\widetilde x(t\min K,t)\\
 &=t(\min J-A_1^2-\min K)+\ord(1).
 \end{aligned}
\]
The coefficient of $t$ is positive by the choice of $K$. We may
therefore take $c_J=(\min J-A_1^2-\min K)/2$ and obtain
$x-\widetilde x(\eta,t)\ge c_Jt$ for all sufficiently large $t$.

Subtracting the Green formulas~\eqref{eq:rh-fields-left} gives
\[
 u(x,t)-v(x,t)
 =\frac{A_1}{2}
  \int_{\operatorname{supp}\widetilde r^\sharp}
  \e^{\widetilde x(\eta,t)-x}
  \left(\e^{2\widetilde r^\sharp(\eta)}
       -\e^{-2\widetilde r^\sharp(\eta)}\right)\,\dd\eta .
\]
The integral is $\ord(\e^{-c_Jt})$. Here the only dependence on
$x$ is through $\e^{-x}$, since $x$ lies to the right of the
whole integration support. Differentiating gives the exact identity
$(u-v)_x=-(u-v)$. Consequently,
\[
 p+q=u+v-u_x+v_x
     =u+v-(u-v)_x
     =u+v+(u-v)=2u.
\]
Equations~\eqref{eq:siii-pq} and~\eqref{eq:siii-U} now give
\[
 u(x,t)=A_1+\frac{\mathcal U_{\rm III}(\widetilde\zeta,t)}{\sqrt t}
              +\ord(t^{-1}\log t).
\]
The exponential estimate for $u-v$ gives the same expansion for
$v$.

It remains to replace the exact reciprocal ray $\widetilde\zeta$
by the explicit expression in~\eqref{eq:siii-physical-ray}.
Dividing~\eqref{eq:siii-x} by $t$ gives
\[
 \widetilde\zeta
 =\widetilde\zeta_0+\frac{2}{t}\log D_{{\rm III},0}(\widetilde\zeta)
       +\ord(t^{-3/2}).
\]
In~\eqref{eq:siii-D0} the integrand is integrable at infinity,
and the finite endpoints depend smoothly on $\widetilde\zeta$.
Thus $\log D_{{\rm III},0}$ and its derivative are bounded on $K$. We first
obtain $\widetilde\zeta-\widetilde\zeta_0=\ord(t^{-1})$ and then
\[
 \frac{2}{t}
 \bigl(\log D_{{\rm III},0}(\widetilde\zeta)-\log D_{{\rm III},0}(\widetilde\zeta_0)\bigr)
 =\ord(t^{-2}).
\]
It follows that
$\widetilde\zeta-\widetilde\zeta_{x,{\rm III}}=\ord(t^{-3/2})$.

To estimate the effect of this substitution in~\eqref{eq:siii-U},
observe first that $s$ depends smoothly on $\widetilde\zeta$ and
that $g''(s;\widetilde\zeta)$ is bounded away from zero. The
derivative of $d_{{\rm III},s}$ is bounded as well. Indeed, in~\eqref{eq:siii-ds}
the substitution $\mu=s+su$ maps the subtracted interval $(s,2s)$
to $(0,1)$, where the difference quotient extends smoothly to
$u=0$. On the remaining intervals the kernel stays away from its
pole, and its derivative in $s$ is integrable at infinity. The
coefficient in~\eqref{eq:sii-beta} is smooth also at zeros of
$\widetilde{\mathfrak r}(s)$, by the calculation in
Section~\ref{subsec:sii-physical}. Differentiating the phase in
\eqref{eq:siii-U} therefore yields
\[
 \sup_{\widetilde\zeta\in K}
 |\partial_{\widetilde\zeta}\mathcal U_{\rm III}(\widetilde\zeta,t)|
 \le C_K(1+t+\log t),\qquad t\ge2.
\]
Since $J-A_1^2$ lies in the interior of $K$, the corrected ray
$\widetilde\zeta_{x,{\rm III}}$ also lies in $K$ for large $t$. The mean value
theorem now gives
\[
 \frac1{\sqrt t}
 \left|\mathcal U_{\rm III}(\widetilde\zeta,t)
          -\mathcal U_{\rm III}(\widetilde\zeta_{x,{\rm III}},t)\right|
 =\ord(t^{-1}),
\]
which proves~\eqref{eq:siii-physical-fields}.
\end{proof}

Equivalently, one may evaluate the oscillatory term at the fixed
ray $\widetilde\zeta_0$ and include the coordinate displacement
explicitly in the phase. Taylor expansion along the stationary
point gives
\[
 \begin{aligned}
 t\,g(s(\widetilde\zeta_{x,{\rm III}});\widetilde\zeta_{x,{\rm III}})
 &=
 t\,g(s(\widetilde\zeta_0);\widetilde\zeta_0)
 +2A_1l_1(s(\widetilde\zeta_0))\log D_{{\rm III},0}(\widetilde\zeta_0)
 +\ord(t^{-1}).
 \end{aligned}
\]
Evaluating the remaining factors in~\eqref{eq:siii-U} at
$\widetilde\zeta_0$ changes $\mathcal U_{\rm III}$ by
$\ord(t^{-1}\log t)$. After multiplication by $t^{-1/2}$, this
change is absorbed into the remainder
in~\eqref{eq:siii-physical-fields}.
\FloatBarrier

\section{Sector~IV asymptotics}
\label{sec:asymptotics-sector-iv}

In sector~IV we consider the right reciprocal rays $y=t\zeta$ with
$\zeta$ in a fixed compact interval $K\subset(2A_1^3/A_2,2A_2^2)$.
All estimates in the reciprocal coordinates are uniform for $\zeta\in K$.
Since $(A_2/A_1)\min K>2A_1^2$, the relation~\eqref{eq:signature-rays}
gives
\[
 \widetilde\zeta
 =\frac{A_2}{A_1}\zeta+\frac{C}{t}
 \ge \frac{A_2}{A_1}\min K+\frac{C}{t}
 >2A_1^2
\]
for all sufficiently large $t$. By~\eqref{eq:signature-left-band},
the real exponential in the $(2,2)$ entry of the left jump therefore
grows as $t\to+\infty$ at each fixed $\lambda\in\dot\Sigma_0$
sufficiently close to either branch point $\pm A_1^{-1}$.

We therefore start from the right RH problem~\eqref{eq:rh-jump-right},
assuming that the discrete spectrum is empty. Its deformation uses
the $g$-function constructed in Section~\ref{sec:empty-spectrum},
whose cut is $[-d(\zeta),d(\zeta)]$, with
$d(\zeta)=(2/(A_2\zeta))^{1/3}$ by~\eqref{eq:sector-iv-g}.
We first determine the asymptotics of the RH solution in $(y,t)$
and show that the common leading term of the two fields is
$1/d(\zeta)$. We then use~\eqref{eq:rh-x-right} to express this
profile in terms of the physical ray variable $\xi=x/t$.

\subsection{The right RH problem in reciprocal coordinates}
\label{subsec:siv-reciprocal}

Write $d=d(\zeta)$ as in~\eqref{eq:sector-iv-g}. Since $d(\zeta)$ is
continuous and $A_2^{-1}<d(\zeta)<A_1^{-1}$ throughout sector~IV,
both $d-A_2^{-1}$ and $A_1^{-1}-d$ have positive lower bounds on
$K$. The open intervals between the original endpoints $\pm A_2^{-1}$
and the moving endpoints $\pm d$ are
\[
 B_d=(-d,-A_2^{-1})\cup(A_2^{-1},d).
\]

Recall that
\[
 g_{\rm IV}(\lambda;\zeta)
 =A_2\zeta\,\frac{L_d(\lambda)^3}{\lambda^2},
 \qquad L_d(\lambda)=\sqrt{\lambda^2-d^2},
\]
where $L_d$ is analytic off $[-d,d]$ and
$L_d(\lambda)\sim\lambda$ as $\lambda\to\infty$.
On the upper side of the cut,
$L_{d,+}(\lambda)=\ii\sqrt{d^2-\lambda^2}$.
On the exterior real intervals, $L_d'(\lambda)=\lambda/L_d(\lambda)$
and $L_d(\lambda)$ has the same sign as $\lambda$. Hence
\begin{equation}\label{eq:siv-sign}
 \begin{aligned}
  g_{{\rm IV},+}(\lambda;\zeta)
  &=-\ii A_2\zeta\,
    \frac{(d^2-\lambda^2)^{3/2}}{\lambda^2},
  &&0<|\lambda|<d,\\
  \partial_\lambda g_{\rm IV}(\lambda;\zeta)
  &=A_2\zeta\,
    \frac{(\lambda^2+2d^2)L_d(\lambda)}{\lambda^3}>0,
  &&|\lambda|>d.
 \end{aligned}
\end{equation}
The positive derivative on $|\lambda|>d$ allows us to choose the
upper lens contour where $\e^{\ii t g_{\rm IV}}$ decays and the
lower lens contour where $\e^{-\ii t g_{\rm IV}}$ decays.

On $B_d$, the first line of~\eqref{eq:siv-sign} gives the real
exponential in the transformed jump,
\[
 \e^{-\ii t g_{{\rm IV},+}(\lambda;\zeta)}
 =\exp\!\left\{-tA_2\zeta\,
       \frac{(d^2-\lambda^2)^{3/2}}{\lambda^2}\right\}.
\]
It decays exponentially at each interior point of $B_d$, uniformly
when $d-|\lambda|$ stays bounded away from zero. As $|\lambda|$
approaches $d$, the coefficient of $-t$ vanishes like
$(d-|\lambda|)^{3/2}$. Thus the exponent remains of order one at
distances comparable to $t^{-2/3}$ from either moving endpoint.
We construct a local Airy model in a disk about each of $\pm d$
to control the jumps on this scale.

\smallskip\noindent\textit{Change of phase.}\enspace
To use the sign properties in~\eqref{eq:siv-sign}, we replace the
right phase
\[
 \theta_2(\lambda;\zeta)
 =A_2l_2(\lambda)\left(\zeta-\frac{2}{\lambda^2}\right)
\]
from~\eqref{eq:rh-phases} by $g_{\rm IV}$. As in
Section~\ref{sec:empty-spectrum}, define
\[
 M(y,t,\lambda)
 =\widehat N(y,t,\lambda)
  \exp\!\left\{\frac{\ii t}{2}
    \bigl(g_{\rm IV}(\lambda;\zeta)-\theta_2(\lambda;\zeta)\bigr)
    \sigma_3\right\}.
\]
Then $M$ satisfies the following RH problem.

\begin{enumerate}[(i)]
\item \emph{Analyticity and normalization.}
The matrix $M$ is analytic off the real axis and has no poles.
For fixed $t$, it satisfies $M(\lambda)=I+\ord(\lambda^{-1})$
as $\lambda\to\infty$ and has finite limits at $0_+$ and $0_-$.

\item \emph{Jump relation.}
Orient the real axis from left to right. The boundary values
satisfy $M_+=M_-J_M$, where
\[
 J_M(\lambda)=
 \begin{cases}
  -\ii\sigma_1,
     & |\lambda|<A_2^{-1},\\[2mm]
  \begin{pmatrix}
   0 & -\mathfrak r^{-1}\\
   \mathfrak r & \e^{-\ii t g_{{\rm IV},+}}
  \end{pmatrix},
     & \lambda\in B_d,\\[4mm]
  \begin{pmatrix}
   1 & -\overline{\mathfrak r}\,\e^{-\ii t g_{\rm IV}}\\
   0 & 1
  \end{pmatrix}
  \begin{pmatrix}
   1 & 0\\
   \mathfrak r\,\e^{\ii t g_{\rm IV}} & 1
  \end{pmatrix},
     & |\lambda|>d .
 \end{cases}
\]

\item \emph{Behavior at the branch points.}
At the fixed endpoints $\pm A_j^{-1}$, $j=1,2$, the matrix $M$
satisfies the same fourth-root bounds as $\widehat N$. At each
moving endpoint $\pm d$, it has finite limits from the upper and
lower half-planes.
\end{enumerate}

To verify~(i), observe that both phases equal
$A_2\zeta\lambda+\ord(\lambda^{-1})$ at infinity. Their difference
is therefore $\ord(\lambda^{-1})$, and the exponential multiplier
tends to $I$ for fixed $t$. At $0_\pm$ we have
\[
 l_2(\lambda)=\pm\frac{\ii}{A_2}+\ord(\lambda^2),
 \qquad
 L_d(\lambda)=\pm\ii d+\ord(\lambda^2).
\]
Since $A_2\zeta d^3=2$, the only pole term of either phase is
$-2\ii/\lambda^2$ at $0_+$ and $2\ii/\lambda^2$ at $0_-$.
Thus $g_{\rm IV}-\theta_2$ has a finite limit on each side of zero.
The multiplier and its inverse are also bounded near the fixed
endpoints, which gives the bounds in~(iii). At $\pm d$,
$g_{\rm IV}$ vanishes and $\theta_2$ is regular. These points lie
in the interior of the original mixed intervals, where $\widehat N$
has finite one-sided limits.

For the jump relation, substituting the definition of $M$ into
$\widehat N_+=\widehat N_-\widehat G_{\rm R}$ gives
\[
 J_M=
 \e^{-\frac{\ii t}{2}(g_{{\rm IV},-}-\theta_{2,-})\sigma_3}
 \widehat G_{\rm R}\,
 \e^{\frac{\ii t}{2}(g_{{\rm IV},+}-\theta_{2,+})\sigma_3}.
\]
On $|\lambda|<A_2^{-1}$, both phases change sign across the cut.
The two diagonal factors on either side of
$\widehat G_{\rm R}=-\ii\sigma_1$ are therefore equal. Since
$\sigma_1\sigma_3=-\sigma_3\sigma_1$, moving either factor across
$\sigma_1$ replaces it by its inverse. This gives
$J_M=-\ii\sigma_1$ on the central interval.

On $B_d$, the original phase $\theta_2$ is continuous across the
real axis. The factors $\e^{-\widehat f_2\sigma_3}$ and
$\e^{\widehat f_2\sigma_3}$ in~\eqref{eq:rh-jump-right}, with
$\widehat f_2=\ii t\theta_2/2$, cancel the corresponding
$\theta_2$ terms in the two diagonal multipliers. Hence
\[
 J_M=
 \e^{-\frac{\ii t}{2}g_{{\rm IV},-}\sigma_3}
 \begin{pmatrix}0&-\mathfrak r^{-1}\\ \mathfrak r&1\end{pmatrix}
 \e^{\frac{\ii t}{2}g_{{\rm IV},+}\sigma_3}.
\]
Here $g_{{\rm IV},-}=-g_{{\rm IV},+}$. Thus the exponentials
cancel in the two off-diagonal entries and give
$\e^{-\ii t g_{{\rm IV},+}}$ in the $(2,2)$ entry.

Finally, on $|\lambda|>d$, the phase $g_{\rm IV}$ is continuous
across the real axis, and the transformed jump has the
upper--lower factorization in the last line of~(ii). Multiplying
the factors gives $1-|\mathfrak r|^2$ in the $(1,1)$ entry.
On $d<|\lambda|<A_1^{-1}$ we have $|\mathfrak r|=1$, so this
entry vanishes and $\overline{\mathfrak r}=\mathfrak r^{-1}$,
as required by the right jump on $\dot\Sigma_0$.

\smallskip\noindent\textit{The scalar conjugation.}\enspace
On the central interval $|\lambda|<A_2^{-1}$, the off-diagonal
entries of $J_M$ are both $-\ii$. On $B_d$, they are
$-\mathfrak r^{-1}$ and $\mathfrak r$. To make both entries equal
to $-\ii$ on $B_d$ as well, we set
\[
 N_{\rm IV}^{(0)}=M D_{\rm IV}^{\sigma_3}.
\]
Here $D_{\rm IV}$ is the scalar function from~\eqref{eq:sector-iv-scalar},
\[
 D_{\rm IV}(\lambda)
 =\exp\!\left\{
   \frac{L_d(\lambda)}{2\pi\ii}
   \int_{B_d}
   \frac{\ell(\mu)}{L_{d,+}(\mu)(\mu-\lambda)}\,\dd\mu
 \right\},
 \qquad \lambda\in\mathbb C\setminus[-d,d],
\]
with the branch of $\ell=\log(-\ii/\mathfrak r)$ fixed there.

The function $D_{\rm IV}$ is analytic and nonzero off $[-d,d]$.
Its boundary values satisfy
\[
 D_{{\rm IV},-}D_{{\rm IV},+}
 =
 \begin{cases}
  1, & |\lambda|<A_2^{-1},\\
  -\ii/\mathfrak r(\lambda), & \lambda\in B_d,
 \end{cases}
 \qquad D_{\rm IV}(\infty)=1.
\]
Indeed, $(\log D_{\rm IV})/L_d$ is the Cauchy integral of
$\ell/L_{d,+}$ over $B_d$. By the Plemelj formula, its upper
trace minus its lower trace equals $\ell/L_{d,+}$ on $B_d$ and
vanishes on the central interval. Since $L_{d,-}=-L_{d,+}$,
multiplication by $L_{d,+}$ gives the \emph{sum}
$\log D_{{\rm IV},+}+\log D_{{\rm IV},-}$. Exponentiation gives
the stated products. At infinity, $L_d(\lambda)/(\mu-\lambda)\to-1$.
The integral of $\ell/L_{d,+}$ vanishes because this function is
odd on the symmetric set $B_d$. Thus $D_{\rm IV}(\infty)=1$.

The choice of logarithm determines the behavior at the inner
endpoints $\pm A_2^{-1}$. At $A_2^{-1}$, subtracting the endpoint
value of $\ell/L_{d,+}$ in the integral gives
\[
 \log D_{\rm IV}(\lambda)
 =-\frac{\ell(A_2^{-1}+0)}{2\pi\ii}
   \log(A_2^{-1}-\lambda)+\ord(1),
 \qquad \lambda\to A_2^{-1},\quad \Im\lambda>0,
\]
as in Section~\ref{sec:empty-spectrum}. In the generic case
$\gamma_2\ne0$, the endpoint value of $\ell$ is $\ii\pi/2$.
Thus $D_{\rm IV}$ has power $-1/4$ above the real axis and
$1/4$ below it. At a simple resonance the endpoint value is
$-\ii\pi/2$, so the powers are $1/4$ above and $-1/4$ below.
The change of sign between the two sides follows from
$L_{d,-}=-L_{d,+}$. The symmetry
$D_{\rm IV}(-\bar\lambda)=\overline{D_{\rm IV}(\lambda)}$
gives the corresponding bounds at $-A_2^{-1}$.

The matrix $N_{\rm IV}^{(0)}$ satisfies the following RH problem.
\begin{enumerate}[(i)]
\item \emph{Analyticity and normalization.}
The matrix is analytic in the upper and lower half-planes and
tends to $I$ as $\lambda\to\infty$. It has finite limits at
$0_+$ and $0_-$, since the Cauchy integral defining
$(\log D_{\rm IV})/L_d$ is analytic near zero.

\item \emph{Jump relation.}
Orient the real axis from left to right, so that the $+$ and $-$
boundary values are taken from the upper and lower half-planes,
respectively. Away from the fixed and moving endpoints, they satisfy
\[
 N_{{\rm IV},+}^{(0)}(\lambda)
 =N_{{\rm IV},-}^{(0)}(\lambda)\,J_{\rm IV}^{(0)}(\lambda),
 \qquad
 J_{\rm IV}^{(0)}
 =D_{{\rm IV},-}^{-\sigma_3}\,J_M\,D_{{\rm IV},+}^{\sigma_3}.
\]
Writing out the jump on each part of the real axis gives
\[
 J_{\rm IV}^{(0)}(\lambda)=
 \begin{cases}
  -\ii\sigma_1,
     & |\lambda|<A_2^{-1},\\[3mm]
  \begin{pmatrix}
   0 & -\ii\\
   -\ii &
   \dfrac{D_{{\rm IV},-}}{D_{{\rm IV},+}}\,
   \e^{-\ii t g_{{\rm IV},+}}
  \end{pmatrix},
     & A_2^{-1}<|\lambda|<d,\\[5mm]
  \begin{pmatrix}
   1-|\mathfrak r|^2 &
   -\overline{\mathfrak r}\,D_{\rm IV}^{-2}\e^{-\ii t g_{\rm IV}}\\
   \mathfrak r\,D_{\rm IV}^{2}\e^{\ii t g_{\rm IV}} & 1
  \end{pmatrix},
     & |\lambda|>d .
 \end{cases}
\]

Indeed, conjugation divides the $(1,2)$ entry of $J_M$ by
$D_{{\rm IV},-}D_{{\rm IV},+}$ and multiplies its $(2,1)$ entry
by the same product. On the central interval this product is $1$.
On $B_d$, where $A_2^{-1}<|\lambda|<d$, it equals
$-\ii/\mathfrak r$, so the two off-diagonal entries become
\[
 -\frac{\mathfrak r^{-1}}{D_{{\rm IV},-}D_{{\rm IV},+}}
 =-\ii,\qquad
 \mathfrak r D_{{\rm IV},-}D_{{\rm IV},+}=-\ii.
\]
Thus the jump on $B_d$ differs from $-\ii\sigma_1$ only in its
$(2,2)$ entry. To separate this entry from the constant jump, write
\begin{equation}\label{eq:siv-band}
 J_{\rm IV}^{(0)}
 =\bigl(I+w_{\rm IV}E_{21}\bigr)(-\ii\sigma_1),
 \qquad
 w_{\rm IV}
 =\ii\,\frac{D_{{\rm IV},-}}{D_{{\rm IV},+}}\,
       \e^{-\ii t g_{{\rm IV},+}},
 \qquad \lambda\in B_d .
\end{equation}
Here $E_{ij}$ denotes the matrix with entry $1$ in position $(i,j)$
and zeros elsewhere. The factorization follows from
$E_{21}(-\ii\sigma_1)=-\ii E_{22}$.

On $|\lambda|>d$, both $D_{\rm IV}$ and $g_{\rm IV}$ are continuous
across the real axis. The jump has the upper--lower factorization
$J_{\rm IV}^{(0)}=U_{\rm IV}L_{\rm IV}$, where
\begin{equation}\label{eq:siv-tri}
 U_{\rm IV}=
 \begin{pmatrix}
  1 & -\overline{\mathfrak r}\,D_{\rm IV}^{-2}\e^{-\ii t g_{\rm IV}}\\
  0 & 1
 \end{pmatrix},
 \qquad
 L_{\rm IV}=
 \begin{pmatrix}
  1 & 0\\
  \mathfrak r\,D_{\rm IV}^{2}\e^{\ii t g_{\rm IV}} & 1
 \end{pmatrix}.
\end{equation}
This factorization also holds on $d<|\lambda|<A_1^{-1}$, where
$|\mathfrak r|=1$ and the $(1,1)$ entry of the product is zero.

\item \emph{Behavior at the endpoints.}
At each fixed endpoint, $N_{\rm IV}^{(0)}D_{\rm IV}^{-\sigma_3}$
satisfies the endpoint conditions of $M$. At $\pm A_1^{-1}$,
$D_{\rm IV}$ is analytic and nonzero, so $N_{\rm IV}^{(0)}$
itself satisfies the same bounds as $M$. At $\pm A_2^{-1}$,
both $D_{\rm IV}$ and its inverse have at most inverse fourth-root
growth. Combining this with the fourth-root bound for $M$ gives,
for fixed $t$,
\[
 N_{\rm IV}^{(0)}(\lambda)
 =\ord\!\left(|\lambda\mp A_2^{-1}|^{-1/2}\right),
 \qquad \lambda\to\pm A_2^{-1}.
\]
At the moving endpoints $\pm d$, the matrix $M$ is bounded.
Since $D_{\rm IV}$ and its inverse have finite limits there,
as shown in Section~\ref{subsec:siv-airy}, $N_{\rm IV}^{(0)}$
is bounded there as well.
\end{enumerate}

\smallskip\noindent\textit{Opening the exterior lenses.}\enspace
We open lenses along the intervals $(-\infty,-d)$ and $(d,\infty)$,
where the jump of $N_{\rm IV}^{(0)}$ factors as
$U_{\rm IV}L_{\rm IV}$ by~\eqref{eq:siv-tri}. Since
$\partial_\lambda g_{\rm IV}>0$ on both intervals
by~\eqref{eq:siv-sign}, we choose the upper contours in
$\Im g_{\rm IV}>0$ and the lower contours in $\Im g_{\rm IV}<0$.
Thus the factor $\e^{\ii t g_{\rm IV}}$ in $L_{\rm IV}$ decays on
the upper contours, and $\e^{-\ii t g_{\rm IV}}$ in $U_{\rm IV}$
decays on the lower contours.

In the upper lenses we continue the coefficient $\mathfrak r$ in
$L_{\rm IV}$ analytically. In the lower lenses we use the Schwarz
conjugate $\overline{\mathfrak r(\bar\lambda)}$ in $U_{\rm IV}$.
The continuations around the fixed branch points $\pm A_1^{-1}$
are given by~\eqref{eq:right-lens-continuation}. In particular,
on $d<|\lambda|<A_1^{-1}$ the upper boundary value of the first
coefficient is $\mathfrak r(\lambda)$, and the lower boundary
value of the second is $\mathfrak r(\lambda)^{-1}$.

Define
\[
 N_{\rm IV}^{(1)}(\lambda)=
 \begin{cases}
  N_{\rm IV}^{(0)}(\lambda)L_{\rm IV}(\lambda)^{-1},
     & \lambda \text{ in an upper lens},\\
  N_{\rm IV}^{(0)}(\lambda)U_{\rm IV}(\lambda),
     & \lambda \text{ in a lower lens},\\
  N_{\rm IV}^{(0)}(\lambda),
     & \text{elsewhere}.
 \end{cases}
\]
The matrix $N_{\rm IV}^{(1)}$ satisfies the following RH problem.

\begin{enumerate}[(i)]
\item \emph{Analyticity and normalization.}
The matrix $N_{\rm IV}^{(1)}$ is analytic off the cut $[-d,d]$
and the exterior lens contours. For fixed $t$, it satisfies
\[
 N_{\rm IV}^{(1)}(\lambda)=I+\ord(\lambda^{-1}),
 \qquad \lambda\to\infty .
\]

\item \emph{Jump relation.}
Orient the cut and all four lens contours from left to right.
The boundary values satisfy
\[
 N_{{\rm IV},+}^{(1)}(\lambda)
 =N_{{\rm IV},-}^{(1)}(\lambda)\,J_{\rm IV}^{(1)}(\lambda),
\]
where, on the open parts of the contour,
\[
 J_{\rm IV}^{(1)}(\lambda)=
 \begin{cases}
  -\ii\sigma_1,
     & \lambda\in(-A_2^{-1},A_2^{-1}),\\[2mm]
  -\ii\begin{pmatrix}0&1\\1&w_{\rm IV}(\lambda)\end{pmatrix},
     & \lambda\in B_d,\\[3mm]
  L_{\rm IV}(\lambda),
     & \lambda \text{ on an upper lens contour},\\[1mm]
  U_{\rm IV}(\lambda),
     & \lambda \text{ on a lower lens contour}.
 \end{cases}
\]
Here $w_{\rm IV}$ is given by~\eqref{eq:siv-band}, and
$L_{\rm IV}$ and $U_{\rm IV}$ are given by~\eqref{eq:siv-tri}.
On the real intervals $|\lambda|>d$, the transformation gives
\[
 U_{\rm IV}^{-1}J_{\rm IV}^{(0)}L_{\rm IV}^{-1}
 =U_{\rm IV}^{-1}(U_{\rm IV}L_{\rm IV})L_{\rm IV}^{-1}=I.
\]
Thus the exterior real intervals carry no jump after the lenses
are opened.

\item \emph{Behavior at the endpoints.}
Near $\pm A_2^{-1}$ the matrix $N_{\rm IV}^{(1)}$ equals
$N_{\rm IV}^{(0)}$ and satisfies its endpoint conditions.
At each moving endpoint $\pm d$, the lens factors and their
inverses are bounded for fixed $t$. Hence $N_{\rm IV}^{(1)}$
is bounded as $\lambda$ approaches the endpoint within each
sector between adjacent contours.

At $\pm A_1^{-1}$ the lens factors are also bounded. Since the
exterior real jump is $I$, each entry of $N_{\rm IV}^{(1)}$ is
holomorphic in a punctured neighborhood of either point and
satisfies the bound $\ord(|\lambda\mp A_1^{-1}|^{-1/4})$ there.
This bound excludes every negative power in its Laurent expansion.
Both singularities are therefore removable.
\end{enumerate}

Choose disks of fixed radius about $\pm d(\zeta)$, small enough to
avoid the fixed branch points for all $\zeta\in K$. Outside these
disks, the decay on the lens contours is uniform. Indeed, on bounded
exterior intervals separated from $\pm d$, the derivative
$\partial_\lambda g_{\rm IV}$ has a positive lower bound
by~\eqref{eq:siv-sign} and the compactness of $K$. At infinity,
\[
 g_{\rm IV}(\lambda;\zeta)
 =A_2\zeta\lambda+\ord(\lambda^{-1}),
 \qquad \min K>0.
\]
The upper and lower contours can therefore be continued at small
fixed heights above and below the real axis within the strip of
analyticity. With this choice, there exists $c_K>0$ such that,
outside the two disks,
\[
 \Im g_{\rm IV}\ge c_K \quad\text{on the upper contours},
 \qquad
 \Im g_{\rm IV}\le -c_K \quad\text{on the lower contours}.
\]
It follows that the lens jumps differ from $I$ by
$\ord(\e^{-c_Kt})$ there, uniformly for $\zeta\in K$.

\subsection{The outer matrix and the fixed endpoints}
\label{subsec:siv-outer}

On $|\lambda|<A_2^{-1}$, the jump of $N_{\rm IV}^{(1)}$ is
$-\ii\sigma_1$. On $B_d$, the only additional entry is
$-\ii w_{\rm IV}$ in position $(2,2)$, and this entry tends to
zero exponentially on compact subintervals of $B_d$
by~\eqref{eq:siv-band}. Since the exterior lens jumps tend to $I$
away from $\pm d$, the outer RH problem has a single constant jump
on $[-d,d]$.

We seek a matrix $H_d$ analytic in $\mathbb C\setminus[-d,d]$,
with continuous boundary values on $(-d,d)$, such that
\[
 H_{d,+}(\lambda)=H_{d,-}(\lambda)(-\ii\sigma_1),
 \qquad -d<\lambda<d,
 \qquad
 H_d(\lambda)\to I \quad\text{as }\lambda\to\infty.
\]
At either endpoint we require
$H_d(\lambda)=\ord(|\lambda\mp d|^{-1/4})$ as $\lambda\to\pm d$.
This is the same outer problem as in sector~I, with $A_1^{-1}$
replaced by $d$ in~\eqref{eq:si-outer}. Its solution is
\begin{equation}\label{eq:siv-H}
 H_d(\lambda)=
 \left(\frac{\lambda+d}{\lambda-d}\right)^{1/4}\frac{I+\sigma_1}{2}
 +\left(\frac{\lambda-d}{\lambda+d}\right)^{1/4}\frac{I-\sigma_1}{2},
\end{equation}
where both fourth roots are chosen to tend to $1$ at infinity.

Indeed, the two terms in~\eqref{eq:siv-H} correspond to the two
multipliers required by the jump. Since $\sigma_1^2=I$, right
multiplication by $-\ii\sigma_1$ multiplies $I+\sigma_1$ by
$-\ii$ and $I-\sigma_1$ by $\ii$. To verify that the fourth roots
have precisely these multipliers, observe that
\[
 \Im\!\left(\frac{\lambda+d}{\lambda-d}\right)
 =-\frac{2d\,\Im\lambda}{|\lambda-d|^2}.
\]
For $\lambda\in(-d,d)$ the quotient is negative. Its limiting
argument is therefore $-\pi$ from the upper half-plane and $\pi$
from the lower half-plane. The upper boundary value of its fourth
root is consequently $\e^{-\ii\pi/2}=-\ii$ times the lower one.
For the second quotient the limiting arguments are interchanged,
so the multiplier is $\e^{\ii\pi/2}=\ii$. This proves the jump
relation. The normalization follows because the two matrix factors
$(I+\sigma_1)/2$ and $(I-\sigma_1)/2$ sum to $I$.

The diagonal entries of $H_d$ are half the sum of the two fourth
roots, and the off-diagonal entries are half their difference.
Thus $\det H_d$ is the product of the two roots, which equals $1$.
In particular, $H_d^{-1}$ has the same fourth-root bound as $H_d$
at each endpoint.

To prove uniqueness, let $\widetilde H_d$ be another solution.
Since $\widetilde H_d$ and $H_d$ have the same jump, the upper
and lower traces of $\widetilde H_dH_d^{-1}$ agree on $(-d,d)$.
The quotient therefore extends analytically across the open cut.
Near either endpoint, each entry of the quotient is
$\ord(|\lambda\mp d|^{-1/2})$. Multiplying an entry by
$\lambda\mp d$ gives a function that tends to zero and hence
extends holomorphically with a zero at the endpoint. Dividing by
$\lambda\mp d$ then shows that the original entry also extends
there. The quotient is therefore entire and tends to $I$ at
infinity. Liouville's theorem gives $\widetilde H_dH_d^{-1}=I$,
which proves uniqueness.

Near each fixed endpoint $\pm A_2^{-1}$, the jumps of
$N_{\rm IV}^{(1)}$ and $H_d$ agree on the central interval.
On the adjacent part of $B_d$, the jump of $N_{\rm IV}^{(1)}$
contains the additional factor $I+w_{\rm IV}E_{21}$
in~\eqref{eq:siv-band}. We account for this factor by constructing
a local matrix in a disk about each endpoint.

Choose the two disks disjoint, with fixed radii small enough that
they stay a positive distance from zero and from $\pm d(\zeta)$
for every $\zeta\in K$. Denote either disk by $\mathbb D_{\rm e}$
and its center by $\lambda_{\rm e}$. Its real diameter has one
part in $(-A_2^{-1},A_2^{-1})$ and the other in $B_d$. On
$\mathbb D_{\rm e}\cap B_d$, the separation from $\pm d(\zeta)$
gives
\[
 A_2\zeta\,\frac{(d^2-\lambda^2)^{3/2}}{\lambda^2}\ge c_K>0.
\]
Thus the exponential in $w_{\rm IV}$ is bounded by $\e^{-c_Kt}$
throughout this part of the diameter. Its prefactor
$D_{{\rm IV},-}/D_{{\rm IV},+}$ has different behavior in the
two endpoint cases. In the generic case the lower and upper powers
of $D_{\rm IV}$ are $1/4$ and $-1/4$, respectively, so their
quotient vanishes with power $1/2$. At a simple resonance the
powers are interchanged. Hence, with $\delta=|\lambda-\lambda_{\rm e}|$,
\[
 |w_{\rm IV}(\lambda)|\le C_K\e^{-c_Kt}
 \begin{cases}
  \delta^{1/2},  & \gamma_2\ne0,\\
  \delta^{-1/2}, & \gamma_2=0 \quad\text{(simple resonance)}.
 \end{cases}
\]
We use the same local matrix in both endpoint cases. In the generic
case the mixed jump is already bounded up to $\lambda_{\rm e}$.
At a simple resonance the local matrix absorbs the inverse
square-root singularity of this jump.

As in~\eqref{eq:si-local-cauchy}, choose a smooth cutoff $\chi$ on
the diameter, equal to one near $\lambda_{\rm e}$ and zero near
the circle $\partial\mathbb D_{\rm e}$. We seek a local matrix
$P_{\rm IV}^{\rm fix}$ analytic off the diameter and matching $H_d$
on the circle. Orient the diameter from left to right. The prescribed
jump relation is
\[
 P_{{\rm IV},+}^{\rm fix}(\lambda)
 =P_{{\rm IV},-}^{\rm fix}(\lambda)\,J_{\rm IV}^{\rm fix}(\lambda),
 \qquad
 J_{\rm IV}^{\rm fix}(\lambda)=
 \begin{cases}
  -\ii\sigma_1,
     & \lambda\in\mathbb D_{\rm e}\cap(-A_2^{-1},A_2^{-1}),\\[2mm]
  -\ii\begin{pmatrix}0&1\\1&\chi(\lambda)w_{\rm IV}(\lambda)\end{pmatrix},
     & \lambda\in\mathbb D_{\rm e}\cap B_d .
 \end{cases}
\]
Since $\chi=1$ near $\lambda_{\rm e}$, this is exactly the jump of
$N_{\rm IV}^{(1)}$ on both sides of the endpoint.

To construct the local matrix, define the scalar Cauchy integral
\[
 \Phi_{\rm IV}(\lambda)
 =\frac{1}{2\pi\ii}
   \int_{\mathbb D_{\rm e}\cap B_d}
   \frac{\chi(\mu)w_{\rm IV}(\mu)}{\mu-\lambda}\,\dd\mu ,
\]
with integration from left to right, and set
\[
 P_{\rm IV}^{\rm fix}(\lambda)=
 \begin{cases}
  H_d(\lambda)\bigl(I+\Phi_{\rm IV}(\lambda)E_{12}\bigr),
       & \Im\lambda>0,\\[1mm]
  H_d(\lambda)\bigl(I+\Phi_{\rm IV}(\lambda)E_{21}\bigr),
       & \Im\lambda<0.
 \end{cases}
\]
Indeed, the jump of $H_d$ interchanges the two triangular factors
through the identity $(-\ii\sigma_1)E_{12}=E_{21}(-\ii\sigma_1)$.
Using $E_{21}^2=0$, we therefore obtain
\[
 (P_{{\rm IV},-}^{\rm fix})^{-1}P_{{\rm IV},+}^{\rm fix}
 =\bigl(I+(\Phi_{{\rm IV},+}-\Phi_{{\rm IV},-})E_{21}\bigr)
   (-\ii\sigma_1).
\]
By the Plemelj formula, the difference of the two traces is
$\chi w_{\rm IV}$ on $\mathbb D_{\rm e}\cap B_d$ and zero on the
central part of the diameter. This gives the prescribed jump.
Moreover, $\det P_{\rm IV}^{\rm fix}=1$, since $H_d$ and both
triangular factors have determinant one.

Finally, both endpoint bounds for $w_{\rm IV}$ give
\[
 \int_{\mathbb D_{\rm e}\cap B_d}
       |\chi(\mu)w_{\rm IV}(\mu)|\,\dd\mu
 =\ord(\e^{-c_Kt}).
\]
For $\lambda\in\partial\mathbb D_{\rm e}$, the Cauchy kernel is
uniformly bounded on the support of $\chi$. Hence
$\Phi_{\rm IV}(\lambda)=\ord(\e^{-c_Kt})$ on the circle.
Since $H_d$ and $H_d^{-1}$ are also bounded there, the matching
estimate is
\[
 P_{\rm IV}^{\rm fix}(\lambda)H_d(\lambda)^{-1}
 =I+\ord(\e^{-c_Kt}),
 \qquad \lambda\in\partial\mathbb D_{\rm e},
\]
uniformly for $\zeta\in K$.

It remains to check the behavior at the center of the disk. To
estimate $\Phi_{\rm IV}$ up to the mixed diameter, let
$\tau=|\mu-\lambda_{\rm e}|$ denote the distance of the integration
point from the endpoint. Write $\beta=1/2$ in the generic case and
$\beta=-1/2$ at a simple resonance. For fixed $t$, the preceding
bound gives $(\chi w_{\rm IV})(\mu)=\ord_t(\tau^\beta)$. We also
use the estimate
\[
 \frac{\dd}{\dd\tau}(\chi w_{\rm IV})(\mu)
 =\ord_t(\tau^{\beta-1}),\qquad \tau\downarrow0,
\]
where the derivative is taken along $B_d$.

To prove this estimate, consider $\lambda_{\rm e}=A_2^{-1}$ and
$\mu=\lambda_{\rm e}+\tau$. By the endpoint assumption in
Section~\ref{sec:notation-assumptions}, the numerator and denominator
of $\mathfrak r=c_{21,+}/c_{11,+}$ become analytic in $l_2$ after
multiplication by $l_2^{1/2}$. The regularized denominator is
nonzero at $l_2=0$ in the generic case. At a simple resonance the
regularized numerator and denominator both have a simple zero,
since they have the same modulus on the mixed interval. Thus
$\mathfrak r$ extends analytically in $l_2$ to a nonzero endpoint
value. In particular, its mixed-interval value and its inverse
extend holomorphically to $|\lambda-\mu|<\tau/2$ and remain
bounded there as $\tau\downarrow0$.

The scalar jump relation gives a continuation of
$D_{{\rm IV},-}/D_{{\rm IV},+}$ to this same disk. Indeed, the
two expressions
\[
 -\frac{\ii}{\mathfrak r(\lambda)D_{\rm IV}(\lambda)^2}
       \quad(\Im\lambda>0),
 \qquad
 \ii\,\mathfrak r(\lambda)D_{\rm IV}(\lambda)^2
       \quad(\Im\lambda<0)
\]
have the common trace $D_{{\rm IV},-}/D_{{\rm IV},+}$ on the
diameter, since $D_{{\rm IV},-}D_{{\rm IV},+}=-\ii/\mathfrak r$.
Throughout the disk, $|\lambda-\lambda_{\rm e}|$ lies between
$\tau/2$ and $3\tau/2$. The upper and lower endpoint bounds for
$D_{\rm IV}$ from Section~\ref{subsec:siv-reciprocal} therefore
bound both expressions by $C_K\tau^\beta$. Cauchy's derivative
estimate on $|\lambda-\mu|=\tau/4$ gives the bound
$\ord(\tau^{\beta-1})$ for the derivative at $\mu$. Since $\chi=1$
near $\lambda_{\rm e}$ and the exponential in~\eqref{eq:siv-band}
is smooth there for fixed $t$, the same estimate holds for the
density, with a constant that may depend on $t$. Reflection gives
the estimate at $-A_2^{-1}$.

In the Cauchy integral for $\Phi_{\rm IV}$, split the mixed diameter
at $\tau=\delta/2$ and $\tau=2\delta$. On the first interval,
$|\mu-\lambda|\ge\delta/2$, so the contribution is
$\ord_t(\delta^\beta)$. On the middle interval, subtract the value
of the density at $\tau=\delta$. Its variation is bounded by
$C_t\delta^{\beta-1}|\tau-\delta|$. Since
$|\tau-\delta|\le|\mu-\lambda|$, the integral of the difference
is also $\ord_t(\delta^\beta)$. The subtracted constant gives the
same bound. Indeed, the Cauchy integral of $1$ over the middle
interval is a difference of logarithms. Both endpoint distances
are comparable to $\delta$, and the arguments remain bounded
on either side, including in the boundary limits. On the last
interval, $|\mu-\lambda|\ge\tau/2$, so the integrand is bounded
by $C_t\tau^{\beta-1}$. Integration gives
\[
 \Phi_{\rm IV}(\lambda)=
 \begin{cases}
  \ord_t(1),             & \gamma_2\ne0,\\
  \ord_t(\delta^{-1/2}), & \gamma_2=0 \quad\text{(simple resonance)},
 \end{cases}
 \qquad \lambda\to\lambda_{\rm e},
\]
uniformly in the direction of approach.

Where $\chi=1$, the jumps of $N_{\rm IV}^{(1)}$ and
$P_{\rm IV}^{\rm fix}$ agree. Their quotient is thus holomorphic
in a punctured disk about $\lambda_{\rm e}$. In the generic case
$(P_{\rm IV}^{\rm fix})^{-1}$ is bounded, and the quotient inherits
the bound $\ord_t(\delta^{-1/2})$ from $N_{\rm IV}^{(1)}$.

At a simple resonance, consider the two columns separately. In
the upper half-disk the first column of $N_{\rm IV}^{(1)}$ is
$D_{\rm IV}$ times the first column of $M$. It is bounded, since
$M=\ord_t(\delta^{-1/4})$ and $D_{\rm IV}=\ord(\delta^{1/4})$.
The second column is $\ord_t(\delta^{-1/2})$. In the lower
half-disk these column bounds are interchanged. The local matrix
$P_{\rm IV}^{\rm fix}$ satisfies the same bounds, since its first
column above the diameter and its second column below the diameter
coincide with the corresponding columns of $H_d$.

Since $\det P_{\rm IV}^{\rm fix}=1$, the adjugate formula pairs
entries of the first column of $N_{\rm IV}^{(1)}$ with entries of
the second column of $P_{\rm IV}^{\rm fix}$, and conversely.
Each product therefore contains a bounded factor. Thus in both
endpoint cases
\[
 N_{\rm IV}^{(1)}(\lambda)\bigl(P_{\rm IV}^{\rm fix}(\lambda)\bigr)^{-1}
 =\ord_t(\delta^{-1/2}),\qquad \lambda\to\lambda_{\rm e}.
\]
This bound excludes every negative power in the Laurent expansion
of each entry. The quotient extends holomorphically through both
fixed endpoints.

\subsection{The local RH problems at the moving endpoints}
\label{subsec:siv-airy}

At $d$, the phase $g_{\rm IV}$ vanishes to order $3/2$, so the
local scale is $|\lambda-d|=\ord(t^{-2/3})$. The outer matrix
$H_d$ in~\eqref{eq:siv-H} has a fourth-root singularity at $d$,
whereas $N_{\rm IV}^{(1)}$ remains bounded in each sector between
the contours. We therefore construct a bounded Airy model in a
disk about $d$. It satisfies the exact jump relations of
$N_{\rm IV}^{(1)}$ on the portion of $B_d$ and on the two lens
arcs inside the disk, and it matches $H_d$ on the boundary as
$t\to\infty$. Reflection across the imaginary axis gives the
corresponding construction at $-d$.

For $\zeta\in K$, the disks about $\pm d$ and $\pm A_2^{-1}$ can
be chosen pairwise disjoint, with radii independent of $\zeta$.
As $\zeta\downarrow 2A_1^3/A_2$, the moving endpoint $d$ approaches
$A_1^{-1}$, where the continuation of $\mathfrak r$ is described
in the local variable $k_1=A_1l_1$. As $\zeta\uparrow 2A_2^2$,
$d$ approaches the fixed endpoint $A_2^{-1}$.

\smallskip\noindent\textit{Local coordinate and orientation.}\enspace
In the disk about $d$, we choose a local coordinate $Z$ in which
the phase takes the Airy form
\begin{equation}\label{eq:siv-airy-coordinate}
 Z=t^{2/3}f_d(\lambda),\qquad
 f_d(\lambda)=\left(\frac{3A_2\zeta}{4}\right)^{2/3}
              \frac{\lambda^2-d^2}{\lambda^{4/3}},
 \qquad
 t\,g_{\rm IV}(\lambda;\zeta)=\frac{4}{3}Z^{3/2}.
\end{equation}
Here $\lambda^{4/3}$ is analytic in the disk and positive on its
real diameter, and $Z^{3/2}$ is defined using the principal
logarithm. With these choices, the phase identity follows directly
from~\eqref{eq:sector-iv-g} for $\lambda>d$ and extends by
analyticity to the disk cut along $B_d$.

The coordinate $f_d$ has a simple zero at $d$, with
\[
 f_d'(d)=2d^{-1/3}\left(\frac{3A_2\zeta}{4}\right)^{2/3}>0.
\]
Indeed, after factoring $\lambda^2-d^2=(\lambda-d)(\lambda+d)$,
we see that $|f_d(\lambda)|/|\lambda-d|$ is bounded above and
below by positive constants throughout the disk, uniformly for
$\zeta\in K$. Thus $Z$ remains bounded precisely on the local
scale $|\lambda-d|=\ord(t^{-2/3})$.

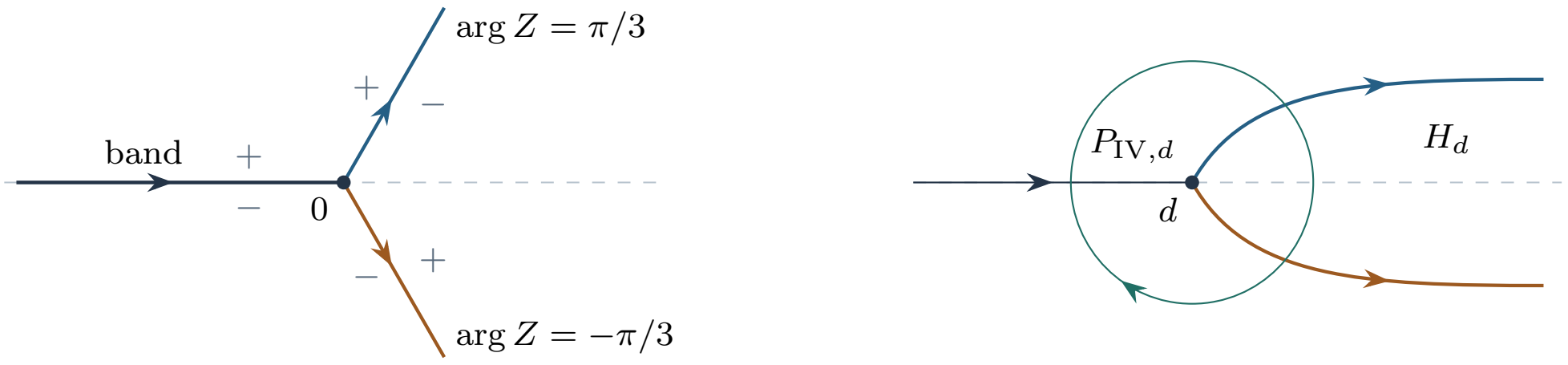
\begin{figure}[htbp]
\centering
\begin{tikzpicture}[x=1cm,y=1cm,font=\footnotesize]
 \draw[rh guide,dashed] (-2.8,0)--(2.65,0);
 \draw[rhInk,line width=.85pt,rh mid arrow=.48] (-2.7,0)--(0,0);
 \draw[rhBlue,rh lip,rh mid arrow=.48] (0,0)--(.83,1.44);
 \draw[rhAmber,rh lip,rh mid arrow=.48] (0,0)--(.83,-1.44);
 \node[rh dot] at (0,0){};
 \node[below left] at (0,0){$0$};
 \node[above] at (-1.65,.03){band};
 \node[text=rhMuted] at (-.78,.21){$+$};
 \node[text=rhMuted] at (-.78,-.21){$-$};
 \node[text=rhMuted] at (.19,.78){$+$};
 \node[text=rhMuted] at (.74,.64){$-$};
 \node[text=rhMuted] at (.74,-.64){$+$};
 \node[text=rhMuted] at (.19,-.78){$-$};
 \node[right] at (.80,1.27){$\arg Z=\pi/3$};
 \node[right] at (.80,-1.27){$\arg Z=-\pi/3$};
 \begin{scope}[xshift=7.0cm]
 \draw[rh guide,dashed] (-2.3,0)--(3.05,0);
 \draw[rhInk,rh mid arrow=.5] (-2.3,0)--(0,0);
 \foreach \sg/\col in {1/rhBlue,-1/rhAmber}{
 \begin{scope}[yscale=\sg]
 \draw[\col,rh lip,rh mid arrow=.60] (0,0)
 .. controls (.45,.8) and (1.4,.85) .. (2.9,.85);
 \end{scope}}
 \draw[rhTeal,rh mid arrow=.35] (1,0) arc[start angle=0,end angle=-360,radius=1];
 \node[rh dot] at (0,0){};\node[below left] at (0,0){$d$};
 \node at (-.49,.30){$P_{{\rm IV},d}$};\node at (2.1,.36){$H_d$};
 \end{scope}
\end{tikzpicture}
\caption{The three rays of the Airy problem in the $Z$-plane (left)
and their preimages at $d$ in the $\lambda$-plane (right).
The signs mark the two boundary values on each oriented ray.
The positive real $Z$-axis has identity jump. The circle is oriented
clockwise.}
\label{fig:siv-airy}
\end{figure}

Figure~\ref{fig:siv-airy} shows the contours in the $Z$-plane.
The part of $B_d$ inside the disk maps to a segment of the negative
real axis oriented toward $Z=0$. We choose the upper and lower
lens arcs so that their images lie on the rays $\arg Z=\pi/3$ and
$\arg Z=-\pi/3$, respectively, both oriented away from $Z=0$.
On the upper ray $Z^{3/2}=\ii|Z|^{3/2}$, and on the lower ray
$Z^{3/2}=-\ii|Z|^{3/2}$. Hence $\e^{\ii t g_{\rm IV}}$ on the
upper arc and $\e^{-\ii t g_{\rm IV}}$ on the lower arc both have
modulus $\exp(-4|Z|^{3/2}/3)$. On each contour, the plus side is
to the left when following the arrow.

\smallskip\noindent\textit{The Airy matrix.}\enspace
In the local coordinate~\eqref{eq:siv-airy-coordinate}, the phase is
\[
 \Theta_{\rm Ai}(Z)=\frac{4}{3}Z^{3/2}
                  =t\,g_{\rm IV}(\lambda;\zeta).
\]
All powers of $Z$ below are defined using the principal logarithm.
The Airy model matrix $\mathcal A_{\rm IV}$ satisfies the following
RH problem.

\begin{enumerate}[(i)]
\item \emph{Analyticity and behavior at zero.}
$\mathcal A_{\rm IV}$ is analytic off the three rays in
Figure~\ref{fig:siv-airy} and remains bounded as $Z\to0$ within
each sector between adjacent rays.

\item \emph{Jump relation.}
The rays $\arg Z=\pm\pi/3$ are oriented away from zero, and the
negative real ray is oriented toward zero. With these orientations,
the boundary values satisfy
$\mathcal A_{{\rm IV},+}=\mathcal A_{{\rm IV},-}J_{\rm Ai}$, where
\begin{equation}\label{eq:siv-airy-jumps}
 J_{\rm Ai}(Z)=
 \begin{cases}
  I-\ii\,\e^{\ii\Theta_{\rm Ai}(Z)}E_{21},
     & \arg Z=\pi/3,\\[1mm]
  I-\ii\,\e^{-\ii\Theta_{\rm Ai}(Z)}E_{12},
     & \arg Z=-\pi/3,\\[1mm]
  -\ii\sigma_1+\e^{-\ii\Theta_{{\rm Ai},+}(Z)}E_{22},
     & Z<0.
 \end{cases}
\end{equation}
On the negative real ray the plus side is the upper side. Hence
\[
 \Theta_{{\rm Ai},+}(Z)=-\frac{4\ii}{3}|Z|^{3/2},
 \qquad
 \Theta_{{\rm Ai},-}(Z)=-\Theta_{{\rm Ai},+}(Z),
 \qquad Z<0.
\]

\item \emph{Normalization at infinity.}
As $Z\to\infty$,
\begin{equation}\label{eq:siv-airy-infty}
 \mathcal A_{\rm IV}(Z)
 =Z^{-\sigma_3/4}\bigl(S^{-1}+\ord(|Z|^{-3/2})\bigr),
 \qquad
 S=S^{-1}=\frac{1}{\sqrt{2}}
 \begin{pmatrix}1&1\\1&-1\end{pmatrix}.
\end{equation}
The expansion is uniform in each closed sector, with the boundary
values taken from within that sector.
\end{enumerate}

We first remove the exponential factors from~\eqref{eq:siv-airy-jumps}
by setting
\[
 \Phi_{\rm Ai}(Z)
 =\mathcal A_{\rm IV}(Z)\,\e^{-\ii\Theta_{\rm Ai}(Z)\sigma_3/2}.
\]
The jump matrix for $\Phi_{\rm Ai}$ is then
\[
 \e^{\ii\Theta_{{\rm Ai},-}\sigma_3/2}\,
 J_{\rm Ai}\,
 \e^{-\ii\Theta_{{\rm Ai},+}\sigma_3/2}.
\]
On the two lens rays the phase is continuous, so this gives
$I-\ii E_{21}$ on the upper ray and $I-\ii E_{12}$ on the lower
ray. On the negative real ray, $\Theta_{{\rm Ai},-}=-\Theta_{{\rm Ai},+}$.
The two diagonal factors therefore leave $-\ii\sigma_1$ unchanged
and cancel the exponential multiplying $E_{22}$. The jump on this
ray is $-\ii\sigma_1+E_{22}$.

To solve the problem with these constant jumps, define
\[
 a_\pm(Z)=\e^{\pm\ii\pi/12}
          \operatorname{Ai}\!\left(\e^{\pm\ii\pi/3}Z\right),
 \qquad
 \Phi_{\rm Ai}^{\,0}(Z)=\sqrt{2\pi}
 \begin{pmatrix}
  a_+(Z)&a_-(Z)\\
  \ii a_+'(Z)&\ii a_-'(Z)
 \end{pmatrix},
\]
where the primes denote derivatives with respect to $Z$.
We take $\Phi_{\rm Ai}=\Phi_{\rm Ai}^{\,0}$ in the central sector
$|\arg Z|<\pi/3$. This sector lies on the minus side of the upper
ray and on the plus side of the lower ray. Thus, to pass from the
central sector into the upper sector, we multiply by the upper
jump. To pass into the lower sector, we multiply by the inverse
of the lower jump. This gives
\[
 \Phi_{\rm Ai}(Z)=
 \begin{cases}
  \Phi_{\rm Ai}^{\,0}(Z),
       & |\arg Z|<\pi/3,\\[1mm]
  \Phi_{\rm Ai}^{\,0}(Z)(I-\ii E_{21}),
       & \pi/3<\arg Z<\pi,\\[1mm]
  \Phi_{\rm Ai}^{\,0}(Z)(I+\ii E_{12}),
       & -\pi<\arg Z<-\pi/3.
 \end{cases}
\]
The resulting jump from the lower to the upper side of the
negative real ray is
\[
 (I+\ii E_{12})^{-1}(I-\ii E_{21})
 =(I-\ii E_{12})(I-\ii E_{21})
 =-\ii\sigma_1+E_{22},
\]
as required. Consequently,
\[
 \mathcal A_{\rm IV}(Z)
 =\Phi_{\rm Ai}(Z)\,\e^{\ii\Theta_{\rm Ai}(Z)\sigma_3/2}
\]
has the three jumps in~\eqref{eq:siv-airy-jumps}.

Since the Airy function is entire, $a_\pm$ and $a_\pm'$ have
finite values at $Z=0$. Thus $\Phi_{\rm Ai}^{\,0}$ has a finite
limit there. In each sector, $\Phi_{\rm Ai}$ is obtained from
$\Phi_{\rm Ai}^{\,0}$ by right multiplication by a constant
matrix, so it also has a finite limit. As $\Theta_{\rm Ai}(Z)\to0$,
the diagonal exponential tends to $I$. Hence $\mathcal A_{\rm IV}$
has the same finite limit as $\Phi_{\rm Ai}$ within each sector.
This proves the required boundedness at zero.

To verify~\eqref{eq:siv-airy-infty}, we use the expansions
\[
 \begin{aligned}
  \operatorname{Ai}(w)
  &=\frac{w^{-1/4}}{2\sqrt{\pi}}\,
    \e^{-2w^{3/2}/3}\bigl(1+\ord(|w|^{-3/2})\bigr),\\
  \operatorname{Ai}'(w)
  &=-\frac{w^{1/4}}{2\sqrt{\pi}}\,
    \e^{-2w^{3/2}/3}\bigl(1+\ord(|w|^{-3/2})\bigr).
 \end{aligned}
\]
Both hold uniformly as $|w|\to\infty$ for $|\arg w|\le 2\pi/3$
(see DLMF, \href{https://dlmf.nist.gov/9.7.E5}{(9.7.5)}
and \href{https://dlmf.nist.gov/9.7.E6}{(9.7.6)}).

Consider first $|\arg Z|\le\pi/3$. For
$w=\e^{\pm\ii\pi/3}Z$, we have $w^{3/2}=\pm\ii Z^{3/2}$.
Thus the exponential in each Airy column is cancelled by the
corresponding diagonal entry of
$\e^{\ii\Theta_{\rm Ai}(Z)\sigma_3/2}$. Substituting the two
expansions above, including the factor $\e^{\pm\ii\pi/3}$ from
differentiating the argument of $a_\pm$, gives
\[
 \sqrt{2\pi}\,Z^{\sigma_3/4}
 \begin{pmatrix}a_\pm(Z)\\ \ii a_\pm'(Z)\end{pmatrix}
 \e^{\pm\ii\Theta_{\rm Ai}(Z)/2}
 =
 \frac{1}{\sqrt{2}}\begin{pmatrix}1\\ \pm1\end{pmatrix}
 +\ord(|Z|^{-3/2}).
\]
The two leading columns form $S^{-1}$. This proves the
normalization in the central sector.

In the upper sector, the first column involves $a_+-\ii a_-$.
In the lower sector, the second column involves $a_-+\ii a_+$.
The Airy connection formula, evaluated at $-Z$, gives
\[
 a_+-\ii a_-=\e^{-\ii\pi/4}\operatorname{Ai}(-Z),
 \qquad
 a_-+\ii a_+=\e^{\ii\pi/4}\operatorname{Ai}(-Z)
\]
(see \href{https://dlmf.nist.gov/9.2.E12}{DLMF, (9.2.12)}).
The constants can also be checked at $Z=0$. Indeed, $a_+$,
$a_-$, and $\operatorname{Ai}(-Z)$ all solve $a''=-Za$, so it
suffices to compare their values and first derivatives there.

In the upper sector $\arg(-Z)=\arg Z-\pi$, so
$(-Z)^{3/2}=\ii Z^{3/2}$. In the lower sector
$\arg(-Z)=\arg Z+\pi$, so $(-Z)^{3/2}=-\ii Z^{3/2}$.
With these branches, the factors $\e^{\mp\ii\pi/4}$ in the
connection formulas cancel the phases of $(-Z)^{-1/4}$.
Moreover, both Airy arguments in each sector satisfy
$|\arg w|\le2\pi/3$. Substitution in the same expansions for
$\operatorname{Ai}$ and $\operatorname{Ai}'$ therefore gives
\[
 Z^{\sigma_3/4}\mathcal A_{\rm IV}(Z)
 =S^{-1}+\ord(|Z|^{-3/2})
\]
uniformly up to both sides of the negative real ray. This
completes the verification of~\eqref{eq:siv-airy-infty}.

Finally, the equation $a''=-Za$ gives
\[
 \frac{\dd}{\dd Z}\bigl(a_+a_-'-a_+'a_-\bigr)=0.
\]
Thus $\det\Phi_{\rm Ai}^{\,0}
=2\pi\ii(a_+a_-'-a_+'a_-)$ is constant. The triangular factors
and the diagonal exponential all have determinant one, so
$\det\mathcal A_{\rm IV}$ has this same constant value in every
sector. Taking determinants in~\eqref{eq:siv-airy-infty} gives
\[
 \det\mathcal A_{\rm IV}=\det S^{-1}=-1.
\]
In particular, $\mathcal A_{\rm IV}^{-1}$ is bounded at zero
in each sector.

For uniqueness, let $\widetilde{\mathcal A}_{\rm IV}$ be another
solution. The jumps cancel in
$\widetilde{\mathcal A}_{\rm IV}\mathcal A_{\rm IV}^{-1}$, so
the quotient extends across the three open rays. It is bounded
at zero and hence extends there as well. At infinity,
\eqref{eq:siv-airy-infty} gives
\[
 \widetilde{\mathcal A}_{\rm IV}\mathcal A_{\rm IV}^{-1}
 =Z^{-\sigma_3/4}
  \bigl(I+\ord(|Z|^{-3/2})\bigr)Z^{\sigma_3/4}
 =I+\ord(|Z|^{-1}).
\]
The quotient is therefore entire and tends to $I$ at infinity.
Liouville's theorem gives
$\widetilde{\mathcal A}_{\rm IV}=\mathcal A_{\rm IV}$.

\smallskip\noindent\textit{Restoring the scattering amplitude.}\enspace
The Airy matrix supplies the exponential factors in the local jumps.
To recover the coefficients of $N_{\rm IV}^{(1)}$
in~\eqref{eq:siv-band} and~\eqref{eq:siv-tri}, we introduce a
scalar factor in the disk about $d$. In this disk $\mathfrak r$ is
analytic and nonzero. Since $|\mathfrak r|=1$ on the real diameter,
$\overline{\mathfrak r(\bar\lambda)}$ and $\mathfrak r(\lambda)^{-1}$
agree there and hence throughout the disk.

Continue the branch of $\ell=\log(-\ii/\mathfrak r)$
in~\eqref{eq:sector-iv-scalar} analytically from $B_d$ into the disk
and set
\begin{equation}\label{eq:siv-alpha}
 \alpha_d(\lambda)
 =\frac{\e^{\ell(\lambda)/2}}{D_{\rm IV}(\lambda)}
 =\frac{1}{D_{\rm IV}(\lambda)\sqrt{\ii\mathfrak r(\lambda)}} .
\end{equation}
The first expression fixes the branch of the square root in the
second. On the part of $B_d$ inside the disk, the scalar jump
$D_{{\rm IV},-}D_{{\rm IV},+}=\e^\ell$ gives
\[
 \alpha_{d,-}\alpha_{d,+}=1,
 \qquad
 \frac{\alpha_{d,+}}{\alpha_{d,-}}
 =\frac{D_{{\rm IV},-}}{D_{{\rm IV},+}}.
\]

We next determine the behavior of $\alpha_d$ at $d$. In the
integral defining $D_{\rm IV}$, extend the density $\ell(\mu)$
by zero on $|\mu|<A_2^{-1}$, so that the integral runs over
$[-d,d]$. Since $1/L_d$ vanishes at infinity and its jump on
$(-d,d)$ is $2/L_{d,+}$, the Cauchy formula gives
\[
 \frac{1}{2\pi\ii}\int_{-d}^{d}
 \frac{\dd\mu}{L_{d,+}(\mu)(\mu-\lambda)}
 =\frac{1}{2L_d(\lambda)}.
\]
We can therefore subtract the local analytic value $\ell(\lambda)$
from the density and write
\[
 \frac{\log D_{\rm IV}(\lambda)-\ell(\lambda)/2}{L_d(\lambda)}
 =
 \frac{1}{2\pi\ii}\int_{-d}^{d}
 \frac{\ell(\mu)-\ell(\lambda)}
      {L_{d,+}(\mu)(\mu-\lambda)}\,\dd\mu ,
\]
where $\log D_{\rm IV}$ denotes the exponent
in~\eqref{eq:sector-iv-scalar}. Near $d$, the divided difference
$(\ell(\mu)-\ell(\lambda))/(\mu-\lambda)$ is analytic, and the
weight $1/L_{d,+}(\mu)$ is integrable. The portion of the integral
away from $d$ is also analytic in $\lambda$ near $d$. Thus the
right-hand side extends holomorphically through $d$. Since
$L_d(\lambda)=\ord(|\lambda-d|^{1/2})$, it follows that
\[
 D_{\rm IV}(\lambda)\longrightarrow \e^{\ell(d)/2},
 \qquad
 \alpha_d(\lambda)=1+\ord(|\lambda-d|^{1/2}),
 \qquad \lambda\to d.
\]
In particular, $\alpha_d$ and its inverse are bounded on both
sides of the cut.

Right multiplication of $\mathcal A_{\rm IV}$ by
$\alpha_d^{-\sigma_3}$ restores the scattering amplitudes in its
jumps. By~\eqref{eq:siv-airy-infty}, the leading term of this
product on the circle is
$Z^{-\sigma_3/4}S^{-1}\alpha_d^{-\sigma_3}$. To match it to
$H_d$, we multiply on the left by
$H_d\alpha_d^{\sigma_3}S Z^{\sigma_3/4}$. The resulting local
matrix is
\begin{equation}\label{eq:siv-P}
 P_{{\rm IV},d}(\lambda)
 =H_d(\lambda)\alpha_d(\lambda)^{\sigma_3}S Z^{\sigma_3/4}
  \mathcal A_{\rm IV}(Z)\alpha_d(\lambda)^{-\sigma_3},
 \qquad Z=t^{2/3}f_d(\lambda).
\end{equation}
We verify the local RH conditions.

\begin{enumerate}[(i)]
\item \emph{Analyticity and behavior at $d$.}
The prefactor $H_d\alpha_d^{\sigma_3}S Z^{\sigma_3/4}$ is analytic
throughout the disk. Indeed, it is the quotient of
$H_d\alpha_d^{\sigma_3}$ by $Z^{-\sigma_3/4}S^{-1}$, and both
matrices have the same jump $-\ii\sigma_1$ on the local band.
For the first matrix this follows from the jump of $H_d$ and
$\alpha_{d,-}\alpha_{d,+}=1$. For the second, the upper and lower
values of $Z^{-\sigma_3/4}$ on the negative real ray differ by
the multiplier $-\ii\sigma_3$, and
$S(-\ii\sigma_3)S^{-1}=-\ii\sigma_1$.

The quotient thus extends across the band away from $d$. For
fixed $t$, both $H_d$ and $Z^{\sigma_3/4}$ are
$\ord_t(|\lambda-d|^{-1/4})$, since $f_d$ has a simple zero
at $d$. The prefactor is therefore
$\ord_t(|\lambda-d|^{-1/2})$. This bound rules out every negative
power in its Laurent expansion, so the singularity is removable.
Its determinant is $\det S=-1$, and hence it is invertible at $d$.
It follows from~\eqref{eq:siv-P} that $P_{{\rm IV},d}$ is analytic
off the band and the two lens arcs. Since $\mathcal A_{\rm IV}$
and its inverse are bounded at $Z=0$ in each sector,
$P_{{\rm IV},d}$ and its inverse are likewise bounded at $d$.

\item \emph{Jump relations.}
On the two lens arcs, $\alpha_d$ is continuous. The jump of
$P_{{\rm IV},d}$ is therefore
$\alpha_d^{\sigma_3}J_{\rm Ai}\alpha_d^{-\sigma_3}$.
On the upper arc this conjugation multiplies the $(2,1)$ entry
by $\alpha_d^{-2}$, and on the lower arc it multiplies the
$(1,2)$ entry by $\alpha_d^2$. By~\eqref{eq:siv-alpha},
\[
 -\ii\alpha_d^{-2}=\mathfrak r D_{\rm IV}^{2},
 \qquad
 -\ii\alpha_d^{2}=-\mathfrak r^{-1}D_{\rm IV}^{-2}.
\]
Since $\Theta_{\rm Ai}(Z)=t\,g_{\rm IV}(\lambda;\zeta)$, the
two jumps are exactly $L_{\rm IV}$ and $U_{\rm IV}$,
respectively, from~\eqref{eq:siv-tri}.

On the band, the two boundary values of $\alpha_d$ enter
separately. The jump is
\[
 \begin{aligned}
 &(P_{{\rm IV},d,-})^{-1}P_{{\rm IV},d,+}\\
 &\quad =
 \alpha_{d,-}^{\sigma_3}
 \bigl(-\ii\sigma_1+\e^{-\ii\Theta_{{\rm Ai},+}}E_{22}\bigr)
 \alpha_{d,+}^{-\sigma_3}\\
 &\quad =
 -\ii\sigma_1+
 \frac{D_{{\rm IV},-}}{D_{{\rm IV},+}}\,
 \e^{-\ii t g_{{\rm IV},+}}E_{22}.
 \end{aligned}
\]
Indeed, $\alpha_{d,-}\alpha_{d,+}=1$ leaves both off-diagonal
entries equal to $-\ii$, while the $(2,2)$ entry is multiplied
by $\alpha_{d,+}/\alpha_{d,-}=D_{{\rm IV},-}/D_{{\rm IV},+}$.
This gives the exact band jump~\eqref{eq:siv-band}.

\item \emph{Matching on the circle.}
On the boundary of the disk, $|f_d(\lambda)|$ is bounded away
from zero uniformly for $\zeta\in K$. Substituting
\eqref{eq:siv-airy-infty} into~\eqref{eq:siv-P} cancels the
powers $Z^{\sigma_3/4}$ and $Z^{-\sigma_3/4}$ and gives
\[
 P_{{\rm IV},d}H_d^{-1}
 =H_d\alpha_d^{\sigma_3}S
  \bigl(S^{-1}+\ord(|Z|^{-3/2})\bigr)
  \alpha_d^{-\sigma_3}H_d^{-1}.
\]
The remaining factors and their inverses are uniformly bounded
on the circle, including both boundary values where it meets
the band. Since $|Z|^{-3/2}=t^{-1}|f_d(\lambda)|^{-3/2}$,
we obtain
\begin{equation}\label{eq:siv-match}
 P_{{\rm IV},d}(\lambda)H_d(\lambda)^{-1}
 =I+\ord(t^{-1}),
 \qquad t\to+\infty,
\end{equation}
uniformly on the circle and for $\zeta\in K$.
\end{enumerate}

The local matrix at $-d$ follows by reflection across the imaginary
axis. In the reflected disk, set
\[
 P_{{\rm IV},-d}(\lambda)
 =\sigma_3\overline{P_{{\rm IV},d}(-\bar\lambda)}\,\sigma_3.
\]
To verify its jumps, recall that
\[
 \begin{aligned}
  g_{\rm IV}(-\bar\lambda;\zeta)
     &=-\overline{g_{\rm IV}(\lambda;\zeta)},&
  D_{\rm IV}(-\bar\lambda)
     &=\overline{D_{\rm IV}(\lambda)},\\
  H_d(\lambda)
     &=\sigma_3\overline{H_d(-\bar\lambda)}\,\sigma_3 .
 \end{aligned}
\]
The mixed-interval symmetry
$\mathfrak r(-\lambda)=-\overline{\mathfrak r(\lambda)}$
also extends to the two disks by analytic continuation.
All contours in the $\lambda$-plane are oriented from left to
right. Reflection reverses both the orientation of the plane
and the direction along each contour, so the plus side maps to
the plus side. Thus the reflected jump is obtained by taking the
complex conjugate of the original jump and conjugating by
$\sigma_3$. This changes the signs of its off-diagonal entries
and preserves its diagonal entries. In particular,
\[
 \sigma_3\overline{-\ii\sigma_1}\,\sigma_3=-\ii\sigma_1.
\]
Applying these identities to~\eqref{eq:siv-band}
and~\eqref{eq:siv-tri} gives the band and lens jumps of
$N_{\rm IV}^{(1)}$ near $-d$. The symmetry of $H_d$ then gives
the same matching estimate~\eqref{eq:siv-match} on the circle
about $-d$.

\subsection{The error problem}
\label{subsec:siv-error}

Let $P_{\rm IV}$ agree with $P_{{\rm IV},d}$ and $P_{{\rm IV},-d}$
in the disks about $d$ and $-d$, respectively, with
$P_{\rm IV}^{\rm fix}$ in the two disks about $\pm A_2^{-1}$,
and with $H_d$ elsewhere. The error matrix is
\[
 \mathcal R_{\rm IV}(\lambda)
 =N_{\rm IV}^{(1)}(\lambda)P_{\rm IV}(\lambda)^{-1}.
\]
It satisfies the following RH problem. All estimates below are
uniform for $\zeta\in K$ as $t\to+\infty$.

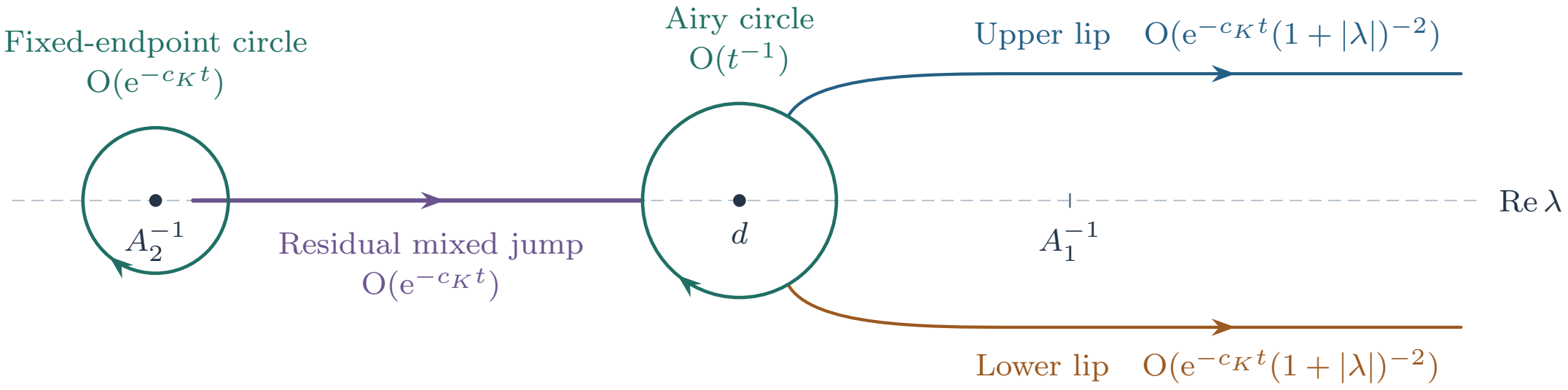
\begin{figure}[htbp]
\centering
\begin{tikzpicture}[x=1cm,y=1cm,font=\footnotesize,
  line cap=round,line join=round]
 \coordinate (sivFixed) at (1.40,0);
 \coordinate (sivAiry) at (6.70,0);
 \def\sivFixedRadius{.66cm}
 \def\sivAiryRadius{.88cm}
 \path (sivFixed) ++(0:.34cm) coordinate (sivCutoff);
 \path (sivAiry) ++(180:\sivAiryRadius) coordinate (sivBandEnd);
 \path (sivAiry) ++(60:\sivAiryRadius) coordinate (sivUpper);
 \path (sivAiry) ++(-60:\sivAiryRadius) coordinate (sivLower);

 \draw[rh guide,densely dashed] (.10,0)--(13.45,0);
 \draw[rhViolet,line width=1.1pt,rh mid arrow=.56]
   (sivCutoff)--(sivBandEnd);
 \draw[rhBlue,rh lip,rh mid arrow=.67]
   (sivUpper) .. controls +(60:.44cm) and +(180:.85cm) ..
   (9.20,1.15)--(13.25,1.15);
 \draw[rhAmber,rh lip,rh mid arrow=.67]
   (sivLower) .. controls +(-60:.44cm) and +(180:.85cm) ..
   (9.20,-1.15)--(13.25,-1.15);

 \draw[rhTeal,line width=.88pt,rh mid arrow=.36]
   (sivFixed) ++(0:\sivFixedRadius)
   arc[start angle=0,end angle=-360,radius=\sivFixedRadius];
 \draw[rhTeal,line width=.88pt,rh mid arrow=.36]
   (sivAiry) ++(0:\sivAiryRadius)
   arc[start angle=0,end angle=-360,radius=\sivAiryRadius];

 \node[rh dot] at (sivFixed) {};
 \node[rh dot] at (sivAiry) {};
 \node[rh label,below=2pt] at (sivFixed) {$A_2^{-1}$};
 \node[rh label,below=2pt] at (sivAiry) {$d$};
 \draw[rhMuted,line width=.45pt] (9.70,-.06)--(9.70,.06);
 \node[rh label,below=2pt] at (9.70,0) {$A_1^{-1}$};
 \node[rh label,anchor=west] at (13.47,0) {$\Re\lambda$};

 \node[rh label,text=rhTeal,align=center,anchor=south]
   at (1.40,.79) {Fixed-endpoint circle\\$\ord(\e^{-c_Kt})$};
 \node[rh label,text=rhTeal,align=center,anchor=south]
   at (6.70,1.00) {Airy circle\\$\ord(t^{-1})$};
 \node[rh label,text=rhViolet,align=center,anchor=north]
   at (3.90,-.16) {Residual mixed jump\\$\ord(\e^{-c_Kt})$};
 \node[rh label,text=rhBlue,anchor=south] at (10.95,1.23)
   {Upper lip\quad $\ord(\e^{-c_Kt}(1+|\lambda|)^{-2})$};
 \node[rh label,text=rhAmber,anchor=north] at (10.95,-1.23)
   {Lower lip\quad $\ord(\e^{-c_Kt}(1+|\lambda|)^{-2})$};
\end{tikzpicture}
\caption{Schematic of the sector~IV error contour in $\Re\lambda>0$.
The labels give bounds for $W_{\rm IV}$. The violet segment begins
inside the fixed-endpoint disk where the cutoff departs from one
and ends at the leftmost point of the Airy circle. Inside that
circle the local matrix has the exact jumps on the band and both
lens arcs. The dashed portions of the real axis carry the identity jump.
Reflection gives the contour in $\Re\lambda<0$, with both circles
again oriented clockwise and the lips and real interval oriented
from left to right.}
\label{fig:siv-error}
\end{figure}

\begin{enumerate}[(i)]
\item \emph{Analyticity and normalization.}
$\mathcal R_{\rm IV}$ is analytic off $\Gamma_{\rm IV}$ and tends
to $I$ as $\lambda\to\infty$. The contour $\Gamma_{\rm IV}$
consists of the four disk boundaries, the portions of the exterior
lens contours outside the Airy disks, and the portions of $B_d$
outside the Airy disks on which $1-\chi$ is supported. Here $\chi$
is extended by zero outside the disks about $\pm A_2^{-1}$.
Figure~\ref{fig:siv-error} shows these contours in $\Re\lambda>0$.

\item \emph{Jump relation.}
Orient the circles clockwise and the lens contours and real intervals
from left to right. The boundary values satisfy
$\mathcal R_{{\rm IV},+}=\mathcal R_{{\rm IV},-}(I+W_{\rm IV})$,
where
\[
 I+W_{\rm IV}=
 \begin{cases}
  P_{\rm IV}H_d^{-1},
     & \text{on each circle},\\[1mm]
  H_d L_{\rm IV}H_d^{-1},
     & \text{on an upper lens contour},\\[1mm]
  H_d U_{\rm IV}H_d^{-1},
     & \text{on a lower lens contour},\\[1mm]
  H_{d,-}\bigl(I+(1-\chi)w_{\rm IV}E_{21}\bigr)H_{d,-}^{-1},
     & \text{on the remaining real intervals}.
 \end{cases}
\]
On a clockwise circle the plus side is the exterior. Thus
$P_{\rm IV}$ in the first line is the boundary value of the local
matrix taken from inside the disk. On the real intervals,
the jump of $N_{\rm IV}^{(1)}$ contains $I+w_{\rm IV}E_{21}$
by~\eqref{eq:siv-band}. The fixed-endpoint matrix accounts for
$I+\chi w_{\rm IV}E_{21}$. Since $E_{21}^2=0$, their quotient
is $I+(1-\chi)w_{\rm IV}E_{21}$. On the lower side of the
diameter, $P_{{\rm IV},-}^{\rm fix}
=H_{d,-}(I+\Phi_{{\rm IV},-}E_{21})$. The second factor commutes
with $E_{21}$, so the last line applies both inside and outside
the fixed-endpoint disk. On all other open real intervals the
error jump is $I$.

\item \emph{Behavior at the endpoints.}
Inside each Airy disk the local matrix has the exact jumps of
$N_{\rm IV}^{(1)}$ on the band and on both lens arcs. Their
quotient therefore extends across all three arcs and is bounded
at the center, so the singularity at each of $\pm d$ is removable.
At $\pm A_2^{-1}$ removability follows from
Section~\ref{subsec:siv-outer}, both in the generic case and at a
simple resonance. At $\pm A_1^{-1}$ the lens construction in
Section~\ref{subsec:siv-reciprocal} already gives a holomorphic
extension of $N_{\rm IV}^{(1)}$, and $H_d^{-1}$ is analytic there.
At contour junctions $\mathcal R_{\rm IV}$ is bounded in each
adjoining region. Near zero the jumps of $N_{\rm IV}^{(1)}$ and
$H_d$ agree, and $N_{\rm IV}^{(1)}$ and $H_d^{-1}$ have finite
one-sided limits. Thus $\mathcal R_{\rm IV}$ extends through zero.
\end{enumerate}

On the circles about $\pm d$, the matching
estimate~\eqref{eq:siv-match} gives $W_{\rm IV}=\ord(t^{-1})$.
On the circles about $\pm A_2^{-1}$ the matching error is
$\ord(\e^{-c_Kt})$ by Section~\ref{subsec:siv-outer}. The same
exponential bound holds on the remaining real intervals. Indeed,
$1-\chi$ vanishes near $\pm A_2^{-1}$, and outside the Airy disks
the coefficient of $-t$ in~\eqref{eq:siv-sign} has a positive
lower bound on $B_d$. On the exterior lens contours, the sign
bounds for $\Im g_{\rm IV}$ and the decay of the reflection
coefficients give
\[
 W_{\rm IV}(\lambda)
 =\ord\!\left(\e^{-c_Kt}(1+|\lambda|)^{-2}\right).
\]
The circles have fixed lengths, the remaining real intervals have
uniformly bounded lengths, and $(1+|\lambda|)^{-2}$ is integrable
on the lens contours. Hence
\[
 \|W_{\rm IV}\|_{L^1(\Gamma_{\rm IV})}
 +\|W_{\rm IV}\|_{L^2(\Gamma_{\rm IV})}
 +\|W_{\rm IV}\|_{L^\infty(\Gamma_{\rm IV})}
 =\ord(t^{-1}).
\]

Let $C_-$ be the minus boundary value of the Cauchy operator on
$\Gamma_{\rm IV}$, as in Section~\ref{subsec:si-error}, and set
$C_{W_{\rm IV}}f=C_-(fW_{\rm IV})$. The disks have fixed radii
and remain uniformly separated for $\zeta\in K$. The lens arcs
can be chosen uniformly smooth, with straight tails and angles
of intersection with the circles bounded away from zero. Away
from the junctions, disjoint contour pieces stay a fixed positive
distance apart.
Consequently the $L^2(\Gamma_{\rm IV})$ norm of $C_-$ is
uniformly bounded, and
\[
 \|C_{W_{\rm IV}}\|_{L^2\to L^2}
 \le \|C_-\|_{L^2\to L^2}\|W_{\rm IV}\|_\infty
 =\ord(t^{-1}).
\]
For sufficiently large $t$, the boundary equation is therefore
solvable by a Neumann series. It gives
\[
 \mathcal R_{{\rm IV},-}-I
 =(\mathrm{Id}-C_{W_{\rm IV}})^{-1}C_-(W_{\rm IV}),
 \qquad
 \|\mathcal R_{{\rm IV},-}-I\|_2=\ord(t^{-1}).
\]
Off the contour the solution is
\[
 \mathcal R_{\rm IV}(\lambda)
 =I+\frac{1}{2\pi\ii}
   \int_{\Gamma_{\rm IV}}
   \frac{\mathcal R_{{\rm IV},-}(\mu)W_{\rm IV}(\mu)}
        {\mu-\lambda}\,\dd\mu .
\]
By Cauchy--Schwarz,
\[
 \|(\mathcal R_{{\rm IV},-}-I)W_{\rm IV}\|_1
 \le \|\mathcal R_{{\rm IV},-}-I\|_2\|W_{\rm IV}\|_2
 =\ord(t^{-2}).
\]
Since $\|W_{\rm IV}\|_1=\ord(t^{-1})$, it follows that
$\|\mathcal R_{{\rm IV},-}W_{\rm IV}\|_1=\ord(t^{-1})$.

Choose a fixed disk about zero whose closure stays a positive
distance from $\Gamma_{\rm IV}$ for every $\zeta\in K$. Both
$(\mu-\lambda)^{-1}$ and its $\lambda$-derivative are uniformly
bounded for $\lambda$ in this disk and $\mu\in\Gamma_{\rm IV}$.
The Cauchy formula and its derivative therefore give
\begin{equation}\label{eq:siv-error-zero}
 \mathcal R_{\rm IV}(\lambda)=I+\ord(t^{-1}),\qquad
 \partial_\lambda\mathcal R_{\rm IV}(\lambda)=\ord(t^{-1}).
\end{equation}

Finally, take $\lambda=\ii\kappa$ and let $\kappa\to+\infty$ with
$\zeta$ and $t$ fixed. The contour lies in a fixed horizontal
strip. Hence $|\ii\kappa/(\mu-\ii\kappa)|\le2$ for all
$\mu\in\Gamma_{\rm IV}$ once $\kappa$ is sufficiently large, and
the ratio tends to $-1$ for each fixed $\mu$. Dominated convergence
in the Cauchy formula gives
\begin{equation}\label{eq:siv-error-infty}
 \lim_{\kappa\to+\infty}\ii\kappa
 \bigl(\mathcal R_{\rm IV}(\ii\kappa)-I\bigr)
 =-\frac{1}{2\pi\ii}
   \int_{\Gamma_{\rm IV}}\mathcal R_{{\rm IV},-}(\mu)
                         W_{\rm IV}(\mu)\,\dd\mu
 =\ord(t^{-1}).
\end{equation}

\subsection{Reconstruction in $( y,t)$}
\label{subsec:siv-rec-fields}

Let $y=t\zeta$ with $\zeta\in K$, and write $d=d(\zeta)$ as
in~\eqref{eq:sector-iv-g}. All estimates as $t\to+\infty$ below
are uniform for $\zeta\in K$. Fix a compact subset of
$\mathbb C\setminus\R$. The disks and lenses may be chosen so that
this set lies outside them, at a positive distance from
$\Gamma_{\rm IV}$. There $P_{\rm IV}=H_d$ and
$N_{\rm IV}^{(1)}=M D_{\rm IV}^{\sigma_3}$. Reversing the change
of phase gives
\begin{equation}\label{eq:siv-rh-asym}
 \begin{aligned}
  \widehat N(y,t,\lambda)
  &=\mathcal R_{\rm IV}(\lambda)H_d(\lambda)
    D_{\rm IV}(\lambda)^{-\sigma_3}
    \exp\!\left\{\frac{\ii t}{2}
    \bigl(\theta_2(\lambda;\zeta)-g_{\rm IV}(\lambda;\zeta)\bigr)
    \sigma_3\right\},\\
  \mathcal R_{\rm IV}(\lambda)&=I+\ord(t^{-1}).
 \end{aligned}
\end{equation}
The first line is exact outside the disks and lenses. The second
follows uniformly on the chosen compact set from the Cauchy formula
in Section~\ref{subsec:siv-error}. The same factorization holds near
$0_+$, where~\eqref{eq:siv-error-zero} also controls the first
spectral derivative of the leftmost factor $\mathcal R_{\rm IV}$.

\smallskip\noindent\textit{Reconstruction from the expansion at $0_+$.}\enspace
We first evaluate the two diagonal factors
in~\eqref{eq:siv-rh-asym}. In~\eqref{eq:sector-iv-scalar},
$\ell/L_{d,+}$ is real and odd on $B_d$. Pairing $\mu$ with $-\mu$
in its Cauchy integral gives the even kernel
\[
 \frac{1}{\mu-\lambda}+\frac{1}{\mu+\lambda}
 =\frac{2\mu}{\mu^2-\lambda^2},\qquad A_2^{-1}<\mu<d.
\]
The continuation of $L_d$ from the upper half-plane is also even
near zero and  $L_{d,+}(0)=\ii d$. The upper continuation of
$D_{\rm IV}$ is therefore even and satisfies
\begin{equation}\label{eq:siv-Dzero}
 D_{{\rm IV},0}(\zeta):=D_{\rm IV}(0_+)
 =\exp\!\left\{\frac{d}{2\pi}\int_{B_d}
   \frac{\ell(\mu)}{\mu L_{d,+}(\mu)}\,\dd\mu\right\}>0,
 \qquad D_{\rm IV}'(0_+)=0 .
\end{equation}
The exponent is real and uniformly bounded on $K$. Indeed, $\ell$
is bounded, $|\mu|\ge A_2^{-1}$ on $B_d$, and
$\int_{B_d}|L_{d,+}(\mu)|^{-1}\,\dd\mu\le\pi$. In particular,
both $D_{{\rm IV},0}$ and its inverse are uniformly bounded.

For the phase factor, recall that $A_2\zeta d^3=2$. Expanding the
two phases at $0_+$ gives
\[
 \begin{aligned}
  \theta_2(\lambda;\zeta)
  &=-\frac{2\ii}{\lambda^2}
    +\ii(\zeta+A_2^2)+\ord(\lambda^2),\\
  g_{\rm IV}(\lambda;\zeta)
  &=-\frac{2\ii}{\lambda^2}
    +\frac{3\ii}{d^2}+\ord(\lambda^2).
 \end{aligned}
\]
Their difference is therefore analytic and even near $0_+$ and
takes the value $\ii\Delta_{\rm IV}(\zeta)$ there, where
\[
 \Delta_{\rm IV}(\zeta)
 =\zeta+A_2^2-\frac{3}{d^2}
 =\left(A_2-\frac{1}{d}\right)^2
    \left(1+\frac{2}{A_2d}\right)>0 .
\]
Indeed, by~\eqref{eq:sector-iv-g}, we have $\zeta=2/(A_2d^3)$.
Substituting this into the expression for $\Delta_{\rm IV}$ gives
\[
 \begin{aligned}
 \Delta_{\rm IV}(\zeta)
 &=\frac{2}{A_2d^3}+A_2^2-\frac{3}{d^2}
  =\frac{(A_2d)^3-3A_2d+2}{A_2d^3}\\
 &=\frac{(A_2d-1)^2(A_2d+2)}{A_2d^3}
  =\left(A_2-\frac{1}{d}\right)^2
   \left(1+\frac{2}{A_2d}\right).
 \end{aligned}
\]
Since $d(\zeta)>A_2^{-1}$ throughout sector~IV, both factors are
strictly positive. By continuity and compactness,
$\min_{\zeta\in K}\Delta_{\rm IV}(\zeta)>0$.
As $\zeta\uparrow 2A_2^2$, we have $d(\zeta)\downarrow A_2^{-1}$,
so $\Delta_{\rm IV}(\zeta)$ tends to zero at the right edge.

Consequently, at $0_+$ the two diagonal factors in~\eqref{eq:siv-rh-asym}
multiply the first and second columns, respectively, by
\[
 D_{{\rm IV},0}^{-1}\e^{-t\Delta_{\rm IV}/2},
 \qquad
 D_{{\rm IV},0}\e^{t\Delta_{\rm IV}/2}.
\]
Both multipliers have zero spectral derivative at $0_+$. We keep
them explicit when applying the error estimate, since the second
one grows exponentially with $t$.

In the basis of~\eqref{eq:rh-zero-right}, the outer matrix
in~\eqref{eq:siv-H} has the expansion
\[
 -\ii\mathcal E^{-1}H_d(\lambda)
 =\sigma_1+\frac{\lambda}{2d}I+\ord(\lambda^2),
 \qquad \lambda\to0_+ .
\]
Multiplication on the left by
$\mathcal E^{-1}\mathcal R_{\rm IV}\mathcal E$ changes the value
at $0_+$ by $\ord(t^{-1})$. By the product rule
and~\eqref{eq:siv-error-zero}, it also changes the first derivative
by $\ord(t^{-1})$. In~\eqref{eq:rh-zero-right}, $\widehat a_1$ is
the value of the $(1,2)$ entry of $-\ii\mathcal E^{-1}\widehat N$,
while $\widehat a_2$ and $\widehat a_3$ are the derivatives of its
$(1,1)$ and $(2,2)$ entries. Restoring the two column multipliers
therefore gives
\begin{equation}\label{eq:siv-acoef}
 \begin{aligned}
  \widehat a_1
  &=D_{{\rm IV},0}\e^{t\Delta_{\rm IV}/2}
       \bigl[1+\ord(t^{-1})\bigr],\\
  \widehat a_2
  &=D_{{\rm IV},0}^{-1}\e^{-t\Delta_{\rm IV}/2}
       \left[\frac{1}{2d}+\ord(t^{-1})\right],\\
  \widehat a_3
  &=D_{{\rm IV},0}\e^{t\Delta_{\rm IV}/2}
       \left[\frac{1}{2d}+\ord(t^{-1})\right].
 \end{aligned}
\end{equation}
Here the coefficients are evaluated at $(y,t)=(t\zeta,t)$.

By~\eqref{eq:rh-profile-right} and the initial mass assumption in
Section~\ref{sec:notation-assumptions},
\[
 r(x(y,t),t)=r^\sharp(y)
 =h\bigl(A_2(y-y(0,0))\bigr).
\]
Thus $r^\sharp$ has fixed compact support. Since $\min K>0$, the
interval $tK$ lies to the right of this support for all sufficiently
large $t$. Both $r^\sharp(y)$ and $(r^\sharp)'(y)$ then vanish on
$tK$. In the right reconstruction formulas, the scalar and
exponential factors in~\eqref{eq:siv-acoef} cancel in the product
$\widehat a_1\widehat a_2$ and in the quotient
$\widehat a_3/\widehat a_1$. Hence
\begin{equation}\label{eq:siv-pq}
 \begin{aligned}
  p(x(y,t),t)&=2\widehat a_1\widehat a_2
                =d^{-1}+\ord(t^{-1}),\\
  q(x(y,t),t)&=2\widehat a_3/\widehat a_1
                =d^{-1}+\ord(t^{-1}),\\
  Q(x(y,t),t)&=p(x(y,t),t)q(x(y,t),t)
                =d^{-2}+\ord(t^{-1}).
 \end{aligned}
\end{equation}
At these points $r=0$, so $m=\rho\,\e^{2r}$ and
$n=\rho\,\e^{-2r}$ give the exact equality $m=n=\rho$.

\smallskip\noindent\textit{Reconstruction of the density.}\enspace
To determine this common value, we use the right density formula
of~\cite{KST26}*{Remark~5.6, (5.16)} in the form
\begin{equation}\label{eq:siv-density-axis}
 \frac{1}{\rho(x(y,t),t)}
 =2\lim_{\kappa\to+\infty}
      \ii\kappa\,\widehat N_{12}(y,t,\ii\kappa)
  -\frac{2}{A_2}(r^\sharp)'(y).
\end{equation}
We justify the limit along the positive imaginary axis as
in~\eqref{eq:rh-density-left-axis}. Using $y_x=\rho/A_2$ and
$\partial_y\widehat f_2=\ii A_2l_2/2$ in the spatial equation
gives the right counterpart of~\eqref{eq:rh-left-spatial-12},
\[
 \partial_y\widehat N_{12}
 =-\frac{\ii A_2}{2}\bigl(\lambda+l_2(\lambda)\bigr)
      \widehat N_{12}
  +\ii\left(\frac{A_2}{2\rho(x(y,t),t)}+(r^\sharp)'(y)\right)
      \widehat N_{22}.
\]
For $\lambda=\ii\kappa$, the coefficient of $\widehat N_{12}$ is
\[
 b_{\kappa,2}
 =\frac{A_2}{2}\left(\kappa+\sqrt{\kappa^2+A_2^{-2}}\right)>0,
 \qquad \frac{\kappa}{b_{\kappa,2}}\longrightarrow\frac{1}{A_2}.
\]
Integration from $y+1$ back to $y$ gives
\[
 \begin{aligned}
  \widehat N_{12}(y,t,\ii\kappa)
  &=\e^{-b_{\kappa,2}}\widehat N_{12}(y+1,t,\ii\kappa)\\
  &\quad-\ii\int_0^1\e^{-b_{\kappa,2}\tau}
    \left(\frac{A_2}{2\rho(x(y+\tau,t),t)}+(r^\sharp)'(y+\tau)\right)
    \widehat N_{22}(y+\tau,t,\ii\kappa)\,\dd\tau .
 \end{aligned}
\]

For sufficiently large $t$, all rays $(y+\tau)/t$, $0\le\tau\le1$,
belong to a slightly larger compact interval within sector~IV.
Fix such a $t$. The Cauchy representation in
Section~\ref{subsec:siv-error} gives
$\mathcal R_{\rm IV}(\ii\kappa)=I+\ord_t(\kappa^{-1})$ uniformly
for labels in $[y,y+1]$. The other factors in~\eqref{eq:siv-rh-asym}
are also $I+\ord_t(\kappa^{-1})$. Indeed, $H_d$ and $D_{\rm IV}$
are analytic at infinity with values $I$ and $1$, respectively, and
$\theta_2-g_{\rm IV}=\ord(\lambda^{-1})$ there. Thus
$\widehat N_{22}(y+\tau,t,\ii\kappa)\to1$ uniformly for
$0\le\tau\le1$. After multiplication by $\ii\kappa$, the boundary
term at $y+1$ tends to zero. The kernels
$b_{\kappa,2}\e^{-b_{\kappa,2}\tau}$ concentrate at $\tau=0$, and
their integral over $[0,1]$ is $1-\e^{-b_{\kappa,2}}\to1$.
Since the coefficient in parentheses is continuous in $\tau$, we obtain
\[
 \lim_{\kappa\to+\infty}\ii\kappa\,\widehat N_{12}(y,t,\ii\kappa)
 =\frac{1}{A_2}
    \left(\frac{A_2}{2\rho(x(y,t),t)}+(r^\sharp)'(y)\right).
\]
This proves~\eqref{eq:siv-density-axis} on the rays under
consideration.

It remains to evaluate this limit from the RH asymptotics. By
\eqref{eq:siv-H},
\[
 H_d(\lambda)=I+\frac{d}{2\lambda}\sigma_1+\ord(\lambda^{-2}).
\]
In~\eqref{eq:siv-rh-asym}, the second column of
$\mathcal R_{\rm IV}H_d$ is multiplied by a scalar that tends to
one as $\kappa\to+\infty$ at fixed $t$. Hence
\[
 \lim_{\kappa\to+\infty}\ii\kappa\,\widehat N_{12}(y,t,\ii\kappa)
 =\frac d2+
   \left(\lim_{\kappa\to+\infty}\ii\kappa
     \bigl(\mathcal R_{\rm IV}(\ii\kappa)-I\bigr)\right)_{12}
 =\frac d2+\ord(t^{-1})
\]
by~\eqref{eq:siv-error-infty}. Since $(r^\sharp)'(y)=0$ on $tK$
for sufficiently large $t$, formula~\eqref{eq:siv-density-axis}
now gives
\[
 \rho(x(y,t),t)^{-1}=d+\ord(t^{-1}),\qquad
 \rho(x(y,t),t)=d^{-1}+\ord(t^{-1}).
\]
The second estimate is uniform because $d>A_2^{-1}>0$.

\subsection{Reconstruction in physical coordinates}
\label{subsec:siv-physical}

We first determine the physical position $x(t\zeta,t)$ of a right
reciprocal ray $y=t\zeta$. Fix a compact interval
$K\subset(2A_1^3/A_2,2A_2^2)$. For all sufficiently large $t$,
$r^\sharp(t\zeta)=0$ for every $\zeta\in K$. The right reconstruction
formula~\eqref{eq:rh-x-right} then reads
\[
 x(t\zeta,t)=t(\zeta+A_2^2)-2\log\widehat a_1(t\zeta,t).
\]
Since $\widehat a_1>0$, taking the real logarithm in the first
line of~\eqref{eq:siv-acoef} gives
\[
 \log\widehat a_1(t\zeta,t)
 =\frac{t}{2}\Delta_{\rm IV}(\zeta)
  +\log D_{{\rm IV},0}(\zeta)+\ord(t^{-1}).
\]
Substituting this expansion and using
$\zeta+A_2^2-\Delta_{\rm IV}(\zeta)=3/d(\zeta)^2$, we obtain
\begin{equation}\label{eq:siv-coordinate}
 x(t\zeta,t)
 =\frac{3t}{d(\zeta)^2}-2\log D_{{\rm IV},0}(\zeta)+\ord(t^{-1}),
 \qquad t\to+\infty ,
\end{equation}
uniformly for $\zeta\in K$. By~\eqref{eq:siv-Dzero},
$\log D_{{\rm IV},0}$ is bounded on $K$.
Thus $x(t\zeta,t)/t$ converges uniformly on $K$ to
$3/d(\zeta)^2=3(A_2\zeta/2)^{2/3}$. This proves the sector~IV ray
map of Section~\ref{subsec:pole-free-physical-rays}.

\begin{theorem}\label{thm:sector-iv-fields}
Under the assumptions of Section~\ref{sec:notation-assumptions},
suppose that the discrete spectrum is empty. Let
$J\subset(3A_1^2,3A_2^2)$ be a compact interval. Along the
physical rays $x=\xi t$, the fields reconstructed
by~\eqref{eq:rh-fields-right} satisfy
\begin{equation}\label{eq:siv-physical-fields}
 u(x,t)=\sqrt{\frac{x}{3t}}+\ord(t^{-1}),\qquad
 v(x,t)=\sqrt{\frac{x}{3t}}+\ord(t^{-1}).
\end{equation}
Moreover, there exists $c_J>0$ such that
\[
 u(x,t)-v(x,t)=\ord(\e^{-c_Jt}).
\]
These estimates hold uniformly for $\xi=x/t\in J$ as $t\to+\infty$,
both in the generic case and at a simple resonance at
$\pm A_2^{-1}$.

By~\eqref{eq:sector-iv-g} and~\eqref{eq:siv-coordinate}, the
limiting physical and reciprocal ray variables satisfy
$\xi=3/d(\zeta)^2$. Thus the common leading term $\sqrt{\xi/3}$
is precisely the rarefaction profile $1/d(\zeta)$ of
Section~\ref{sec:empty-spectrum}. It increases across sector~IV,
with limits $A_1$ and $A_2$ at the left and right edges,
respectively.
\end{theorem}

\begin{proof}
The limiting map $\zeta\mapsto 3/d(\zeta)^2$ is strictly increasing
and maps $(2A_1^3/A_2,2A_2^2)$ onto $(3A_1^2,3A_2^2)$.
For the given $J$, we may therefore choose a compact interval
$K\subset(2A_1^3/A_2,2A_2^2)$ so that
\[
 \frac{3}{d(\min K)^2}<\min J\le\max J<\frac{3}{d(\max K)^2}.
\]
It follows from~\eqref{eq:siv-coordinate} that, for all sufficiently
large $t$,
\[
 x(t\min K,t)<t\min J\le t\max J<x(t\max K,t).
\]
Since $y_x=\rho/A_2>0$, the map $y\mapsto x(y,t)$ is strictly
increasing. Hence each physical point with $x/t\in J$ has a unique
reciprocal label $y=t\zeta$ with $\zeta\in K$, at which we can
apply~\eqref{eq:siv-pq}.

We next estimate $u-v$. Since $r^\sharp$ has fixed compact support
and $\min K>0$, this support lies to the left of $t\min K$ for all
sufficiently large $t$. Its physical image therefore lies to the
left of $x(t\min K,t)$. For $x/t\in J$, the distance from $x$ to
this image is bounded below by
\[
 t\min J-x(t\min K,t)
 =t\left(\min J-\frac{3}{d(\min K)^2}\right)+\ord(1)
 \ge c_Jt,
 \qquad
 c_J=\frac12\left(\min J-\frac{3}{d(\min K)^2}\right)>0 .
\]
Subtracting the two Green formulas in~\eqref{eq:rh-fields-right}
now gives
\[
 (u-v)(x,t)
 =\frac{A_2}{2}\int_{\operatorname{supp}r^\sharp}
   \e^{x(\eta,t)-x}
   \bigl(\e^{2r^\sharp(\eta)}-\e^{-2r^\sharp(\eta)}\bigr)\,\dd\eta .
\]
The exponential is bounded by $\e^{-c_Jt}$ throughout the integral,
and the remaining factor is integrable on a fixed compact set.
Thus $u-v=\ord(\e^{-c_Jt})$. At fixed $t$, the only dependence on
$x$ in this integral is through $\e^{-x}$. Differentiation therefore
gives the exact identity $(u-v)_x=-(u-v)$ at the same points.

Recalling that $p=u-u_x$ and $q=v+v_x$, we obtain
\[
 p+q=u+v-(u-v)_x=u+v+(u-v)=2u .
\]
By~\eqref{eq:siv-pq}, this gives
$u(x,t)=d(\zeta)^{-1}+\ord(t^{-1})$. The estimate for $u-v$ gives
the same expansion for $v(x,t)$.

Finally, dividing~\eqref{eq:siv-coordinate} by $3t$ yields
$\xi/3=d(\zeta)^{-2}+\ord(t^{-1})$. Since $\xi\in J$ and
$d(\zeta)^{-1}>A_1>0$, we have
\[
 \left|\sqrt{\frac{\xi}{3}}-\frac{1}{d(\zeta)}\right|
 =\frac{\left|\xi/3-d(\zeta)^{-2}\right|}
        {\sqrt{\xi/3}+d(\zeta)^{-1}}
 =\ord(t^{-1}).
\]
Since $\xi=x/t$, substitution into the expansions of $u$ and $v$
gives~\eqref{eq:siv-physical-fields}.
\end{proof}

\FloatBarrier

\section{Sector~V asymptotics}
\label{sec:asymptotics-sector-v}

Fix a reciprocal ray $y=t\zeta$ with $\zeta>2A_2^2$ and suppose
that the discrete spectrum is empty. We consider the right RH
problem for $\widehat N(y,t,\lambda)$ with jump matrix~\eqref{eq:rh-jump-right}.
By~\eqref{eq:signature-derivative}, the phase $\theta_2(\lambda;\zeta)$
has no stationary points on $\dot\Sigma_2$. It vanishes at the branch
points $\pm A_2^{-1}$, so for fixed $t$ the exponential factors would
tend to $1$ along a contour ending at either point. To obtain exponential
decay along the entire lens contours, we let them pass above and below
the branch points and meet the real axis in $(-A_2^{-1},A_2^{-1})$,
as shown in Figure~\ref{fig:sv-opening}(b). The estimates in the
reciprocal coordinate are uniform for $\zeta$ in any compact interval
$K\subset(2A_2^2,\infty)$.

\subsection{The right RH problem in reciprocal coordinates}
\label{subsec:sv-reciprocal}

We take the right phase $\theta_2$ as the $g$-function. Along the ray
$y=t\zeta$, we have
\begin{equation}\label{eq:sv-phase}
 g(\lambda;\zeta)=\theta_2(\lambda;\zeta)
 =A_2l_2(\lambda)\left(\zeta-\frac{2}{\lambda^2}\right),
 \qquad 2\widehat f_2(y,t,\lambda)=\ii t g(\lambda;\zeta).
\end{equation}
For $|\lambda|>A_2^{-1}$, we have $\lambda/l_2(\lambda)\ge1$ and
$4/(A_2^2\lambda^4)-2/\lambda^2\le2A_2^2$.
Hence~\eqref{eq:signature-derivative} gives
\[
 \partial_\lambda g(\lambda;\zeta)
 =A_2\frac{\lambda}{l_2(\lambda)}
   \left(\zeta+\frac{2}{\lambda^2}-\frac{4}{A_2^2\lambda^4}\right)
 \ge A_2(\min K-2A_2^2)>0 .
\]
Since $g$ is real on these intervals, for each such $\lambda$ and
all sufficiently small $\varepsilon>0$,
\[
 \Im g(\lambda-\ii\varepsilon;\zeta)<0<
 \Im g(\lambda+\ii\varepsilon;\zeta).
\]

On $\dot\Sigma_1\cup\dot\Sigma_0$, we write the upper--lower
factorization~\eqref{eq:sector-v-factorization} as
\begin{equation}\label{eq:sv-factors}
 \widehat G_{\rm R}=U_{\rm V}L_{\rm V},\qquad
 \begin{aligned}
 U_{\rm V}&=I-\overline{\mathfrak r}\,\e^{-\ii t g}E_{12},\\
 L_{\rm V}&=I+\mathfrak r\,\e^{\ii t g}E_{21}.
 \end{aligned}
\end{equation}
Here $g=g(\lambda;\zeta)$, $\mathfrak r$ is the right reflection
coefficient in~\eqref{eq:rh-reflections}, and $E_{ij}$ has its only
nonzero entry, equal to one, in position $(i,j)$. On $\dot\Sigma_0$,
$|\mathfrak r|=1$, so the $(1,1)$ entry of $U_{\rm V}L_{\rm V}$ is
$1-|\mathfrak r|^2=0$ and $\overline{\mathfrak r}=\mathfrak r^{-1}$
in the $(1,2)$ entry, as required by~\eqref{eq:rh-jump-right}.

\begin{figure}[htbp]
\centering
\begin{tikzpicture}[x=1.08cm,y=1cm,every node/.style={inner sep=1.5pt},
  ax/.style={draw=rhMuted,line width=.45pt},
  cut/.style={draw=rhInk,line width=1.05pt},
  mixed/.style={draw=rhViolet,line width=1.15pt},
  lab/.style={font=\footnotesize,text=rhInk},
  tag/.style={font=\footnotesize\bfseries,text=rhInk,anchor=west}]

 \node[tag] at (-7.15,2.77) {(a) Original contour};
 \draw[ax] (-7.1,2.08)--(7.1,2.08);
 \foreach \a/\b in {-7/-4.50,4.50/7}
   \draw[cut,rh mid arrow=.72] (\a,2.08)--(\b,2.08);
 \foreach \a/\b in {-4.50/-1.50,1.50/4.50}
   \draw[mixed,rh mid arrow=.68] (\a,2.08)--(\b,2.08);
 \draw[cut,rh mid arrow=.68] (-1.50,2.08)--(1.50,2.08);
 \foreach \x in {-5.75,-3,3,5.75}
   \node[lab,above] at (\x,2.12) {$U_{\rm V}L_{\rm V}$};
 \node[lab,above] at (0,2.12) {$-\ii\sigma_1$};

 \node[tag] at (-7.15,1.42) {(b) After opening the lenses};
 \foreach \ys/\shadecol/\lipcol in
   {1/{rhPos!58}/rhBlue,-1/{rhNeg!65}/rhAmber}{
   \begin{scope}[yscale=\ys]
     \foreach \side in {-1,1}{
       \begin{scope}[xscale=\side]
         \fill[\shadecol] (.73,0)
           .. controls (1.08,.78) and (2.13,.81) .. (3.15,.81)
           --(7,.81)--(7,0)--cycle;
       \end{scope}}
     \draw[\lipcol,rh lip,rh mid arrow=.38]
       (-7,.81)--(-3.15,.81)
       .. controls (-2.13,.81) and (-1.08,.78) .. (-.73,0);
     \draw[\lipcol,rh lip,rh mid arrow=.73]
       (.73,0) .. controls (1.08,.78) and (2.13,.81) .. (3.15,.81)
       --(7,.81);
   \end{scope}}

 \draw[ax] (-7.1,0)--(7.1,0);
 \draw[cut,rh mid arrow=.88] (-1.50,0)--(1.50,0);
 \foreach \x in {-5.75,-3,3,5.75}
   \node[lab,fill=white,inner sep=1.1pt] at (\x,0) {$I$};
 \node[lab,fill=white,inner sep=1.1pt] at (0,0) {$-\ii\sigma_1$};

 \foreach \x/\point in {-4.50/{-A_1^{-1}},-1.50/{-A_2^{-1}},
                         1.50/{A_2^{-1}},4.50/{A_1^{-1}}}{
   \foreach \row in {2.08,0}{
     \node[rh dot] at (\x,\row) {};
     \node[lab,below=2pt] at (\x,\row) {$\point$};}}
 \node[rh dot] at (-.73,0) {};
 \node[rh dot] at ( .73,0) {};
 \node[lab,anchor=north west,yshift=-2pt] at (-.73,0) {$-\lambda_{\rm V}$};
 \node[lab,anchor=north east,yshift=-2pt] at ( .73,0) {$\lambda_{\rm V}$};

 \foreach \x in {-5.85,5.85}{
   \node[lab,text=rhBlue,above]  at (\x, .83) {$L_{\rm V}$};
   \node[lab,text=rhAmber,below] at (\x,-.83) {$U_{\rm V}$};}
 \node[lab,font=\scriptsize] at (-5.85, .40) {$\Im g>0$};
 \node[lab,font=\scriptsize] at (-5.85,-.40) {$\Im g<0$};
 \node[lab] at (5.85, .40) {$\widehat N L_{\rm V}^{-1}$};
 \node[lab] at (5.85,-.40) {$\widehat N U_{\rm V}$};
\end{tikzpicture}
\caption{Opening the lenses for the right RH problem in sector~V.
All contours are oriented from left to right. The violet intervals
in (a) are $\dot\Sigma_0$, where $|\mathfrak r|=1$. In (b), the
formulas inside the right lenses give $N_{\rm V}^{(1)}$
in~\eqref{eq:sv-open}. Each of the three open portions of the cut
separated by $\pm\lambda_{\rm V}$ carries the jump $-\ii\sigma_1$.
The real jump on $\dot\Sigma_0\cup\dot\Sigma_1$ is $I$.}
\label{fig:sv-opening}
\end{figure}
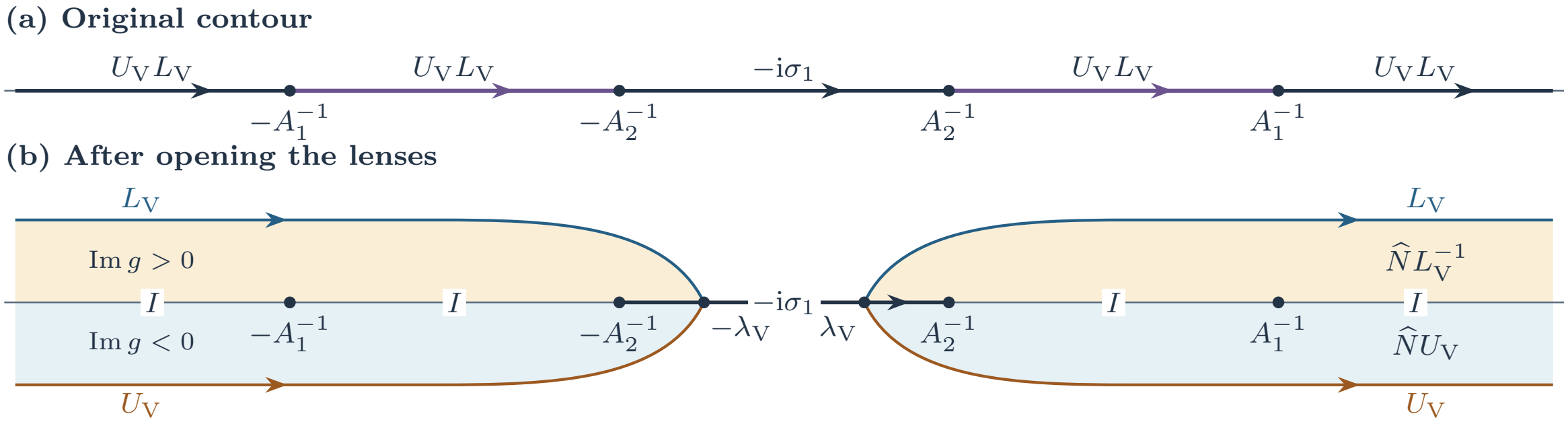

The signs of $\Im g$ allow us to move $L_{\rm V}$ above the real
axis, where $\e^{\ii t g}$ decays, and $U_{\rm V}$ below it, where
$\e^{-\ii t g}$ decays. This leaves the identity jump on
$\dot\Sigma_1\cup\dot\Sigma_0$, so we take the scalar conjugating
function to be $1$. On the portions of $\dot\Gamma_2$ enclosed by
the lenses in Figure~\ref{fig:sv-opening}(b), the original jump is
$-\ii\sigma_1$. We next show that continuing the two factors around
$\pm A_2^{-1}$ preserves this jump both in the generic case
$\gamma_2\ne0$ and at a simple resonance.

\smallskip\noindent\textit{Continuation at the branch points.}\enspace
On the mixed interval to the right of $A_2^{-1}$, the amplitudes
in the upper and lower lenses are $\mathfrak r$ and
$\mathfrak r^{-1}$, respectively. Their continuations through
$\pm A_1^{-1}$ are already given by~\eqref{eq:right-lens-continuation}.
We show that continuing them around $A_2^{-1}$, one through each
half-plane, gives the \emph{same} boundary value on the adjacent
part of the central cut. This identity allows both lenses to pass
the endpoint while preserving the jump $-\ii\sigma_1$.

Use the local variable $k_2=A_2l_2(\lambda)$, so that
$\lambda=A_2^{-1}\sqrt{1+k_2^2}$ near $A_2^{-1}$. On the upper
side, write
\[
 \mathfrak c(k_2)=k_2^{1/2}c_{11}(\lambda_+),
\]
with $k_2^{1/2}>0$ on the positive mixed interval. At $t=0$ the
scattering relation gives $c_{11}=\det(\Psi_1^{(1)},\Psi_2^{(2)})$.
Near $A_2^{-1}$ the upper continuation of $\Psi_1^{(1)}$ is
holomorphic in $\lambda$, and $k_2^{1/2}\Psi_2^{(2)}$ is
holomorphic in $k_2$ by Section~\ref{sec:notation-assumptions}.
Thus $\mathfrak c$ extends holomorphically to a disk about
$k_2=0$. We use the two scattering
identities
\[
 c_{11}(\lambda_+)\in\R\quad(\lambda\in\dot\Gamma_2),\qquad
 \overline{c_{11}(\lambda_+)}=\ii c_{21}(\lambda_+)
       \quad(\lambda\in\dot\Sigma_0),
\]
from~\cite{KST26}*{Corollary~3.23 and the proof of Proposition~3.26}.

On the upper side of the central cut $k_2=\ii v$ with $v>0$.
There $k_2^{1/2}=\e^{\ii\pi/4}\sqrt v$, so the first identity
gives $\mathfrak c(\ii v)=\ii\overline{\mathfrak c(\ii v)}$.
Both sides of
\[
 \mathfrak c(k_2)=\ii\,\overline{\mathfrak c(-\bar k_2)}
\]
are holomorphic in $k_2$ and agree on this segment. Hence the
identity holds throughout the disk. In particular, for real
$k_2>0$ the second scattering identity gives
\[
 k_2^{1/2}c_{21}(\lambda_+)
 =-\ii\,\overline{\mathfrak c(k_2)}=-\mathfrak c(-k_2).
\]
Consequently the two amplitudes on the mixed interval continue
in the local variable as
\begin{equation}\label{eq:sv-threshold-amplitudes}
 \mathfrak r:\quad -\frac{\mathfrak c(-k_2)}{\mathfrak c(k_2)},
 \qquad
 \mathfrak r^{-1}:\quad -\frac{\mathfrak c(k_2)}{\mathfrak c(-k_2)} .
\end{equation}
In the generic case $\mathfrak c(0)\ne0$, so both quotients
are holomorphic near zero and have value $-1$ there. At a simple
resonance $\mathfrak c$ has a simple zero. Cancelling the common
factor $k_2$ gives two holomorphic quotients, now with value $1$.
These are the two endpoint cases of~\cite{KST26}*{Corollary~3.33
and Section~4.1.2}.

On the central cut $k_{2,-}=-k_{2,+}$. The first quotient
in~\eqref{eq:sv-threshold-amplitudes} at $k_{2,+}$ therefore
equals the second at $k_{2,-}$. In the notation
$\mathfrak r^*(\lambda)=\overline{\mathfrak r(\bar\lambda)}$ for
the lower continuation, this says that
$(\mathfrak r^*)_-=\mathfrak r_+$ on that part of the cut.
Also $g_-=-g_+$ there. Using
$(-\ii\sigma_1)E_{21}=E_{12}(-\ii\sigma_1)$ and $E_{12}^2=0$,
we obtain the exact factorization
\begin{equation}\label{eq:sv-cut-factorization}
 U_{{\rm V},-}(-\ii\sigma_1)L_{{\rm V},+}
 =\bigl[I+\bigl(\mathfrak r_+-(\mathfrak r^*)_-\bigr)
             \e^{\ii t g_+} E_{12}\bigr](-\ii\sigma_1)
 =-\ii\sigma_1 .
\end{equation}
On the negative mixed interval,
$\mathfrak r(-\lambda)=-\overline{\mathfrak r(\lambda)}$
by~\cite{KST26}*{(4.6c)}. Reflection
$\lambda\mapsto-\bar\lambda$ preserves each half-plane and carries
both continuations to minus their complex conjugates. Hence the
same boundary identity and~\eqref{eq:sv-cut-factorization} hold
near $-A_2^{-1}$.

\smallskip\noindent\textit{Opening the lenses.}\enspace
Fix $\lambda_{\rm V}$ sufficiently close to $A_2^{-1}$ that the
continuations just constructed hold for
$\lambda_{\rm V}<|\lambda|<A_2^{-1}$, and choose it to satisfy
\[
 \sqrt{2/\min K}<\lambda_{\rm V}<A_2^{-1}.
\]
This choice is possible because $\min K>2A_2^2$. At
$\lambda=\pm\lambda_{\rm V}$ the phase satisfies
\[
 \Im g_+(\lambda;\zeta)=-\Im g_-(\lambda;\zeta)
 =A_2\sqrt{A_2^{-2}-\lambda_{\rm V}^2}
       \left(\zeta-\frac{2}{\lambda_{\rm V}^2}\right)>0
\]
with a positive lower bound on $K$.

Let $\Gamma_{\rm V}^+$ denote the two upper lens contours and
$\Gamma_{\rm V}^-$ the two lower ones. The contours meet the real
axis at $\pm\lambda_{\rm V}$ and pass above and below both branch
points on the corresponding side. They can be chosen independently
of $\zeta\in K$. Indeed, near $A_2^{-1}$,
\[
 g=k_2\left(\zeta-\frac{2A_2^2}{1+k_2^2}\right),\qquad
 \Im g=\bigl(\zeta-2A_2^2+\ord(|k_2|^2)\bigr)\Im k_2
\]
by~\eqref{eq:signature-complex}. Thus $\Im g$ has the sign of
$\Im k_2$ in a sufficiently small neighborhood, uniformly on $K$.
The branch $l_2(\lambda)\sim\lambda$ has $\Im k_2>0$ above the
real axis and $\Im k_2<0$ below it. The respective signs therefore
hold as the contours go around $A_2^{-1}$. Reflection gives the
signs at $-A_2^{-1}$. On compact
exterior intervals the lower bound for $g'$ gives the same choice
of upper and lower contours. For large $|\lambda|$ we have
$g=A_2\zeta\lambda+\ord(\lambda^{-1})$ in the strip of analyticity,
so the contours can run at fixed positive and negative heights.
By compactness on the remaining arcs, there exists $\eta_K>0$
such that
\begin{equation}\label{eq:sv-sign-gap}
 \Im g\ge\eta_K \quad\text{on }\Gamma_{\rm V}^+,\qquad
 \Im g\le-\eta_K\quad\text{on }\Gamma_{\rm V}^- .
\end{equation}

Continue the factors in~\eqref{eq:sv-factors} into the indicated
lenses and set
\begin{equation}\label{eq:sv-open}
 N_{\rm V}^{(1)}=
 \begin{cases}
  \widehat N L_{\rm V}^{-1},&\text{in an upper lens},\\
  \widehat N U_{\rm V},&\text{in a lower lens},\\
  \widehat N,&\text{elsewhere}.
 \end{cases}
\end{equation}
The deformed RH problem is the following.

\begin{enumerate}[(i)]
\item \emph{Analyticity and normalization.}
$N_{\rm V}^{(1)}$ is analytic off
$\Gamma_2\cup\Gamma_{\rm V}^+\cup\Gamma_{\rm V}^-$ and is
$I+\ord(\lambda^{-1})$ at infinity.

\item \emph{Jump relation.}
Orient the cut and all four lens contours from left to right.
Then $N_{{\rm V},+}^{(1)}=N_{{\rm V},-}^{(1)}J_{\rm V}^{(1)}$
with
\begin{equation}\label{eq:sv-open-jumps}
 J_{\rm V}^{(1)}(\lambda)=
 \begin{cases}
  L_{\rm V}(\lambda),&\lambda\in\Gamma_{\rm V}^+,\\
  U_{\rm V}(\lambda),&\lambda\in\Gamma_{\rm V}^-,\\
  -\ii\sigma_1,&|\lambda|<A_2^{-1},\quad
                    \lambda\ne\pm\lambda_{\rm V}.
 \end{cases}
\end{equation}
Indeed, on $\dot\Sigma_0\cup\dot\Sigma_1$ the new jump is
$U_{\rm V}^{-1}(U_{\rm V}L_{\rm V})L_{\rm V}^{-1}=I$.
For $\lambda_{\rm V}<|\lambda|<A_2^{-1}$,
\eqref{eq:sv-cut-factorization} gives the jump $-\ii\sigma_1$.
For $|\lambda|<\lambda_{\rm V}$ the central jump follows directly
from the original RH problem.

\item \emph{Behavior at the distinguished points.}
The matrix has finite one-sided limits at zero and is bounded in
each region adjoining $\pm\lambda_{\rm V}$. At $\pm A_2^{-1}$
it has at most fourth-root growth for fixed $t$. At $\pm A_1^{-1}$
the real jump has cancelled and the lens factors are bounded.
Each entry is therefore holomorphic in a punctured disk with
growth at most $\ord_t(|\lambda\mp A_1^{-1}|^{-1/4})$. Its
Laurent expansion has no negative powers, so these two points
are removable.
\end{enumerate}

\smallskip\noindent\textit{The outer RH problem.}\enspace
By~\eqref{eq:sv-sign-gap}, the jumps on the upper and lower lens
contours tend to $I$. The remaining jump is $-\ii\sigma_1$
on $\dot\Gamma_2$. We denote the solution of the outer RH problem
by $H_{\rm V}$. It is characterized by the following conditions.
\begin{enumerate}[(i)]
\item $H_{\rm V}$ is analytic in $\mathbb C\setminus\Gamma_2$ and
$H_{\rm V}(\lambda)\to I$ as $\lambda\to\infty$.
\item With $\Gamma_2$ oriented from left to right,
$H_{{\rm V},+}=H_{{\rm V},-}(-\ii\sigma_1)$ on $\dot\Gamma_2$.
\item $H_{\rm V}$ has at most fourth-root growth at $\pm A_2^{-1}$
and finite boundary values on the open cut.
\end{enumerate}
This problem is obtained from~\eqref{eq:siv-H} by taking
$d=A_2^{-1}$. In particular,
\begin{equation}\label{eq:sv-outer}
 H_{\rm V}(\lambda)=
 \left(\frac{\lambda+A_2^{-1}}{\lambda-A_2^{-1}}\right)^{1/4}
       \frac{I+\sigma_1}{2}
 +\left(\frac{\lambda-A_2^{-1}}{\lambda+A_2^{-1}}\right)^{1/4}
       \frac{I-\sigma_1}{2},
 \qquad \lambda\in\mathbb C\setminus\Gamma_2 .
\end{equation}
Both roots tend to one at infinity. On the open cut the upper
boundary value of the first root is $-\ii$ times its lower value,
and the multiplier of the second root is $\ii$. Since
$(I\pm\sigma_1)\sigma_1=\pm(I\pm\sigma_1)$, these multipliers
give the prescribed jump. The product of the roots is one, so
$\det H_{\rm V}=1$ and $H_{\rm V}^{-1}$ has the same fourth-root
bounds. If another normalized solution is multiplied on the right
by $H_{\rm V}^{-1}$, the quotient extends across the open cut.
Its growth at either endpoint is at most inverse square-root order.
This excludes a pole and makes both singularities removable.
Liouville's theorem thus gives uniqueness.

\subsection{The error problem}
\label{subsec:sv-error}

Set
\[
 \mathcal R_{\rm V}=N_{\rm V}^{(1)}H_{\rm V}^{-1},\qquad
 \Gamma_{\rm V}=\Gamma_{\rm V}^+\cup\Gamma_{\rm V}^- .
\]
On the open cut $N_{\rm V}^{(1)}$ and $H_{\rm V}$ have exactly
the same jump. At each of $\pm A_2^{-1}$ the quotient therefore
extends to a punctured disk, and the two fourth-root bounds give
\[
 \mathcal R_{\rm V}(\lambda)
   =\ord_t\bigl(|\lambda\mp A_2^{-1}|^{-1/2}\bigr).
\]
Since each entry is holomorphic in this punctured disk, the bound
excludes every negative Laurent coefficient. The singularities of
$\mathcal R_{\rm V}$ are removable in both endpoint cases. At
$\pm A_1^{-1}$ analyticity follows from the deformed RH problem
and~\eqref{eq:sv-outer}.

\begin{figure}[htbp]
\centering
\begin{tikzpicture}[x=1.0cm,y=1cm,
  sv label/.style={font=\footnotesize,text=rhInk,inner sep=1.5pt}]
 \draw[rh guide,densely dashed] (.15,0)--(12.85,0);
 \foreach \sg/\col in {1/rhBlue,-1/rhAmber}{
   \begin{scope}[yscale=\sg]
    \draw[\col,rh lip,rh mid arrow=.59] (2.50,0)
      .. controls (3.15,.88) and (4.40,1.02) .. (5.70,1.02)
      --(12.60,1.02);
   \end{scope}}
 \foreach \x/\s in {.55/0,2.50/{\lambda_{\rm V}},4.15/{A_2^{-1}},7.1/{A_1^{-1}}}{
   \node[rh dot] at (\x,0){};
   \node[sv label,below] at (\x,-.08){$\s$};}
 \node[sv label,above,text=rhBlue] at (7.2,1.07)
   {$H_{\rm V}L_{\rm V}H_{\rm V}^{-1}$};
 \node[sv label,below,text=rhAmber] at (7.2,-1.07)
   {$H_{\rm V}U_{\rm V}H_{\rm V}^{-1}$};
 \node[sv label,anchor=west] at (3.4,1.77)
   {$\|W_{\rm V}(\lambda)\|\le C_K(1+|\lambda|)^{-2}\e^{-\eta_Kt}$
    on both arcs};
 \node[sv label,above] at (10.4,.04) {$I$};
 \node[sv label,anchor=west] at (12.90,0) {$\lambda$};
\end{tikzpicture}
\caption{The error contour for $\Re\lambda>0$. The labels on the
arcs give the jump matrices of $\mathcal R_{\rm V}$. Across the
dashed real axis the error matrix extends holomorphically away
from $\lambda_{\rm V}$, where the two arcs meet. The reflected
arcs in $\Re\lambda<0$ have the same estimates and are oriented
from left to right.}
\label{fig:sv-error}
\end{figure}
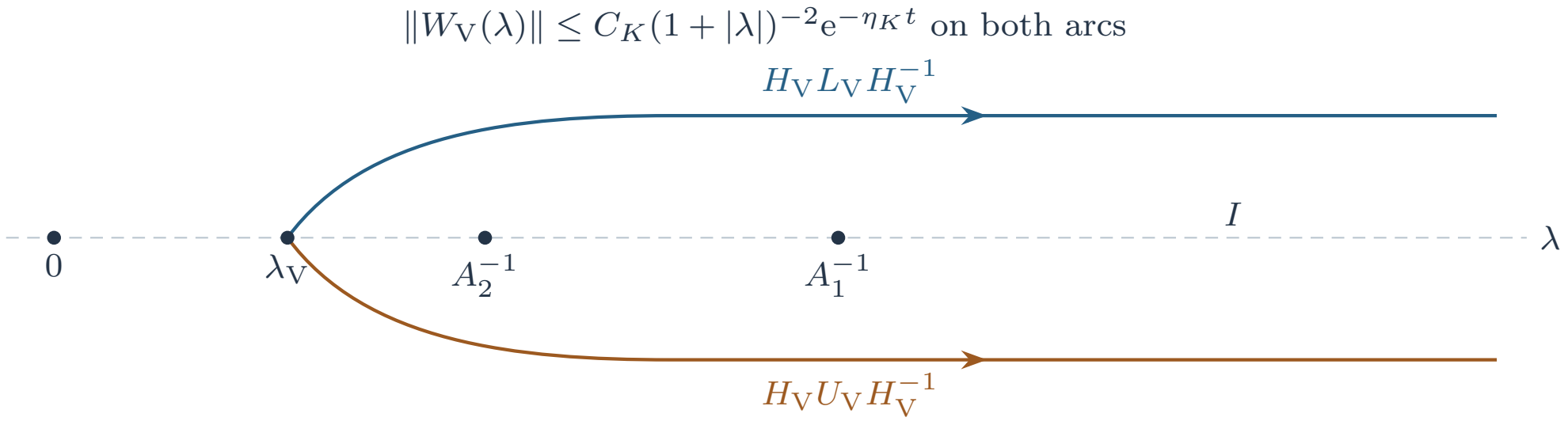

The normalized error RH problem has the following form.
\begin{enumerate}[(i)]
\item $\mathcal R_{\rm V}$ is analytic in
$\mathbb C\setminus\Gamma_{\rm V}$, including a fixed disk about
zero, and is $I+\ord(\lambda^{-1})$ at infinity.
\item On the four contours oriented from left to right,
$\mathcal R_{{\rm V},+}=\mathcal R_{{\rm V},-}(I+W_{\rm V})$, where
\begin{equation}\label{eq:sv-error-jump}
 I+W_{\rm V}=
 \begin{cases}
  H_{\rm V} L_{\rm V}H_{\rm V}^{-1},&\lambda\in\Gamma_{\rm V}^+,\\
  H_{\rm V} U_{\rm V}H_{\rm V}^{-1},&\lambda\in\Gamma_{\rm V}^- .
 \end{cases}
\end{equation}
Across the real intervals the boundary values agree.
\item At the two contour junctions $\pm\lambda_{\rm V}$ the matrix
is bounded in each adjoining region.
\end{enumerate}
The four lens contours carry the entire error jump and stay a
positive distance from $\pm A_2^{-1}$.
Figure~\ref{fig:sv-error} shows the two contours in $\Re\lambda>0$.

The matrices $H_{\rm V}$ and $H_{\rm V}^{-1}$ are bounded on
both sides of the error contour, with their corresponding
one-sided values at the junctions. The continued scattering
amplitudes are bounded on the finite arcs and are
$\ord(|\lambda|^{-2})$ on the horizontal tails. Thus
\eqref{eq:sv-factors}, \eqref{eq:sv-sign-gap}, and
\eqref{eq:sv-error-jump} give
\[
 \|W_{\rm V}(\lambda)\|
 \le C_K(1+|\lambda|)^{-2}\e^{-\eta_Kt},
 \qquad\lambda\in\Gamma_{\rm V}.
\]
In particular,
\begin{equation}\label{eq:sv-norms}
 \|W_{\rm V}\|_{L^1(\Gamma_{\rm V})}
 +\|W_{\rm V}\|_{L^2(\Gamma_{\rm V})}
 +\|W_{\rm V}\|_{L^\infty(\Gamma_{\rm V})}
 \le C_K\e^{-\eta_Kt}.
\end{equation}

For clarity, we write out the solution of the error problem. With
the orientations above, let $C_-$ be the minus boundary value of
\[
 (C_{\Gamma_{\rm V}}f)(\lambda)=\frac{1}{2\pi\ii}
   \int_{\Gamma_{\rm V}}\frac{f(\mu)}{\mu-\lambda}\,\dd\mu,
 \qquad \lambda\notin\Gamma_{\rm V},
\]
as in Section~\ref{subsec:si-error}, and set
$C_{W_{\rm V}}f=C_-(fW_{\rm V})$. The $L^2$ norm of $C_-$ is
bounded independently of $t$ and $\zeta\in K$. Indeed, the
contours are fixed for $K$, consist of smooth arcs with straight
tails, and can be chosen to meet at nonzero angles. By
\eqref{eq:sv-norms}, $\|C_{W_{\rm V}}\|_{L^2\to L^2}<1$ for
all sufficiently large $t$.

By normalization at infinity and boundedness at the junctions,
$\mathcal R_{{\rm V},-}-I\in L^2(\Gamma_{\rm V})$. The additive jump is
$\mathcal R_{{\rm V},+}-\mathcal R_{{\rm V},-}
 =\mathcal R_{{\rm V},-}W_{\rm V}$. Boundedness at the junctions
makes the integrals around small circles about these points tend
to zero. Cauchy's formula and its minus boundary value therefore
give
\begin{equation}\label{eq:sv-cauchy}
 \begin{aligned}
 \mathcal R_{{\rm V},-}-I
  &=(\mathrm{Id}-C_{W_{\rm V}})^{-1}C_-(W_{\rm V}),\\
 \mathcal R_{\rm V}(\lambda)
  &=I+\frac{1}{2\pi\ii}\int_{\Gamma_{\rm V}}
       \frac{\mathcal R_{{\rm V},-}(\mu)W_{\rm V}(\mu)}
            {\mu-\lambda}\,\dd\mu .
 \end{aligned}
\end{equation}
The inverse is given by the convergent Neumann series. This proves
uniqueness and gives
$\|\mathcal R_{{\rm V},-}-I\|_2=\ord(\e^{-\eta_Kt})$.
By Cauchy--Schwarz,
\[
 \|\mathcal R_{{\rm V},-}W_{\rm V}\|_1
 \le \|W_{\rm V}\|_1+
     \|\mathcal R_{{\rm V},-}-I\|_2\|W_{\rm V}\|_2
 =\ord(\e^{-\eta_Kt}).
\]
At a fixed positive distance from $\Gamma_{\rm V}$, both the Cauchy
kernel and its spectral derivative are uniformly bounded. Thus
\begin{equation}\label{eq:sv-error-zero}
 \mathcal R_{\rm V}(\lambda)=I+\ord(\e^{-\eta_Kt}),\qquad
 \partial_\lambda\mathcal R_{\rm V}(\lambda)=\ord(\e^{-\eta_Kt}).
\end{equation}
In particular, these estimates hold throughout a fixed disk about zero.

Along $\lambda=\ii\kappa$ we also obtain the first coefficient at
infinity. The contour lies in a fixed horizontal strip, so
$\ii\kappa/(\mu-\ii\kappa)$ is uniformly bounded there for large
$\kappa$ and tends to $-1$ for each $\mu$. Dominated convergence
in~\eqref{eq:sv-cauchy} at fixed $t$ gives
\begin{equation}\label{eq:sv-error-infty}
 \lim_{\kappa\to+\infty}\ii\kappa
       \bigl(\mathcal R_{\rm V}(\ii\kappa)-I\bigr)
 =-\frac{1}{2\pi\ii}\int_{\Gamma_{\rm V}}
      \mathcal R_{{\rm V},-}(\mu)W_{\rm V}(\mu)\,\dd\mu
 =\ord(\e^{-\eta_Kt}).
\end{equation}

\subsection{Reconstruction in $(y,t)$}
\label{subsec:sv-rec-fields}

\smallskip\noindent\textit{Asymptotics of the right RH matrix.}\enspace
Outside the lenses, \eqref{eq:sv-open} gives the exact identity
$\widehat N=\mathcal R_{\rm V}H_{\rm V}$. Given a compact subset of
$\mathbb C\setminus\R$, we may choose the lenses sufficiently close
to the real axis that this set lies outside them and at a positive
distance from $\Gamma_{\rm V}$. By~\eqref{eq:sv-error-zero},
\begin{equation}\label{eq:sv-matrix}
 \widehat N(y,t,\lambda)=H_{\rm V}(\lambda)+\ord(\e^{-ct}),
 \qquad y/t\in K,
\end{equation}
uniformly on the chosen spectral compact set. Here $c>0$ may
depend on that set as well as on $K$. In a fixed upper half-disk
about zero the same identity holds, and~\eqref{eq:sv-error-zero}
also gives the estimate for the first derivative at $0_+$.

\smallskip\noindent\textit{The coefficients at $0_+$.}\enspace
The fourth roots in~\eqref{eq:sv-outer} have upper values
$\e^{-\ii\pi/4}$ and $\e^{\ii\pi/4}$ at zero and logarithmic
derivatives $A_2/2$ and $-A_2/2$, respectively. Substitution into
\eqref{eq:sv-outer} gives, in the basis of~\eqref{eq:rh-zero-right},
\[
 -\ii\mathcal E^{-1}H_{\rm V}(\lambda)
   =\sigma_1+\frac{A_2}{2}\lambda I+\ord(\lambda^2),
 \qquad \lambda\to0_+ .
\]
Multiplying on the left by
$\mathcal E^{-1}\mathcal R_{\rm V}\mathcal E$ changes the value
and first derivative at $0_+$ by $\ord(\e^{-\eta_Kt})$. In
\eqref{eq:rh-zero-right}, $\widehat a_1$ is the value of the
$(1,2)$ entry, while $\widehat a_2$ and $\widehat a_3$ are the
derivatives of the $(1,1)$ and $(2,2)$ entries. We therefore
obtain
\begin{equation}\label{eq:sv-reconstruction-coefficients}
 \widehat a_1=1+\ord(\e^{-\eta_Kt}),\qquad
 \widehat a_2=\frac{A_2}{2}+\ord(\e^{-\eta_Kt}),\qquad
 \widehat a_3=\frac{A_2}{2}+\ord(\e^{-\eta_Kt}),
 \qquad y=t\zeta .
\end{equation}

\smallskip\noindent\textit{The fields at $x=x(y,t)$.}\enspace
Recall from~\eqref{eq:rh-profile-right} and
Section~\ref{subsec:siv-rec-fields} that
\[
 r(x(y,t),t)=r^\sharp(y)
   =h\bigl(A_2(y-y(0,0))\bigr).
\]
In particular, $r^\sharp$ has fixed compact support. Since
$\min K>0$, all $y\in tK$ lie to the right of that support for
sufficiently large $t$. Both $r^\sharp(y)$ and $(r^\sharp)'(y)$
are then zero. The right reconstruction formulas in
Section~\ref{sec:rh-reconstruction} and
\eqref{eq:sv-reconstruction-coefficients} yield
\begin{equation}\label{eq:sv-reciprocal-fields}
 \begin{aligned}
 p(x(y,t),t)&=2\widehat a_1\widehat a_2
                =A_2+\ord(\e^{-\eta_Kt}),\\
 q(x(y,t),t)&=2\widehat a_3/\widehat a_1
                =A_2+\ord(\e^{-\eta_Kt}),\\
 Q(x(y,t),t)&=4\widehat a_2\widehat a_3
                =A_2^2+\ord(\e^{-\eta_Kt}).
 \end{aligned}
\end{equation}
Here all three coefficients are evaluated at $(y,t)$. Since $r=0$,
the identities $m=\rho\e^{2r}$ and $n=\rho\e^{-2r}$ also give
$m=n=\rho$ exactly at these points.

To determine their common value, we use the expansion at
infinity. Formula~\eqref{eq:sv-outer} gives
\[
 H_{\rm V}(\lambda)
 =I+\frac{\sigma_1}{2A_2\lambda}+\ord(\lambda^{-2}).
\]
For $\lambda=\ii\kappa$ with $\kappa$ large we are outside the
lenses. Substituting $\widehat N=\mathcal R_{\rm V}H_{\rm V}$ and
using~\eqref{eq:sv-error-infty}, we find
\[
 \lim_{\kappa\to+\infty}\ii\kappa\,\widehat N_{12}(y,t,\ii\kappa)
 =\frac{1}{2A_2}
  +\left(\lim_{\kappa\to+\infty}\ii\kappa
           \bigl(\mathcal R_{\rm V}(\ii\kappa)-I\bigr)\right)_{12}
 =\frac{1}{2A_2}+\ord(\e^{-\eta_Kt}).
\]
The right density formula~\eqref{eq:siv-density-axis} applies along
this same spectral ray. Indeed, for $y/t\in K$ and all large $t$,
the labels $y+\tau$, $0\le\tau\le1$, lie in $t$ times a slightly
larger compact interval within sector~V. For fixed such $t$,
\eqref{eq:sv-cauchy} and $H_{\rm V}(\infty)=I$ give
$\widehat N_{22}(y+\tau,t,\ii\kappa)\to1$ uniformly in $\tau$.
This is the normalization used in the integration of the right
spatial equation in Section~\ref{subsec:siv-rec-fields}. Since
$(r^\sharp)'(y)=0$, it follows that
\begin{equation}\label{eq:sv-density}
 \frac{1}{\rho(x(y,t),t)}
 =2\lim_{\kappa\to+\infty}\ii\kappa\,\widehat N_{12}(y,t,\ii\kappa)
 =\frac{1}{A_2}+\ord(\e^{-\eta_Kt}),\qquad
 \rho(x(y,t),t)=A_2+\ord(\e^{-\eta_Kt}).
\end{equation}

\subsection{Reconstruction in physical coordinates}
\label{subsec:sv-physical}

For $y/t\in K$ and all sufficiently large $t$, we have
$r^\sharp(y)=0$ and, by~\eqref{eq:sv-reconstruction-coefficients},
$\log\widehat a_1(y,t)=\ord(\e^{-\eta_Kt})$. The exact right
coordinate formula~\eqref{eq:rh-x-right} thus gives
\begin{equation}\label{eq:sv-coordinate}
 x(t\zeta,t)=t(\zeta+A_2^2)+\ord(\e^{-\eta_Kt}),\qquad
 \frac{x(t\zeta,t)}{t}
 =\zeta+A_2^2+\ord(t^{-1}\e^{-\eta_Kt}).
\end{equation}
The limiting map sends $\zeta>2A_2^2$ onto $\xi=x/t>3A_2^2$,
as in~\eqref{eq:signature-physical-map}.

\begin{theorem}\label{thm:sector-v-background}
Under the assumptions of Section~\ref{sec:notation-assumptions},
suppose that the discrete spectrum is empty. For every compact
interval $J\subset(3A_2^2,\infty)$ there exists $c_J>0$ such that
the fields reconstructed by~\eqref{eq:rh-fields-right} satisfy
\begin{equation}\label{eq:sv-physical-fields}
 u(x,t)=A_2+\ord(\e^{-c_Jt}),\qquad
 v(x,t)=A_2+\ord(\e^{-c_Jt}),\qquad t\to+\infty ,
\end{equation}
uniformly for $x/t\in J$. The estimates hold in the generic case
and at a simple resonance at $\pm A_2^{-1}$.
\end{theorem}

\begin{proof}
Choose a compact interval $K\subset(2A_2^2,\infty)$ such that
\[
 A_2^2+\min K<\min J\le\max J<A_2^2+\max K.
\]
At the two ends of $K$, formula~\eqref{eq:sv-coordinate} gives
\[
 x(t\min K,t)<t\min J\le t\max J<x(t\max K,t)
\]
for all sufficiently large $t$. Since $y_x=\rho/A_2>0$, the map
$y\mapsto x(y,t)$ is strictly increasing. Every physical point
with $x/t\in J$ therefore has a unique reciprocal label $y\in tK$,
and~\eqref{eq:sv-reciprocal-fields} gives the estimates for
$p=u-u_x$ and $q=v+v_x$ at that point.

To recover $u$ and $v$, consider the physical image of
$\operatorname{supp}r^\sharp$ at time $t$. For large $t$ its
labels all lie to the left of $t\min K$. Thus, for every point
$x(\eta,t)$ in that image and every $x/t\in J$,
\[
 \begin{aligned}
 x-x(\eta,t)
 &\ge t\min J-x(t\min K,t)\\
 &=t(\min J-A_2^2-\min K)+\ord(\e^{-\eta_Kt})
 \ge \tfrac12(\min J-A_2^2-\min K)t .
 \end{aligned}
\]
The last coefficient is positive by the choice of $K$. Subtract
the two Green formulas~\eqref{eq:rh-fields-right}. Their
integrands agree outside $\operatorname{supp}r^\sharp$, and the
preceding inequality fixes the sign in the Green kernel. Hence
\[
 (u-v)(x,t)=\frac{A_2}{2}\int_{\operatorname{supp}r^\sharp}
   \e^{x(\eta,t)-x}
   \bigl(\e^{2r^\sharp(\eta)}-\e^{-2r^\sharp(\eta)}\bigr)\,\dd\eta .
\]
The factor in parentheses is integrable on a fixed compact set.
It follows that $u-v=\ord(\e^{-c't})$ with
$c'=(\min J-A_2^2-\min K)/2$. At fixed $t$ the dependence on $x$
in this integral is through $\e^{-x}$, so $(u-v)_x=-(u-v)$.
Consequently
\[
 p+q=u+v-(u-v)_x=u+v+(u-v)=2u .
\]
The first two lines of~\eqref{eq:sv-reciprocal-fields} give
$u=A_2+\ord(\e^{-\eta_Kt})$. The estimate for $u-v$ gives the
second assertion of~\eqref{eq:sv-physical-fields}, with the same
exponent $c_J=\min\{\eta_K,c'\}$ valid for both fields.
\end{proof}
\FloatBarrier

\section{Concluding remarks}
\label{sec:concluding-remarks}

Theorem~\ref{thm:solitonless-main-results} describes the long-time
behavior of $u$ and $v$ for solitonless data in the interiors of
the five sectors. When the discrete spectrum is present, each pair
of eigenvalues $\pm\lambda_k$, $0<\lambda_k<A_2^{-1}$, enters the
right and left RH problems through the residue conditions
\eqref{eq:rh-poles-right} and~\eqref{eq:rh-poles-left}, respectively.
By~\eqref{eq:rh-phases}, the exponential in the right residue
condition at $\lambda_{k+}$ is
\[
 \e^{2\widehat f_2(y,t,\lambda_{k+})}
 =\exp\!\left\{-\sqrt{1-A_2^2\lambda_k^2}
               \left(y-\frac{2t}{\lambda_k^2}\right)\right\}.
\]
It remains of order one when $y-2t/\lambda_k^2$ stays bounded.
The corresponding ray $\zeta=y/t=2/\lambda_k^2$ lies in sector~V
because $2/\lambda_k^2>2A_2^2$. The right-background relation
$x/t=A_2^2+\zeta$ in~\eqref{eq:signature-physical-map} thus gives
$A_2^2+2/\lambda_k^2$ as the expected physical speed of the soliton.

The four limiting sector boundaries in Table~\ref{tab:pole-free-regions}
lead to different transition problems. At $\xi=x/t=3A_1^2/4$, the
two positive stationary points of the left phase merge at $2/A_1$,
and the two negative ones merge at $-2/A_1$. As $\xi$ approaches
$A_1^2$ from sector~II, the larger positive stationary point tends
to infinity and the smaller one tends to $\sqrt{2}/A_1$,
by~\eqref{eq:signature-roots}. In the corresponding limit
$\widetilde y/t\to0$, bounded left labels $\widetilde y$ can still
lie in the support of the transported profile $\widetilde r^\sharp$
in~\eqref{eq:rh-profile-left}.

At the two edges of the rarefaction region, $\xi=3A_1^2$ and
$\xi=3A_2^2$, the moving endpoint $d(\zeta)$ in~\eqref{eq:sector-iv-g}
reaches $A_1^{-1}$ and $A_2^{-1}$, respectively. The cubic behavior
of the phase at these edges suggests a transition scale
$x-3A_j^2t=\ord(t^{1/3})$, $j=1,2$. Justifying this scale in the
physical coordinate requires uniform control of the coordinate
error near each edge, as discussed in
Section~\ref{subsec:pole-free-physical-rays}.

We will adress the points highlighted above in the subsequent publication, which is currently in preparation.

\section{Acknowledgment}

IK acknowledges the support from the Austrian Science Fund (FWF), grant no.
10.55776/ESP691.
DS acknowledges the support from the National 
Research Foundation of Ukraine, grant no. 2025.07/0437.

\section{Declaration of generative AI and AI-assisted technologies in the writing process}

We used OpenAI’s ChatGPT (GPT-6 Sol) to transcribe handwritten notes into LaTeX, fill in routine mathematical details, check proofs, and improve the clarity of the exposition. We reviewed all AI-assisted material and independently verified the mathematical arguments by hand. We take full responsibility for the final manuscript.

\bibliography{references}

@article{BIS10,
  author = {Boutet de Monvel, Anne and Its, Alexander and Shepelsky, Dmitry},
  title = {{Painlev\'{e}-type asymptotics for the Camassa--Holm equation}},
  journal = {SIAM J. Math. Anal.},
  volume = {42},
  year = {2010},
  number = {4},
  pages = {1854--1873},
}

@article{BKS20,
  author = {Boutet de Monvel, Anne and Karpenko, Iryna and Shepelsky, Dmitry},
  title = {{A Riemann-Hilbert approach to the modified Camassa--Holm equation with nonzero boundary conditions}},
  journal = {J. Math. Phys.},
  volume = {61},
  year = {2020},
  number = {3},
  pages = {031504, 24},
}

@article{BKS21,
  author  = {{Boutet de Monvel}, Anne and Karpenko, Iryna and Shepelsky, Dmitry},
  title   = {The modified {Camassa--Holm} equation on a nonzero background:
             large-time asymptotics for the {Cauchy} problem},
  journal = {Pure and Applied Functional Analysis},
  year    = {2022},
  volume  = {7},
  number  = {3},
  pages   = {887--914}
}

@article{BKST09,
  author = {Boutet de Monvel, Anne and Kostenko, Aleksey and Shepelsky, Dmitry and Teschl, Gerald},
  title = {{Long-time asymptotics for the Camassa--Holm equation}},
  journal = {SIAM J. Math. Anal.},
  volume = {41},
  year = {2009},
  number = {4},
  pages = {1559--1588},
}

@article{BS06,
  author = {Boutet de Monvel, Anne and Shepelsky, Dmitry},
  title = {{Riemann--Hilbert approach for the Camassa--Holm equation on the line}},
  journal = {C. R. Math. Acad. Sci. Paris},
  volume = {343},
  year = {2006},
  number = {10},
  pages = {627--632},
}

@article{DZ93,
  author = {Deift, P. and Zhou, X.},
  title = {{A steepest descent method for oscillatory Riemann--Hilbert problems. Asymptotics for the MKdV equation}},
  journal = {Ann. Math.},
  volume = {137},
  year = {1993},
  number = {2},
  pages = {295--368},
}

@article{Karpenko2022,
  author  = {Karpenko, I.},
  title   = {{Long-time asymptotics for the modified Camassa--Holm equation with nonzero boundary conditions}},
  journal = {Journal of Mathematical Physics, Analysis, Geometry},
  volume  = {18},
  number  = {2},
  pages   = {224--252},
  year    = {2022},
  doi     = {10.15407/mag18.02.224}
}

@article{KST22,
  author = {Karpenko, Iryna and Shepelsky, Dmitry and Teschl, Gerald},
  title = {{A Riemann--Hilbert approach to the modified Camassa--Holm equation with step-like boundary conditions}},
  journal = {Monatshefte f\"ur Mathematik},
  volume = {201},
  year = {2023},
  pages = {127–172},
}

@article{SQQ11,
    author = {J. Song and C. Qu and Z. Qiao}, 
    title = {A new integrable two-component system with cubic nonlinearity},
    journal = {J. Math. Phys.},
    year = 2011,
    volume = {52, 1 },
    pages = {013503}
}

@article{KST25,
  author  = {Karpenko, Iryna and Shepelsky, Dmitry and Teschl, Gerald},
  title   = {The Modified {Camassa--Holm} Equation with Step-Like Boundary
             Conditions: A Characterization of Existence},
  journal = {arXiv preprint arXiv:2507.02100},
  year    = {2025},
  doi     = {10.48550/arXiv.2507.02100},
  url     = {https://arxiv.org/abs/2507.02100}
}

@misc{KST26,
  author        = {Karpenko, Iryna and Shepelsky, Dmitry and Teschl, Gerald},
  title         = {A {Riemann--Hilbert} approach to the two-component
                   modified {Camassa--Holm} system with step-like
                   boundary conditions},
  year          = {2026},
  howpublished  = {arXiv:2610.39938},
  url           = {https://arxiv.org/abs/2610.39938}
}

@article{FLY,
  author  = {Fan, Engui and Li, Gaozhan and Yang, Yiling},
  title   = {On the long-time asymptotics of the modified {Camassa--Holm}
             equation with step-like initial data},
  journal = {European J. Appl. Math.},
  volume  = {37},
  number  = {2},
  year    = {2026},
  pages   = {405--448},
  doi     = {10.1017/S0956792525000178}
}

@article{Lenells17,
  author  = {Lenells, Jonatan},
  title   = {The nonlinear steepest descent method for
             {Riemann--Hilbert} problems of low regularity},
  journal = {Indiana Univ. Math. J.},
  year    = {2017},
  volume  = {66},
  number  = {4},
  pages   = {1287--1332},
  doi     = {10.1512/iumj.2017.66.6078}
}

@article{AELT16,
  author  = {Andreiev, Kyrylo and Egorova, Iryna and
             Lange, Till Luc and Teschl, Gerald},
  title   = {Rarefaction waves of the {Korteweg--de Vries} equation
             via nonlinear steepest descent},
  journal = {J. Differential Equations},
  year    = {2016},
  volume  = {261},
  number  = {10},
  pages   = {5371--5410},
  doi     = {10.1016/j.jde.2016.08.009}
}

@article{Minakov15,
  author  = {Minakov, Alexander},
  title   = {{Riemann--Hilbert} problem for {Camassa--Holm} equation
             with step-like initial data},
  journal = {J. Math. Anal. Appl.},
  year    = {2015},
  volume  = {429},
  number  = {1},
  pages   = {81--104},
  doi     = {10.1016/j.jmaa.2015.03.059}
}

@article{Minakov16,
  author  = {Minakov, Alexander},
  title   = {Asymptotics of step-like solutions for the {Camassa--Holm}
             equation},
  journal = {J. Differential Equations},
  year    = {2016},
  volume  = {261},
  number  = {11},
  pages   = {6055--6098},
  doi     = {10.1016/j.jde.2016.08.028}
}
\end{document}